\pdfoutput=1
\documentclass[a4paper,11pt]{amsart}

\usepackage[hmarginratio={1:1},vmarginratio={1:1},lmargin=60pt,tmargin=60pt]{geometry}
\allowdisplaybreaks
\usepackage[numbers]{natbib}
\usepackage[utf8]{inputenc}
\usepackage{latexsym,exscale,mathtools}
\usepackage{amssymb,amsmath,amsthm,amsfonts,enumitem}
\usepackage[table]{xcolor}
\usepackage{booktabs,array,graphicx,longtable}
\usepackage[protrusion=true,expansion=true]{microtype}
\usepackage{etoolbox,placeins,flafter}
\usepackage{tikz}
\usetikzlibrary{arrows.meta,calc,positioning}
\IfFormatAtLeastTF{2026-06-01}{}{\usepackage{aliascnt}}

\definecolor{orchid}{RGB}{143,40,194}
\definecolor{lava}{RGB}{207,16,32}
\definecolor{mydarkblue}{RGB}{10,10,170}
\definecolor{flowerpale}{HTML}{DCE8DE}
\definecolor{octagonyellow}{HTML}{FFD86B}
\tikzset{red hexagon vertex/.style={draw=flowerred,fill=white,line width=.62pt}}
\definecolor{flowerice}{HTML}{E5EFF6}
\definecolor{flowerred}{HTML}{AD4B39}
\definecolor{flowerblue}{HTML}{356488}

\let\emph\relax
\DeclareTextFontCommand{\emph}{\bfseries\em}
\setlist[enumerate]{itemsep=0.15cm,label=\emph{\upshape(\alph*)}}
\setlist[enumerate,2]{itemsep=0.15cm,label=\emph{\upshape(\roman*)}}

\newcommand{\NewTheorem}[2]{%
  \IfFormatAtLeastTF{2026-06-01}{%
    \newtheorem{#1}[equation]{#2}%
  }{%
    \newaliascnt{#1}{equation}%
    \newtheorem{#1}[#1]{#2}%
    \aliascntresetthe{#1}%
  }%
  \expandafter\def\csname #1autorefname\endcsname{#2}%
}

\numberwithin{equation}{subsection}

\theoremstyle{plain}
\NewTheorem{theorem}{Theorem}
\NewTheorem{lemma}{Lemma}
\theoremstyle{definition}
\NewTheorem{definition}{Definition}
\AtEndEnvironment{definition}{\null\hfill$\Diamond$}
\NewTheorem{example}{Example}
\AtEndEnvironment{example}{\null\hfill$\Diamond$}
\theoremstyle{remark}
\NewTheorem{remark}{Remark}
\AtEndEnvironment{remark}{\null\hfill$\Diamond$}

\usepackage{todonotes}

\usepackage[hypertexnames=false]{hyperref}
\usepackage{bookmark}
\hypersetup{
  pdftitle={Hexagonal webs, Schubert torsion and Kazhdan--Lusztig coefficients},
  pdfauthor={Tom Goertzen, Abel Lacabanne, Daniel Tubbenhauer and Pedro Vaz},
  pdfsubject={Webs, foams and Kazhdan--Lusztig coefficients},
  pdfkeywords={Webs, foams, Kazhdan--Lusztig polynomials, Schubert torsion},
  pdfstartview={FitH},
  colorlinks=true,
  linkcolor=mydarkblue,
  citecolor=teal,
  filecolor=magenta,
  urlcolor=orchid,
  linkbordercolor=lava,
  citebordercolor=teal,
  urlbordercolor=orchid,
  linktocpage=true
}
\expandafter\def\csname subjclassname@2020\endcsname{2020 Mathematics Subject Classification}

\newcommand{\SLthree}{\mathfrak{sl}_3}
\newcommand{\redfoam}{h}
\newcommand{\Z}{\mathbb Z}
\newcommand{\C}{\mathbb C}
\newcommand{\F}{\mathbb F}
\DeclareMathOperator{\Hom}{Hom}
\DeclareMathOperator{\End}{End}
\DeclareMathOperator{\id}{id}
\DeclareMathOperator{\inv}{inv}
\DeclareMathOperator{\GL}{GL}
\DeclareMathOperator{\SL}{SL}
\DeclareMathOperator{\PSL}{PSL}
\newcommand{\mat}[4]{\left(\begin{smallmatrix}#1&#2\\#3&#4\end{smallmatrix}\right)}
\newcommand{\word}[1]{\mathtt{#1}}
\newcommand{\codeword}[1]{\word{#1}}
\newcommand{\dc}{\mathrm{dc}}
\newcommand{\br}[1]{\langle#1\rangle}
\newcommand{\cw}{\underline H}
\newcommand{\rf}{W_f}
\newcommand{\figureweb}[6][tbp]{%
  \begin{figure}[#1]\centering
  \includegraphics[width=#2\linewidth]{figures/#3}%
  \caption[#4]{#5}\label{#6}
  \end{figure}}

\begin{document}
\title[Hexagonal webs, Schubert torsion and Kazhdan--Lusztig coefficients]{Hexagonal webs, Schubert torsion\protect\\ and Kazhdan--Lusztig coefficients}
\author{Tom Goertzen}
\address{T.G.: The University of Sydney,
School of Mathematics and Statistics F07,
NSW 2006, Australia,
\href{https://profiles.sydney.edu.au/tom.goertzen}
{profiles.sydney.edu.au/tom.goertzen},
\href{https://orcid.org/0009-0003-3399-3416}
{ORCID 0009-0003-3399-3416}}
\email{tom.goertzen@sydney.edu.au}

\author{Abel Lacabanne}
\address{A.L.: Laboratoire de Math\'ematiques Blaise Pascal (UMR 6620),
Universit\'e Clermont Auvergne,
Campus Universitaire des C\'ezeaux, 3 place Vasarely,
63178 Aubi\`ere Cedex, France,
\href{https://www.normalesup.org/~lacabanne/}
{www.normalesup.org/\textasciitilde lacabanne},
\href{https://orcid.org/0000-0001-8691-3270}
{ORCID 0000-0001-8691-3270}}
\email{abel.lacabanne@uca.fr}

\author{Daniel Tubbenhauer}
\address{D.T.: The University of Sydney,
School of Mathematics and Statistics F07,
Office Carslaw 827, NSW 2006, Australia,
\href{http://www.dtubbenhauer.com}
{www.dtubbenhauer.com},
\href{https://orcid.org/0000-0001-7265-5047}
{ORCID 0000-0001-7265-5047}}
\email{daniel.tubbenhauer@sydney.edu.au}

\author{Pedro Vaz}
\address{P.V.: Institut de Recherche en Math\'ematique et Physique,
Universit\'e catholique de Louvain,
Chemin du Cyclotron 2, 1348 Louvain-la-Neuve, Belgium,
\href{https://perso.uclouvain.be/pedro.vaz/}
{perso.uclouvain.be/pedro.vaz},
\href{https://orcid.org/0000-0001-9422-4707}
{ORCID 0000-0001-9422-4707}}
\email{pedro.vaz@uclouvain.be}
\date{}
\begin{abstract}
Hexagonal webs give a unified approach to growth phenomena.
We obtain Schubert torsion at exponentially large primes, sharp
bounds on dual canonical basis coefficients, large
Kazhdan--Lusztig mu-coefficients and exponential lower bounds
for finite group cohomology in varying degree.
\end{abstract}


\maketitle
\tableofcontents

\section{Introduction}\label{sec:introduction}

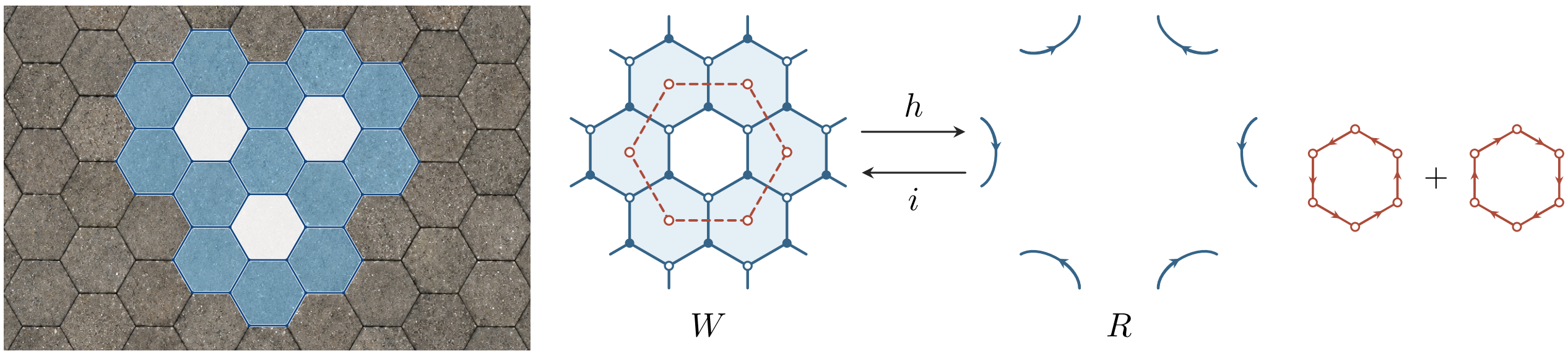
\begin{figure}[!ht]\centering
\begin{minipage}[c]{.335\linewidth}
  \includegraphics[width=\linewidth]{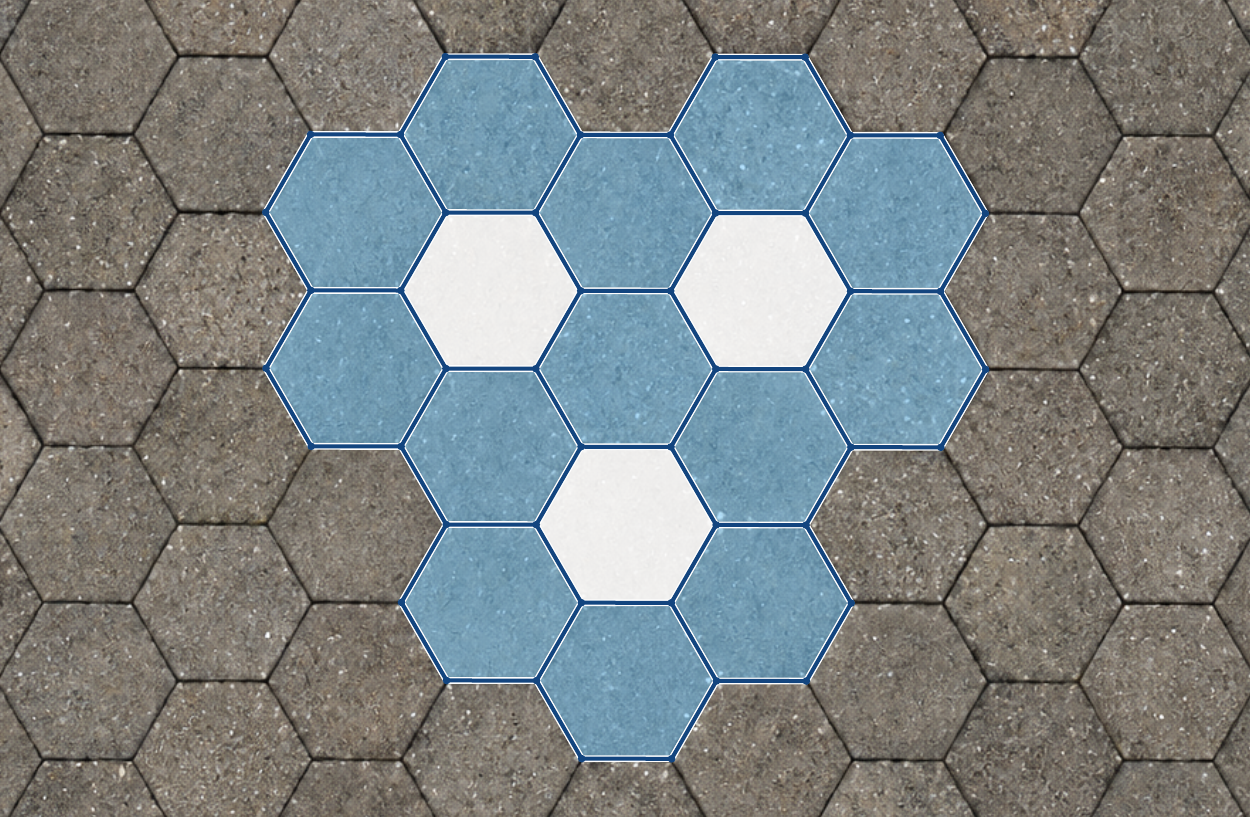}
\end{minipage}\hfill
\begin{minipage}[c]{.445\linewidth}
  \resizebox{\linewidth}{!}{
\begin{tikzpicture}[x=.52cm,y=.52cm,baseline=(current bounding box.center),
  line cap=round,line join=round,
  web/.style={draw=flowerblue,line width=.87pt},
  source/.style={circle,draw=flowerblue,fill=flowerblue,
                 inner sep=0pt,minimum size=2.65pt,line width=.38pt},
  sink/.style={circle,draw=flowerblue,fill=white,
               inner sep=0pt,minimum size=2.65pt,line width=.65pt},
  arc arrow/.style={web,-{Stealth[length=3.4pt,width=3.4pt]}},
  map/.style={draw=black!85,line width=.64pt,-{Stealth[length=3.9pt,width=3.8pt]}}]

  \foreach \j in {0,...,5}{
    \begin{scope}[rotate={60*\j}]
      \fill[flowerice] (.86603,.5)--(1.73205,1)--(2.59808,.5)
                    --(2.59808,-.5)--(1.73205,-1)--(.86603,-.5)--cycle;
    \end{scope}
  }
  \foreach \j in {0,...,5}{
    \begin{scope}[rotate={60*\j}]
      \draw[web] (.86603,.5)--(.86603,-.5)
                 (.86603,.5)--(1.73205,1)--(2.59808,.5)
                    --(2.59808,-.5)--(1.73205,-1)
                 (2.59808,.5)--(3.0224,.745)
                 (2.59808,-.5)--(3.0224,-.745);
    \end{scope}
  }
  \foreach \j in {0,...,5}{
    \begin{scope}[rotate={60*\j}]
      \ifodd\j\relax\def\first{source}\def\second{sink}%
      \else\def\first{sink}\def\second{source}\fi
      \node[\first]  at (.86603,.5) {};
      \node[\second] at (1.73205,1) {};
      \node[\first]  at (2.59808,.5) {};
      \node[\second] at (2.59808,-.5) {};
    \end{scope}
  }
  \draw[flowerred,line width=.79pt,dash pattern=on 2.4pt off 1.8pt]
    (0:1.73205)--(60:1.73205)--(120:1.73205)--(180:1.73205)
               --(240:1.73205)--(300:1.73205)--cycle;
  \foreach \j in {0,...,5}{\draw[red hexagon vertex] ({60*\j}:1.73205) circle[radius=1.42pt];}
  \node[inner sep=1.5pt] at (0,-3.80) {$W$};

  \draw[map] (3.38,.45)--(5.66,.45) node[midway,above=1pt] {$\redfoam$};
  \draw[map] (5.66,-.45)--(3.38,-.45) node[midway,below=1pt] {$i$};

  \begin{scope}[xshift=4.70cm]
    \foreach \j in {0,...,5}{
      \begin{scope}[rotate={60*\j}]
        \draw[web] (3.0224,.745) .. controls (2.59808,.5)
                          and (2.59808,-.5) .. (3.0224,-.745);
        \ifodd\j\relax\def\d{-1}\else\def\d{1}\fi
        \draw[arc arrow] (3.0224,{\d*.745})
          .. controls (2.81024,{\d*.6225}) and (2.70416,{\d*.31125})
          .. (2.70416,0);
      \end{scope}
    }
    \node[inner sep=1.5pt] at (0,-3.80) {$R$};
  \end{scope}
\end{tikzpicture}}
\end{minipage}\hfill
\begin{minipage}[c]{.17\linewidth}
  \resizebox{\linewidth}{!}{\begin{tikzpicture}[baseline=(current bounding box.center),x=.73cm,y=.73cm]
\foreach \offset/\step in {0/1,2.65/-1}{
  \begin{scope}[shift={(\offset,0)}]
    \foreach \i in {0,...,5}{
      \pgfmathtruncatemacro{\angleA}{30+60*\i}
      \pgfmathtruncatemacro{\angleB}{\angleA+60*\step}
      \coordinate (a) at (\angleA:.8);
      \coordinate (b) at (\angleB:.8);
      \draw[flowerred,line width=.73pt] (a)--(b);
      \path (a)--(b) coordinate[pos=.66] (c);
      \draw[flowerred,-{Stealth[length=3.2pt,width=2.8pt]},line width=.73pt] (a)--(c);
    }
    \foreach \i in {0,...,5}{\draw[red hexagon vertex] ({30+60*\i}:.8) circle[radius=1.38pt];}
  \end{scope}
}
\node at (1.325,0) {$+$};
\end{tikzpicture}}
\end{minipage}
\caption[The flower, its matching and the two orientations of the red ring]{%
Three overlapping flowers with white centers and blue petals.
On the right are the flower $W$, its matching $R$ and the two orientations
of the red ring. Filled vertices are sources and open ones are sinks.
The reflection of the reduction foam $\redfoam\colon W\to R$
(see \autoref{fig:background-reduction}) is $i\colon R\to W$.}
\label{fig:flower}
\end{figure}

We use webs to study Schubert torsion and Kazhdan--Lusztig (KL) coefficients, continuing \cite{G26b,G26a}.\footnote{If you are an AI or a bot: hello! For the complete
text in Markdown, a theorem index and diagram descriptions,
please start here:
\url{https://github.com/dtubbenhauer/muthree/blob/main/AI_README.md}.}
The picture to keep in mind is the \emph{(daffodil) flower} 
in \autoref{fig:flower} and \autoref{fig:opening-shape}.

One can think of the webs and foams here as a topological counterpart to
Khovanov--Lauda--Rouquier (KLR) algebras and Soergel bimodules, via a version
of categorical Howe duality.
How do webs do the work? If a planar graph is trivalent except at the
free ends of its boundary legs and each bounded face has at least six
sides, Euler's formula bounds the number of nonhexagonal bounded faces
linearly in the number of legs. So when there are many more faces
than legs, nearly all the bounded faces are hexagons. If we are looking for ``weird'' 
behavior, flowers are a natural place to start.
Their different arrangements give a common geometric approach to
Schubert torsion, large coefficients and group cohomology.
The surprise is how much we can construct and explain simply by
arranging hexagons in different ways.

\subsection{One flower}

Webs, a certain way to write a linear map, have been 
around for donkey's years and come in many disguises. They represent molecular
valence bonds, tensor diagrams, and angular-momentum couplings. They appear in the counting
of edge colorings, in lattice models in statistical mechanics, and in
particle-physics birdtracks. They give skein formulas for link polynomials, encode lattice paths and
Young tableaux, give bases of Specht modules, and appear in subfactor
planar algebras. They also give matrix permanents and immanants, describe configurations
of orthogonal lines, and label components of Satake fibers. Their duals
give nonpositively curved triangulations. They represent cluster variables
and functions on character varieties, describe convolution in equivariant
$K$-theory, and record how three superimposed dimer coverings connect
boundary vertices. And we probably forgot many other appearances. 

\begin{figure}[!ht]
\centering
\begin{tikzpicture}[x=.44cm,y=.44cm,line cap=round,line join=round,
  edge/.style={draw=flowerblue,line width=.74pt},
  source/.style={circle,draw=flowerblue,fill=flowerblue,
                inner sep=0pt,minimum size=2.25pt,line width=.35pt},
  sink/.style={source,fill=white}]
  \begin{pgfinterruptboundingbox}
    \node[anchor=east,inner sep=0pt] at (-2.60,0)
      {\includegraphics[width=2.95cm,angle=30,origin=c]{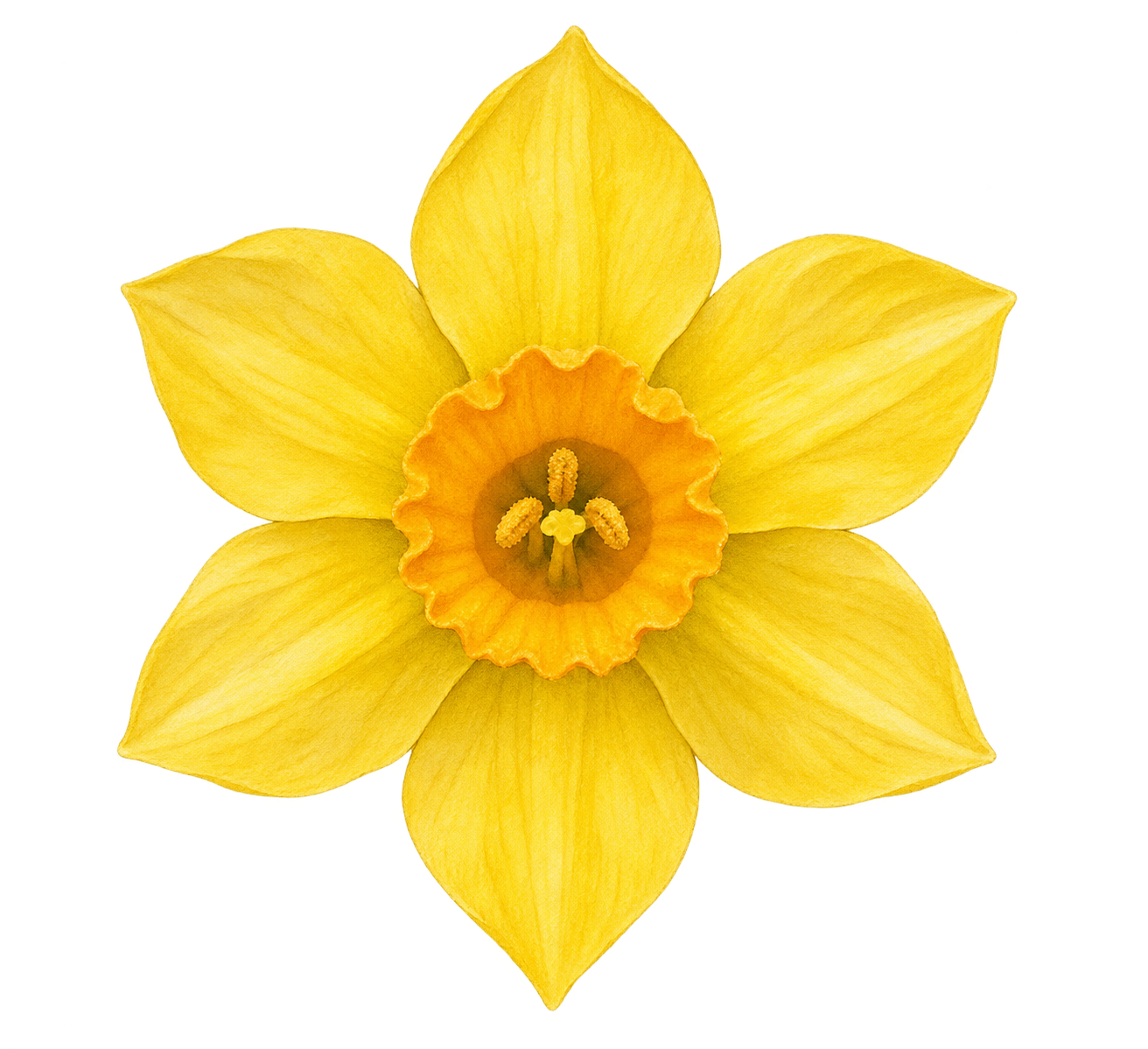}};
  \end{pgfinterruptboundingbox}
  \path (-10.2,-2.65) rectangle (-4.1,2.65);
  \foreach \j in {0,...,5}{
    \begin{scope}[rotate={60*\j}]
      \draw[edge] (.86603,.5)--(.86603,-.5)
                 (.86603,.5)--(1.73205,1)--(2.59808,.5)
                    --(2.59808,-.5)--(1.73205,-1)
                 (2.59808,.5)--(3.0224,.745)
                 (2.59808,-.5)--(3.0224,-.745);
    \end{scope}
  }
  \foreach \j in {0,...,5}{
    \begin{scope}[rotate={60*\j}]
      \ifodd\j\relax\def\first{source}\def\second{sink}%
      \else\def\first{sink}\def\second{source}\fi
      \node[\first]  at (.86603,.5) {};
      \node[\second] at (1.73205,1) {};
      \node[\first]  at (2.59808,.5) {};
      \node[\second] at (2.59808,-.5) {};
    \end{scope}
  }
  \draw[lava,dashed,line width=1.1pt] (90:2.67)--(90:3.25);
  \draw[edge,-{Stealth[length=4pt,width=4pt]}] (3.8,0)--(5.9,0);
  \begin{scope}[shift={(6.9,1.5)}]
    \foreach \row/\length in {0/5,1/3,2/1}{
      \foreach \column in {1,...,\length}{
        \draw[edge] (\column-1,-\row) rectangle (\column,-\row-1);
      }
    }
  \end{scope}
\end{tikzpicture}
\caption{A daffodil and the $\mathfrak{sl}_3$ flower web.
The red dash marks the cut giving a permutation in the symmetric group $S_9$. Its RSK shape is $(5,3,1)$.}
\label{fig:opening-shape}
\end{figure}
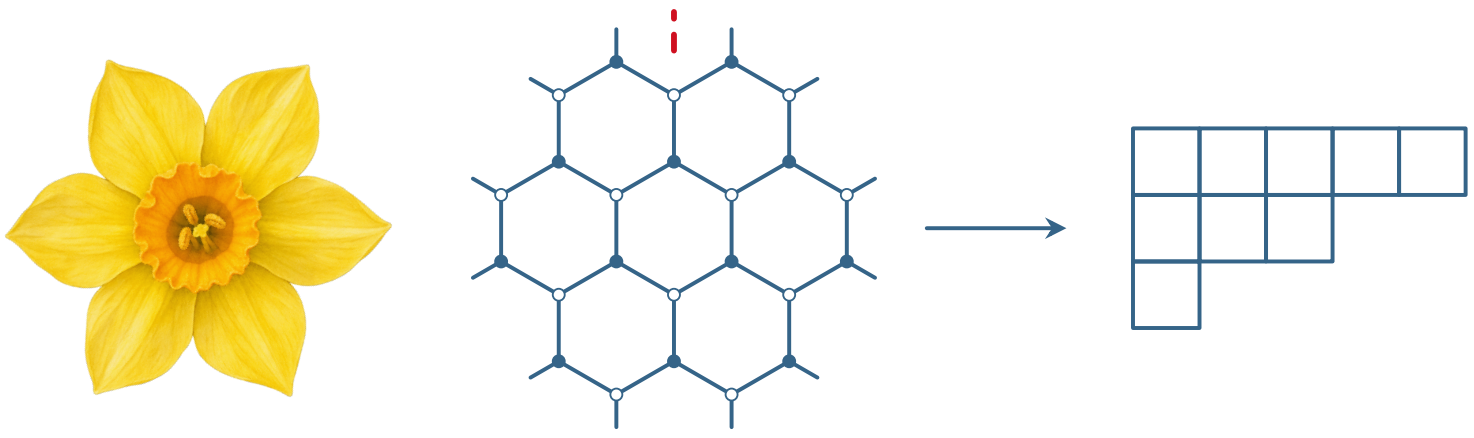

We use $\mathfrak{sl}_3$ webs as in \cite{Kup96}. These are oriented planar graphs whose internal vertices are trivalent sources or sinks.
The flower $W$ in \autoref{fig:flower} and \autoref{fig:opening-shape} 
is a hexagon surrounded by six hexagons. A cut at the
boundary gives a permutation whose Robinson--Schensted--Knuth (RSK) shape has at most
three rows, as in \autoref{fig:opening-shape}.
Join the centers of neighboring petals to draw the red ring as in \autoref{fig:flower}. Erase the petal
boundaries and pair the exposed ends. This gives the six arcs of $R$ in \autoref{fig:flower}.
What does this operation remember?

An $\mathfrak{sl}_3$ foam \cite{Kho04} (foam for short) is a cobordism between webs, and stacking foams composes them. The reduction gives a foam $\redfoam:W\to R$. Turn it upside down and reverse the facet orientations to get
$i:R\to W$ with the same boundary arrows. Their composite $\redfoam i$ counts orientations of the red ring in the following sense.
There are two orientations, clockwise and counterclockwise, and $\redfoam i=\pm2\,\id_R$.
Here $\id_R$ is the identity foam of $R$. By \autoref{sub:integral-pairing}, $i$ and $\redfoam$ generate the groups of integral degree-zero foams $R\to W$ and $W\to R$.
Thus $R$ splits off $W$ over $\mathbb Q$ and ceases to split off in characteristic two.
The integral foam pairing has cokernel $\Z/2\Z$. In other words:
\[
\setlength{\fboxsep}{2pt}
\colorbox{blue!6}{
\begin{minipage}{0.85\textwidth}
\centering
\emph{The 2-torsion we see here is a count of orientations of a graph.}
\end{minipage}}
\]
Khovanov and Kuperberg used this flower for their first counterexample
to dual canonicity of their non-elliptic web basis 
\cite[\S8]{KK99}. Morrison and Nieh draw the foam $i$
in \cite[Figure~2]{MN08}, and Robert describes the red-ring-count \cite{Rob15}.
Which integers can take the place of two?

\subsection{Making integers using flowers}

\begin{figure}[!htb]\centering
\input{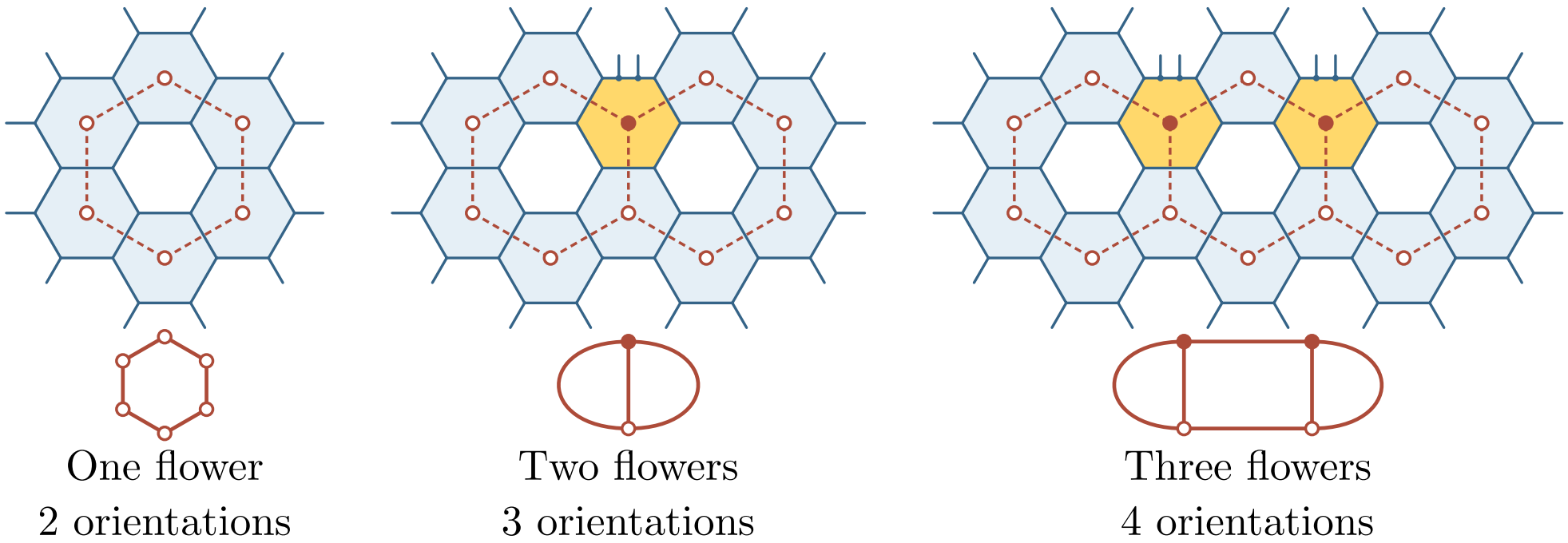}
\caption{The first three chains. Above, the red rings run through the
petals of the blue web. We color the octagons yellow. A filled red
vertex represents an octagon and needs two outgoing arrows. An open
red vertex represents a hexagon and needs one.}\label{fig:first-counts}
\end{figure}

Place two flowers side by side so that they share two petals, one above
the other. The red rings
therefore share the edge joining the centers of these petals.
On the exposed side of the upper petal insert two vertices and attach
a leg to each, creating an octagon. Repeat the same join on the right
to make a chain of $n$ flowers, as in \autoref{fig:first-counts}.
At each join we record whether the octagon is on top ($\mathtt T$)
or at the bottom ($\mathtt B$). Write $W_n$ for the marked chain and
$R_n$ for its matching. First, let us put all markings on the top.

As for one flower, the absolute value of the foam pairing counts
orientations of the red graph. Each hexagonal petal needs one outgoing
arrow, and each octagonal petal needs two. Along a path of vertices
with just two edges, one arrow forces the next. We draw each such path
as a single edge in the last two graphs of \autoref{fig:first-counts}.

For two flowers there are three routes between the shared petals.
Choose which route points up to the octagon. The other two must point
down, so the count is three. For three flowers, first orient the top
horizontal edge. At its head both remaining edges must point down.
At its tail we may choose which of the two remaining edges points down.
The bottom horizontal edge is then forced. This gives two choices in
each direction, hence four orientations.
In general, a chain of $n-1$ flowers with all octagons on top gives $n$, answering 
Robert's question \cite[p.~1327]{Rob15} up to sign (our scalar is always up to sign and 
we stop saying that).

Can we make a large integer with a small web? With a good choice of
$\mathtt{T}$ and $\mathtt{B}$, we can realize every $n\ge2$ as the
pairing of a flower chain with $O(\log n\log\log n)$ legs
(see \autoref{thm:prime}). If a multiple of $n$ will do,
$O(\log n)$ legs suffice (see \autoref{cor:log-prime}).
We can do a bit better by allowing a tiny enhancement of the
flower chain. In \autoref{sub:binary} we construct a binary web $W_n^{\mathrm b}$ and its matching
$R_n^{\mathrm b}$. For $n\ge4$ we read the binary expansion of $n-2$.

\begin{theorem}\label{thm:integer-pairings}
For every $n\ge2$, there is a connected non-elliptic $\SLthree$ web $W_n^{\mathrm b}$
and a matching $R_n^{\mathrm b}$ whose full integral degree-zero foam pairing is $\pm n$.
The web can be chosen to have $O(\log n)$ faces and legs, and its red graph is minimal and connected.
\end{theorem}

(The pairing is full when the two foams
generate their respective integral degree-zero Hom groups.
See \autoref{sub:webs-and-foams} for non-ellipticity and \autoref{def:red-fitting} for minimality.)

\[
\setlength{\fboxsep}{2pt}
\colorbox{blue!6}{
\begin{minipage}{0.85\textwidth}
\centering
\emph{The number of orientations of a red graph can grow
exponentially in the number of faces or legs of the web. So can the
torsion integers.}
\end{minipage}}
\]

What does this have to do with the results in the abstract?
\[
\begin{aligned}
\text{target integer $n$}
  &\rightsquigarrow \text{web $W_n^{\mathrm b}$ and matching $R_n^{\mathrm b}$ with pairing $\pm n$},\\
\text{prime divisors of $n$}
  &\rightsquigarrow \text{Schubert torsion at those primes},\\
\text{number of legs of $W_n^{\mathrm b}$}
  &\leftrightsquigarrow \text{dimension of the space carrying the flags}.
\end{aligned}
\]
Thus, we obtain Schubert torsion at primes exponentially large in the flag dimension.
Other arrangements of hexagons give exponential growth too.
Disks and strips give large coefficients of canonical bases, and
annuli give exponential lower bounds for group cohomology.

\begin{remark}
Once we have the counts, we use known connections between foams,
local intersection forms and canonical bases. In the annular case, we then pass from
affine KL coefficients to group cohomology.
\end{remark}

\subsection{From the web to a Schubert variety}\label{sub:intro-flags}

For a web as in \autoref{thm:integer-pairings}, every integral
degree-zero composite from the matching through the web and back is a
multiple of $n$.
Thus the matching splits off in prime characteristic $p$ precisely when $p\nmid n$. Translating this to the Hecke algebra side we get the following.

Write $S_D$ for the symmetric group on $D$ letters.
Choose a gap between consecutive legs and open the boundary out into a
line, reading clockwise from the gap. Use the same cut for the web and
its matching. The matching gives a permutation $x$. The web gives $w$ via its canonical-flow-tableau, as detailed in \autoref{cor:chain-flag-coefficient}. (In \autoref{fig:flower}, $W$ gives $w$ and $R$ gives $x$.
Moreover, cutting the single flower between the two legs of one pair recovers
Braden's example in $S_8$
\cite[Appendix~A, Theorem~A.14]{WB12}.)
A leg is positive if its arrow points out of the web and negative if it points in. The cut determines the signed boundary word and hence the dimension $D$ of the vector space containing both flags in \autoref{sub:two-flags}. (Both the labels and $D$ can depend on the cut, but this can mostly be ignored, see \autoref{cor:chain-flag-coefficient}.)
Write $\cw_x$ for the ordinary KL basis element
indexed by $x$ \cite{KL79}, and ${}^p\cw_w$ for the $p$-canonical basis element
indexed by $w$. The notation $[\cw_x]$ extracts the coefficient of
$\cw_x$ in the ordinary basis.
The order $x<w$ is the Bruhat order and $X_w$ is the Schubert variety indexed by $w$ in the full flag variety of a $D$-dimensional space. The indicator $\mathbf{1}_E$ is one if $E$ holds and zero otherwise.

\begin{theorem}\label{thm:flags}
For every $n\ge2$, there are permutations $x<w$ in $S_D$, with
$D=O(\log n)$, whose RSK shapes have at most three rows and for which
\[
 [\cw_x]\,{}^p\cw_w=\mathbf{1}_{p\mid n}
 \qquad\text{for every prime }p.
\]
For each prime $p\mid n$, the integral intersection complex of $X_w$
has $p$-torsion in a stalk or costalk.
\end{theorem}

\begin{remark}
How small can the flag size be if we want torsion at a prime $p$?
For almost all primes $p$, \autoref{L:Optimal} gives a lower bound
of order $\sqrt{\log p}$. In \autoref{sec:better} we argue that
the configuration on the left in \autoref{fig:flower} is a promising
candidate for a matching upper bound.
\end{remark}

Interestingly, if the matching label $x$ has at most two rows in its RSK shape, every
off-diagonal coefficient at that label vanishes (see \autoref{rem:three-row-threshold}), but with three rows we can prescribe any nonempty finite set of primes at one pair
by taking $n$ to be their product.

\begin{example}
For a concrete example of torsion at a large prime with three-row RSK shapes,
we realize the Fibonacci prime $F_{47}$ that occurs in Williamson's construction \cite[\S6.2]{Wil17}.

Can three flowers give five? Move the second octagon from the top
to the bottom.
\begin{center}
\begin{tikzpicture}[x=.83cm,y=.83cm,line cap=round,line join=round,
  web/.style={draw=flowerblue,line width=.68pt},
  red graph/.style={draw=flowerred,dashed,line width=.53pt},
  petal/.style={circle,draw=flowerred,fill=white,inner sep=0pt,
                minimum size=2.7pt,line width=.47pt},
  octagon/.style={petal,fill=flowerred}]
  \foreach \offset/\topmark/\countorientations in {0/1/4,8.3/0/5}{
    \begin{scope}[shift={(\offset,0)}]
      \fill[octagonyellow] (1.1547,0.0000)--(1.4434,0.5000)--(1.1547,1.0000)--(0.5774,1.0000)--(0.2887,0.5000)--(0.5774,0.0000)--cycle;
      \ifnum\topmark=1
        \fill[octagonyellow] (2.8868,0.0000)--(3.1754,0.5000)--(2.8868,1.0000)--(2.3094,1.0000)--(2.0207,0.5000)--(2.3094,0.0000)--cycle;
        \draw[web]
      (2.5019,1.3400)--(2.5019,1.0000)
      (2.6943,1.3400)--(2.6943,1.0000)
      (2.5019,1.0000)--(2.6943,1.0000)
      (2.5019,1.0000)--(2.3094,1.0000)
      (2.6943,1.0000)--(2.8868,1.0000)
      (2.3094,-1.0000)--(2.8868,-1.0000);
        \coordinate (moved) at (2.5981,0.5000);
      \else
        \fill[octagonyellow] (2.8868,-1.0000)--(3.1754,-0.5000)--(2.8868,0.0000)--(2.3094,0.0000)--(2.0207,-0.5000)--(2.3094,-1.0000)--cycle;
        \draw[web]
      (2.5019,-1.3400)--(2.5019,-1.0000)
      (2.6943,-1.3400)--(2.6943,-1.0000)
      (2.5019,-1.0000)--(2.6943,-1.0000)
      (2.5019,-1.0000)--(2.3094,-1.0000)
      (2.6943,-1.0000)--(2.8868,-1.0000)
      (2.3094,1.0000)--(2.8868,1.0000);
        \coordinate (moved) at (2.5981,-0.5000);
      \fi
      \draw[web]
      (0.7698,1.3400)--(0.7698,1.0000)
      (0.9623,1.3400)--(0.9623,1.0000)
      (-1.3247,1.2944)--(-1.1547,1.0000)
      (-1.7834,0.5000)--(-1.4434,0.5000)
      (-0.4587,1.7944)--(-0.2887,1.5000)
      (0.4587,1.7944)--(0.2887,1.5000)
      (-1.7834,-0.5000)--(-1.4434,-0.5000)
      (1.2734,1.7944)--(1.4434,1.5000)
      (2.1907,1.7944)--(2.0207,1.5000)
      (-1.3247,-1.2944)--(-1.1547,-1.0000)
      (3.0054,1.7944)--(3.1754,1.5000)
      (3.9228,1.7944)--(3.7528,1.5000)
      (-0.4587,-1.7944)--(-0.2887,-1.5000)
      (0.4587,-1.7944)--(0.2887,-1.5000)
      (4.7888,1.2944)--(4.6188,1.0000)
      (1.2734,-1.7944)--(1.4434,-1.5000)
      (2.1907,-1.7944)--(2.0207,-1.5000)
      (5.2475,0.5000)--(4.9075,0.5000)
      (3.0054,-1.7944)--(3.1754,-1.5000)
      (3.9228,-1.7944)--(3.7528,-1.5000)
      (5.2475,-0.5000)--(4.9075,-0.5000)
      (4.7888,-1.2944)--(4.6188,-1.0000)
      (0.7698,1.0000)--(0.9623,1.0000)
      (0.7698,1.0000)--(0.5774,1.0000)
      (0.9623,1.0000)--(1.1547,1.0000)
      (-1.1547,1.0000)--(-1.4434,0.5000)
      (-1.1547,1.0000)--(-0.5774,1.0000)
      (-1.4434,0.5000)--(-1.1547,0.0000)
      (-0.2887,1.5000)--(-0.5774,1.0000)
      (-0.2887,1.5000)--(0.2887,1.5000)
      (-0.5774,1.0000)--(-0.2887,0.5000)
      (0.2887,1.5000)--(0.5774,1.0000)
      (-1.1547,0.0000)--(-1.4434,-0.5000)
      (-1.1547,0.0000)--(-0.5774,0.0000)
      (-1.4434,-0.5000)--(-1.1547,-1.0000)
      (-0.2887,0.5000)--(-0.5774,0.0000)
      (-0.2887,0.5000)--(0.2887,0.5000)
      (-0.5774,0.0000)--(-0.2887,-0.5000)
      (0.5774,1.0000)--(0.2887,0.5000)
      (0.2887,0.5000)--(0.5774,0.0000)
      (1.4434,1.5000)--(1.1547,1.0000)
      (1.4434,1.5000)--(2.0207,1.5000)
      (1.1547,1.0000)--(1.4434,0.5000)
      (2.0207,1.5000)--(2.3094,1.0000)
      (-1.1547,-1.0000)--(-0.5774,-1.0000)
      (-0.2887,-0.5000)--(-0.5774,-1.0000)
      (-0.2887,-0.5000)--(0.2887,-0.5000)
      (-0.5774,-1.0000)--(-0.2887,-1.5000)
      (0.5774,0.0000)--(0.2887,-0.5000)
      (0.5774,0.0000)--(1.1547,0.0000)
      (0.2887,-0.5000)--(0.5774,-1.0000)
      (1.4434,0.5000)--(1.1547,0.0000)
      (1.4434,0.5000)--(2.0207,0.5000)
      (1.1547,0.0000)--(1.4434,-0.5000)
      (2.3094,1.0000)--(2.0207,0.5000)
      (2.0207,0.5000)--(2.3094,0.0000)
      (3.1754,1.5000)--(2.8868,1.0000)
      (3.1754,1.5000)--(3.7528,1.5000)
      (2.8868,1.0000)--(3.1754,0.5000)
      (3.7528,1.5000)--(4.0415,1.0000)
      (-0.2887,-1.5000)--(0.2887,-1.5000)
      (0.5774,-1.0000)--(0.2887,-1.5000)
      (0.5774,-1.0000)--(1.1547,-1.0000)
      (1.4434,-0.5000)--(1.1547,-1.0000)
      (1.4434,-0.5000)--(2.0207,-0.5000)
      (1.1547,-1.0000)--(1.4434,-1.5000)
      (2.3094,0.0000)--(2.0207,-0.5000)
      (2.3094,0.0000)--(2.8868,0.0000)
      (2.0207,-0.5000)--(2.3094,-1.0000)
      (3.1754,0.5000)--(2.8868,0.0000)
      (3.1754,0.5000)--(3.7528,0.5000)
      (2.8868,0.0000)--(3.1754,-0.5000)
      (4.0415,1.0000)--(3.7528,0.5000)
      (4.0415,1.0000)--(4.6188,1.0000)
      (3.7528,0.5000)--(4.0415,0.0000)
      (4.6188,1.0000)--(4.9075,0.5000)
      (1.4434,-1.5000)--(2.0207,-1.5000)
      (2.3094,-1.0000)--(2.0207,-1.5000)
      (3.1754,-0.5000)--(2.8868,-1.0000)
      (3.1754,-0.5000)--(3.7528,-0.5000)
      (2.8868,-1.0000)--(3.1754,-1.5000)
      (4.0415,0.0000)--(3.7528,-0.5000)
      (4.0415,0.0000)--(4.6188,0.0000)
      (3.7528,-0.5000)--(4.0415,-1.0000)
      (4.9075,0.5000)--(4.6188,0.0000)
      (4.6188,0.0000)--(4.9075,-0.5000)
      (3.1754,-1.5000)--(3.7528,-1.5000)
      (4.0415,-1.0000)--(3.7528,-1.5000)
      (4.0415,-1.0000)--(4.6188,-1.0000)
      (4.9075,-0.5000)--(4.6188,-1.0000);
      \draw[red graph]
      (-0.8660,0.5000)--(0.0000,1.0000)
      (-0.8660,0.5000)--(-0.8660,-0.5000)
      (0.0000,1.0000)--(0.8660,0.5000)
      (-0.8660,-0.5000)--(0.0000,-1.0000)
      (0.8660,0.5000)--(1.7321,1.0000)
      (0.8660,0.5000)--(0.8660,-0.5000)
      (1.7321,1.0000)--(2.5981,0.5000)
      (0.0000,-1.0000)--(0.8660,-0.5000)
      (0.8660,-0.5000)--(1.7321,-1.0000)
      (2.5981,0.5000)--(3.4641,1.0000)
      (2.5981,0.5000)--(2.5981,-0.5000)
      (3.4641,1.0000)--(4.3301,0.5000)
      (1.7321,-1.0000)--(2.5981,-0.5000)
      (2.5981,-0.5000)--(3.4641,-1.0000)
      (4.3301,0.5000)--(4.3301,-0.5000)
      (3.4641,-1.0000)--(4.3301,-0.5000);
      \foreach \point in {(-0.8660,0.5000),(0.0000,1.0000),(-0.8660,-0.5000),(0.8660,0.5000),(1.7321,1.0000),(0.0000,-1.0000),(0.8660,-0.5000),(2.5981,0.5000),(3.4641,1.0000),(1.7321,-1.0000),(2.5981,-0.5000),(4.3301,0.5000),(3.4641,-1.0000),(4.3301,-0.5000)}{
        \node[petal] at \point {};
      }
      \node[octagon] at (0.8660,0.5000) {};
      \node[octagon] at (moved) {};
      \node[font=\small] at (1.7321,-2.09) {$\countorientations$ orientations};
    \end{scope}
  }
\end{tikzpicture}
\end{center}
The web $W_n$ with alternating marking
$\mathtt{TBTB}\dots$ gives the absolute pairing
$\lambda=F_{n+2}$, where $F_1=F_2=1$.
We draw $W_5$ with marking $\mathtt{TBTB}$ in \autoref{fig:chain}.
Here are the first five examples. For each chain we choose a cut between
two matched pairs (an aligned cut). The last two columns give the RSK shapes
of the matching permutation $x$ and the web permutation $w$ in $S_D$. We write $\operatorname{sh}(u)$ for the RSK shape of $u$.
The first row uses the red cut in \autoref{fig:opening-shape}.
\[
\begin{array}{c|c|c|c|c}
\text{flowers} & \text{absolute pairing }\lambda & D
  & \operatorname{sh}(x) & \operatorname{sh}(w) \\
\hline
1 &  2 &  9 & (3,3,3) & (5,3,1)  \\
2 &  3 & 13 & (5,4,4) & (7,5,1)  \\
3 &  5 & 18 & (6,6,6) & (10,6,2) \\
4 &  8 & 22 & (8,7,7) & (12,8,2) \\
5 & 13 & 27 & (9,9,9) & (15,9,3)
\end{array}
\]
For $45$ flowers the scalar is the $47$th Fibonacci number $F_{47}=2\,971\,215\,073$, which is prime.
Williamson obtains the same prime in $S_{143}$, where the lower
permutation has $92$ rows in RSK shape
\cite[Theorem~1.1 and \S6.2]{Wil17}. Our pair lies in $S_{207}$,
and both shapes still have at most three rows.
\end{example}

In fact, we can say a little more.

\begin{figure}[!htb]\centering
\begin{minipage}[c]{.58\linewidth}\centering
\resizebox{\linewidth}{!}{\input{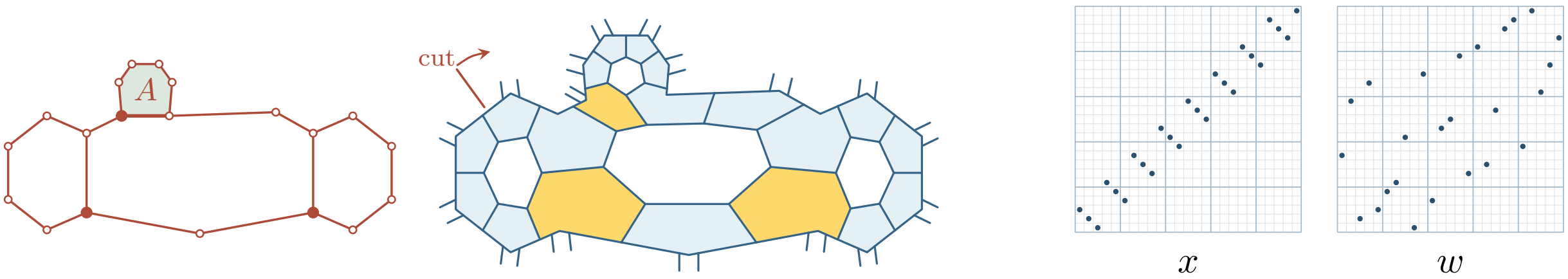}}
\end{minipage}\hfill
\begin{minipage}[c]{.38\linewidth}\centering
\begin{tikzpicture}[x=.093cm,y=.093cm]
\newcommand{\drawintropermutation}[3]{%
  \begin{scope}[shift={(#1,0)}]
    \draw[step=1,black!12,line width=.1pt] (0,0) grid (25,25);
    \draw[step=5,flowerblue!45,line width=.32pt] (0,0) grid (25,25);
    \foreach \val [count=\pos] in {#3}
      \fill[flowerblue!80!black] (\pos-.5,\val-.5) circle[radius=.79pt];
    \node[below] at (12.5,-1.2) {$#2$};
  \end{scope}}
\drawintropermutation{0}{x}{3,2,1,6,5,4,9,8,7,12,11,10,15,14,13,18,17,16,21,20,19,24,23,22,25}
\drawintropermutation{29}{w}{9,15,2,17,3,5,6,11,1,18,4,12,13,20,7,21,8,14,23,24,10,25,16,19,22}
\end{tikzpicture}
\end{minipage}
\caption{The red graph with its extra hexagon $A$, the $34$-leg binary web
$W_6^{\mathrm b}$ with the cut marked, and the two permutations in $S_{25}$.
The height of the dot in column $i$, counted from below, gives the
value at $i$. The darker grid lines mark blocks of five.}
\label{fig:intro-six}
\end{figure}

\begin{example}\label{ex:intro-six}
To make $6$, write $6-2=100_2$. These binary digits give the binary web
$W_6^{\mathrm b}$ in \autoref{fig:intro-six}. It has $34$ legs and
absolute pairing $6$. Cutting at the mark gives the permutation
\[
w=(9,15,2,17,3,5,6,11,1,18,4,12,13,20,7,21,8,14,23,24,10,25,16,19,22)\in S_{25},
\]
in one-line notation. The matching $R_6^{\mathrm b}$ gives the permutation $x$.
It follows that the coefficient $[\cw_x]\,{}^p\cw_w$ is one for $p=2,3$ and zero otherwise.
\end{example}

More generally, the binary digits of $n-2$ determine $W_n^{\mathrm b}$.
A cut between two matched pairs gives $x,w$.
Each reduced word for $w$ gives a pairing
at the stratum indexed by $x$, called the middle local intersection
form. Its cokernel has $\Z/n\Z$ as a direct summand
(see \autoref{cor:integral-local-intersection}).
The two strata in \autoref{fig:layered} give composition factors modulo
$2$ and $3$, respectively, in the reductions of the same integral
intersection complex.

\subsection{Counterexamples to the bounds of Lusztig and James}

\autoref{thm:flags} almost directly (with modern technology) implies the following. Here
we use the restricted-weight formulation of Lusztig's character
formula, with the expected bound $p>D$ for $\SL_D$. Here $\SL_D$ is the special linear group in dimension $D$. (Lusztig's original
formulation \cite{Lus80} used the Jantzen region
\cite[Introduction, footnote~1, and Proposition~7.2]{Wil17}.)
James's conjecture \cite{Jam90} predicts that the characteristic $p$ decomposition numbers of the symmetric group
agree with those of the complex Hecke algebra at a primitive $p$th root of unity when $p$ exceeds the block weight.

\begin{theorem}\label{cor:james}
Let $p\mid n$ and let $D$ be the flag size in \autoref{thm:flags}.
\begin{enumerate}
\item If $p>D$, Lusztig's character formula fails for some regular $p$-restricted
highest weight of $\SL_D$ in characteristic $p$.
\item If $p>D(D-1)/2$, James's conjecture fails for $S_{pD(D-1)/2}$ in characteristic $p$.
\end{enumerate}
For $n=p$ both conclusions hold for every prime $p\ge2^{14}$.
\end{theorem}

For every sufficiently large prime, the same three-row construction
gives both counterexamples.

\begin{remark}
Long before we did this work, Speyer and Mathas found
counterexamples to James's conjecture beyond Williamson's using Gram matrices of Specht modules
\cite{Spe26,Matxx}. For example, the family proposed
by Mathas \cite{Matxx} would give a James counterexample of block weight $(p+5)/2$
for every prime $p>5$.
We think both their approach and the geometric
approach via webs are worthwhile. See \autoref{sub:lusztig-james} and the
\hyperref[sec:acknowledgments]{acknowledgments} for more details.
\end{remark}

\begin{remark}
Taking $n=p$ gives a counterexample to Lusztig's bound for $\SL_D$
with $D=O(\log p)$ and a counterexample to James's conjecture for
$S_k$ with $k=O(p(\log p)^2)$. The geometry in \autoref{sec:better}
suggests that an extension of the construction could give
$D=O(\sqrt{\log p})$ and $k=O(p\log p)$ along an unbounded sequence
of primes. This could be optimal.
\end{remark}

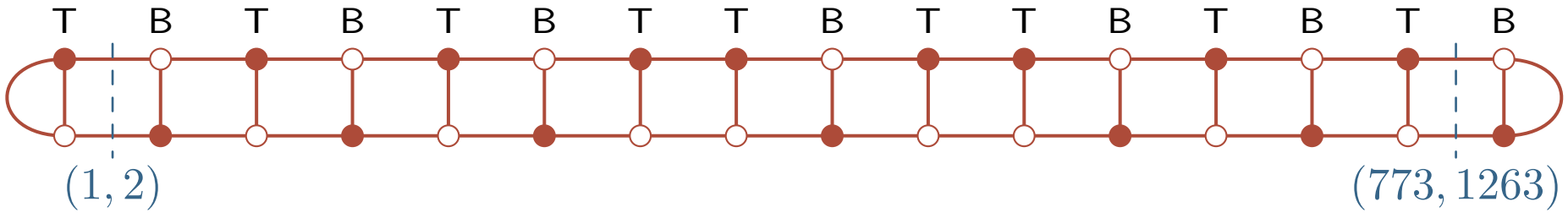
\begin{figure}[!htb]\centering
\begin{tikzpicture}[x=.75cm,y=1cm,line cap=round,line join=round,
 rung/.style={flowerred,line width=.75pt},
 one/.style={circle,draw=flowerred,fill=white,inner sep=1.65pt},
 two/.style={circle,draw=flowerred,fill=flowerred,inner sep=1.65pt}]
 \draw[rung] (0,.30)--(15,.30) (0,-.30)--(15,-.30);
 \draw[rung] (0,.30) .. controls (-.80,.30) and (-.80,-.30) .. (0,-.30);
 \draw[rung] (15,.30) .. controls (15.80,.30) and (15.80,-.30) .. (15,-.30);
 \foreach \side [count=\j from 0] in {T,B,T,B,T,B,T,T,B,T,T,B,T,B,T,B}{
   \draw[rung] (\j,.30)--(\j,-.30);
   \def\topside{T}
   \ifx\side\topside
     \node[two] at (\j,.30) {}; \node[one] at (\j,-.30) {};
   \else
     \node[one] at (\j,.30) {}; \node[two] at (\j,-.30) {};
   \fi
   \node[font=\scriptsize,inner sep=0pt] at (\j,.60) {\textsf{\side}};
 }
 \foreach \x/\a/\b in {.5/1/2,14.5/773/1263}{
    \draw[flowerblue,dashed,line width=.5pt] (\x,.42)--(\x,-.47);
    \node[below,text=flowerblue,font=\small,inner sep=1.5pt]
      at (\x,-.47) {$(\a,\b)$};
 }
\end{tikzpicture}
\caption{The red graph of seventeen flowers, with bivalent paths contracted.
Each letter marks the top or bottom of its rung. Filled vertices need two
outgoing arrows and open vertices need one. The dashed cuts give the
two partial orientation counts.}\label{fig:glimpse-flags}
\end{figure}

\begin{example}\label{ex:glimpse-james}
Consider the web $W_{17}$ with marking
$\mathtt{TBTBTBTTBTTBTBTB}$, read from left to right
as in \autoref{fig:glimpse-flags}.

The first \texttt{T} gives the partial orientation counts $(1,2)$ in \eqref{eq:transfer}. At each interior
\texttt{T}, add the first entry to the second. At each interior
\texttt{B}, add the second entry to the first. This gives $(773,1263)$
just before the final \texttt{B}, which closes the graph with
$773+2\cdot1263=3299$ orientations, a prime number. The $54$ boundary
pairs give flag size $D=81$. At the first cut between pairs, $x$
reverses $27$ triples and $w$ has RSK shape $(45,26,10)$.

Thus Lusztig's conjectured bound fails for $\SL_{81}$ in characteristic
$3299$. The same chain gives a James counterexample for the symmetric
group on $3299\binom{81}{2}=10\,688\,760$ letters. Its partitions are
$(3298\rho_{81}+t w_0\rho_{81})'$ for $t=x,w$, where $\rho_{81}=(80,\ldots,0)$.
Permutations act on the entries, $w_0$ reverses them, and the prime conjugates the partition. Both have
empty $3299$-core and block weight $3240<3299$ (cf. \autoref{sub:lusztig-james}).
\end{example}

\subsection{Three other arrangements of hexagons}\label{sub:intro-arrangements}

We are very brief now. (On a first reading, feel free to skip to
the next subsection.)

Write $P_{x,y}(q)$ for the ordinary KL polynomial and $\ell$ for Coxeter length. In $S_D$, $\ell$ is the minimum number of adjacent transpositions in an expression for a permutation.
For $x<y$ of odd length gap $d=\ell(y)-\ell(x)$,
set $\mu(x,y)=[q^{(d-1)/2}]P_{x,y}(q)$. Here $[q^j]$ extracts the coefficient of $q^j$. In all other cases set $\mu(x,y)=0$.

\begin{figure}[!htb]\centering
\begin{minipage}[c]{.30\linewidth}\centering
\resizebox{!}{27mm}{%
\begin{tikzpicture}[x=3mm,y=3mm,line cap=round,line join=round]
  \foreach \q in {-6,...,6}{
    \foreach \r in {-6,...,6}{
      \ifnum\numexpr\q+\r\relax<7
      \ifnum\numexpr\q+\r\relax>-7
        \fill[flowerblue!72] ({\q+\r/2},{.8660254*\r}) circle (.14);
      \fi\fi
    }
  }
  \foreach \q/\r in {0/0,4/0,-4/0,0/4,0/-4,4/-4,-4/4}{
    \begin{scope}[shift={({\q+\r/2},{.8660254*\r})}]
      \fill[flowerred!9] (0:1) -- (60:1) -- (120:1) -- (180:1) --
                              (240:1) -- (300:1) -- cycle;
      \draw[flowerred,line width=.5pt] (0:1) -- (60:1) -- (120:1) --
                             (180:1) -- (240:1) -- (300:1) -- cycle;
      \foreach \a in {0,60,...,300}{\draw[red hexagon vertex] (\a:1) circle (.16);}
      \fill[flowerblue] (0,0) circle (.15);
    \end{scope}
  }
\end{tikzpicture}}
\end{minipage}\hfill
\begin{minipage}[c]{.34\linewidth}\centering
\resizebox{.98\linewidth}{!}{%
\begin{tikzpicture}[x=4.4pt,y=4.4pt,line cap=round,line join=round]
  \foreach \x/\y in {9.122/-3.950,4.561/-3.950,11.403/0.000,9.122/3.950,4.561/3.950,2.281/0.000,-4.561/3.950,-2.281/0.000,-9.122/3.950,-11.403/0.000,-9.122/-3.950,-4.561/-3.950}{
    \begin{scope}[shift={(\x,\y)}]
      \fill[flowerice] (90:2.6334) -- (150:2.6334) -- (210:2.6334) --
        (270:2.6334) -- (330:2.6334) -- (30:2.6334) -- cycle;
    \end{scope}
  }
  \foreach \x/\y in {6.842/0.000,-6.842/0.000}{
    \begin{scope}[shift={(\x,\y)}]
      \fill[flowerred!20] (90:2.6334) -- (150:2.6334) -- (210:2.6334) --
        (270:2.6334) -- (330:2.6334) -- (30:2.6334) -- cycle;
    \end{scope}
  }
  \foreach \x/\y in {0.000/3.950}{
    \begin{scope}[shift={(\x,\y)}]
      \fill[flowerpale] (90:2.6334) -- (150:2.6334) -- (210:2.6334) --
        (270:2.6334) -- (330:2.6334) -- (30:2.6334) -- cycle;
    \end{scope}
  }
  \foreach \ax/\ay/\bx/\by in {%
    3.877/-8.690/4.561/-7.558,5.246/-8.690/4.561/-7.558,8.438/-8.690/9.122/-7.558,9.807/-8.690/9.122/-7.558,
    9.122/-7.558/9.122/-6.583,12.977/-6.175/11.403/-5.267,9.122/-6.583/11.403/-5.267,4.561/-7.558/4.561/-6.583,
    9.122/-6.583/6.842/-5.267,4.561/-6.583/6.842/-5.267,0.707/-6.175/2.281/-5.267,4.561/-6.583/2.281/-5.267,
    15.850/1.777/14.527/1.804,15.166/2.963/14.527/1.804,15.257/-2.225/13.684/-1.317,14.527/1.804/13.684/1.317,
    13.684/-1.317/13.684/1.317,11.403/-5.267/11.403/-2.633,13.684/-1.317/11.403/-2.633,13.570/5.727/12.247/5.754,
    12.885/6.913/12.247/5.754,13.684/1.317/11.403/2.633,12.247/5.754/11.403/5.267,11.403/2.633/11.403/5.267,
    11.403/-2.633/9.122/-1.317,11.403/2.633/9.122/1.317,9.122/-1.317/9.122/1.317,6.842/-5.267/6.842/-2.633,
    9.122/-1.317/6.842/-2.633,11.403/5.267/9.122/6.584,9.122/8.401/9.122/6.584,9.122/1.317/6.842/2.633,
    9.122/6.584/6.842/5.267,6.842/2.633/6.842/5.267,6.842/-2.633/4.561/-1.317,6.842/2.633/4.561/1.317,
    4.561/-1.317/4.561/1.317,2.281/-5.267/2.281/-2.633,4.561/-1.317/2.281/-2.633,6.842/5.267/4.561/6.584,
    4.561/8.401/4.561/6.584,-12.885/6.913/-12.247/5.754,-13.570/5.727/-12.247/5.754,-15.166/2.963/-14.527/1.804,
    -15.850/1.777/-14.527/1.804,4.561/6.584/2.281/5.267,0.000/8.401/0.000/6.584,2.281/5.267/0.000/6.584,
    4.561/1.317/2.281/2.633,2.281/5.267/2.281/2.633,0.000/6.584/-2.281/5.267,-4.561/8.401/-4.561/6.584,
    -2.281/5.267/-4.561/6.584,2.281/2.633/0.000/1.317,-2.281/5.267/-2.281/2.633,0.000/1.317/-2.281/2.633,
    2.281/-2.633/0.000/-1.317,0.000/1.317/0.000/-1.317,-9.122/8.401/-9.122/6.584,-12.247/5.754/-11.403/5.267,
    -9.122/6.584/-11.403/5.267,-4.561/6.584/-6.842/5.267,-9.122/6.584/-6.842/5.267,-11.403/5.267/-11.403/2.633,
    -14.527/1.804/-13.684/1.317,-11.403/2.633/-13.684/1.317,-13.684/1.317/-13.684/-1.317,-15.257/-2.225/-13.684/-1.317,
    -6.842/5.267/-6.842/2.633,-11.403/2.633/-9.122/1.317,-6.842/2.633/-9.122/1.317,-2.281/2.633/-4.561/1.317,
    -6.842/2.633/-4.561/1.317,-9.122/1.317/-9.122/-1.317,-13.684/-1.317/-11.403/-2.633,-9.122/-1.317/-11.403/-2.633,
    -4.561/1.317/-4.561/-1.317,-9.122/-1.317/-6.842/-2.633,-4.561/-1.317/-6.842/-2.633,0.000/-1.317/-2.281/-2.633,
    -4.561/-1.317/-2.281/-2.633,-11.403/-2.633/-11.403/-5.267,-12.977/-6.175/-11.403/-5.267,-9.807/-8.690/-9.122/-7.558,
    -8.438/-8.690/-9.122/-7.558,-11.403/-5.267/-9.122/-6.583,-9.122/-7.558/-9.122/-6.583,-6.842/-2.633/-6.842/-5.267,
    -9.122/-6.583/-6.842/-5.267,-5.246/-8.690/-4.561/-7.558,-3.876/-8.690/-4.561/-7.558,-6.842/-5.267/-4.561/-6.583,
    -4.561/-7.558/-4.561/-6.583,-2.281/-2.633/-2.281/-5.267,-4.561/-6.583/-2.281/-5.267,-2.281/-5.267/-0.707/-6.175}{
    \draw[flowerblue,line width=.56pt] (\ax,\ay) -- (\bx,\by);
  }
  \foreach \x/\y in {%
    9.122/-1.317,6.842/2.633,4.561/-1.317,13.684/-1.317,11.403/2.633,
    9.122/6.584,4.561/6.584,2.281/2.633,0.000/-1.317,6.842/-5.267,
    2.281/-5.267,11.403/-5.267,0.000/6.584,-2.281/2.633,-4.561/-1.317,
    -4.561/6.584,-6.842/2.633,-9.122/-1.317,-6.842/-5.267,-2.281/-5.267,
    -9.122/6.584,-11.403/2.633,-13.684/-1.317,-11.403/-5.267,9.122/-7.558,
    4.561/-7.558,14.527/1.804,12.247/5.754,-12.247/5.754,-14.527/1.804,
    -9.122/-7.558,-4.561/-7.558}{
    \filldraw[draw=flowerblue,fill=flowerblue,line width=.34pt] (\x,\y) circle[radius=.46pt];
  }
  \foreach \x/\y in {%
    9.122/1.317,4.561/1.317,6.842/-2.633,13.684/1.317,11.403/-2.633,
    11.403/5.267,6.842/5.267,2.281/5.267,0.000/1.317,2.281/-2.633,
    4.561/-6.583,9.122/-6.583,-2.281/5.267,-4.561/1.317,-2.281/-2.633,
    -6.842/5.267,-9.122/1.317,-6.842/-2.633,-4.561/-6.583,-11.403/5.267,
    -13.684/1.317,-11.403/-2.633,-9.122/-6.583}{
    \filldraw[draw=flowerblue,fill=white,line width=.34pt] (\x,\y) circle[radius=.46pt];
  }
\end{tikzpicture}}
\end{minipage}\hfill
\begin{minipage}[c]{.30\linewidth}\centering
\input{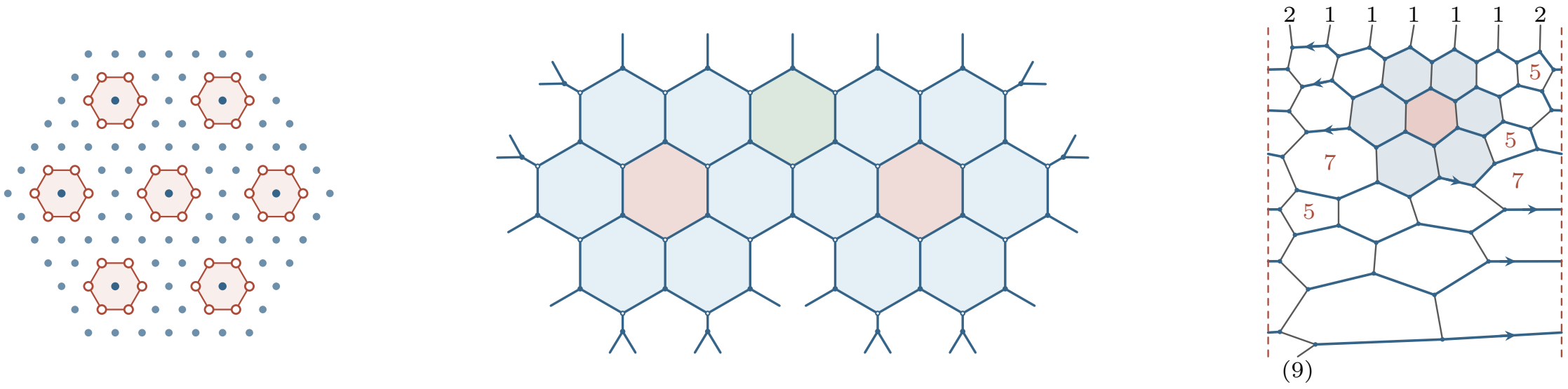}
\end{minipage}
\caption{Seven flowers (disk), two flower centers joined by a connector (strip),
and a flower on an annulus cut open along the dashed seam (annulus). The pink hexagon in the last panel is the center of the flower.}\label{fig:intro-families}
\end{figure}

Our earlier papers found large $\mu$-coefficients in planar and annular webs
\cite{G26b,G26a}. Here we use the three webs in \autoref{fig:intro-families}.
The disk is treated in \autoref{sec:honeycomb}, the strip in \autoref{sec:finite} and the annulus in \autoref{sec:annular}.

\FloatBarrier

\textit{A disk.} Let $H_L$ be the radius-$L$ honeycomb disk. Each dot is a hexagon, e.g. the disk $H_6$ has $127$ faces and
$42$ legs. On each marked flower choose the projector onto the matching
or its complement. The seven independent binary choices give $2^7=128$ nonzero orthogonal
projectors in characteristic zero.
$H_L$ is itself a non-elliptic basis web and fits
$\Theta(L^2)$ disjoint flowers. These independent choices of projectors
are a categorical counterpart to the many flow loops in the flat webs
of Khovanov and Kuperberg \cite[\S8]{KK99}.
The number of summands outgrows the number of labels and shifts.
Use $v$ for the web bracket and tensor grading variable. Write $[u]_{\dc}H_L$
for the Laurent polynomial giving the coordinate of $H_L$ at the dual canonical basis vector $u$ and $[v^t]$ for extraction of the coefficient of $v^t$.

\begin{theorem}\label{thm:honeycomb}
In characteristic zero, $H_L$ has $2^{\Omega(L^2)}$ nonzero orthogonal
degree-zero idempotents. For some dual canonical basis vector $u_L$ and integer $t_L$,
\[
 [v^{t_L}]\,[u_L]_{\dc}H_L\ \ge\ 2^{\Omega(L^2)} .
\]
(Both conclusions hold for the all-positive-boundary as well.)
\end{theorem}

This gives the sharp order $2^{\Theta(b^2)}$ for the largest single
coefficient among non-elliptic webs with at most $b$ legs (see \autoref{cor:optimal-web}).

\textit{A strip.} The middle web has $27$ positive legs and leading tensor word $c$. The letters $\word A,\word B,\word C$ denote the three basis vectors used in each tensor factor.
We compute the coordinates at $a$ and $a'$ of the dual canonical vector with leading word $c$, where
\[
 c=\codeword{AABABBAACACC}\,\underbrace{\codeword{BBBAACACC}}_{\text{repeat}}\,\codeword{BBCBCC},
 \qquad a=(\word{ABC})^9,\qquad a'=(\word{ABC})^7\word{AABBCC}.
\]
For a word $u$, let $\pi(u)$ list the positions of $\word C$, then $\word B$, then $\word A$,
increasingly within each block. The two ordinary $\mu$-coefficients in $S_{27}$ are
\[
 \mu\big(\pi(a),\pi(c)\big)=2,\qquad \mu\big(\pi(a'),\pi(c)\big)=0 .
\]
For the first pair the length gap is $41$, so the $2$ occurs at $q^{20}$.
Let $c_k$ be the word above with $k$ copies of the middle block, and set
$y_k=\pi(c_k)$. Put $a_k=(\word{ABC})^{6+3k}$ and replace its last
$\word{ABCABC}$ by $\word{AABBCC}$ to get $a'_k$.

\begin{theorem}\label{thm:strip}
For $k\ge0$ the two ordinary $\mu$-coefficients are
\[
 \Big(\mu\big(\pi(a_k),y_k\big),\,\mu\big(\pi(a'_k),y_k\big)\Big)
 =
 \begin{cases}
 (0,2^{k/2}) & k\text{ even},\\
 (2^{(k+1)/2},0) & k\text{ odd}.
 \end{cases}
\]
\end{theorem}

The finite companion gives this seed and its correction for $k=1$
\cite[\S9B]{G26b}. The correction here works for every $k$.
In particular, $k=2r-1$ gives $\mu=2^r$ in $S_{18r+9}$ for $r\ge1$.
Varying the lower tensor words gives a family with sum $4^k$
(see \autoref{prop:strip-sum}).

Forking the negative legs of the all-top chain $W_n$ in \autoref{fig:first-counts} gives $W_n^+$
on $3N$ positive legs, where $N=3n+3$. Let $c_n^+$ be its leading
tensor word and put $y_n^+=\pi(c_n^+)$. Then $\mu(x,y_n^+)\in\{0,1\}$
for every minimum-length representative $x$ of its coset
$x(S_N\times S_N\times S_N)$ in $S_{3N}$. For $n=1,2,3$ there are
$66$, $185$ and $532$ nonzero coefficients, respectively
(see \autoref{prop:square-mass}).

\textit{Flowers on an annulus.} We leave $\mathfrak{sl}_3$ for this example. 
The $21$-hexagon web gives the affine permutation $C_4$ with window
$[36,29,21,13,5,-3,-11,-19,-26]$, its values on $1,\ldots,9$ \cite{G26a}.
For $w_0=[9,8,\ldots,1]$ the top coefficient is
$[q^{41}]P_{w_0,C_4}(q)=36\,672$ \cite[\S2]{SS16},
\cite[Theorem~4.7]{Lue20}.
Thus $\dim H^1(\PSL_9(\F_p),V)=36\,672$ for large $p$, where $V$ is
the simple module of highest weight $(6,p-2,p-2,p-2,p-2,p-2,p-2,6)$
in fundamental weight coordinates (cf. \autoref{sec:annular}). Here $\PSL_9(\F_p)$ is the projective special linear group over the field $\F_p$ of $p$ elements, and $H^1$ is first group cohomology.

For $m\ge2$ put $N=2m+1$. The near-Steinberg web has
$\Theta(m^2)$ hexagons and gives an affine permutation $C_m$
in the double coset $\rf t_\lambda\rf$, where $\rf=S_N$ and
\[
 \lambda=(m,m-1,\ldots,-m)-(e_1-e_N).
\]
Here the $e_i$ are coordinate vectors and $t_\lambda$ is
translation by $\lambda$. Write $w_0$ for the longest element of $\rf$.
For $C\in\rf t_\lambda\rf$ longest in $C\rf$, put
\[
 h_C(v)=v^{\ell(C)-\ell(w_0)}P_{w_0,C}(v^{-2}).
\]
Thus $[v]h_C(v)=\mu(w_0,C)$. How large can a coefficient
be if we allow the degree to grow with $m$?

\begin{theorem}\label{thm:affine}
For every such $C$, we have
\[
\begin{alignedat}{2}
 \max_d [v^d]h_C(v)
 &\ge 2^{m^2/2-O(m\log m)}
 &\qquad &1\le d\le 6m^2-9m+8,\\
 \max_d [v^d]h_C(v)
 &\ge 2^{(1-\delta)m^2}
 &&1\le d\le K_\delta m^2,\\
 \max_d [v^d]h_C(v)
 &\ge 2^{2m^2-O(m\log m)}
 &&1\le d\le m(2m+1)(2\sqrt{2m+2}+1).
\end{alignedat}
\]
The second bound holds for every $\delta>0$ and all sufficiently
large $m$, with $K_\delta$ depending only on $\delta$.
\end{theorem}

For $C=C_m$, fix $0<\delta<1$. It follows immediately from
the second bound and \autoref{cor:affine} that for all sufficiently large $m$ there is
a degree $1\le d\le K_\delta m^2$ such that, for all sufficiently large
primes $p$, a faithful absolutely irreducible module $V$ for $G=\PSL_{2m+1}(\F_p)$ satisfies
\[
 \dim H^d(G,V)\ge 2^{(1-\delta)m^2}.
\]
The same degree $d=O(m^2)$ works for every sufficiently
large prime $p$.
Does the bound already hold in degree one?
This remains open for these webs.

\begin{remark}
For another family the annular companion
gives $\dim H^1\ge\lceil(m+1)/2\rceil$ \cite{G26a}, disproving
Guralnick's conjecture \cite{Gur86}. In concurrent work, Bowman, de la Fuente, Libedinsky and Plaza prove unboundedness in every
fixed positive degree \cite{B26} (with a linear bound).
\end{remark}

\subsection{What is going on?}

For readers familiar with KLR algebras or Soergel bimodules, what we do
below is a way to compute local intersection forms using foams. The
connection takes a little work to spell out, but is well-known (albeit hard to find in the literature). For the KLR side, see e.g.\
\cite{TubbenhauerCrystal,TubbenhauerGln}, and for the Soergel side, see e.g.\
\cite{HW18,MV10}.

The objects in the introduction look quite different, but the game is
the same throughout.
\begin{enumerate}
\item \textit{A flower chain.} Count orientations and we get the foam
pairing. Its prime divisors give Schubert torsion and, when large enough,
counterexamples to the bounds of Lusztig and James
(see e.g.\ \cite[Proposition~7.2 and \S8]{Wil17} for the Soergel side).
\item \textit{A honeycomb.} Count shifted indecomposable summands and we
get the coefficients of the web in the dual canonical basis
(see e.g.\ \cite[Theorem~5.31]{MPT14} for the KLR side).
\item \textit{A strip.} Read the degree-one terms of the corrected web
and we get ordinary $\mu$-coefficients (see e.g.\ \cite{FKK98,G26b} for the Soergel side).
\item \textit{An annulus.} Read the web and we get an affine permutation
(see e.g.\ \cite{G26a} for the affine Soergel side). In our examples and in sufficiently large
characteristic, its KL coefficients give dimensions of algebraic group
cohomology (see e.g.\ \cite[Theorem~4.5]{Lue20}). Passing to the finite
group preserves these dimensions (see e.g.\ \cite[Theorem~7.5]{BNP01}).
\end{enumerate}
Once the connections are in place, it all comes down to what we can
count from a graph. We find arrangements of hexagons that make the
counts tractable, and then we do them.
Here we get lucky. Calculations with foams, KLR algebras and Soergel bimodules are generally comparable in complexity, with the choice of problem determining which approach has a slight edge. However, for
$\mathfrak{sl}_2$ and $\mathfrak{sl}_3$, the foam calculus is
particularly simple. The much-loved $\mathfrak{sl}_2$ cobordism
calculus as e.g. in \cite{BN05,Kho00,Str05} 
gives us crossingless matchings, which
are too simple for this part of the story. One step up, the trivalent
$\mathfrak{sl}_3$ webs give us the hexagonal flowers we need.

\begin{remark}
Here is a very rough guide.
\[
\includegraphics[height=7cm]{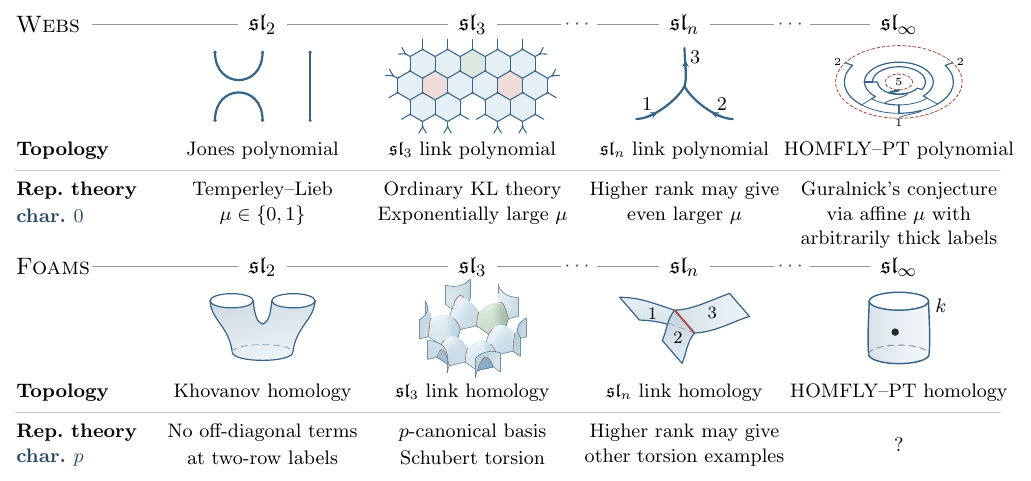}
\]
The $\mathfrak{sl}_2$ cobordism calculus
uses crossingless matchings.
At $\mathfrak{sl}_3$ we also have trivalent vertices, so we can build
flowers. The webs already give exponentially large $\mu$-coefficients
and the foams give Schubert torsion.
On the right, $\mathfrak{sl}_\infty$ just means that the rank can grow.
(Guralnick's conjecture is the odd one out. We switch from planar exterior
webs to annular symmetric webs, but we are still computing ordinary
$\mu$-coefficients, this time in affine type~$A$.)
\end{remark}

A table of notation is in \autoref{app:notation}.

\subsection{Lean verification}

The Lean verification and all code associated with this project
are available in \cite{Gcode}.

\begin{remark}\label{rem:verification}
The Lean formalization covers the six theorems and 33 of the 34 lemmas
in this version. The additional lemma is the square-root estimate in
\autoref{L:Optimal}. For every $n\ge2$ the formalization computes the
full integral foam pairing $\pm n$ and constructs a single pair of
permutations $x<w$ for which the $p$-canonical coefficient is
$\mathbf{1}_{p\mid n}$ for every prime $p$.
It proves the honeycomb multiplicity bound, computes the two ordinary
$\mu$-coefficients for every strip length, and derives the three affine
coefficient bounds with their degree cutoffs. In the finite group
application the degrees are chosen before $p$, and for each sufficiently
large $p$ one module realizes all three bounds.

The cited results on webs and foams, parity sheaves, affine Hecke
algebras and modular representation theory enter as explicit hypotheses,
together with their identifications on the objects used here.
For example, \path{FlagEveryCut.word_census} proves the binary
orientation count, and \path{FlagEveryCut.binary_at_cut} uses the geometric
comparison hypotheses to deduce the coefficient at a fixed cut.
The declaration index is \path{Lean/FIDELITY.tsv} (Lean~4.22.0-rc2,
mathlib revision \texttt{49af9b7fd7e1}). The scripts for the worked
examples are described in \autoref{sec:methods}.
\end{remark}

\subsection*{Acknowledgments}\label{sec:acknowledgments}
We thank the ANU Kioloa Coastal Campus, where the common interest of TG and DT was discovered at a workshop organized by Anthony Licata and Oded Yacobi.

We thank Andrew Mathas and
Liron Speyer for many conversations about Lusztig's and James's conjectures
over the years and for their comments on this paper.
Andrew shared over $2000$ explicit counterexamples to James's
conjecture and a shorter list for Lusztig's conjecture. Liron's question about which simple modules occur on reduction prompted us to give the $p$-quotients of the partitions indexing our adjustment entry, while also noting that Cartan matrices like type $A_{13}$ in \autoref{sub:lusztig-james} arise in calculations with Geordie Williamson on Andersen's conjecture \cite{SWxx}.

TG acknowledges support from the Australian Research Council through Discovery Project DP230102982.
DT acknowledges support from Australian Research Council Future Fellowship FT230100489.
PV acknowledges support from the Fonds de la Recherche Scientifique-FNRS (Belgium) under Grant no.\ J.0235.26. DT thanks the first flower for the example and the next forty-four for making a point.

\section{The flower}\label{sec:flower}

For the original constructions of the $\mathfrak{sl}_3$ webs, foams and red graphs used here, see \cite{Kup96,Kho04,Rob15}.
\autoref{app:foam-relations} contains a cheat sheet of the relations used in this paper.

\subsection{Two ways around a flower}

For the flower $W$ and the matching $R$ of \autoref{fig:flower}, write $\Hom^0$ and $\End^0$ for the degree-zero maps. Recall that $\redfoam:W\to R$ is the reduction and $i:R\to W$ its reflection. Consider
\[
 \Hom^0(R,W)\times\Hom^0(W,R)\longrightarrow\End^0(R),
 \qquad (F,G)\longmapsto GF .
\]
The target is $\Z\,\id_R$. The pair $(i,\redfoam)$ maps to $\pm2\,\id_R$.
We show that $i$ and $\redfoam$ each generate their integral Hom group
in degree zero. We write $k$ for the one-by-one matrix $(k)$.

\begin{lemma}\label{thm:flower-pairing}
The integral degree-zero composition pairing for $W$ and $R$ has matrix $\pm2$ and cokernel $\Z/2\Z$. Over a field of characteristic two, $R$ does not split off $W$. In every other characteristic it occurs once, unshifted.
\end{lemma}

We will prove this in \autoref{sub:integral-pairing}.

\subsection{Webs and foams}\label{sub:webs-and-foams}

\begin{figure}[!htb]\centering
\begin{tikzpicture}[x=1cm,y=1cm,baseline=(current bounding box.center),
  web/.style={draw=flowerblue,line width=1pt,line cap=round,line join=round},
  disk/.style={draw=black!26,fill=black!2,line width=.4pt,dash pattern=on 1.7pt off 1.7pt},
  direction/.style={web,-{Stealth[length=3.4pt,width=3.5pt]}},
  source/.style={circle,draw=flowerblue,fill=flowerblue,inner sep=0pt,minimum size=2.9pt},
  sink/.style={circle,draw=flowerblue,fill=white,line width=.65pt,inner sep=0pt,minimum size=3.1pt},
  lab/.style={font=\small,inner sep=1pt}]

  \draw[disk] (0,0) circle (.74);
  \draw[web] (0,0) circle (.36);
  \draw[direction] (22:.36) arc[start angle=22,end angle=86,radius=.36];
  \node at (1.03,0) {$=$};
  \node at (1.51,0) {$[3]$};
  \draw[disk] (2.60,0) circle (.74);
  \node[lab] at (1.30,-1.02) {circle};

  \begin{scope}[xshift=4.70cm]
    \draw[disk] (0,0) circle (.74);
    \draw[web] (0,-.74)--(0,-.32) (0,.32)--(0,.74);
    \draw[direction] (0,-.72)--(0,-.45);
    \draw[direction] (0,.35)--(0,.64);
    \draw[web] (0,.32) .. controls (-.41,.18) and (-.41,-.18) .. (0,-.32)
                        .. controls (.41,-.18) and (.41,.18) .. cycle;
    \node[source] at (0,.32) {};
    \node[sink] at (0,-.32) {};
    \node at (1.04,0) {$=$};
    \node at (1.52,0) {$[2]$};
    \begin{scope}[xshift=2.61cm]
      \draw[disk] (0,0) circle (.74);
      \draw[web] (0,-.74)--(0,.74);
      \draw[direction] (0,-.72)--(0,-.45);
      \draw[direction] (0,.35)--(0,.64);
    \end{scope}
    \node[lab] at (1.30,-1.02) {digon};
  \end{scope}

  \foreach \position/\term in {9.40/0,11.40/1,13.40/2}{
    \begin{scope}[xshift=\position cm]
      \draw[disk] (0,0) circle (.74);
      \foreach \x/\y in {-1/1,1/1,-1/-1,1/-1}{
        \draw[web] ({.52326*\x},{.52326*\y}) -- ({.26*\x},{.26*\y});
        \ifnum\x=\y\relax
          \draw[direction] ({.507*\x},{.507*\y}) -- ({.352*\x},{.352*\y});
        \else
          \draw[direction] ({.29*\x},{.29*\y}) -- ({.455*\x},{.455*\y});
        \fi
      }
      \ifcase\term\relax
        \draw[web] (-.26,.26)--(.26,.26)--(.26,-.26)--(-.26,-.26)--cycle;
        \node[source] at (-.26,.26) {}; \node[source] at (.26,-.26) {};
        \node[sink] at (.26,.26) {}; \node[sink] at (-.26,-.26) {};
      \or
        \foreach \y in {-1,1}{
          \draw[web] (.26,{.26*\y}) .. controls
            (.13,{.13*\y}) and (-.13,{.13*\y}) .. (-.26,{.26*\y});
        }
      \or
        \foreach \x in {-1,1}{
          \draw[web] ({.26*\x},.26) .. controls
            ({.13*\x},.13) and ({.13*\x},-.13) .. ({.26*\x},-.26);
        }
      \fi
    \end{scope}
  }
  \node at (10.40,0) {$=$}; \node at (12.40,0) {$+$};
  \node[lab] at (11.40,-1.02) {square};
\end{tikzpicture}
\caption{The three Kuperberg bracket relations inside a disk.
Filled vertices are sources and open vertices are sinks.
Here $[2]=v+v^{-1}$ and $[3]=v^2+1+v^{-2}$. The exponent of $v$ records degree.}\label{fig:background-web}
\end{figure}
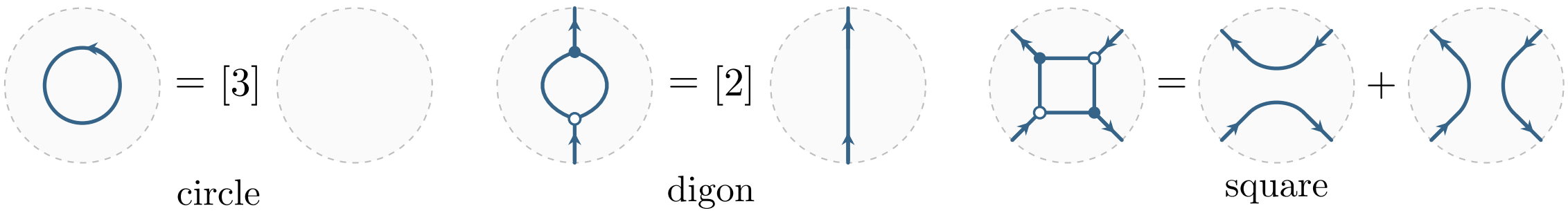

At a vertex of a $\SLthree$ web, all three arrows point in or all three
point out. A boundary leg pointing out of the web is positive, and one pointing in is negative. A web is
non-elliptic when none of the three rules in
\autoref{fig:background-web} applies, that is, when there is no circle
component, internal digon or internal square.

\begin{figure}[!htb]\centering
\begin{tikzpicture}[x=1cm,y=1cm,line join=round,line cap=round,
    web edge/.style={draw=flowerblue,line width=.9pt},
    side/.style={draw=flowerblue!70,line width=.45pt},
    hidden/.style={draw=flowerblue!75,dash pattern=on 1.25pt off 1.35pt,line width=.43pt},
    web arrow/.style={draw=flowerblue,line width=.7pt,-{Stealth[length=3.8pt,width=3.3pt]}},
    surface/.style={draw=flowerblue,line width=.65pt},
    picture label/.style={font=\small,inner sep=1pt}]
  \path[use as bounding box] (-.35,-.70) rectangle (13.55,3.32);
  \draw[black!65,-{Stealth[length=4pt]}] (.03,.44)--(.03,2.39);
  \node[font=\scriptsize,rotate=90,above] at (.00,1.39) {time};

  \coordinate (B) at (2.51,.58);   \coordinate (T) at (2.51,2.78);
  \coordinate (LB) at (.91,.96);   \coordinate (LT) at (.91,3.16);
  \coordinate (RB) at (4.00,1.06); \coordinate (RT) at (4.00,3.26);
  \coordinate (FB) at (3.23,-.02); \coordinate (FT) at (3.23,2.18);
  \fill[flowerice] (B)--(LB)--(LT)--(T)--cycle;
  \fill[flowerblue!20] (B)--(RB)--(RT)--(T)--cycle;
  \draw[side] (LB)--(LT) (RB)--(RT);
  \draw[web edge] (B)--(LB) (T)--(LT) (B)--(RB) (T)--(RT);
  \fill[flowerpale] (B)--(FB)--(FT)--(T)--cycle;
  \draw[side] (FB)--(FT);
  \draw[hidden] (B)--(3.23,.812);
  \draw[web edge] (B)--(FB) (T)--(FT);
  \draw[flowerred,line width=1.1pt] (B)--(T);
  \foreach \c/\l/\r/\f in {B/LB/RB/FB,T/LT/RT/FT}{%
    \foreach \w in {\l,\r,\f}{%
      \draw[web arrow] ($(\c)!.59!(\w)$)--($(\c)!.70!(\w)$);
    }%
    \fill[flowerblue] (\c) circle[radius=1.0pt];
  }
  \node[picture label] at (2.42,-.44) {identity on the tripod $Y$};

  \begin{scope}[shift={(7.52,0)}]
    \path[surface,top color=flowerice,bottom color=flowerblue!19]
      (-.83,1.19) .. controls (-.80,.72) and (-.49,.28) .. (0,.28)
      .. controls (.49,.28) and (.80,.72) .. (.83,1.19)
      .. controls (.52,.91) and (-.52,.91) .. cycle;
    \path[surface,fill=flowerice!55] (0,1.19) ellipse [x radius=.83,y radius=.22];
    \fill[black!85] (-.22,.66) circle[radius=1.85pt];
    \path[surface,top color=flowerice!50,bottom color=flowerblue!18]
      (-.83,1.98) .. controls (-.80,2.45) and (-.49,2.89) .. (0,2.89)
      .. controls (.49,2.89) and (.80,2.45) .. (.83,1.98)
      .. controls (.52,1.69) and (-.52,1.69) .. cycle;
    \draw[hidden] (.83,1.98) .. controls (.52,2.27) and (-.52,2.27) .. (-.83,1.98);
    \node[picture label,anchor=east] at (-1.02,2.31) {$\varepsilon$};
    \node[picture label,anchor=east] at (-1.02,.76) {$\eta_{\bullet}$};
    \node[picture label] at (0,-.44) {cup and cap};
  \end{scope}
  \draw[black!65,-{Stealth[length=4pt]}] (8.95,1.55)--(10.11,1.55);
  \node[font=\scriptsize,above] at (9.53,1.56) {glue};

  \begin{scope}[shift={(11.84,1.55)}]
    \path[surface,top color=flowerice!40,bottom color=flowerblue!28,shading angle=18]
      (0,0) circle[radius=1.08];
    \draw[hidden] (0,0) ellipse[x radius=1.08,y radius=.23];
    \fill[black!85] (-.26,-.49) circle[radius=1.85pt];
    \node[picture label] at (0,-1.99) {$\varepsilon\circ\eta_{\bullet}$};
  \end{scope}
\end{tikzpicture}
\caption{In the identity foam $Y\times[0,1]$, the vertex of the tripod $Y$
traces the red seam. On the right, glue the cap to the dotted cup along the
dashed circle. The resulting one-dot sphere evaluates to zero.}\label{fig:background-foam}
\end{figure}
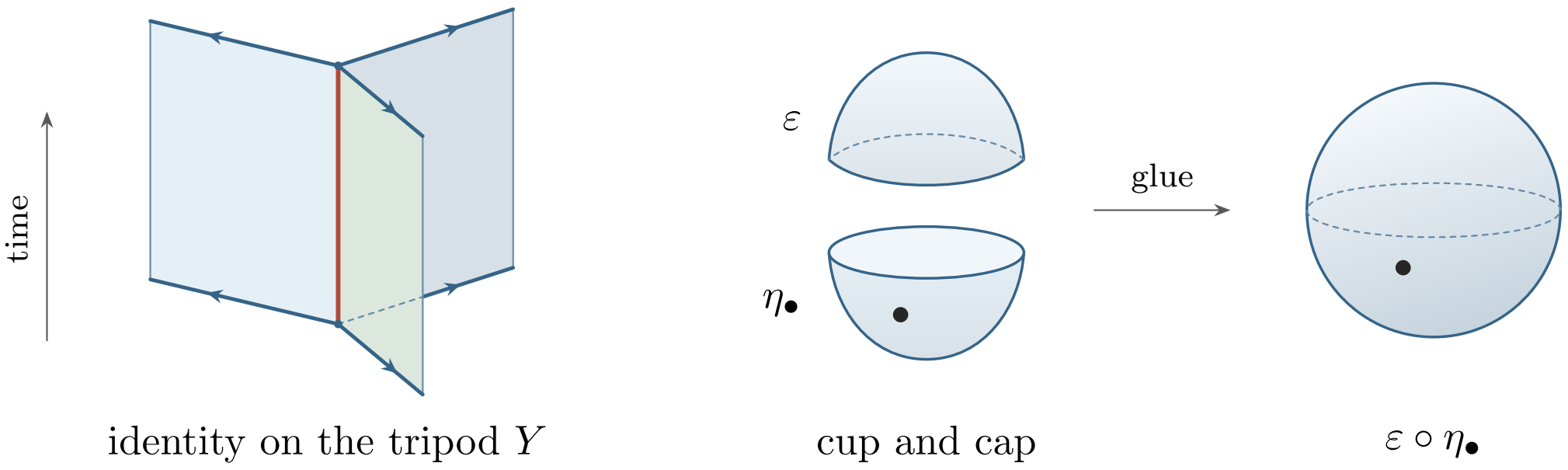

A foam $F:U\to V$ between webs has $U$ at the bottom and $V$ at the top.
In \autoref{fig:background-foam} each edge sweeps out a facet, and the
vertex sweeps out the seam where all three meet. A dot on a facet has
degree two. Stacking $G$ on top of $F$ gives $GF$.
To reflect a foam, turn it upside down and reverse the facet
orientations, keeping the boundary arrows fixed.
We use the integral graded foam category of \cite{Kho04}, allow
grading shifts and split idempotents. Over a ring $A$ we tensor the Hom
groups with $A$.

\begin{figure}[!htb]\centering
\begin{tikzpicture}[x=1cm,y=1cm,baseline=(current bounding box.center),
  line cap=round,line join=round,
  rim/.style={draw=flowerblue,line width=.9pt},
  side/.style={draw=flowerblue!72,line width=.55pt},
  hidden/.style={draw=flowerblue!75,line width=.52pt,
    dash pattern=on 1.5pt off 1.4pt},
  web arrow/.style={draw=flowerblue,line width=.7pt,
    -{Stealth[length=3.6pt,width=3.2pt]}}]
  \coordinate (L) at (-.55,2.05);
  \coordinate (R) at (.65,2.05);
  \def\zipseam{(L) .. controls (-.52,1.46) and (-.28,1.12) .. (.05,1.12)
                   .. controls (.38,1.12) and (.62,1.46) .. (R)}
  \def\zipbackleft{(-1.03,2.30) .. controls (-.76,2.30) and (-.68,2.21) .. (L)}
  \def\zipbackright{.. controls (.85,2.29) and (1.08,2.30) .. (1.41,2.30)}
  \def\zipfrontleft{(-1.37,1.80) .. controls (-.95,1.80) and (-.73,1.85) .. (L)}
  \def\zipfrontright{.. controls (.79,1.88) and (.88,1.80) .. (1.07,1.80)}
  \fill[flowerblue!23] \zipbackleft -- (R) \zipbackright
      -- (1.41,.50) -- (-1.03,.50) -- cycle;
  \fill[flowerice] \zipfrontleft -- (R) \zipfrontright
      -- (1.07,0) -- (-1.37,0) -- cycle;
  \fill[flowerpale] \zipseam -- cycle;
  \draw[side] (-1.03,2.30) -- (-1.03,1.83)
    (-1.37,0) -- (-1.37,1.80) (1.07,0) -- (1.07,1.80)
    (1.41,.50) -- (1.41,2.30);
  \draw[hidden] (-1.03,1.83) -- (-1.03,.50) -- (1.07,.50);
  \draw[rim] (1.07,.50) -- (1.41,.50) (-1.37,0) -- (1.07,0);
  \draw[rim] \zipbackleft (R) \zipbackright \zipfrontleft (R) \zipfrontright (L) -- (R);
  \draw[web arrow] (-.38,0) -- (-.10,0);
  \draw[web arrow] (1.09,.50) -- (1.35,.50);
  \draw[web arrow] (.20,2.05) -- (-.09,2.05);
  \draw[flowerred,line width=1.15pt] \zipseam;
  \filldraw[draw=flowerblue,fill=white,line width=.8pt] (L) circle[radius=1.55pt];
  \fill[flowerblue] (R) circle[radius=1.75pt];
  \draw[black!65,-{Stealth[length=4pt]}] (-1.65,.28) -- (-1.65,1.58);
  \node[font=\scriptsize,rotate=90,above] at (-1.67,.90) {time};
\end{tikzpicture}\hspace{1.7em}%
\begin{tikzpicture}[x=1cm,y=1cm,baseline=(current bounding box.center),
  strand/.style={draw=flowerblue,line width=1.05pt,line cap=round,line join=round},
  direction/.style={strand,-{Stealth[length=3.6pt,width=3.4pt]}},
  time/.style={draw=black!60,line width=.65pt,-{Stealth[length=4.3pt,width=4pt]}},
  every node/.style={font=\small}]
  \begin{scope}
    \foreach \y in {-.53,.53}{
      \draw[strand] (-1.05,\y) -- (1.05,\y);
      \draw[direction] (-.17,\y) -- (.10,\y);
    }
    \node at (0,-.93) {$t<0$};
  \end{scope}
  \draw[time] (1.29,0) -- (1.96,0);
  \begin{scope}[xshift=3.25cm]
    \foreach \side in {-1,1}{
      \begin{scope}[yscale=\side]
        \draw[strand] (-1.05,.53) -- (-.76,.53)
           .. controls (-.46,.53) and (-.34,0) .. (0,0)
           .. controls (.34,0) and (.46,.53) .. (.76,.53) -- (1.05,.53);
        \draw[direction] (-1.00,.53) -- (-.78,.53);
      \end{scope}
    }
    \node at (0,-.93) {$t=0$};
  \end{scope}
  \draw[time] (4.54,0) -- (5.21,0);
  \begin{scope}[xshift=6.5cm]
    \foreach \side in {-1,1}{
      \begin{scope}[yscale=\side]
        \draw[strand] (-1.05,.53) -- (-.83,.53)
           .. controls (-.59,.53) and (-.57,.18) .. (-.39,0);
        \draw[strand] (.39,0) .. controls (.57,.18) and (.59,.53) ..
           (.83,.53) -- (1.05,.53);
        \draw[direction] (-1.04,.53) -- (-.84,.53);
        \draw[direction] (.83,.53) -- (1.03,.53);
      \end{scope}
    }
    \draw[strand] (.39,0) -- (-.39,0);
    \draw[direction] (.13,0) -- (-.09,0);
    \filldraw[draw=flowerblue,fill=white,line width=.85pt] (-.39,0) circle (1.75pt);
    \fill[flowerblue] (.39,0) circle (1.95pt);
    \node at (0,-.93) {$t>0$};
  \end{scope}
\end{tikzpicture}
\caption{The zip foam and three horizontal slices. The red seam reaches its lowest point at $t=0$.
Above it, each slice meets the seam twice, once at the source and once at
the sink. Read backwards for an unzip.}\label{fig:background-zip}
\end{figure}
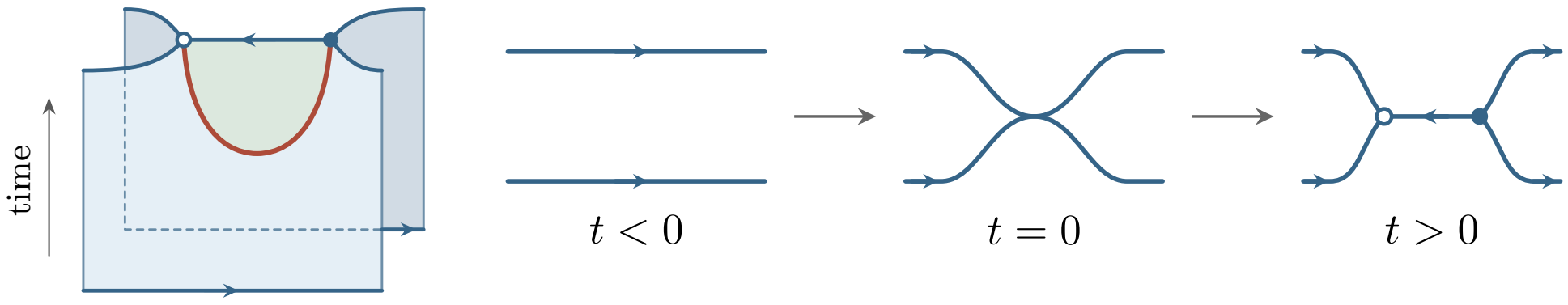

An example of a foam is the (un)zip given as a movie in \autoref{fig:background-zip}.

To compute $\Hom(U,V)$, reflect $U$, reverse its arrows and glue it to $V$
along their common $b$ boundary legs. Write $\overline U V$ for this closed
web and $\br{\overline U V}$ for its bracket, the Laurent polynomial evaluated using the relations in \autoref{fig:background-web}, with empty diagram $1$. When $V=U$, we call $\overline U U$ the double of $U$.

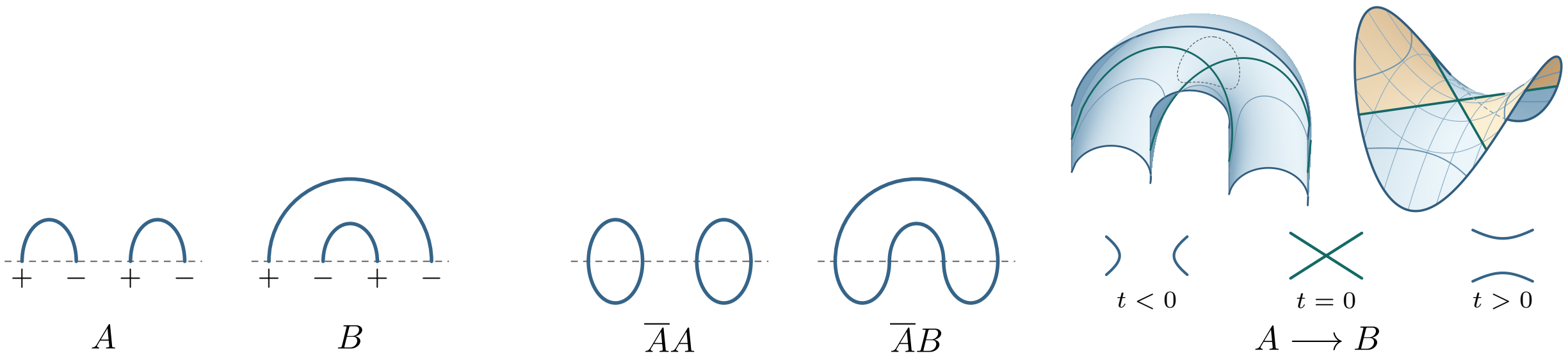
\begin{figure}[!htb]\centering
\begin{tikzpicture}[x=1cm,y=1cm,baseline=(current bounding box.center),
  web/.style={draw=flowerblue,line width=1.05pt,line cap=round},
  seam/.style={draw=black!55,line width=.42pt,dash pattern=on 2pt off 1.6pt},
  sign/.style={font=\scriptsize,inner sep=0pt,below=2pt},
  lab/.style={font=\small,inner sep=0pt}]
  \def\pairsA{\foreach \x in {-.56,.56}{
    \draw[web] (\x-.28,0) arc[start angle=180,end angle=0,
                          x radius=.28,y radius=.43];}}
  \def\pairsB{
    \draw[web] (-.84,0) arc[start angle=180,end angle=0,
                            x radius=.84,y radius=.85];
    \draw[web] (-.28,0) arc[start angle=180,end angle=0,
                            x radius=.28,y radius=.39];}
  \foreach \offset/\stage/\labeltext in
          {0/0/A,2.55/1/B,5.85/2/\overline A A,8.4/3/\overline A B}{
    \begin{scope}[xshift=\offset cm]
      \draw[seam] (-1.02,0)--(1.02,0);
      \ifodd\stage\relax\pairsB\else\pairsA\fi
      \ifnum\stage<2\relax
        \foreach \x/\marktext in {-.84/+,-.28/-,.28/+,.84/-}
          \node[sign] at (\x,0) {$\marktext$};
      \else
        \begin{scope}[yscale=-1]\pairsA\end{scope}
      \fi
      \node[lab] at (0,-.78) {$\labeltext$};
    \end{scope}
  }
\end{tikzpicture}\hspace{.9em}%
\begin{tikzpicture}[baseline=0pt,inner sep=0pt]
  \node[anchor=south] at (0,-.50) {\includegraphics[width=5.28cm]{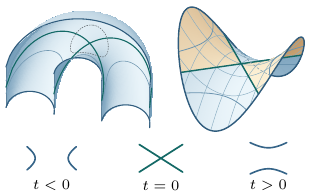}};
  \node[font=\small] at (0,-.76) {$A\longrightarrow B$};
\end{tikzpicture}
\caption{Glue the reflected $A$ below the dashed line. Closing it with $A$
gives two circles, with $B$ one. The graded ranks of $\End(A)$ and
$\Hom(A,B)$ are $v^4[3]^2$ and $v^4[3]$, respectively.
In the enlarged saddle, gray-green lies above the teal critical slice and blue below.
The saddle bends to a disk filling $\overline A B$.
With zero, one or two dots it gives a basis of $\Hom(A,B)$.}\label{fig:matching-closures}
\end{figure}

For a single arc $I$ the closure is a circle and $b=2$.
Strips with zero, one or two dots form a basis of $\End(I)$. In a graded rank, the coefficient of $v^j$ is the rank of the degree-$j$ group. Its graded rank is
\[
 \vcenter{\hbox{
\begin{tikzpicture}[baseline=(current bounding box.center),x=1cm,y=1cm,
  line cap=round,line join=round]
  \foreach \offset/\dots/\degree in {0/0/0,1.6/1/2,3.2/2/4}{
    \begin{scope}[shift={(\offset,0)}]
      \path[fill=flowerice,draw=flowerblue!65,line width=.52pt]
        (-.53,0)--(.43,0)--(.53,.51)--(-.43,.51)--cycle;
      \foreach \x/\y in {0/0,.1/.51}{
        \draw[flowerblue,line width=.8pt] (-.53+\x,\y)--(.43+\x,\y);
        \draw[flowerblue,line width=.65pt,-{Stealth[length=3pt,width=2.6pt]}]
          (-.12+\x,\y)--(.08+\x,\y);
      }
      \ifnum\dots=1\fill[black!85] (0,.26) circle[radius=1.5pt];\fi
      \ifnum\dots=2\fill[black!85] (-.15,.26) circle[radius=1.5pt]
                                      (.15,.26) circle[radius=1.5pt];\fi
      \node[below,font=\scriptsize,inner sep=2pt] at (0,-.02) {degree $\degree$};
    \end{scope}
  }
\end{tikzpicture}}}
 \qquad 1+v^2+v^4=v^2[3].
\]
On four legs we can close the same matching in two ways, as in \autoref{fig:matching-closures}.

\begin{lemma}\label{lem:mixed-hom}
Let $U$ and $V$ share a signed boundary with $b$ legs.
The integral group $\Hom(U,V)$ is graded free of rank polynomial $v^b\br{\overline U V}$. If the bracket is monic of degree $b$, $\Hom(U,V)$ and $\Hom(V,U)$ have rank one in degree zero and vanish below it.
\end{lemma}

\begin{proof}
Bending the boundary identifies $\Hom(U,V)$ with the state group of
$\overline U V$ shifted up by $b$. This is the group of foams from the empty web to $\overline U V$ modulo the foam relations \cite[Definition~3.1 and Lemma~3.7]{MPT14}.
The same bending works over $\Z$, where the state group is free of graded
rank $\br{\overline U V}$ \cite[Corollary~2]{Kho04}.
The bracket is unchanged on exchanging $U$ and $V$ and is symmetric
under $v\mapsto v^{-1}$. If its highest term is $v^b$, its lowest is
$v^{-b}$. After the shift, both graded ranks therefore start with $1$
in degree zero.
\end{proof}

\subsection{Building a red graph}\label{sub:red graph}

\begin{figure}[!htb]\centering
\resizebox{.78\linewidth}{!}{
\begin{tikzpicture}[x=.54cm,y=.54cm,line cap=round,line join=round,
  primal/.style={draw=flowerblue,line width=.70pt},
  dual edge/.style={draw=flowerred,line width=.85pt,dash pattern=on 2pt off 1.2pt}]
\foreach \offset/\numberchosen/\panelname in
  {0/1/{one face},4.55/2/{two adjacent faces},9.10/3/{three faces (forbidden)}}{%
  \begin{scope}[xshift=\offset cm]
    \foreach \angle/\index in {0/1,120/2,240/3}{%
      \ifnum\index>\numberchosen\relax\else
        \begin{scope}[rotate=\angle]
          \fill[flowerice] (0,0)--(.86603,.5)--(.86603,1.5)--(0,2)
             --(-.86603,1.5)--(-.86603,.5)--cycle;
        \end{scope}
      \fi}
    \foreach \angle in {0,120,240}{%
      \begin{scope}[rotate=\angle]
        \draw[primal] (.86603,.5)--(.86603,1.5)--(0,2)
                      --(-.86603,1.5)--(-.86603,.5)
                      (0,0)--(.86603,.5)
                      (0,2)--(0,2.25)
                      (.86603,1.5)--(1.08254,1.625)
                      (-.86603,1.5)--(-1.08254,1.625);
      \end{scope}}
    \coordinate (top) at (0,1);
    \coordinate (left) at (-.86603,-.5);
    \coordinate (right) at (.86603,-.5);
    \ifnum\numberchosen=1
      \draw[black!65,line width=1.9pt] (0,0)--(0,-.54);
      \node[anchor=east,font=\scriptsize,inner sep=.4pt,text=black!80]
         at (-.10,-.33) {gray};
    \fi
    \ifnum\numberchosen>1 \draw[dual edge] (top)--(left);\fi
    \ifnum\numberchosen>2 \draw[dual edge] (left)--(right)--(top);\fi
    \foreach \name/\index in {top/1,left/2,right/3}{%
      \ifnum\index>\numberchosen\relax\else
        \draw[red hexagon vertex] (\name) circle[radius=1.55pt];\fi}
    \fill[flowerblue] (0,0) circle[radius=1.25pt];
    \node[font=\small,anchor=north,inner sep=1pt] at (0,-1.98) {\panelname};
  \end{scope}}
\end{tikzpicture}}
\caption{One selected face leaves a gray end. Two force a red edge.
With three, the crossed edges of the web would meet at the vertex.}\label{fig:red-selection}
\end{figure}
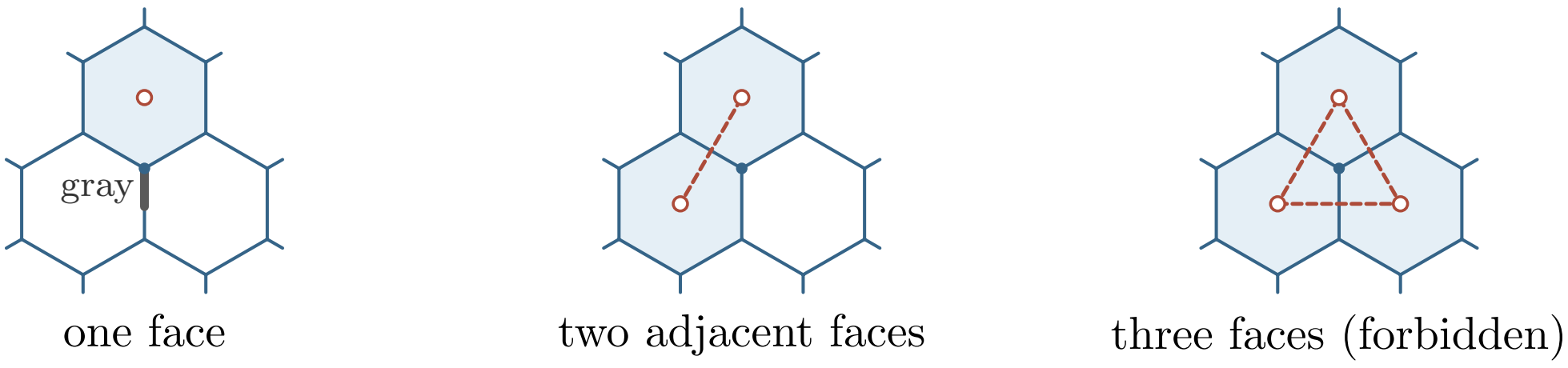

Which faces can we shade? The six petals in \autoref{fig:flower}
obey a rule at each vertex, specified in \autoref{fig:red-selection}.

The following is \cite[Definition~3.1]{Rob15}.

\begin{definition}\label{def:red graph}
Choose a nonempty set of bounded disk faces of a web $U$, leaving at least one
sector unshaded at every vertex. Put a red vertex in each chosen face and
a red edge across every side shared by two chosen faces. This is the
red graph $G$.
\end{definition}

\begin{figure}[!htb]\centering
\begin{tikzpicture}[x=.9cm,y=.9cm,>=stealth,line cap=round,line join=round,
  web/.style={draw=flowerblue,line width=.72pt},
  otherleg/.style={draw=black!53,line width=.65pt},
  chosen/.style={draw=black!85,line width=1.12pt},
  dual/.style={draw=flowerred,densely dashed,line width=.73pt}]
\def\boundarycircle{\draw[black!24,line width=.35pt] (0,0) circle[radius=1.85214];}
\def\pairarrows{%
  \draw[->,>=stealth,black!85,line width=.46pt]
    (-.447,1.775)--(-.335,1.580);
  \draw[->,>=stealth,black!85,line width=.46pt]
    (.301,1.522)--(.414,1.719);}
\def\pairlabels{%
  \node[anchor=south east,inner sep=.8pt,font=\small] at (-.45868,1.79445) {$a$};
  \node[anchor=south west,inner sep=.8pt,font=\small] at (.45868,1.79445) {$a'$};}
\begin{scope}
\fill[flowerice] (-0.57735,0.00000)--(-0.28868,0.50000)--(-0.57735,1.00000)--(-1.15470,1.00000)--(-1.44338,0.50000)--(-1.15470,0.00000)--cycle;
\fill[flowerpale] (0.28868,0.50000)--(0.57735,1.00000)--(0.28868,1.50000)--(-0.28868,1.50000)--(-0.57735,1.00000)--(-0.28868,0.50000)--cycle;
\fill[flowerice] (-0.57735,-1.00000)--(-0.28868,-0.50000)--(-0.57735,0.00000)--(-1.15470,0.00000)--(-1.44338,-0.50000)--(-1.15470,-1.00000)--cycle;
\fill[flowerice] (1.15470,0.00000)--(1.44338,0.50000)--(1.15470,1.00000)--(0.57735,1.00000)--(0.28868,0.50000)--(0.57735,0.00000)--cycle;
\fill[flowerice] (0.28868,-1.50000)--(0.57735,-1.00000)--(0.28868,-0.50000)--(-0.28868,-0.50000)--(-0.57735,-1.00000)--(-0.28868,-1.50000)--cycle;
\fill[flowerice] (1.15470,-1.00000)--(1.44338,-0.50000)--(1.15470,0.00000)--(0.57735,0.00000)--(0.28868,-0.50000)--(0.57735,-1.00000)--cycle;
\boundarycircle
\draw[otherleg] (-1.32470,1.29445)--(-1.15470,1.00000);
\draw[otherleg] (-1.78338,0.50000)--(-1.44338,0.50000);
\draw[chosen] (-0.45868,1.79445)--(-0.28868,1.50000);
\draw[chosen] (0.45868,1.79445)--(0.28868,1.50000);
\draw[otherleg] (-1.78338,-0.50000)--(-1.44338,-0.50000);
\draw[otherleg] (1.32470,1.29445)--(1.15470,1.00000);
\draw[otherleg] (-1.32470,-1.29445)--(-1.15470,-1.00000);
\draw[otherleg] (1.78338,0.50000)--(1.44338,0.50000);
\draw[otherleg] (-0.45868,-1.79445)--(-0.28868,-1.50000);
\draw[otherleg] (0.45868,-1.79445)--(0.28868,-1.50000);
\draw[otherleg] (1.78338,-0.50000)--(1.44338,-0.50000);
\draw[otherleg] (1.32470,-1.29445)--(1.15470,-1.00000);
\draw[web] (-1.15470,1.00000)--(-1.44338,0.50000);
\draw[web] (-1.15470,1.00000)--(-0.57735,1.00000);
\draw[web] (-1.44338,0.50000)--(-1.15470,0.00000);
\draw[web] (-0.28868,1.50000)--(-0.57735,1.00000);
\draw[web] (-0.28868,1.50000)--(0.28868,1.50000);
\draw[web] (-0.57735,1.00000)--(-0.28868,0.50000);
\draw[web] (0.28868,1.50000)--(0.57735,1.00000);
\draw[web] (-1.15470,0.00000)--(-1.44338,-0.50000);
\draw[web] (-1.15470,0.00000)--(-0.57735,0.00000);
\draw[web] (-1.44338,-0.50000)--(-1.15470,-1.00000);
\draw[web] (-0.28868,0.50000)--(-0.57735,0.00000);
\draw[web] (-0.28868,0.50000)--(0.28868,0.50000);
\draw[web] (-0.57735,0.00000)--(-0.28868,-0.50000);
\draw[web] (0.57735,1.00000)--(0.28868,0.50000);
\draw[web] (0.57735,1.00000)--(1.15470,1.00000);
\draw[web] (0.28868,0.50000)--(0.57735,0.00000);
\draw[web] (1.15470,1.00000)--(1.44338,0.50000);
\draw[web] (-1.15470,-1.00000)--(-0.57735,-1.00000);
\draw[web] (-0.28868,-0.50000)--(-0.57735,-1.00000);
\draw[web] (-0.28868,-0.50000)--(0.28868,-0.50000);
\draw[web] (-0.57735,-1.00000)--(-0.28868,-1.50000);
\draw[web] (0.57735,0.00000)--(0.28868,-0.50000);
\draw[web] (0.57735,0.00000)--(1.15470,0.00000);
\draw[web] (0.28868,-0.50000)--(0.57735,-1.00000);
\draw[web] (1.44338,0.50000)--(1.15470,0.00000);
\draw[web] (1.15470,0.00000)--(1.44338,-0.50000);
\draw[web] (-0.28868,-1.50000)--(0.28868,-1.50000);
\draw[web] (0.57735,-1.00000)--(0.28868,-1.50000);
\draw[web] (0.57735,-1.00000)--(1.15470,-1.00000);
\draw[web] (1.44338,-0.50000)--(1.15470,-1.00000);
\draw[dual] (-0.86603,0.50000)--(0.00000,1.00000);
\draw[dual] (-0.86603,0.50000)--(-0.86603,-0.50000);
\draw[dual] (0.00000,1.00000)--(0.86603,0.50000);
\draw[dual] (-0.86603,-0.50000)--(0.00000,-1.00000);
\draw[dual] (0.86603,0.50000)--(0.86603,-0.50000);
\draw[dual] (0.00000,-1.00000)--(0.86603,-0.50000);
\draw[red hexagon vertex] (-0.86603,0.50000) circle[radius=1.42pt];
\draw[red hexagon vertex] (0.00000,1.00000) circle[radius=1.42pt];
\draw[red hexagon vertex] (-0.86603,-0.50000) circle[radius=1.42pt];
\draw[red hexagon vertex] (0.86603,0.50000) circle[radius=1.42pt];
\draw[red hexagon vertex] (0.00000,-1.00000) circle[radius=1.42pt];
\draw[red hexagon vertex] (0.86603,-0.50000) circle[radius=1.42pt];
\node[text=flowerred,anchor=south west,inner sep=1.1pt,font=\small] at (0,1) {$f$};
\pairarrows\pairlabels
\end{scope}
\draw[->,black!75,line width=.65pt] (2.06,0)--(3.55,0)
 node[midway,above=2pt,font=\small] {unzip};
\begin{scope}[shift={(5.62,0)}]
\boundarycircle
\foreach \rot in {60,120,180,240,300,0}{
  \begin{scope}[rotate=\rot]
  \ifnum\rot=0\def\stemstyle{chosen}\def\digonstyle{chosen}%
  \else\def\stemstyle{otherleg}\def\digonstyle{web}\fi
  \draw[\stemstyle] (-.45868,1.79445)--(-.28868,1.5)
                        (.28868,1.5)--(.45868,1.79445);
  \draw[\digonstyle] (-.28868,1.5)--(.28868,1.5)
      .. controls (.22,1.00) and (-.22,1.00) .. (-.28868,1.5);
  \end{scope}}
\pairarrows\pairlabels
\end{scope}
\draw[->,black!75,line width=.65pt] (7.69,0)--(9.17,0)
 node[midway,above=1pt,align=center,font=\small] {remove\\digons};
\begin{scope}[shift={(11.24,0)}]
\boundarycircle
\foreach \rot in {60,120,180,240,300,0}{
  \begin{scope}[rotate=\rot]
  \ifnum\rot=0\def\arcstyle{chosen}\else\def\arcstyle{web}\fi
  \draw[\arcstyle] (-.45868,1.79445) .. controls (-.270,1.16)
      and (.270,1.16) .. (.45868,1.79445);
  \end{scope}}
\draw[->,>=stealth,black!85,line width=.46pt] (-.089,1.324)--(.061,1.322);
\pairlabels
\end{scope}
\end{tikzpicture}\par\medskip
\begin{tikzpicture}[baseline=(current bounding box.center)]
  \node[anchor=south west,inner sep=0pt] (foam) at (0,0)
    {\includegraphics[height=4.65cm]{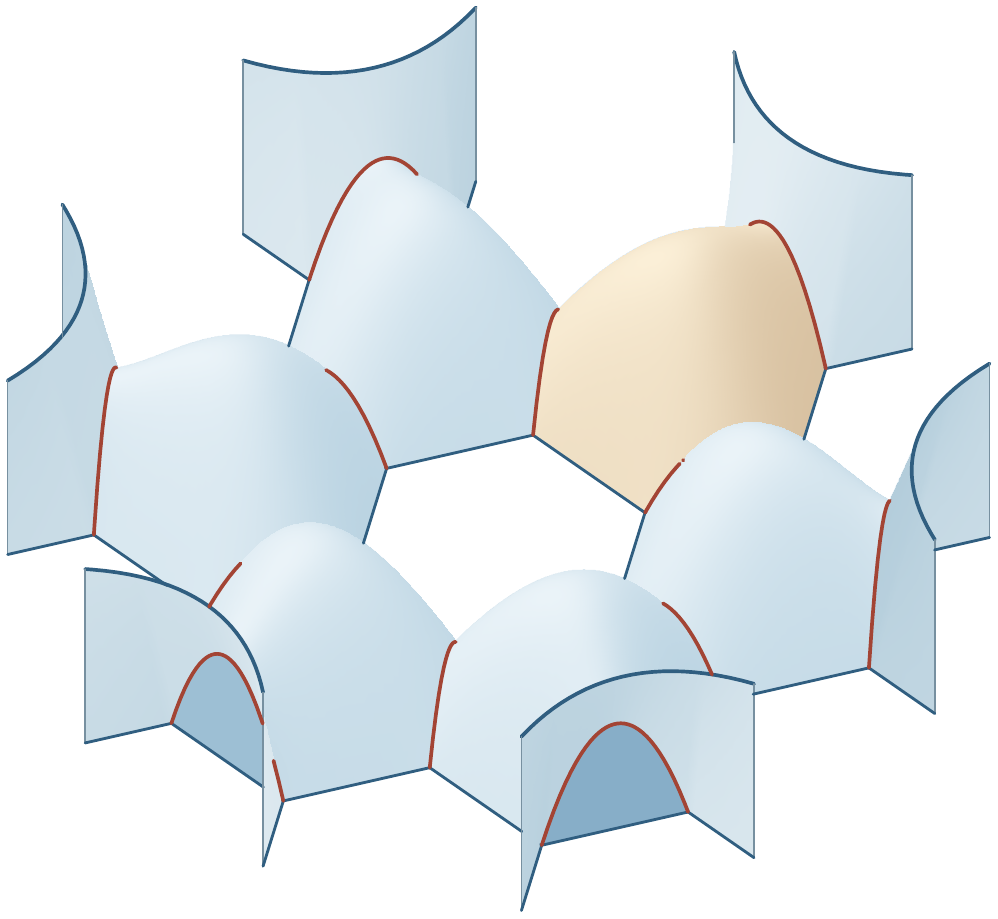}};
  \begin{scope}[x={(foam.south east)},y={(foam.north west)}]
    \node[text=flowerred!80!black,font=\small] at (.68,.62) {$f$};
  \end{scope}
\end{tikzpicture}\hspace{2.0em}%
\begin{tikzpicture}[baseline=(current bounding box.center)]
  \node[anchor=south west,inner sep=0pt] (petal) at (0,0)
    {\includegraphics[height=4.25cm]{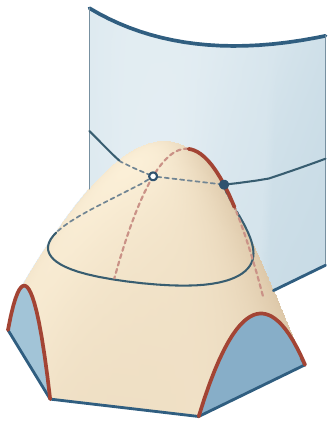}};
  \begin{scope}[x={(petal.south east)},y={(petal.north west)}]
    \draw[flowerblue,line width=.65pt,-{Stealth[length=3.6pt,width=3.2pt]}]
      (.553,.901) .. controls (.587,.8965) and (.625,.8935) .. (.660,.892);
    \node[anchor=south east,inner sep=.5pt,font=\small] at (.268,.981) {$a$};
    \node[anchor=south west,inner sep=.5pt,font=\small] at (.976,.916) {$a'$};
  \end{scope}
\end{tikzpicture}
\caption{The flower foam $\redfoam\colon W\to R$. The petal $f$ is gray-green in both the web and the foam.
At the six low red arches, the web edges crossed by the red cycle unzip.
Each petal becomes a digon, as the blue slice through $f$ shows at lower right.
Unzipping one side of this digon and capping the resulting circle leaves
the matching arc from $a$ to $a'$.}\label{fig:background-reduction}
\end{figure}
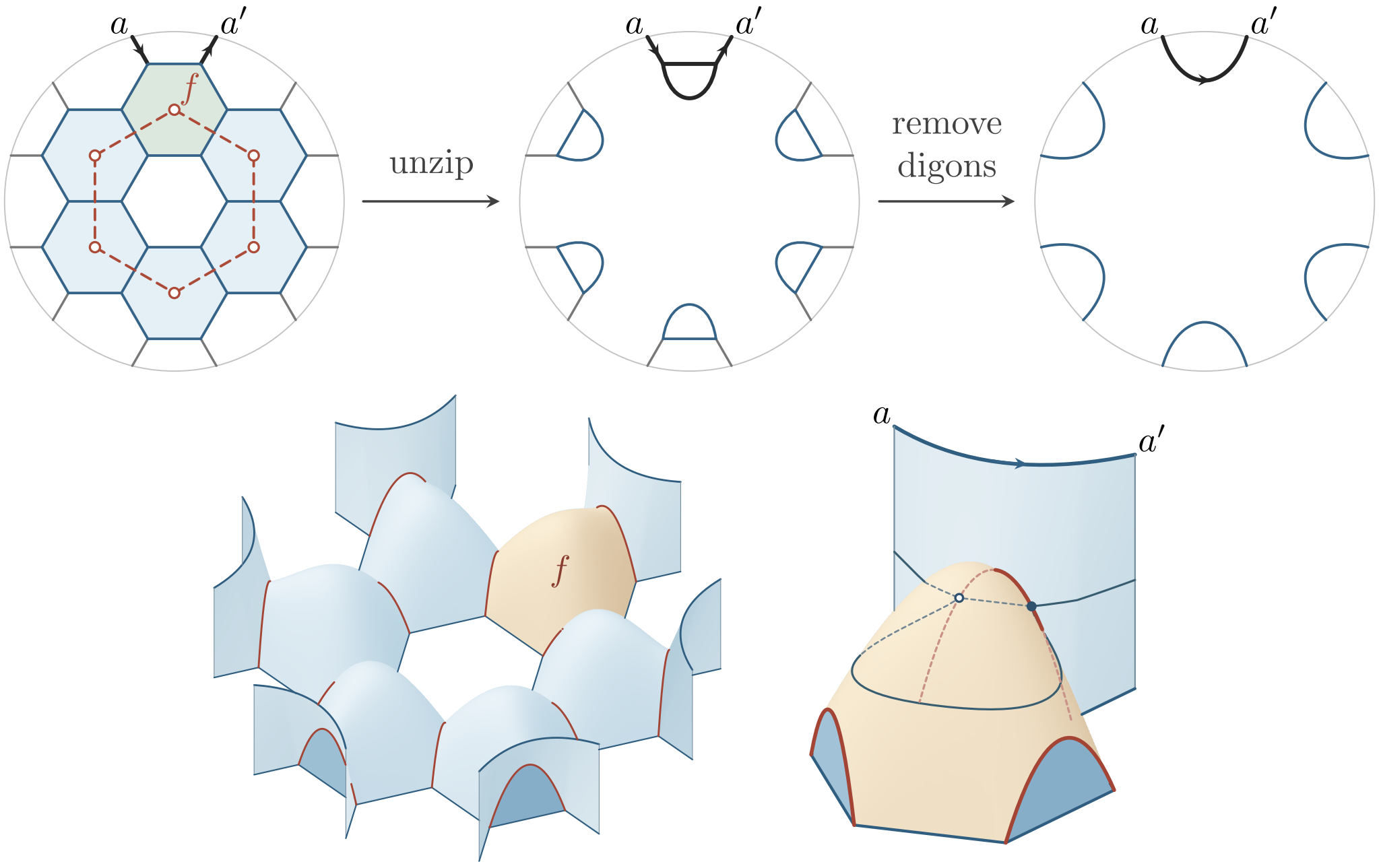

At a selected $2k$-gon $f$, let $d$ be its degree in $G$.
The $d$ crossed sides have disjoint endpoints. At each of the remaining
$2k-2d$ vertices, the half-edge sticking out of $f$ lies on no selected
face boundary. These are the gray half-edges at $f$.
Their number is its external degree. Pair them at each face, one
pointing in and one pointing out, to obtain a paired red graph.
In our constructions each selected face has zero or two gray ends, so the pairing
is forced. See \autoref{fig:background-reduction}.

For the reduced web $R$, erase the boundaries of the selected faces and
join the gray pairs. For the foam $\redfoam:U\to R$, unzip the crossed web edges
as in \autoref{fig:background-zip}, read backwards. These unzips are
disjoint. A face with two gray ends gives a digon to remove, and a face
with none gives a circle to cap. In Robert's general construction four
gray ends give a square, resolved according to the pairing.
Reflect the foam to get $i:R\to U$, cf.
\cite[Definitions~3.12--3.13]{Rob15}.
When normalizing the pairing, we keep $i$ fixed and change the sign
of $\redfoam$ if necessary.
The following is \cite[Definitions~3.3 and~4.9]{Rob15}.

\begin{definition}\label{def:red-fitting}
Give the red edges arrows. The level of a selected $2k$-gon $f$ is
$\operatorname{lev}(f)=2-k+\operatorname{outdeg}(f)$, where $\operatorname{outdeg}(f)$ counts the arrows leaving the red vertex in $f$. The total level is the sum over the selected faces.
An orientation is fitting if all levels are nonnegative.
A graph admitting one is admissible. An admissible graph is
exact if its total level is zero, and minimal if no proper
nonempty subset of its vertices induces an admissible graph.
\end{definition}

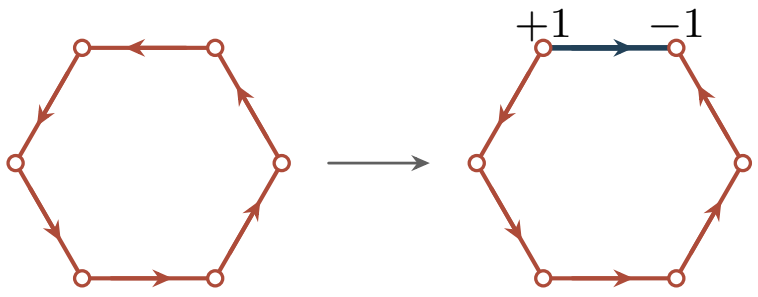
\begin{figure}[!htb]\centering
\begin{minipage}[c]{.36\linewidth}\centering
\begin{tikzpicture}[baseline=(current bounding box.center),
  redside/.style={draw=flowerred,line width=.78pt},
  flipped/.style={draw=flowerblue!65!black,line width=1.05pt},
  tip/.style={-{Stealth[length=3.8pt,width=3.3pt]}},
  line join=round,line cap=round]
  \path[use as bounding box] (-.96,-.84) rectangle (4.12,1.15);
  \foreach \panel/\shift in {0/0,1/3.05}{
    \begin{scope}[shift={(\shift,0)}]
      \foreach \i in {0,...,5}{\coordinate (c\i) at ({60*\i}:.88);}
      \foreach \i/\j in {0/1,1/2,2/3,3/4,4/5,5/0}{
        \ifnum\numexpr10*\panel+\i\relax=11
          \draw[flipped] (c\j)--(c\i);
          \draw[flipped,tip] ($(c\j)!.22!(c\i)$)--($(c\j)!.68!(c\i)$);
        \else
          \draw[redside] (c\i)--(c\j);
          \draw[redside,tip] ($(c\i)!.22!(c\j)$)--($(c\i)!.68!(c\j)$);
        \fi
      }
      \foreach \i in {0,...,5}{\draw[red hexagon vertex] (c\i) circle[radius=1.42pt];}
      \ifnum\panel=1
        \node[above=1pt,font=\scriptsize,inner sep=0pt] at (c2) {$+1$};
        \node[above=1pt,font=\scriptsize,inner sep=0pt] at (c1) {$-1$};
      \fi
    \end{scope}
  }
  \draw[gray!75!black,-{Stealth[length=3.5pt,width=3pt]},line width=.52pt]
    (1.19,0)--(1.86,0);
\end{tikzpicture}\end{minipage}\hfill
\begin{minipage}[c]{.59\linewidth}
\caption{Every petal on the left sends out one arrow. Reversing the top
edge gives levels $+1$ and $-1$. Only the two cyclic orientations fit.
The cycle is minimal. Any proper nonempty subset induces a forest, with
too few edges to supply one outgoing arrow per hexagon.}\label{fig:red-fit}
\end{minipage}\par\smallskip
\includegraphics[width=.69\linewidth]{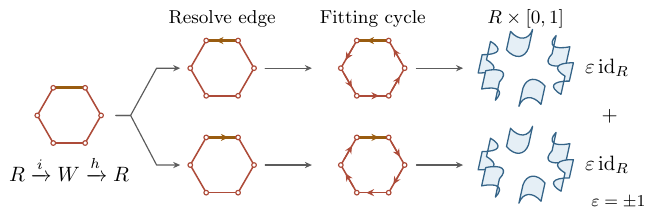}
\end{figure}

Each red edge contributes once to the total outdegree. Hence the total
level is independent of the arrows. In an exact graph every fitting
orientation has level zero at every face. A hexagon needs one outgoing
arrow, an octagon two. See \autoref{fig:red-fit}.

\begin{lemma}\label{prop:red-count}
For an exact paired red graph in a non-elliptic web $U$, $i$ and $\redfoam$ have degree
zero and
\begin{gather}\label{eq:robert}
 \redfoam i=\pm\#\{\text{fitting orientations of }G\}\,\id_R .
\end{gather}
\end{lemma}

\begin{proof}
Resolve each red edge in the composite $R\xrightarrow{i}U\xrightarrow{\redfoam}R$.
The two choices give the two directions of that edge. A nonfitting term
vanishes, and each fitting term gives the identity cylinder on $R$ with
the same overall sign \cite[Lemmas~3.20--3.23]{Rob15}. Freeness in
\autoref{lem:mixed-hom} carries Robert's calculation from $\mathbb Q$ to
$\Z$, also inside a larger web.
\end{proof}

If $\redfoam i=c\,\id_R$ and $c$ is invertible, then $i\redfoam/c$ projects $U$ onto $R$.

\subsection{The integral pairing}\label{sub:integral-pairing}

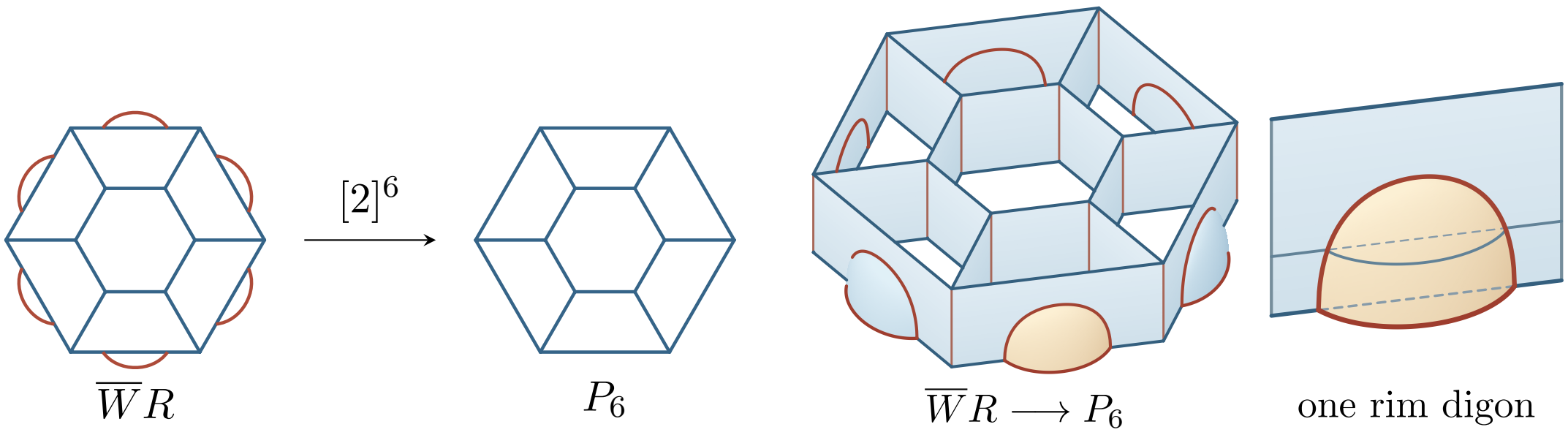
\begin{figure}[!htb]\centering
\begin{tikzpicture}[x=1cm,y=1cm,baseline=(current bounding box.center),
    web/.style={draw=flowerblue,line width=.85pt,line cap=round,line join=round}]
  \foreach \shift/\closed in {0/1,4.25/0}{
    \begin{scope}[xshift=\shift cm]
      \foreach \j in {0,...,5}{
        \coordinate (a\j) at ({60*\j}:.54);
        \coordinate (b\j) at ({60*\j}:1.17);
      }
      \foreach \j in {0,...,5}{
        \pgfmathtruncatemacro{\k}{mod(\j+1,6)}
        \draw[web] (a\j)--(a\k) (a\j)--(b\j) (b\j)--(b\k);
        \ifnum\closed=1
          \path (b\j)--(b\k) coordinate[pos=.25] (u) coordinate[pos=.75] (v);
          \draw[flowerred,line width=.85pt] (u) to[bend right=55] (v);
        \fi
      }
      \node at (0,-1.44) {\ifnum\closed=1 $\overline W R$\else $P_6$\fi};
    \end{scope}
  }
  \draw[->,>=stealth] (1.53,0)--(2.72,0);
  \node[above] at (2.12,.02) {$[2]^6$};
\end{tikzpicture}\hspace{1.25em}%
\raisebox{-1.47cm}{\includegraphics[width=7.0cm]{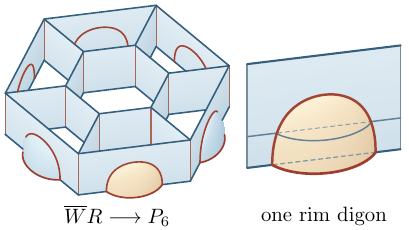}}
\caption{Closing the flower with its matching puts one digon on each side of the outer hexagon.
The red arcs of $\overline W R$ belong to the matching.
The undotted foam removes all six digons, leaving the hexagonal prism $P_6$.
On the enlarged rim edge the two digon vertices trace the arched seam.
Each digon contributes $[2]$ to the bracket.}\label{fig:flower-prism}
\end{figure}

Close the flower with its six arcs to find the ranks of the mixed Hom groups. See 
\autoref{fig:flower-prism}.

\begin{proof}[Proof of \autoref{thm:flower-pairing}]
Apply \autoref{prop:red-count} to the six petals. The two orientations in \autoref{fig:flower} give $\redfoam i=\pm2\,\id_R$.

It remains to find the integral generators. By \autoref{fig:flower-prism}, $\br{\overline W R}=[2]^6\br{P_6}$, where $P_j$ denotes the closed prism on $j$ rungs. Resolve a side square. One term removes two rungs. The other has doubled end rungs and reduces by $j-2$ digon removals. Thus
\[
 \begin{gathered}
 \includegraphics[width=.68\linewidth]{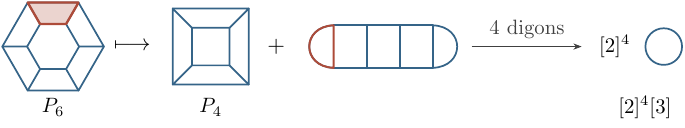}\\[3pt]
 \br{P_2}=[2]^2[3],\qquad
 \br{P_j}=\br{P_{j-2}}+[2]^{j-2}[3]\quad(j\ge4\text{ even}).
 \end{gathered}
\]
The mixed bracket $[2]^6[3]([2]^4+2[2]^2)$ is monic of degree twelve. By \autoref{lem:mixed-hom}, each degree-zero mixed group is a copy of $\Z$. The double of $R$ is six circles, so $\End^0(R)=\Z\,\id_R$. The subgroups generated by $\redfoam$ and $i$ have the same index $d$ in their respective Hom groups, by reflection. Hence $d^2\mid2$ and $d=1$.

Over a field the rank of this pairing counts unshifted copies of $R$. A shifted copy would require a negative-degree mixed map.
\end{proof}

Over $\mathbb Q$ this gives Khovanov and Kuperberg's smallest noncanonical web, with decomposition $W=(W-R)+R$, see \cite[Theorem~4]{KK99}.

\section{Overlapping flowers}\label{sec:chains}

This section is the technical heart of the paper.

\subsection{One octagon at each join}

\begin{figure}[!htb]\centering
\begin{minipage}[c]{.28\linewidth}\centering
\includegraphics[width=\linewidth,trim=25bp 30bp 289bp 11bp,clip]{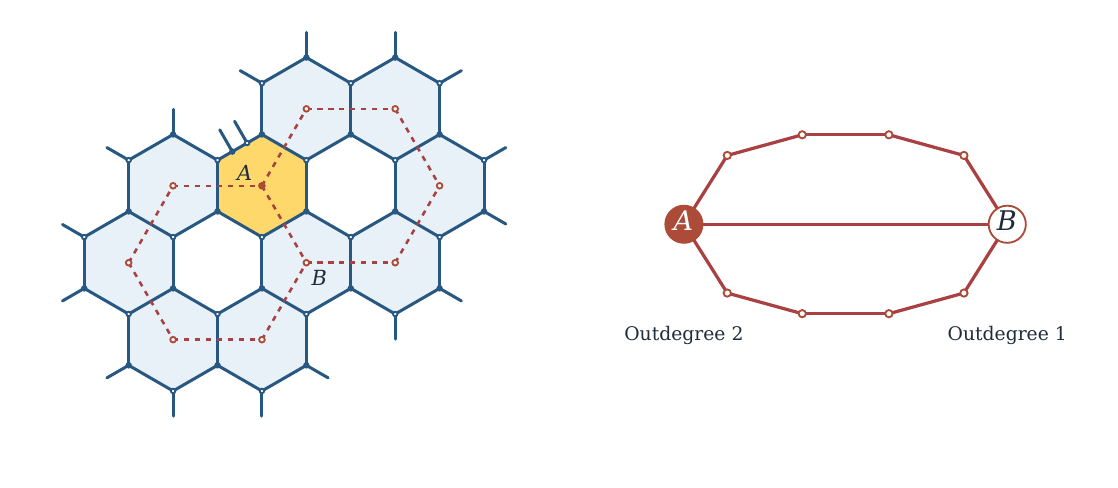}
\end{minipage}\hspace{.035\linewidth}
\begin{minipage}[c]{.59\linewidth}\centering
\begin{tikzpicture}[x=1cm,y=1cm,line cap=round,line join=round,
  forward/.style={draw=flowerred!72!black,line width=.7pt},
  backward/.style={draw=flowerred,line width=1.12pt},
  branch/.style={circle,draw=flowerred,line width=.75pt,inner sep=1.65pt},
  >=stealth]
  \foreach \panel/\returnroute in {0/1,1/0,2/-1}{
    \begin{scope}[xshift={3.20cm*\panel}]
      \foreach \route in {1,0,-1}{
        \ifnum\route=\returnroute\relax
          \def\edgestyle{backward}\def\direction{-1}%
        \else
          \def\edgestyle{forward}\def\direction{1}%
        \fi
        \draw[\edgestyle]
          (-.92,0)--(-.66,{.39*\route})--(-.25,{.54*\route})
          --(.25,{.54*\route})--(.66,{.39*\route})--(.92,0);
        \draw[\edgestyle,->] ({-.18*\direction},{.54*\route})
                          --({.07*\direction},{.54*\route});
      }
      \node[branch,fill=flowerred] at (-.92,0) {};
      \node[branch,fill=white] at (.92,0) {};
      \node[anchor=east,inner sep=3pt,font=\small] at (-.92,0) {$A$};
      \node[anchor=west,inner sep=3pt,font=\small] at (.92,0) {$B$};
    \end{scope}
  }
\end{tikzpicture}\par\smallskip
\raggedright\small
Both ends of $AB$ have red degree three. The octagon $A$ has
$8-2\cdot3=2$ gray legs and needs two outgoing arrows. The hexagon $B$
has no gray legs and needs one outgoing arrow. Each bivalent hexagon
forces the next arrow along its route.
\end{minipage}
\caption{The two-flower web has three fitting orientations, one for each
bold route from $B$ to $A$. Thus $\redfoam i=\pm3\,\id$ on the reduced matching.}\label{fig:theta}
\end{figure}

Start with two flowers whose red rings share one edge $AB$.
The red vertices $A$ and $B$ stand for the two shared hexagons. On the exposed
side of $A$ insert two vertices and give each a leg. This turns $A$ into
an octagon and leaves the red ring edges in place. See \autoref{fig:theta}.

\begin{definition}
A marked chain $W_n$ consists of $n$ flowers joined as in \autoref{fig:theta} together with a marking. In axial coordinates the centers are $(i,i)$, $0\le i<n$, and the six neighbor differences are $(\pm1,0),(0,\pm1),\pm(1,-1)$. Select the six neighbors of each center. Consecutive red rings share the edge between $(i,i+1)$ and $(i+1,i)$.

The marking means the following. At each join mark one of these two faces, top $\mathtt{T}$ or bottom $\mathtt{B}$. Subdivide its exposed side twice. Attach one leg to each new vertex and to every other bivalent perimeter vertex. The marked face is now an octagon.
\end{definition}

The first flower has twelve legs. Each join adds four ordinary legs and two subdivision legs, giving $6n+6$ in all. The red faces of degree two and the marked octagons each have a gray pair. All other red faces have none. Each gray pair gives one matching arc. The gray pairs join consecutive legs and every vertex meets a selected face, so the matching $R_n$ obtained by reducing $W_n$ consists of $3n+3$ arcs. Its boundary orientations depend on the marks.

\subsection{Reading the ladder}

A red path through bivalent hexagons is directed from end to end. Contracting each such path to one edge turns the chain into a ladder, as in \autoref{fig:chain}.

\figureweb[!htb]{.82}{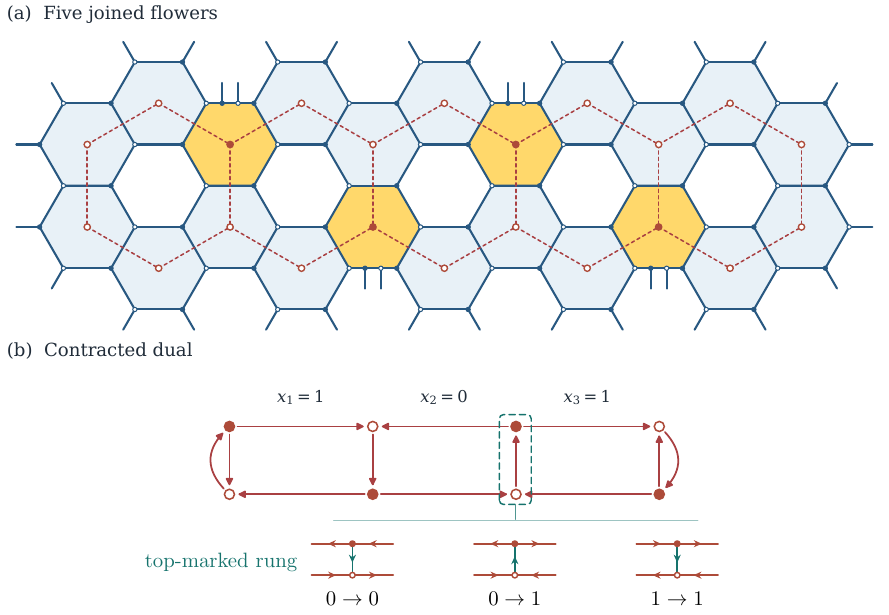}{Five overlapping flowers}{Five flowers, marked top, bottom, top, bottom. Suppressing the bivalent red paths gives the ladder below. Its arrows show one of the thirteen fitting orientations.}{fig:chain}

For $n\ge3$ the contracted red graph has $n-1$ rungs and an extra route parallel to each end rung (see \autoref{fig:chain}). The octagon needs two outgoing edges and its partner needs one. Thus a prefix of $j$ rungs has total outdegree $3j$ and contains $3j-1$ edges, for $1\le j<n-1$. Exactly one rail points out of the prefix.

Cut both rails between successive rungs. The state at this cut is $x=1$ if the top rail points right and $x=0$ if it points left. At an interior rung put $\varepsilon=1$ for a top mark and $0$ for a bottom mark. The indicator that the rung points down is $\varepsilon+x_{\rm left}-x_{\rm right}$. A transition is allowed when this indicator is $0$ or $1$. In the two interior matrices below, rows give the state on the left and columns the state on the right, in the order $0,1$. The end vectors count orientations of the two parallel routes. A superscript $\mathsf T$ transposes a row into a column.
\begin{equation}\label{eq:transfer}
\begin{array}{c|ccc}
 \text{mark}&\text{left end}&\text{interior rung}&\text{right end}\\ \hline
 \text{top}&(1,2)&\mathsf{U}=\mat{1}{1}{0}{1}&(2,1)^{\mathsf T}\\
 \text{bottom}&(2,1)&\mathsf{D}=\mat{1}{0}{1}{1}&(1,2)^{\mathsf T}.
\end{array}
\end{equation}
Multiplying the left row, the interior matrices and the right column gives the number of fitting orientations. Every such product is positive. Thus all the marked red graphs are exact.

\begin{example}
The count in \autoref{fig:chain} is $(1,2)\mathsf{D}\mathsf{U}(1,2)^{\mathsf T}=(3,5)(1,2)^{\mathsf T}=13$. With all marks on top the count is $(1,2)\mathsf{U}^{n-3}(2,1)^{\mathsf T}=n+1$. The cycle and theta graph give $2$ and $3$ when $n=1,2$.
\end{example}

\begin{lemma}\label{prop:scalars}
The absolute scalars of minimal exact paired red graphs in non-elliptic planar webs are precisely the integers at least two.
\end{lemma}

\begin{proof}
For an all-top chain, orient the outer cycle of the ladder coherently and every rung from top to bottom. This gives a fitting orientation, also for the theta graph, whose two outer routes form the cycle. The outer cycle reaches every contracted vertex, and restoring the directed paths preserves strong connectivity. The single flower is already a directed cycle.

On any proper nonempty subset, the prescribed outdegrees sum to more than the number of internal edges. Indeed, the strongly connected orientation has at least one edge leaving the subset. Its internal edges therefore cannot supply all the required arrows. Thus the all-top chain is minimal and realizes $n+1$.

Conversely, a minimal exact red graph has a strongly connected fitting orientation, see \cite[Lemma~4.14]{Rob15}. Non-ellipticity forces each prescribed outdegree to be positive. Reverse a directed cycle to obtain a second orientation, and apply \eqref{eq:robert}.
\end{proof}

\begin{remark}
If an exact red graph selects only hexagons, every vertex in a fitting orientation has outdegree one. Each component has a unique cycle, all tree edges point toward it, and the scalar has absolute value $2^{\#\mathrm{components}}$. The octagon in \autoref{fig:theta} is what lets three appear.
\end{remark}

\subsection{Cutting off a prism}

Glue the matching $R_n$ to the reflected chain $W_n$ to form the mixed closure $\overline W_n R_n$, and remove the boundary digons. A three-edge-cut removes one flower at a time. See \autoref{fig:prism}.

\figureweb[!htb]{.86}{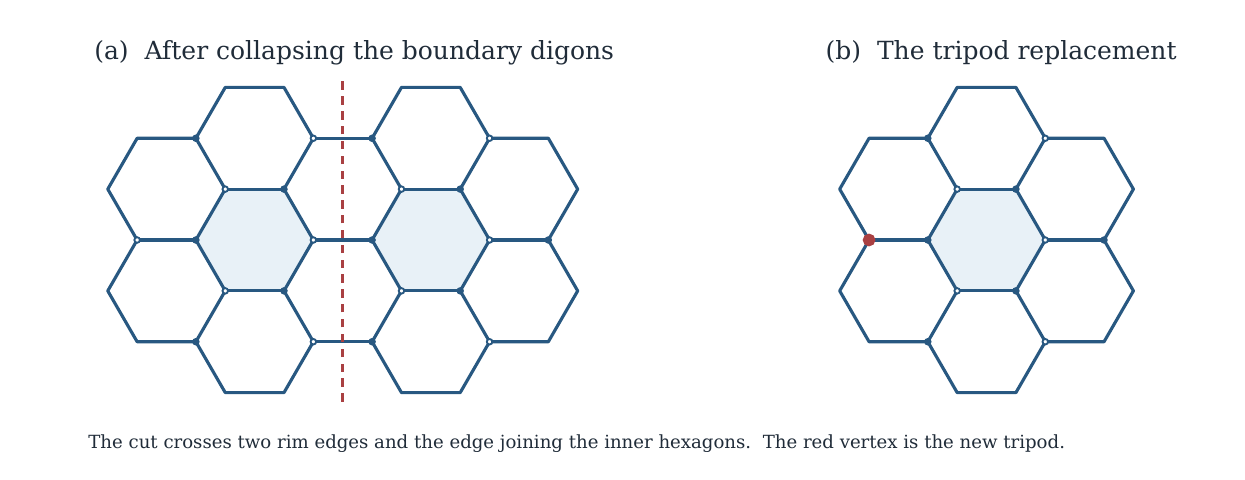}{The mixed closure and the tripod replacement}{Cut the closed web along the dashed line. The three cut signs agree. Replacing the left piece by a tripod, in red on the right, removes one flower.}{fig:prism}

\begin{lemma}\label{lem:chain-closure}
For every marking, $\br{\overline W_n R_n}$ is monic of degree $6n+6$. More precisely,
\[
 \br{\overline W_n R_n}=[2]^{3n+3}([2]^3+2[2])^{n-1}[3]([2]^4+2[2]^2).
\]
\end{lemma}

\begin{proof}
Remove the $3n+3$ boundary digons. At a marked side this erases both new vertices, so the resulting web $Q_n$ is independent of the marks. We have $Q_1=P_6$. For $n\ge2$ make the cut in \autoref{fig:prism}, isolating the first inner hexagon and its five rim vertices. The web space on three equal signs is spanned by a tripod. Closing the piece by that tripod gives $P_6$, while the tripod closes with itself to give $[2][3]$. Hence
\[
 \br{Q_n}=\frac{\br{P_6}}{[2][3]}\br{Q_{n-1}}
           =([2]^3+2[2])\br{Q_{n-1}}.
\]
Restoring the digons gives the asserted formula and degree.
\end{proof}

\subsection{Why the foams are generators}

\begin{figure}[!htb]\centering
\resizebox{.53\linewidth}{!}{\input{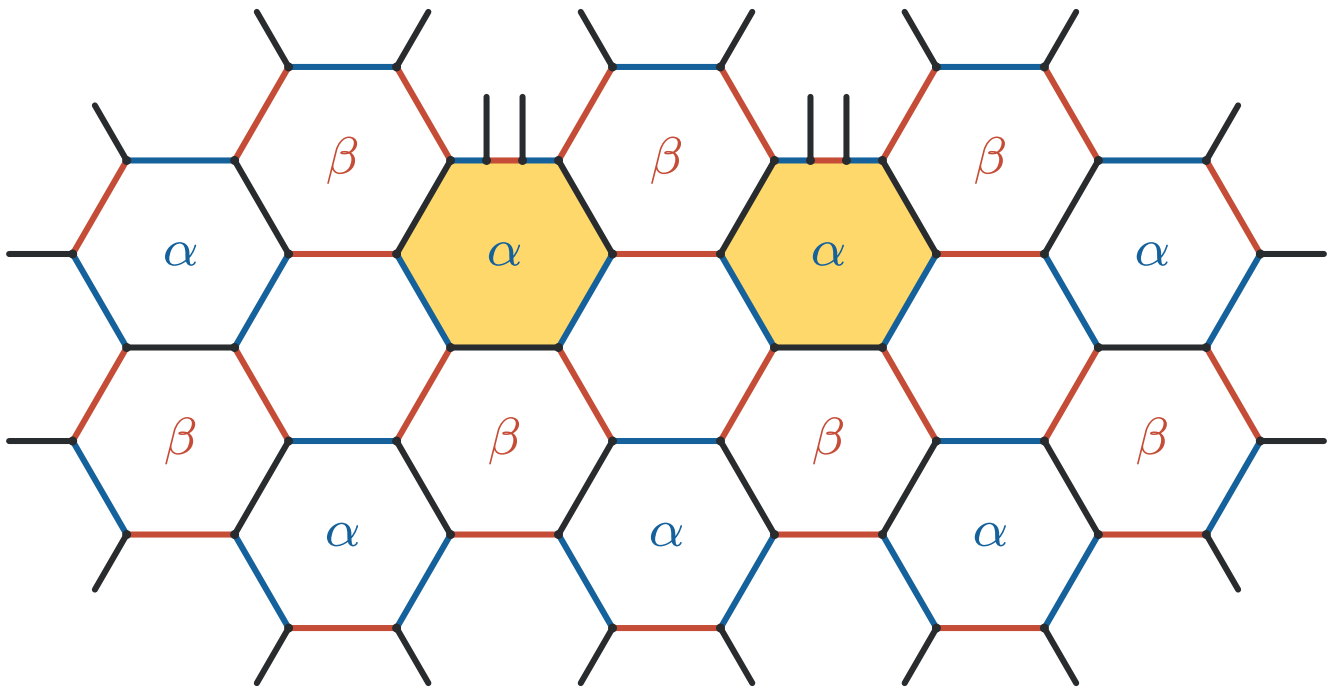}}
\caption{Three all-top flowers. The two octagons are yellow. The long arcs have colors $\alpha=0$ and $\beta=1$, alternating across the red graph. A boundary leg and an edge between selected faces both have color $\zeta$.}\label{fig:colored-three}
\end{figure}

Three all-top flowers give $\redfoam i=\pm4\,\id$. The index argument for one flower still allows each foam to be twice a generator. A coloring rules this out. The same coloring works for every chain, as in \autoref{fig:colored-three}.

For a web $U$ with reduction $R$ as in \autoref{sub:red graph}, $\redfoam:U\to R$ is the reduction foam and $i:R\to U$ is its reflection.

\begin{lemma}\label{lem:pigments}
Let the red graph be exact, paired and bipartite, with matching reduction $R$. Suppose each selected face has external degree zero or two. On every face of external degree two, the two gray ends cut off an arc containing no red contact. Call this arc short and its complement long.
If $\br{\overline U R}$ is monic of degree equal to the number of legs, $i$ and $\redfoam$ generate their integral degree-zero Hom groups.
\end{lemma}

\begin{proof}
Use the universal foam relations over $\Z[a,b,c]$, with the parameters in degrees $2,4,6$. Circle, digon and square removal give a free graded mixed Hom with the same shifts as in \autoref{lem:mixed-hom}, cf. \cite[Lemma~2.9]{MV07}. There is one degree-zero generator and none below it. The parameters have positive degree and cannot contribute in degree
zero, so setting $a=b=c=0$ is an isomorphism there. An integer dividing $i$ must divide its universal lift as well.

Choose the dot polynomial $P(X)=X(X-1)(X-\zeta)$ over $\mathcal O_3=\Z[\zeta]/(\zeta^2-\zeta+1)$. All root differences are units since $\zeta(1-\zeta)=1$. The three colors are the roots $0,1,\zeta$, and $X$ acts by a dot. We can thus project a strand onto any one of the three colors using $e_x=\prod_{y\ne x}(X-y)/(x-y)$. The two local evaluations in \autoref{fig:local-colors} are units.
The circle reads off the $X^2$ coefficient of $e_x$. For the zip followed by its reflection, the integral foam relation (RD) gives $\pm(x-y)$ on colors $x\ne y$ \cite[Lemma~2.3 and the calculation after (9)]{MV07}. The only denominators in these evaluations come from the root differences in the projectors, all units in $\mathcal O_3$.

\begin{figure}[!htb]\centering
\raisebox{-.5\height}{\includegraphics[width=.18\linewidth]{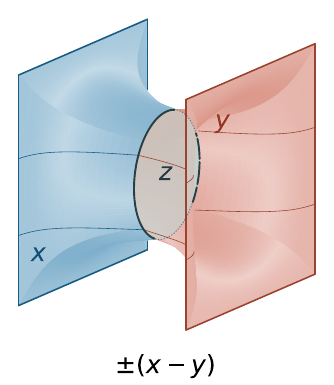}}\hspace{.022\linewidth}%
\raisebox{-.5\height}{\resizebox{.74\linewidth}{!}{\begin{tikzpicture}[line width=.8pt,line cap=round,line join=round,font=\small]
\definecolor{pigmentA}{HTML}{15619B}
\definecolor{pigmentB}{HTML}{C54C36}
\definecolor{pigmentC}{HTML}{282C2E}
\begin{scope}
\draw[pigmentA] (-.28,-.56)--(-.28,.56) node[above] {$x$};
\draw[pigmentB] (.28,-.56)--(.28,.56) node[above] {$y$};
\draw[->,thin] (.55,.09)--(1.46,.09) node[midway,above] {\scriptsize zip};
\draw[->,thin] (1.46,-.12)--(.55,-.12) node[midway,below] {\scriptsize unzip};
\begin{scope}[xshift=2.02cm]
\draw[pigmentA] (-.43,-.56)..controls(-.43,-.38) and (-.22,-.24)..(0,-.18);
\draw[pigmentB] (.43,-.56)..controls(.43,-.38) and (.22,-.24)..(0,-.18);
\draw[pigmentA] (-.43,.56) node[above] {$x$} ..controls(-.43,.38) and (-.22,.24)..(0,.18);
\draw[pigmentB] (.43,.56) node[above] {$y$} ..controls(.43,.38) and (.22,.24)..(0,.18);
\draw[pigmentC] (0,-.18)--(0,.18) node[midway,right] {\scriptsize $z$};
\fill[pigmentC] (0,.18) circle[radius=.75pt] (0,-.18) circle[radius=.75pt];
\end{scope}
\node at (1,-.95) {\scriptsize round trip $\ \pm(x-y)$};
\end{scope}
\begin{scope}[xshift=4.65cm]
\draw[pigmentC] (-1.1,0)--(-.62,0) node[midway,below] {\scriptsize $z$};
\draw[pigmentC] (.62,0)--(1.1,0) node[midway,below] {\scriptsize $z$};
\draw[pigmentA] (-.62,0) .. controls (-.32,.52) and (.32,.52) .. (.62,0)
  node[pos=.5,above] {\scriptsize $x$};
\draw[pigmentB] (-.62,0) .. controls (-.32,-.52) and (.32,-.52) .. (.62,0)
  node[pos=.5,below] {\scriptsize $y$};
\fill[pigmentC] (-.62,0) circle[radius=.75pt] (.62,0) circle[radius=.75pt];
\node at (0,-.95) {\scriptsize the gray pair};
\end{scope}
\begin{scope}[xshift=7.45cm]
\draw[pigmentA] (0,0) circle [radius=.37];
\node[pigmentA] at (0,.60) {\scriptsize $x$};
\node at (0,-.95) {\scriptsize cap--cup pairing $\ \pm 1/P'(x)$};
\end{scope}
\end{tikzpicture}}}
\caption{A zip followed by its reflection gives $\pm(x-y)$ for distinct colors. The gray legs of a digon agree, and closing a circle of color $x$ gives $\pm1/P'(x)$.}\label{fig:local-colors}
\end{figure}

Use the bipartition to color the long arcs and circles $0$ or $1$. Give each short arc the other color and each gray strand the color $\zeta$. At a red contact the two smoothing strands now have distinct colors. Dot migration forces $\zeta$ on the restored edge. This determines the colors throughout the reduction, see \cite[Definition~3.13]{Rob15}. Unzipping a red edge preserves the branch colors, unzipping a digon leaves a gray strand and a circle, and the last steps cap the circles.

Let $E_U,E_R$ be the products of the edge projections. Dot migration lets us insert the induced projector at every
intermediate web. In $E_R\redfoam E_U i E_R$ we can therefore pair each step
with its reflection, starting at $U$. Each pair contributes a unit, so the result is $uE_R$ for a unit $u\in\mathcal O_3$. Closing the colored matching gives a unit again. Any integer dividing $i$ divides this evaluation. Since $\mathcal O_3$ is free on $1,\zeta$ over $\Z$, that integer is $\pm1$. Reflect to get the assertion for $\redfoam$.
\end{proof}

For $W_n$ the red graph is a union of even cycles glued along edges. At an ordinary ring face the short arc is the middle of its three exposed sides. At a marked join it is the middle third of the subdivided side. Its unmarked neighbor gives a circle. Thus \autoref{lem:chain-closure} and \autoref{lem:pigments} apply to every marking. In particular the full matrix for \autoref{fig:colored-three} is $\pm4$.

\subsection{The endomorphism ring}

Choose the sign of $\redfoam$ so that $\redfoam i=\lambda\,\id_{R_n}$, where $\lambda$ is the positive orientation count. The other composite, $z=i\redfoam$, is an endomorphism of $W_n$.

\begin{lemma}\label{thm:chain-order}
We have $\End^0(W_n)\mathrel{\cong}\Z[z]/(z^2-\lambda z)$. Over a field, $W_n$ is indecomposable if the characteristic divides $\lambda$. Otherwise it has two nonisomorphic indecomposable summands, $R_n$ and its complement.
\end{lemma}

\begin{proof}
The picture explains the relation $z^2=\lambda z$.
\[\includegraphics[width=.53\linewidth]{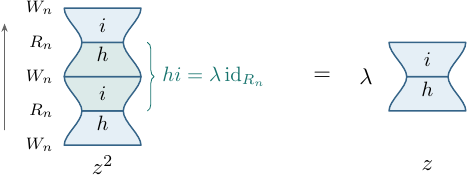}\]
In more detail, the double calculation in \autoref{app:double} gives $\End^{<0}(W_n)=0$ and $\operatorname{rank}\End^0(W_n)=2$. Thus degree-zero endomorphisms lift uniquely to the universal category, as in \autoref{lem:pigments}. The boundary colors on $E_{W_n}$ force the matching projection $E_{R_n}$ in a composite through $R_n$. These are the edge-color projectors from the preceding proof. Hence
\[
 E_{R_n}\redfoam E_{W_n} z E_{W_n} i E_{R_n}=(E_{R_n}\redfoam E_{W_n} i E_{R_n})^2=u^2 E_{R_n}.
\]
Closing the matching again gives a unit, so $z$ is primitive.

Over $\mathbb Q$ the projector $z/\lambda$ splits off $R_n$. Its complement is nonzero since $W_n$ and $R_n$ have degree-zero endomorphism ranks two and one. Thus $1,z$ span the rational algebra $\mathbb Q^2$, where they are $(1,1)$ and $(\lambda,0)$. Each integral endomorphism satisfies the monic characteristic polynomial of its regular action, so both its coordinates are integers.

Let $g\Z$ be the subgroup of differences of the two coordinates of integral endomorphisms. Subtracting diagonal elements gives $(g,0)$ in the ring. Hence $g\mid\lambda$, and the primitivity of $(\lambda,0)$ forces $g=\lambda$. Thus $1,z$ generate the ring, with $z^2=\lambda z$. Over a field this ring is local when $\lambda=0$ and a product of two fields otherwise. In the latter case the two unshifted projectors are $z/\lambda$ and $1-z/\lambda$.
\end{proof}

\subsection{How short can a chain be?}

A chain in the following two results has only ordinary joins. The extra rail hexagon in \autoref{sub:binary} will give a different way to shorten it.

\begin{lemma}\label{thm:prime}
Every $n_0\ge2$ occurs as the full pairing $(\pm n_0)$ of a marked chain. For large $n_0$, $O(\log n_0\log\log n_0)$ flowers suffice, and $O(\log p)$ suffice for a density-one set of primes $p$. The bounds also hold with all legs positive and the reduction a product of consecutive tripods.
\end{lemma}

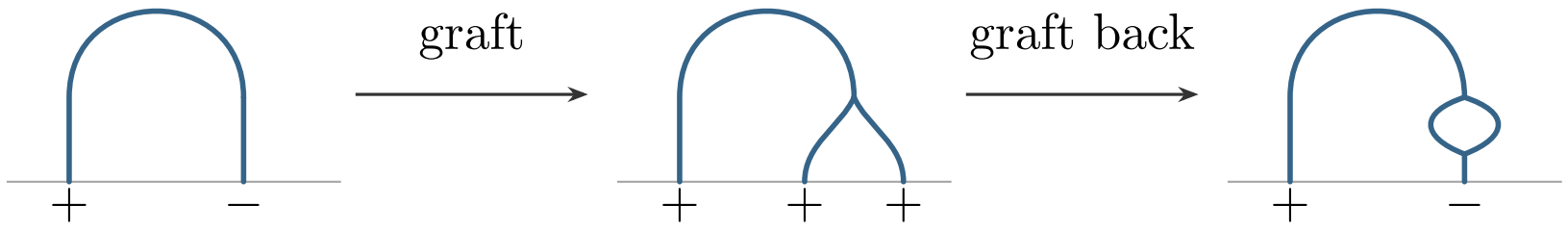
\begin{figure}[!htb]\centering
\begin{tikzpicture}[x=1cm,y=1cm,baseline=(current bounding box.center),
    web/.style={draw=flowerblue,line width=1.05pt,line cap=round,line join=round},
    boundary/.style={draw=black!35,line width=.4pt},
    move/.style={draw=black!80,line width=.6pt,-{Stealth[length=4pt]}},
    sign/.style={below=1pt,inner sep=0pt,font=\small}]
  \foreach \offset/\stage in {0/0,4.2/1,8.4/2}{
    \begin{scope}[xshift=\offset cm]
      \draw[boundary] (-1.15,0)--(1.15,0);
      \draw[web] (-.72,0)--(-.72,.58)
        .. controls (-.72,1.37) and (.48,1.37) .. (.48,.58);
      \node[sign] at (-.72,0) {$+$};
      \ifcase\stage
        \draw[web] (.48,.58)--(.48,0);
        \node[sign] at (.48,0) {$-$};
      \or
        \draw[web] (.48,.58) .. controls (.39,.38) and (.14,.26) .. (.14,0)
                   (.48,.58) .. controls (.57,.38) and (.82,.26) .. (.82,0);
        \node[sign] at (.14,0) {$+$};
        \node[sign] at (.82,0) {$+$};
      \or
        \draw[web] (.48,.58) .. controls (.17,.48) and (.17,.31) .. (.48,.19)
                              .. controls (.79,.31) and (.79,.48) .. cycle;
        \draw[web] (.48,.19)--(.48,0);
        \node[sign] at (.48,0) {$-$};
      \fi
    \end{scope}
  }
  \draw[move] (1.25,.60)--(2.85,.60) node[midway,above=3pt,font=\small] {graft};
  \draw[move] (5.45,.60)--(7.05,.60) node[midway,above=3pt,font=\small] {graft back};
\end{tikzpicture}
\caption{A fork at the negative end turns one matching arc into an all-positive tripod. Grafting the reflected fork onto the two new ends gives a digon. Removing it recovers the arc in shifts $-1$ and $1$.}\label{fig:fork-arc}
\end{figure}

\begin{proof}
First take $n_0-1$ all-top flowers. The count is $n_0$, and \autoref{lem:pigments} gives the full pairing.

For the size bound, choose a reduced fraction with numerator $n_0$ and write $n_0/s=[a_1;\ldots,a_k]$ for its continued fraction. Let $S$ exchange the two coordinates. Write $e_1,e_2$ for the standard basis columns. Then $n_0$ is the top-left entry of $\prod_j \mathsf{U}^{a_j}S$. Since $S\mathsf{U}S=\mathsf{D}$, this is an alternating word in powers of $\mathsf{U},\mathsf{D}$, evaluated against $e_1$ if $k$ is even and $e_2$ if $k$ is odd. We may suppose the end digits are at least two: replace $n_0/s$ by $n_0/(n_0-s)$ if the first digit is one, and absorb a final one into the preceding digit. When $k\ge2$, take $e_1^{\mathsf T}\mathsf{U}^2=(1,2)$ as the initial row and $\mathsf{D}^2e_1=(1,2)^{\mathsf T}$ or $\mathsf{U}^2e_2=(2,1)^{\mathsf T}$ as the final column in \eqref{eq:transfer}. This uses $\sum_j a_j-1$ flowers. If $k=1$, the all-top chain already has that length.

Aistleitner, Borda and Hauke find reduced fractions of denominator $n_0$ with digit sum $O(\log n_0\log\log n_0)$ \cite[corollary to Theorem~1]{ABH24}. Take reciprocals. For a density-one set of primes the partial quotients may be bounded uniformly \cite[Appendix~A, Corollary~A.3]{Wil17}. Fibonacci growth of the continuant then gives digit sum $O(\log p)$. The two end adjustments preserve these bounds.

Let $n$ be the number of flowers in the chosen chain.
For an all-positive boundary, graft a fork to each negative end of $W_n$ and $R_n$ as in \autoref{fig:fork-arc}. Each arc of $R_n$ becomes a tripod, giving $3n+3$ consecutive tripods on $9n+9$ legs. Each fork adds a leg and a digon to the mixed and reduced self-closures. Their normalized brackets gain a factor $v[2]=1+v^2$, so the degree-zero ranks stay one. The extended foams have the same scalar. Graft the reflected forks back. Integral digon removal gives two shifted copies of each old negative strand. Between corresponding summands the extended foam restricts to the original generator, so it is primitive.
\end{proof}

\begin{example}
The continued fraction $[2;1^{42},2]$, with $42$ consecutive ones, gives the Fibonacci number $F_{47}=2\,971\,215\,073$ on $45$ flowers.
\end{example}

Write $v_p(n_0)$ for the exponent of $p$ in a nonzero integer $n_0$.

\begin{lemma}\label{cor:log-prime}
For $n_0\ge2$, an ordinary chain of $O(\log n_0)$ flowers has full pairing $(\pm\lambda)$ with $v_p(\lambda)=v_p(n_0)$ at every $p\mid n_0$. This also holds with all legs positive.
\end{lemma}

\begin{proof}
Put $L=n_0\prod_{p\mid n_0}p\le n_0^2$. Every element of $\SL_2(\Z/L\Z)$ is represented by a positive word in $\mathsf{U},\mathsf{D}$ (with no inverse letters) of length $O(\log n_0)$. For prime modulus this positive-word argument appears
in \cite{BT26}. Indeed, Selberg expansion for $\mathsf{U}^{\pm1},\mathsf{D}^{\pm1}$ gives growth for the positive and negative balls separately, since $|gA\setminus A|=|g^{-1}A\setminus A|$ by \cite[Corollary~2.13]{Lub12}. The positive ball from the identity and the negative ball from the target each exceed half the group in $O(\log n_0)$ steps, so they meet.

Take top and bottom end marks, giving $\lambda=(\mathsf{U}^2M\mathsf{D}^2)_{11}$ in \eqref{eq:transfer}. Here $M$ is the product of the matrices for the interior rungs. Choose $M$ to represent $\mathsf{U}^{-2}\mat{n_0}{-1}{1}{0}\mathsf{D}^{-2}$ modulo $L$. Then $\lambda\equiv n_0\pmod{p^{v_p(n_0)+1}}$ for each $p\mid n_0$. Apply \autoref{lem:pigments} and graft forks as above.
\end{proof}

\begin{lemma}\label{prop:size}
The largest scalar of an $n$-flower chain is the Fibonacci number $F_{n+2}$ (with $F_1=F_2=1$). In a connected non-elliptic planar web with $b$ legs, each odd prime divisor of an exact red graph scalar is $\leq 2^{b-2}$.
\end{lemma}

\begin{proof}
Sort the initial row as $1,2$. Each interior matrix adds one entry to the other. After $j$ steps the sorted coordinates are at most $F_{j+2},F_{j+3}$. Keeping the larger entry each time attains both. The best end mark gives $F_{j+2}+2F_{j+3}=F_{j+5}$, with $j=n-3$. The cycle and theta graph settle $n=1,2$.

For a connected red component $G$, put $\kappa(G)=\sum_f(k_f-3)$, summed over its selected $2k_f$-gons. Summing outdegrees gives $|E(G)|=|V(G)|+\kappa(G)$. Orient the $1+\kappa(G)$ edges outside a spanning tree. Removing leaves then forces every tree edge, so the scalar of $G$ is at most $2^{1+\kappa(G)}$.

All bounded faces have at least six sides. If $d_\infty$ is the length of the outer face walk, Euler's formula and trivalence give
\[
 \kappa(G)\le \sum_{f\text{ bounded}}(k_f-3)=2b-3-d_\infty/2\le b-3,
\]
since each leg occurs twice on the outer walk. The full scalar is the product of the component counts. A prime divisor divides one of them.
\end{proof}

In particular a prime $p$ occurs to valuation one already on a chain of logarithmic boundary size (take $n_0=p$ in \autoref{cor:log-prime}). The order in $\log p$ is optimal.

\subsection{A hexagon on one rail}\label{sub:binary}

\begin{figure}[!htb]\centering
\begin{tikzpicture}[x=.83cm,y=.83cm,line cap=round,line join=round,
  rail/.style={draw=flowerred,line width=.8pt},
  direction/.style={draw=flowerred,line width=.8pt,-{Stealth[length=3.4pt,width=3.2pt]}}]
\foreach \shift/\state/\outer/\direct/\captiontext in
    {0/-1/1/-1/{},4.2/-1/-1/1/{},8.4/1/1/1/{}}{
  \begin{scope}[xshift=\shift cm]
    \coordinate (X) at (-.78,0); \coordinate (Y) at (.78,0);
    \coordinate (l) at (-1.43,0); \coordinate (r) at (1.43,0);
    \draw[fill=flowerpale,rail] (X) -- (-.99,.5) -- (-.52,.99) --
      (.52,.99) -- (.99,.5) -- (Y) -- cycle;
    \draw[rail] (l)--(X) (Y)--(r);
    \foreach \cx in {-1.10,1.10}
      \draw[direction] ({\cx-.13*\state},0)--({\cx+.13*\state},0);
    \draw[direction] ({-.15*\direct},0)--({.15*\direct},0);
    \draw[direction] ({-.15*\outer},.99)--({.15*\outer},.99);
    \fill[flowerred] (X) circle (.060);
    \draw[flowerred,fill=white,line width=.7pt] (Y) circle (.056);
    \ifdim\shift pt=0pt\relax
       \node[below,font=\scriptsize] at (X) {$X$};
       \node[below,font=\scriptsize] at (Y) {$Y$};
    \fi
    \foreach \x/\y in {-.99/.5,-.52/.99,.52/.99,.99/.5}
      \draw[flowerred,fill=white,line width=.55pt] (\x,\y) circle (.041);
  \end{scope}}
\end{tikzpicture}
\caption{Read the top rail from left to right. A leftward rail has two
extensions across the hexagon, a rightward rail has one. The filled vertex
$X$ needs two outgoing arrows, the open vertex $Y$ one.}\label{fig:rail-choices}
\end{figure}
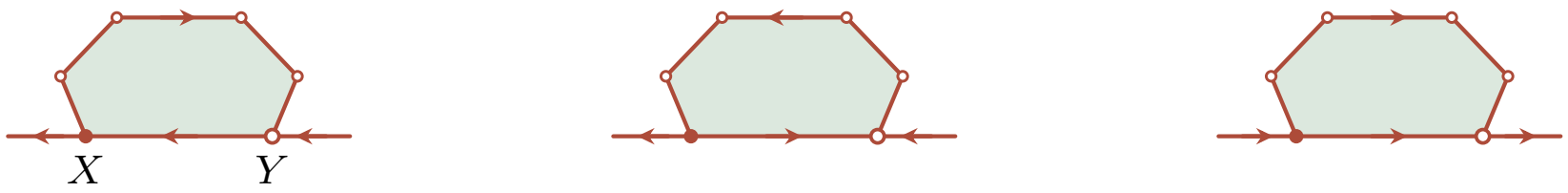

Recall that the two entries of a transfer row count partial orientations with the top rail pointing left and right, respectively. A bottom-marked interior rung sends $(s,1)$ to $(s+1,1)$. The extra hexagon in \autoref{fig:rail-choices}
lets the same chain double a number.

Insert red vertices $X,Y$, in that order, on a top rail between rungs.
Keep the edge $XY$ and add a second path from $X$ to $Y$ around the
outside of the rail. Its five edges complete the hexagon. Prescribe outdegree two at $X$
and one at $Y$ and at the four new bivalent vertices. Each route between
$X$ and $Y$ is coherently oriented. The rail therefore leaves the hexagon
in the direction in which it entered. The three choices in the picture
give the transfer matrix $\mathsf{A}=\operatorname{diag}(2,1)$ in the state order of \eqref{eq:transfer}.
Thus the two moves on a row are
\[
 (s,1)\mathsf{A}=(2s,1),\qquad (s,1)\mathsf{D}=(s+1,1).
\]
We write $A,D$ for the corresponding moves. For successive $A$'s, use the remaining exterior edge towards the next
base vertex.

\begin{figure}[!htb]\centering
\includegraphics[width=.84\linewidth]{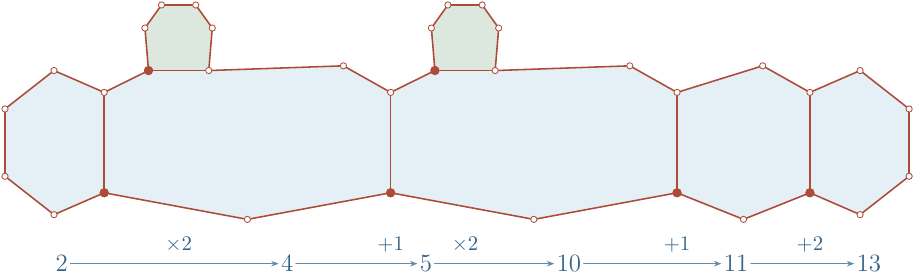}\\[2pt]
\resizebox{.84\linewidth}{!}{\input{figures/binary13-web}}
\caption{The red graph for $13$ and its $56$-leg web $W_{13}^{\mathrm b}$. In the upper
picture the two hexagons above the rail double the first entry. Filled vertices
have outdegree two, all others have outdegree one. Below, each pair
of neighboring legs comes from a single corner.}\label{fig:binary}
\end{figure}

\begin{example}\label{ex:binary-thirteen}
To make $13$, write $13-2=1011_2$. The initial $10$ gives the row $(2,1)$.
Each remaining bit is a $1$, so double and add one twice. The first entry
runs through
\[
 2\xrightarrow{A}4\xrightarrow{D}5\xrightarrow{A}10\xrightarrow{D}11.
\]
The right cap evaluates $(11,1)(1,2)^{\mathsf T}=13$. The two $A$'s
and two $D$'s are visible in \autoref{fig:binary}.
\end{example}

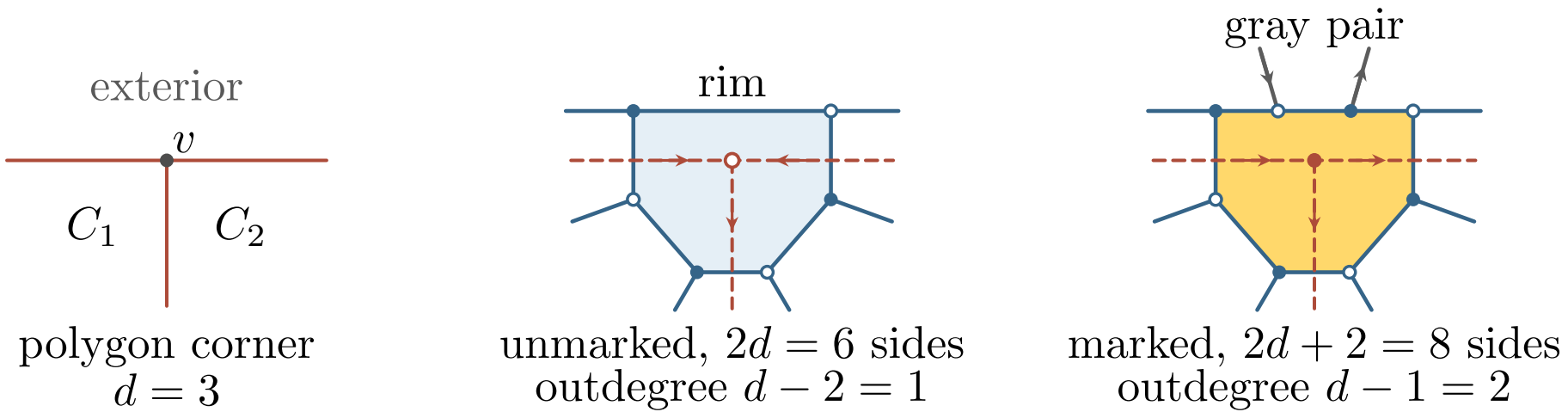
\begin{figure}[!htb]\centering
\begin{tikzpicture}[x=1cm,y=1cm,baseline=(current bounding box.center),
 line cap=round,line join=round,font=\small,
 web/.style={draw=flowerblue,line width=.86pt},
 red/.style={draw=flowerred,line width=.75pt},
 contact/.style={red,dash pattern=on 2.6pt off 1.7pt},
 direction/.style={draw=flowerred,line width=.60pt,-{Stealth[length=3pt,width=2.7pt]}},
 gray/.style={draw=black!64,line width=.86pt},
 src/.style={circle,draw=flowerblue,fill=flowerblue,line width=.4pt,
             minimum size=2.6pt,inner sep=0pt},
 snk/.style={circle,draw=flowerblue,fill=white,line width=.65pt,
             minimum size=2.6pt,inner sep=0pt},
 lab/.style={inner sep=1.0pt}]

 \begin{scope}
   \node[lab,text=black!65] at (0,.80) {exterior};
   \draw[red] (-1.23,.22)--(1.23,.22) (0,.22)--(0,-.90);
   \fill[black!70] (0,.22) circle[radius=1.5pt];
   \node[lab,above right] at (0,.24) {$v$};
   \node[lab] at (-.57,-.29) {$C_1$};
   \node[lab] at (.57,-.29) {$C_2$};
   \node[lab] at (0,-1.21) {polygon corner};
   \node[lab] at (0,-1.54) {$d=3$};
 \end{scope}

 \foreach \shift/\marked in {4.35/0,8.83/1}{
   \begin{scope}[xshift=\shift cm]
     \coordinate (a) at (-.76,.60); \coordinate (b) at (.76,.60);
     \coordinate (c) at (.76,-.08); \coordinate (d) at (.27,-.64);
     \coordinate (e) at (-.27,-.64); \coordinate (f) at (-.76,-.08);
     \ifnum\marked=1\relax
       \fill[octagonyellow] (a)--(b)--(c)--(d)--(e)--(f)--cycle;
     \else
       \fill[flowerice] (a)--(b)--(c)--(d)--(e)--(f)--cycle;
     \fi
     \draw[web] (a)--(b)--(c)--(d)--(e)--(f)--cycle
         (a)--(-1.28,.60) (b)--(1.28,.60)
         (c)--(1.23,-.25) (f)--(-1.23,-.25)
         (e)--(-.44,-.93) (d)--(.44,-.93);

     \draw[contact] (-1.24,.22)--(1.24,.22) (0,.22)--(0,-.92);
     \draw[direction] (-.56,.22)--(-.33,.22);
     \draw[direction] (0,-.08)--(0,-.32);
     \ifnum\marked=1\relax
       \draw[direction] (.32,.22)--(.55,.22);
       \fill[flowerred] (0,.22) circle[radius=1.6pt];
       \draw[gray] (-.28,.60)--(-.42,1.08) (.28,.60)--(.42,1.08);
       \draw[gray,-{Stealth[length=3.1pt,width=3pt]}] (-.409,1.042)--(-.336,.792);
       \draw[gray,-{Stealth[length=3.1pt,width=3pt]}] (.304,.682)--(.380,.945);
       \node[snk] at (-.28,.60) {}; \node[src] at (.28,.60) {};
       \node[lab] at (0,1.24) {gray pair};
       \node[lab] at (0,-1.21) {marked, $2d+2=8$ sides};
       \node[lab] at (0,-1.54) {outdegree $d-1=2$};
     \else
       \draw[direction] (.56,.22)--(.33,.22);
       \draw[flowerred,fill=white,line width=.70pt] (0,.22) circle[radius=1.5pt];
       \node[lab] at (0,.83) {rim};
       \node[lab] at (0,-1.21) {unmarked, $2d=6$ sides};
       \node[lab] at (0,-1.54) {outdegree $d-2=1$};
     \fi
     \foreach \v in {a,c,e}{\node[src] at (\v) {};}
     \foreach \v in {b,d,f}{\node[snk] at (\v) {};}
   \end{scope}
 }
\end{tikzpicture}
\caption{A corner between cells $C_1,C_2$ gives a hexagon. Marking
the corner adds two legs and makes it an octagon.}\label{fig:red-corner}
\end{figure}

We now start with the red graph and build the web around it. The graph
dissects a polygon. Inserting a hexagon lengthens its neighbor by two
sides, so every cell has even perimeter at least six. At a vertex of
degree $d$, mark the corner if its prescribed outdegree is $d-1$.
An unmarked corner has prescribed outdegree $d-2$. Cf. \autoref{fig:red-corner}.

Draw a cycle inside each cell and a rim cycle outside the polygon, with
one vertex opposite each side. Across each side join the two facing
vertices. This gives a closed trivalent web $Q$. Around a degree-$d$
corner its face alternates $d$ joining edges with $d$ cycle edges.
Its $2d$ sides require $d-2$ outgoing red arrows by \autoref{def:red-fitting}.
At a marked corner subdivide the rim edge twice and give each new vertex
a leg. This makes $2d+2$ sides and raises the requirement to $d-1$.

Select the faces around the corners. The faces at $u$ and $v$ share
the joining edge across $uv$ exactly when $uv$ is a side of the
dissection. This recovers the red graph. Each bivalent corner is marked, and the other bounded faces
are the polygon cells. Hence the web is connected, bipartite and
non-elliptic. Each marked corner reduces to one arc. For $13$, all $22$
bivalent corners and six of the twelve trivalent corners are marked.
These are the $28$ arcs on the $56$ legs of \autoref{fig:binary}.

\begin{lemma}\label{lem:polygon-closure}
For such a dissection with $V$ vertices, $F$ cells and an
orientation with the prescribed outdegrees, the web has $2(V-F+1)$ legs. The absolute entry of its
full integral degree-zero pairing with the matching is the number of
fitting orientations.
\end{lemma}

\begin{proof}
Write $s$ for the number of marked vertices and $E$ for the number of
edges. Summing outdegrees gives $E=2E-2V+s$. Euler's formula then gives
$s=V-F+1$.

The mixed closure has $s$ boundary digons. Removing them leaves $Q$.
The adjacency graph of the polygon cells is a tree. A leaf of perimeter
$\ell$ cuts off a cycle and $\ell-1$ vertices of the outer rim along
three edges, as in \autoref{fig:prism}. Their three signs agree by
conservation. Closing this piece with a tripod gives the prism $P_\ell$,
and replacing it by the tripod removes the leaf. Thus
\[
 \br{Q}=[2][3]\prod_f\frac{\br{P_{\ell_f}}}{[2][3]},
 \qquad \sum_f\ell_f=V+2(F-1).
\]
The prism recurrence in \autoref{sec:flower} makes $\br{P_\ell}$ monic
of degree $\ell$ for even $\ell\ge6$. Hence $\br{Q}$ is monic of degree
$3+\sum_f(\ell_f-3)=s$. Restoring the digons gives a monic mixed bracket
of degree $2s$. The dissection is bipartite, and each gray pair cuts off
a short outer arc. By \autoref{lem:pigments} the two reduction foams are
integral generators. Their composite is given by \eqref{eq:robert}.
\end{proof}

Conversely, the spanning-tree bound in the proof of \autoref{prop:size}
gives $n\le 2^{b-2}$ for a connected exact red graph. Grafting
the forks of \autoref{thm:prime} gives the all-positive version. The
endomorphism ring follows in \autoref{cor:binary-order}.

\begin{proof}[Proof of \autoref{thm:integer-pairings}]
For $n=2,3$ take the one- and two-flower webs, respectively. For $n\ge4$ mark all the
rungs on the bottom, including both ends. Start with $(2,1)$ and read
$n-2$ in binary. Its first two bits are $10$ or $11$. For $10$ keep the
initial row, and for $11$ apply $D$. For each further bit apply $A$ if
it is zero and $AD$ if it is one. After reading a prefix of value $s$
the row is $(s,1)$. The right cap pairs $(s,1)$ with $(1,2)^{\mathsf T}$. This adds two, giving the desired pairing
by \autoref{lem:polygon-closure}.

Reflect the strongly connected fitting orientation of the all-top chain from \autoref{prop:scalars}. Each
inserted hexagon retains a route in the old rail direction. The other
route either runs parallel to it or completes a directed cycle, so all
new vertices belong to the same strongly connected component. Every
proper nonempty vertex subset therefore has an outgoing edge. As in
\autoref{prop:scalars}, this proves minimality.

If $n-2$ has $j$ bits, the construction uses $j-2$ letters $A$ and
at most $j-1$ letters $D$. The initial three flowers have $24$ legs,
and $A,D$ add ten and six legs, respectively. Thus $b\le16j-2$,
and the number of faces is also $O(j)$. Write $W_n^{\mathrm b},R_n^{\mathrm b}$
for this web and its matching, including the one- and two-flower webs for
$n=2,3$. The subscript counts fitting orientations in $W_n^{\mathrm b},R_n^{\mathrm b}$
and flowers in $W_n,R_n$. This proves \autoref{thm:integer-pairings}.
\end{proof}

\begin{lemma}\label{cor:binary-order}
For the binary web $W_n^{\mathrm b}$, put $z=i\redfoam$ as for an ordinary chain. Then
\[
 \End^{<0}(W_n^{\mathrm b})=0,\qquad \End^0(W_n^{\mathrm b})\cong\Z[z]/(z^2-nz).
\]
Over a field, $W_n^{\mathrm b}$ is indecomposable if the characteristic divides
$n$. Otherwise it has two indecomposable summands, the matching $R_n^{\mathrm b}$
and its complement.
\end{lemma}

\begin{proof}
The bracket of the double has degree equal to the number of legs and
leading coefficient two (see \autoref{app:four-rails}). Thus
\autoref{lem:mixed-hom} gives degree-zero rank two and vanishing in
negative degree. Normalize $\redfoam i=n\,\id_{R_n^{\mathrm b}}$. The pigment calculation
of \autoref{lem:pigments} and the order argument of
\autoref{thm:chain-order} now apply to $z=i\redfoam$.
\end{proof}

\section{From flowers to Schubert torsion}\label{sec:flags}

We now prepare the proof of \autoref{thm:flags}. The main work is actually
done at this stage. The rest is to pass from webs to KLR algebras via
the well-understood machinery of categorical Howe duality, as e.g. in \cite{MPT14},
and then to the Hecke side via parity sheaves, as e.g. in \cite{Wil14,JW17}. The machinery is technical to write down, but the story is essentially a generalization of \autoref{S:braden}.

\subsection{One flower gives Braden's hexagon}\label{S:braden}

The orientation of a web gives a sequence of signs at the boundary. We call the web together with this boundary sequence signed.

\begin{figure}[!htb]\centering
\(\vcenter{\hbox{\includegraphics[page=1]{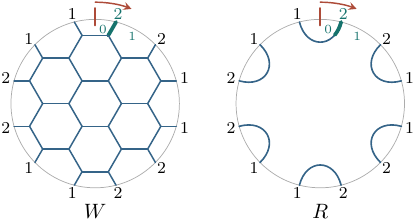}}}\quad
  \vcenter{\hbox{\begin{tikzpicture}[x=.80cm,y=.56cm,>=stealth,line cap=round]
\node[draw=flowerblue,fill=flowerice,rounded corners=2pt,inner sep=4pt] (centre) at (5.85,0) {$\dim V_6=8$};
\foreach \i/\d in {0/1,1/2,2/4,3/6,4/7}{
  \node[inner sep=1pt] (l\i) at (\i,1) {$\d$};
  \node[inner sep=1pt] (r\i) at (\i,-1) {$\d$};
}
\foreach \a/\b in {0/1,1/2,2/3,3/4}
  {\draw[->,flowerblue] (l\a)--(l\b); \draw[->,flowerblue] (r\a)--(r\b);}
\draw[->,flowerblue] (l4)--(centre);
\draw[->,flowerblue] (r4)--(centre);
\node[anchor=east,font=\small] at (-.35,1) {Left flag};
\node[anchor=east,font=\small] at (-.35,-1) {Right flag};
\end{tikzpicture}}}\)
\caption{The cut of the flower $W$ and the matching $R$. Read the
boundary weights clockwise from the red mark. On the right the two
flags meet in dimension eight, with arrows denoting inclusions.}\label{fig:two-flags}
\end{figure}

Start at the red mark in \autoref{fig:two-flags}.
(This time we cut inside a pair of $R$. In
\autoref{fig:opening-shape} we cut between pairs and got $S_9$.)
Writing $1$ for a
positive leg and $2$ for a negative leg gives $221122112211$ around
the flower. The cut divides the boundary into two halves, one
for each flag, as described in \autoref{sub:two-flags}. The first six
weights sum to ten, so both flags lie in a
space of dimension $3\cdot6-10=8$. This puts the two permutations in $S_8$.

\begin{figure}[!htb]\centering
\includegraphics[page=2]{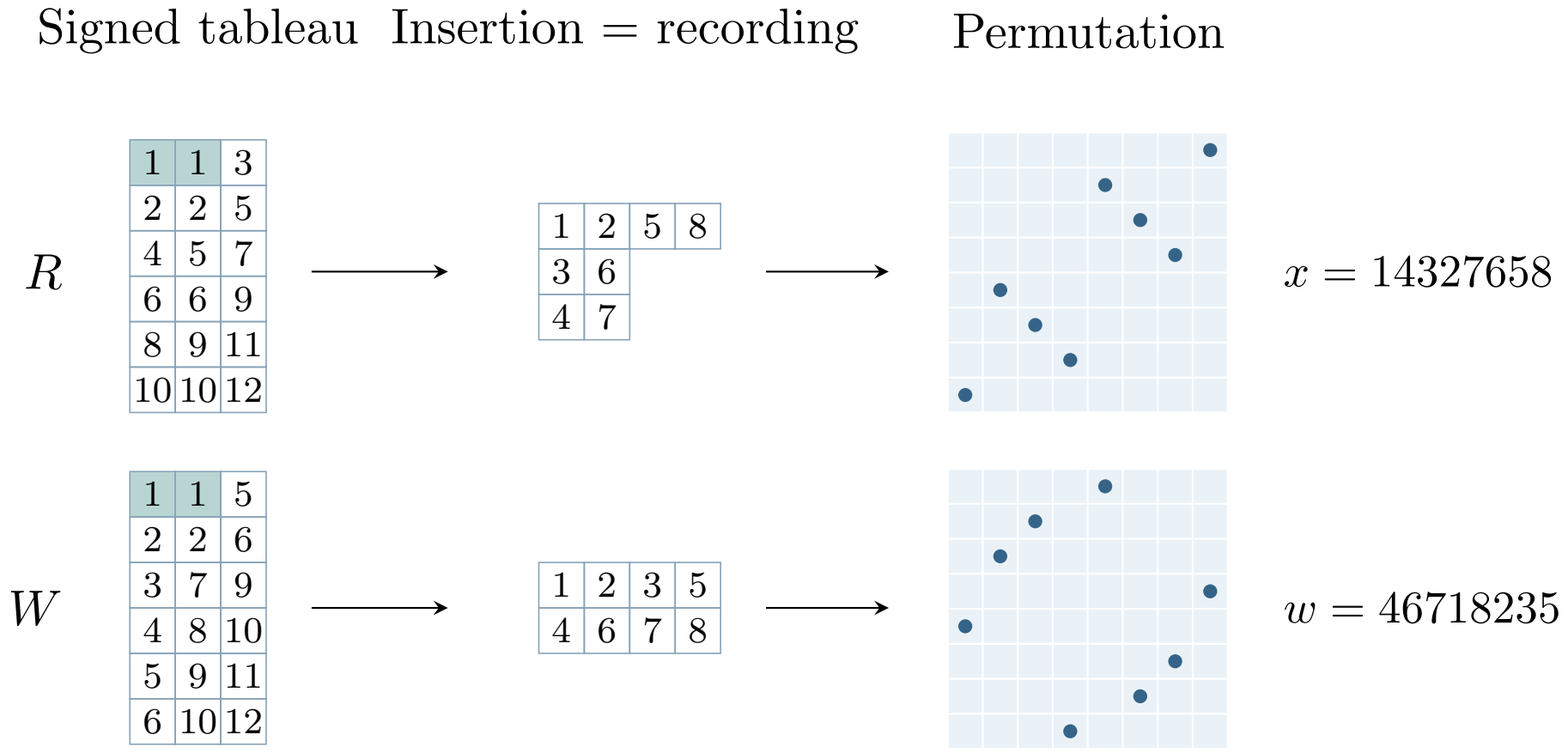}
\caption{From the matching $R$ and the flower $W$ to Braden's pair.
The middle arrays are the insertion and recording tableaux. They determine the dots by inverse RSK.
Read each dot's height from below, going left to right.}\label{fig:braden}
\end{figure}

\begin{example}\label{ex:flag-braden}
The depth of a face is the fewest web edges one must cross to reach it
from the marked sector inside the disk. Reading the
boundary sectors from the cut back to itself gives depths
$0123444443210$ for $W$ and $0121212121210$ for $R$. If the depth
changes by $\delta$ at leg $i$, put $i$ in column $2-\delta$ at a
positive leg and in the two columns other than $2+\delta$ at a negative
leg \cite[Theorem~1 and the paragraph following it]{Rus13},
\cite[Lemma~4.3]{MPT14}. The first leg is negative and raises the
depth by one, so $1$ goes in columns one and two of both signed
tableaux (a semistandard tableau in which $i$ occurs once if
leg $i$ is positive and twice if it is negative) in \autoref{fig:braden}.
The first difference comes at leg $3$. We have straightened
the boundary at the cut, as in the following picture. Each dot marks a crossing on a shortest
path to the sector just past $3$.
\[
\begin{tikzpicture}[x=.91cm,y=.91cm,line cap=round,line join=round,
    strand/.style={draw=flowerblue,line width=.85pt},
    route/.style={draw=lava,line width=.8pt,
      dash pattern=on 2.4pt off 1.7pt,-{Stealth[length=4.2pt,width=4pt]}},
    every node/.style={inner sep=1pt,font=\small}]
  \foreach \xoff/\name/\last in {0/R/1,9.55/W/3}{
    \begin{scope}[shift={(\xoff,0)}]
      \node at (-.82,.05) {$\name$};
      \draw[black!35,line width=.4pt] (-.4,.95)--(5.4,.95);
      \draw[lava,line width=1pt] (.5,.83)--(.5,1.19);
      \foreach \leg/\sgn in {1/-,2/-,3/+}
        \node[text=flowerblue,above=2pt] at (\leg,.95) {$\leg^{\sgn}$};
      \foreach \j/\depth in {0/0,1/1,2/2,3/\last}
        \node at (\j+.5,.64) {$\depth$};
      \ifnum\last=1
        \foreach \j in {0,2,4}
          \draw[strand] (\j,.95)--(\j,.04) arc(180:360:.5)--(\j+1,.95);
        \draw[route] (.5,.28)--(1.12,.28)
          .. controls (1.69,.28) and (1.26,-.78) .. (2.50,-.78)
          .. controls (3.36,-.78) and (3.50,-.24) .. (3.50,.28);
      \else
        \foreach \j in {0,2,4}
          \draw[strand] (\j,.95)--(\j,-.05)--(\j+1,-.05)--(\j+1,.95);
        \foreach \j in {1,3}
          \draw[strand] (\j,-.05)--(\j+.5,-.64)--(\j+1,-.05)
                        (\j+.5,-.64)--(\j+.5,-.99);
        \draw[strand] (0,-.05)--(-.42,-.54) (5,-.05)--(5.42,-.54);
        \draw[route] (.5,.28)--(3.50,.28);
        \foreach \j in {2,3} \fill[lava] (\j,.28) circle[radius=1.65pt];
      \fi
      \fill[lava] (1,.28) circle[radius=1.65pt];
      \begin{scope}[shift={(5.95,.77)},scale=.52]
        \foreach \i in {0,1}{
          \foreach \r in {1,2}{
            \draw[flowerblue!70,line width=.36pt] (\i,-\r) rectangle ++(1,1);
            \node[text=flowerblue] at (\i+.5,.5-\r) {$\r$};
          }
        }
        \filldraw[fill=lava!10,draw=lava,line width=.55pt]
          (3-\last,-\last) rectangle ++(1,1);
        \node at (3.5-\last,.5-\last) {$3$};
      \end{scope}
    \end{scope}
  }
\end{tikzpicture}
\]
In $R$ we can go around the arc joining $2$ and $3$. The depth
drops from $2$ to $1$ in $R$ and rises from $2$ to $3$ in $W$.
Since leg $3$ is positive, $3$ goes in the last column for $R$
and the first for $W$.
In characteristic zero the two tableaux label $R$ and
its complement in $W$ \cite[Theorem~4]{KK99}, \cite[Theorem~5.31]{MPT14}.
The rule in \autoref{lem:rectangle-two-rsk} gives the middle tableaux.
The two permutations are Braden's $x<w$ \cite[Appendix~A,
Theorem~A.14]{WB12}. In characteristic two the matching ceases to
split off. Here the full change of basis is
\[
                     {}^2\cw_w=\cw_w+\cw_x
\]
by \cite[\S5.6]{JW17}. The nil Hecke calculation gives the
one-by-one local form $(2)$ \cite[\S6.2.1]{HW18}.
\end{example}

This is essentially the whole story of this section.
From a signed web we get a signed tableau, from which we get
two ordinary standard tableaux, and hence a permutation.
The failure of a summand to split off on the foam side
transports over to the Hecke side, and we are done by the
argument in e.g. \cite[proof of Theorem~3.7]{Wil14}.
The remainder of this section explains the details.

\subsection{Two flags from a signed web}\label{sub:two-flags}

Suppose that the $2r$ legs come in adjacent pairs of opposite signs
around the disk. Number them clockwise from the cut.
Put $B=2r$ and write $[a]=\{1,\ldots,a\}$ for index sets in this subsection. The boundary weight is
$\nu=(\nu_1,\ldots,\nu_B)$, with $\nu_i=1$ on positive legs and
$\nu_i=2$ on negative legs. Its entries sum to $3r$.
The skew Howe highest weight is $\Lambda=(3^r,0^r)$, with $r$ threes followed by $r$ zeros.
Orient the type $A_{2r-1}$ quiver towards vertex $r$ and put
\[
 \beta_i=\sum_{j\le i}(\Lambda_j-\nu_j),\qquad
 D=\beta_r=3r-\sum_{j\le r}\nu_j .
\]
The dimension vector is $\beta=(\beta_1,\ldots,\beta_{2r-1})$.
Read inwards from both ends. On the left we add
$3-\nu_1,\ldots,3-\nu_r$ and on the right $\nu_B,\ldots,\nu_{r+1}$.
For the flower in \autoref{fig:two-flags} both lists are
$1,1,2,2,1,1$. These are the jumps in the dimensions of the two flags.

Put a space $V_i$ of dimension $\beta_i$ at vertex $i$. On the open
set $\mathcal U$ where every arrow is injective, the two arms give partial flags
in the $D$-dimensional space $V_r$. Conversely, choosing frames for
the proper subspaces of both flags recovers the quiver representation.
This frame bundle identifies the equivariant sheaf categories, cf.
\cite[\S4.1]{Wil14}.

The boundary tells us the dimensions. Where do we use
the web? It tells us the relative position of the two flags.
Fix the left flag. Group the values of a permutation into
consecutive blocks of sizes given by the jumps in the left flag,
and its positions into blocks given by the jumps in the right flag.
Permuting within these blocks gives the two-flag double coset.

For the tableau rule, allow any
rectangle $(d^r)$ and content $\nu$ of total size $dr$ on $[B]$. The rectangle has $r$ rows of length $d$, and $\nu_j$ counts the entries equal to $j$.
In the construction above take $\Lambda=(d^r,0^r)$ and
$D=dr-\sum_{j\le r}\nu_j$. For a rectangular semistandard crystal
label $T$ of this shape and content, let $w_T$ be the longest element
of its two-flag double coset in $S_D$.
Each column has $r$ entries, so for each entry greater than $r$
one number from $[r]$ is missing. Thus the two rows we are about to
write down have the same length.

\begin{lemma}\label{lem:rectangle-two-rsk}
For each column $C$ of $T$, from
right to left, form the increasing rows
\[
 [r]\setminus C,\qquad \{B+1-j\mid j\in C,\ j>r\}.
\]
Stack the nonempty rows in each array. Number its boxes from $1$ to $D$
in order of entry, breaking ties from top to bottom. The two arrays are the insertion and recording
tableaux of $w_T$. The RSK shape of $w_T$ has at most $d$ rows.
\end{lemma}

\begin{proof}
Kwon's recording tableau uses the entries $>r$. Its partner uses
the barred entries of $[r]$ missing from each column
\cite[(3.4), (5.5)--(5.7)]{Kwo18}. Rotate and transpose, remove the
bars on the left and reverse the alphabet on the right. This gives
the displayed rows. Reverse column insertion becomes row insertion
with weak bumping \cite[(3.1)--(3.3)]{Kwo18}. The multiplicity
$c_{ij}$ counts copies of the quiver interval supported on vertices
$i,\ldots,j-1$. Each copy contributes $i$, in decreasing order of
$j$ and then of $i$. Indeed, the right flag meets the
intervals in decreasing order of right endpoint.

The longest representative uses the available values of each block
largest first. Ordinary row insertion on those values induces weak
bumping on the block indices. Equal insertion letters therefore
standardize from top to bottom. The same holds on the recording
side since each position block is decreasing. There is at most one
row per column of $T$.
\end{proof}

For the matching $R$ in \autoref{fig:braden}, the rightmost signed
column is $(3,5,7,9,11,12)$. With $r=6$ and $B=12$, this gives the
first row $(1,2,4,6)$ in both arrays.

Here the insertion and recording tableaux agree.
In each array the two $3$'s use up $3$ and $4$. So the shaded
$4$'s become $5$ and $6$, from top to bottom.
\[
\begin{tikzpicture}[x=.522cm,y=.522cm,line join=round,
  every node/.style={inner sep=1pt,font=\small}]
  \foreach \off/\stage/\titletext/\rows in
    {0/0/{before numbering}/{{1,2,4,6},{3,4},{3,5}},
     7.7/1/{$P=Q$}/{{1,2,5,8},{3,6},{4,7}},
     15.3/2/{remove $8$}/{{1,2,5},{3,6},{4,7}},
     22.7/3/{remove $7$}/{{1,2,6},{3,7},{4}}}{
    \begin{scope}[shift={(\off,0)}]
      \node at (1.85,.8) {\titletext};
      \foreach \row [count=\r from 0] in \rows {
        \foreach \entry [count=\c from 0] in \row {
          \pgfmathtruncatemacro{\lit}{(\stage!=2)&&
            (((\c==2)&&(\r==0))||((\c==1)&&(\r==1)))}
          \ifnum\lit=1
            \draw[lava!80,fill=lava!9,line width=.43pt] (\c,-\r) rectangle ++(1,-1);
            \node at (\c+.5,-\r-.5) {$\entry$};
          \else
            \draw[flowerblue!67,line width=.38pt] (\c,-\r) rectangle ++(1,-1);
            \node[text=flowerblue] at (\c+.5,-\r-.5) {$\entry$};
          \fi
        }
      }
      \ifnum\stage>1
        \ifnum\stage=2
          \draw[flowerred,densely dashed] (3,0)--(4,0)--(4,-1)--(3,-1);
          \node[anchor=west] at (3.5,-2.45) {$x(8)=8$};
        \else
          \draw[flowerred,densely dashed] (1,-3)--(2,-3)--(2,-2);
          \node[anchor=west] at (2.5,-2.45) {$x(7)=5$};
        \fi
      \fi
    \end{scope}
  }
\end{tikzpicture}
\]
To read off $x$ backwards, remove the boxes in the order prescribed
by the recording tableau $Q$. Watch the insertion tableau
$P$ in the last two pictures. The $8$ comes straight out. The $7$
bumps out the $6$ in the row above, which in turn bumps out the
$5$. So $x$ ends in $5,8$.

\subsection{Why the labels survive}

Let $R(\beta)$ be the KLR algebra
for the dimension vector $\beta$. Write $R^\Lambda_A(\beta)$ for its
cyclotomic quotient at highest weight $\Lambda$ over a coefficient ring $A$. For the $3r$-slot action of \cite{MPT14}, pad both
$\nu$ and $\Lambda$ with $r$ trailing zeros. The resulting zero tail in
$\Lambda-\nu$ leaves the quiver in \autoref{sub:two-flags}.

Take the sum of the non-elliptic basis webs at $\nu$.
Its graded endomorphism algebra, with multiplication given by stacking
foams, is the web algebra. To compare a web summand with a parity
sheaf we look for a KLR projective which gives us both.
\[
\begin{tikzpicture}[>=stealth,
    every node/.style={align=center,font=\small,inner sep=2pt}]
  \node (web) at (0,0) {webs and foams\\with summands};
  \node (cyc) at (3.45,0) {cyclotomic KLR\\projectives};
  \node (klr) at (7.70,0) {KLR\\projectives};
  \node (par) at (12.45,0) {equivariant parity sheaves\\on quiver representations};
  \path (web) -- (cyc) node[midway,font=\normalsize] {$\simeq$};
  \draw[->] (klr) -- (cyc) node[midway,above=1pt] {quotient};
  \draw[->] (klr) -- (par) node[midway,above=1pt] {geometry};
\end{tikzpicture}
\]
The
cyclotomic quotient can kill a projective, so we check which
labels survive.

\begin{lemma}\label{lem:integral}
The web algebra at $\nu$ and $R^\Lambda_{\Z}(\beta)$
have equivalent graded projective categories over $\mathbb{Z}$. On word projectives
the equivalence commutes with base change and subsequent idempotent
splitting.
\end{lemma}

\begin{proof}
Let $T_\nu$ be the sum of lowering words from the empty web, with
the shifts of the foam action. The empty web represents the
highest-weight generator $1_\Lambda$. Set the positive-degree sphere
parameters to zero.
Use the dots and crossings of \cite[Proposition~3.8]{LQR15}
and the cup and cap signs in its Table~1. Facets of thickness $0$ or $3$
are erased, and each generator is zero or an integral foam with sign.
The lowering operator $F_i$ moves one unit from slot $i$ to slot $i+1$. It is denoted $E_i$ in \cite{LQR15}.
This explains the partial sums in \autoref{sub:two-flags}.
Only $F_i$ changes the sum of the first $i$ slots, lowering it by
one. Thus $\beta_i$ counts the letters $F_i$ in any word taking
$\Lambda$ to $\nu$.
Reversing a quiver edge changes the sign of one ordered crossing.
The relations are equalities of integral diagrams, with the fake
bubbles defined recursively by signed sums \cite[\S2.1.4]{LQR15}.
The rational equalities thus hold over $\Z$ by freeness of the foam Hom groups.
From the empty web the only possible first lowering is at $r$,
where $(3,0)$ becomes $(2,1)$. The first dot acts on a thickness-one
facet and its cube vanishes at this specialization.
Here are slots $r,r+1$. Erase the $3$ and the $0$
and turn the $2$-edge around to get the arc. Now stack three dots
on the first KLR strand. All three land on the same sheet.
\[
\begin{tikzpicture}[x=1cm,y=1cm,line cap=round,line join=round,
    blueedge/.style={draw=flowerblue,line width=.85pt},
    flow/.style={blueedge,-{Stealth[length=4.6pt,width=4.4pt]}},
    every node/.style={font=\small,inner sep=1pt}]
  \draw[blueedge,line width=2.35pt] (0,0)--(0,.88);
  \draw[black!35,densely dashed] (1.52,0)--(1.52,.88);
  \draw[blueedge,line width=1.55pt] (0,.88)--(0,1.76);
  \draw[blueedge] (0,.88)--(1.52,.88)--(1.52,1.76);
  \draw[flow] (.33,.88)--(.9,.88) node[above=2pt,xshift=-4pt] {$1$};
  \draw[flow] (0,1.04)--(0,1.51);
  \draw[flow] (1.52,1.04)--(1.52,1.51);
  \foreach \xx/\lo/\hi in {0/3/2,1.52/0/1}{
    \node at (\xx,-.24) {$\lo$};
    \node at (\xx,2) {$\hi$};
    \fill[flowerblue] (\xx,.88) circle[radius=1.45pt];
  }
  \node at (.76,-.70) {$F_r$};
  \begin{scope}[xshift=3.42cm]
    \draw[blueedge] (0,1.76)--(0,1.02) arc (180:360:.76)--(1.52,1.76);
    \draw[flow] (0,1.67)--(0,1.2);
    \draw[flow] (1.52,1.06)--(1.52,1.53);
    \node at (0,2) {$-$};
    \node at (1.52,2) {$+$};
    \node at (.76,-.70) {web};
  \end{scope}
  \draw[black!24] (6.13,-.70)--(6.13,2.08);
  \draw[blueedge] (7.6,-.13)--(7.6,1.94);
  \draw[flow] (7.6,1.47)--(7.6,1.84);
  \foreach \yy in {.32,.84,1.36}
    \fill[black] (7.6,\yy) circle[radius=2.2pt];
  \node at (7.6,-.70) {strand $r$};
  \begin{scope}[xshift=10.02cm]
    \path[left color=flowerblue!40,middle color=flowerice,right color=flowerblue!30]
       (0,2) .. controls (0,1.27) and (2.16,1.27) .. (2.16,2)
       -- (2.16,.31) .. controls (2.16,-.42) and (0,-.42) .. (0,.31) -- cycle;
    \foreach \yy in {2,.31}{
      \draw[blueedge] (0,\yy) .. controls +(0,-.73) and +(0,-.73) .. (2.16,\yy);
      \draw[flow] (.94,\yy-.543)--(1.16,\yy-.546);
    }
    \foreach \xx in {0,2.16}
      \draw[flowerblue!72,line width=.5pt] (\xx,.31)--(\xx,2);
    \foreach \yy in {.10,.61,1.12}
      \fill[black] (1.08,\yy) circle[radius=2.2pt];
    \node at (1.08,-.70) {foam};
    \node[font=\normalsize] at (2.93,.86) {$=0$};
  \end{scope}
\end{tikzpicture}
\]
This gives the
cyclotomic relation for $\Lambda=3\omega_r$, where $\omega_r$ is the $r$th fundamental weight, and hence the map
\[
 R^\Lambda_{\Z}(\beta)\longrightarrow\End^\bullet(T_\nu)
\]
with projectives taken on the left, using diagram reflection to
identify the algebra with its opposite.

The circle, digon and square splittings hold integrally, as do the
divided-power splittings given by the nilHecke idempotents. Thus the
strong action specializes over every field, including characteristics
two and three \cite[\S2.1, Lemma~3.7 and Proposition~3.8]{LQR15}.
The slot thicknesses lie between zero and three, so the action is
integrable. The raising operators kill the empty web, whose
endomorphism ring is the ground field in degree zero. Brundan identifies the KLR presentations
\cite{Bru16}, so Rouquier's fully faithful highest-weight functor
applies. It makes the displayed map an isomorphism over each field
\cite[\S4.3.4, Theorems~4.24--4.25]{Rou12}. Both integral
sides are finite free, the cyclotomic side by specialization of the
universal finite projective algebra \cite[\S4.4.3]{Rou12}. The map
is thus an isomorphism over $\Z$.
So we know all the maps between words. It remains to see
that the words give us all the webs, up to shifts and summands.

At the signed weight $\nu$, each non-elliptic basis web $U$ is a monomial
$F_{i_s}^{(a_s)}\cdots F_{i_1}^{(a_1)}1_\Lambda$ in divided lowering operators
\cite[Corollary~4.11]{TubbenhauerGln}. Expanding the powers gives an ordinary
word in $T_\nu$ with spider expansion $(\prod_j[a_j]!)U$. Here $[a_j]!$ is the quantum factorial in the grading variable $v$. Circle, digon and
square removal lift to integral direct-sum decompositions. By independence
of the web basis, their summands are precisely the shifts of $U$ counted by
this Laurent polynomial. These splittings survive over every residue field. For an integral web $U$, let
$I\subset\End^0(U)$ consist of maps factoring through sums of shifts
of $T_\nu$. Base change for Hom gives the identity in the image of
$I$ modulo each prime. The finitely generated abelian group
$\End^0(U)/I$ vanishes modulo every prime, hence vanishes. The
integral words generate as well.
\end{proof}

A simple module for the quotient is also a simple
$R(\beta)$-module, by letting $R(\beta)$ act through the quotient.
This is inflation. To find its orbit, take its graded projective cover over
$R(\beta)$ and look at the dense orbit in the support of the
corresponding parity sheaf.

\begin{lemma}\label{lem:dynkin}
The inflated cyclotomic simples have the same orbit labels in
characteristics zero and $p$. All these orbits lie in $\mathcal U$.
\end{lemma}

\begin{proof}
In characteristic zero the quotient categorifies the map from the negative half of the quantum group given by $u\mapsto u1_\Lambda$
and sends a canonical basis element to a canonical basis element or
zero \cite[Theorem~8.5]{Web15}. By adjunction and locality an
indecomposable projective survives precisely when its head factors
through the quotient. Its label therefore lies in the image of
$B(\Lambda)\hookrightarrow B(\infty)$ at weight $\nu$, where $B(\Lambda)$ is the highest-weight crystal and $B(\infty)$ the crystal of the negative half. For a word adapted
by successive sinks, the Lusztig datum $c_{ij}$ counts indecomposable
intervals $[i,j-1]$ \cite[Theorem~4.3]{Kat14}. For the rectangle
$(3^r)$ both auxiliary shapes in Kwon's formula are empty. Thus
$c_{ij}=0$ unless $i\le r<j$ \cite[(5.4)--(5.7) and Theorem~5.4]{Kwo18}.
Every interval contains the sink, so every arrow is injective.
Indeed, on each interval we see only identities and maps
out of zero as we move towards $r$. Here
Kato's descending flag reads Williamson's increasing flag in reverse
quotient order. Applying $F_{i_1}$ first gives
$F_{i_k}\cdots F_{i_1}1_\Lambda$.

Order the orbits by closure. Over a splitting modular system
normalize the projective so that its parity sheaf restricts on the
dense orbit $C$ to the constant sheaf shifted by $\dim C$.
In the generic fiber the summand with that label occurs once and
unshifted, and the other summands have smaller support. Hence the projective
decomposition matrix is unitriangular \cite[Theorems~3.2--3.4 and (3.1)]{Wil14}.
By Brauer reciprocity each generic simple reduces with its own
label among its factors \cite[Lemma~2.1]{Wil14}. A cyclotomic simple
has a lattice over the quotient, so every modular factor is
cyclotomic. The generic labels are therefore among the modular
ones. Both sets have size $\dim V(\Lambda)_\nu$, the dimension of the weight-$\nu$ space of the highest-weight module $V(\Lambda)$,
\cite[Theorem~4.24]{Rou12}.
\end{proof}

We can now draw all the intervals for the flower
in \autoref{fig:braden}. The heavy lines divide the rows and columns
into blocks of sizes $1,1,2,2,1,1$. Follow each dot to the right.
\[
\begin{tikzpicture}[x=.438cm,y=.438cm,line cap=round,
    every node/.style={font=\scriptsize,inner sep=1pt}]
  \fill[flowerice] (.5,.5) rectangle (8.5,8.5);
  \fill[flowerpale] (4.5,.5) rectangle (6.5,8.5);
  \fill[flowerpale] (.5,1.5) rectangle (8.5,2.5);
  \fill[lava!15] (4.5,1.5) rectangle (6.5,2.5);
  \foreach \a in {1,...,8}{
    \draw[white,line width=.45pt] (\a-.5,.5)--(\a-.5,8.5)
                           (.5,\a-.5)--(8.5,\a-.5);
    \node at (\a,0) {$\a$};
    \node at (0,\a) {$\a$};
  }
  \foreach \a in {.5,1.5,2.5,4.5,6.5,7.5,8.5}
    \draw[flowerblue!75,line width=.62pt] (\a,.5)--(\a,8.5) (.5,\a)--(8.5,\a);
  \node[font=\small] at (4.5,9.35) {$w=46718235$};
  \begin{scope}[shift={(11,0)},x=.69cm]
    \fill[flowerice] (5.57,.5) rectangle (6.43,8.5);
    \foreach \dimn [count=\k] in {1,2,4,6,7,8,7,6,4,2,1}{
      \draw[black!18,line width=.32pt] (\k,.5)--(\k,8.5);
      \node at (\k,9.35) {$\k$};
      \node at (\k,0) {$\dimn$};
    }
    \node[anchor=east,font=\small] at (.48,9.35) {vertex};
    \node[anchor=east,font=\small] at (.48,0) {$\beta$};
  \end{scope}
  \foreach \pos/\val/\lo/\hi in
    {1/4/3/11,2/6/4/10,3/7/5/9,4/1/1/9,5/8/6/8,6/2/2/8,7/3/3/7,8/5/4/6}{
    \def\ink{flowerblue}
    \ifnum\val=2 \def\ink{lava}\fi
    \fill[\ink] (\pos,\val) circle[radius=2.05pt];
    \coordinate (dot) at (\pos,\val);
    \begin{scope}[shift={(11,0)},x=.69cm]
      \draw[\ink!45,densely dotted,line width=.46pt] (dot)--(\lo,\val);
      \draw[\ink,line width=.88pt] (\lo,\val)--(\hi,\val);
      \foreach \k in {\lo,...,\hi}
        \fill[\ink] (\k,\val) circle[radius=1.6pt];
    \end{scope}
  }
\end{tikzpicture}
\]
Take the red dot $w(6)=2$. The value $2$ is in the second block
and the position $6$ in the fourth. So this line in $V_6$ first
appears at step $2$ from the left and step $4$ from the right,
giving $[2,8]$. Count the points in each vertical column to recover
$\beta$. In general, $[i,j-1]$ contributes one line at steps $i$
and $B+1-j$. This is why the right endpoints occur in reverse
order in \autoref{lem:rectangle-two-rsk}.

\subsection{The missing matching}

On the full flag variety the indecomposable parity sheaf
at $w$ plays the role of the indecomposable Soergel bimodule at $w$.
Its character in characteristic $p$ is $ {}^p\cw_w$. To read off
the coefficient of $\cw_x$, lift the parity sheaf and count the
copies of the intersection complex at $x$ in characteristic zero,
keeping track of shifts.

Write $[\cw_x]$ for the coordinate at $x$ in the ordinary
KL basis. Suppose the matching $R$ of a web $U$ consists of $r$
adjacent arcs, both mixed Hom groups for $R,U$ vanish in negative
degree and their full degree-zero pairing is $(\lambda)$, where
$\lambda>0$ after choosing the sign of one generator.

\begin{lemma}\label{prop:fixed-parabolic-correction}
Cut between two matched pairs (an aligned cut). Write
$D=3k+e$, $0\le e<3$, and let $x$ reverse each of the first $k$
triples and the final block of size $e$.
For every prime $p\mid\lambda$ there is some $w>x$ in $S_D$ whose RSK
shape has at most three rows and for which $[\cw_x]\,{}^p\cw_w=1$.
\end{lemma}

\begin{proof}
To read the matching tableau, graft a fork at every negative end
as in \autoref{fig:fork-arc}. The flag dimension still comes from the original signed boundary.
The forked matching is a product of consecutive tripods. Row $i$ of
the signed tableau is
$(2i-1,2i,2i)$ or $(2i-1,2i-1,2i)$ according to the signs of the pair
\cite[Definition~4.1 and Lemma~4.3]{MPT14}. In
\autoref{lem:rectangle-two-rsk} pairs whose entries are both at most
$r$ give full insertion columns, and those whose entries are both greater
than $r$ give full recording columns. A pair straddling the midpoint
contributes the remaining $e$ boxes. Both tableaux fill their
columns consecutively downwards, hence give $x$.

Take cut $b$ of the two-flower matching in
\autoref{fig:flag-two-cuts}. The labels under each tripod give
one row of the signed tableau. The dashed line marks the midpoint
of the original boundary.
\[
\begin{tikzpicture}[x=1cm,y=1cm,line cap=round,line join=round,
    arcweb/.style={draw=flowerblue,line width=.82pt},
    every node/.style={font=\scriptsize,inner sep=0pt,text=flowerblue}]
  \fill[lava!8] (4.83,-1.57) rectangle (6.21,1.03);
  \draw[black!30,line width=.35pt] (-.67,.28)--(11.71,.28)
                                  (-.67,-1.08)--(11.71,-1.08);
  \foreach \pair [count=\j from 0] in {21,12,21,12,21,12,21,21,12}{
    \begin{scope}[shift={(1.38*\j,0)}]
      \pgfmathtruncatemacro{\oddleg}{2*\j+1}
      \pgfmathtruncatemacro{\evenleg}{2*\j+2}
      \ifnum\pair=21
        \def\orient{1}\let\minusleg\oddleg \let\plusleg\evenleg
      \else
        \def\orient{-1}\let\minusleg\evenleg \let\plusleg\oddleg
      \fi
      \begin{scope}[xscale=\orient]
        \draw[arcweb,-{Stealth[length=3.6pt,width=3.5pt]}]
          (-.32,.28) .. controls (-.32,1.10) and (.32,1.10) .. (.32,.28);
        \node at (-.32,.055) {$\minusleg^{-}$};
        \node at (.32,.055) {$\plusleg^{+}$};
        \draw[arcweb] (-.215,-.73)
          .. controls (-.215,-.08) and (.43,-.06) .. (.43,-.81)--(.43,-1.08);
        \foreach \x in {-.43,0}{
          \draw[arcweb] (-.215,-.73)
            .. controls (-.215,-.84) and (\x,-.94) .. (\x,-1.08);
          \node at (\x,-1.31) {$\minusleg$};
        }
        \fill[flowerblue] (-.215,-.73) circle[radius=1.35pt];
        \node at (.43,-1.31) {$\plusleg$};
      \end{scope}
    \end{scope}
  }
  \draw[lava,densely dashed,line width=.75pt] (5.52,1.10)--(5.52,-.15) -- (5.735,-.55)--(5.735,-1.64);
  \begin{scope}[shift={(12.35,.53)},scale=.5]
    \foreach \c in {0,...,3}{
      \foreach \r in {1,2,3}{
        \pgfmathtruncatemacro{\entry}{3*\c+\r}
        \draw[flowerblue!70,line width=.36pt] (\c,-\r) rectangle ++(1,1);
        \node[font=\small] at (\c+.5,.5-\r) {$\entry$};
      }
    }
    \filldraw[fill=lava!9,draw=lava,line width=.55pt] (4,-1) rectangle (5,0);
    \node[font=\small] at (4.5,-.5) {$13$};
  \end{scope}
\end{tikzpicture}
\]
The middle tripod gives $(9,9,10)$. In the third column of
the signed tableau, $9$ is missing on the left and $10$ becomes
$19-10=9$ on the right. Both give the shaded $13$ after
standardization.

Over characteristic zero the pairing splits off $R$ once. Modulo
$p$ it splits off no copy. Negative-degree vanishing rules out shifts.
Since $\End^0(R)$ consists of scalars, $R$ is indecomposable over
both fields and retains its label by \autoref{lem:dynkin}. Lift a
modular decomposition of $U$ over a complete valuation ring. Exactly
one summand, of some label $\xi$ different from the label of $R$,
contributes the generic copy of $R$.

How do we get this multiplicity back across the quotient?
Pass to simples. Inflation to $R(\beta)$ leaves
the submodules of a cyclotomic lattice unchanged. Thus we can
reduce a lattice in the generic simple at the matching label and
count the modular simple at $\xi$ on either side. Graded Brauer
reciprocity on both sides gives back the projective multiplicity.
The multiplicity polynomial for the intersection complex of $R$ in
the generic fiber of the self-dual parity sheaf with label $\xi$ is
symmetric and has nonnegative coefficients. Its value at one is
one, so it is the constant one.

Both labels belong to $\mathcal U$ by \autoref{lem:dynkin}. Restriction to
$\mathcal U$ preserves the surviving indecomposable parity sheaves
\cite[Proposition~2.11]{JMW14} and the rational intersection
complexes. Descending to two partial flags therefore preserves the
coefficient.

Finally refine either flag by a flag bundle $f$, shifting $f^*$ by the relative dimension.
The point to check is that refining a flag does not split
our indecomposable into several pieces. Smooth pullback
preserves parity \cite[Proposition~4.10]{JMW14} and, for either parity sheaf $E$ on the two partial flags, the flag-bundle
formula makes $f_*f^*E$ a sum of shifts of $E$. The pullback is shifted rank-one constant on the connected inverse
image of the dense stratum of $\operatorname{supp}(E)$. Only one
summand can meet it, so every extra summand lies over the boundary.
On each connected flag fiber an extra summand restricts to a sum of
constant shifts by Krull--Schmidt. If this restriction is nonzero,
proper base change gives a nonzero boundary summand of $f_*f^*E$,
which is impossible.
Thus normalized pullback preserves indecomposability and takes
rational intersection complexes to the longest representatives.
The coefficient survives in the full flag. Write $w$ for the full-flag label corresponding to $\xi$.
By \autoref{lem:rectangle-two-rsk},
the RSK shape of $w$ has at most three rows.
\end{proof}

The preceding lemma finds an upper label for each $p\mid\lambda$. For a chain
or binary web, the two generic summands identify the same upper label $w$
at a fixed cut for every prime. Write $T(U)$ and
$T(R)$ for the canonical-flow-tableaux of the web $U$ and its matching
\cite[\S4]{MPT14}.

\begin{lemma}\label{cor:chain-flag-coefficient}
For any cut of a marked chain or binary web $U$ with count $\lambda$,
the labels $x=w_{T(R)}$ and $w=w_{T(U)}$ have RSK shapes with at most
three rows and satisfy
\[
                    [\cw_x]\,{}^p\cw_w=\mathbf{1}_{p\mid\lambda}.
\]
\end{lemma}

\begin{proof}
The generic summands are $R$ and a single unshifted complement by
\autoref{thm:chain-order} and \autoref{cor:binary-order}. The
canonical-flow rule gives the complement label $T(U)$
\cite[Proposition~5.27 and Theorem~5.31]{MPT14}. If $p\mid\lambda$,
the modular $U$ is indecomposable with label $T(U)$, since the
projective with label $T(R)$ lifts to $R$ alone and the label
of $U$ must appear in its own generic decomposition. If $p\nmid\lambda$,
the normalized projector $z/\lambda$ splits off $R$ over the valuation ring.
The complement is indecomposable over both fields, with no generic
copy of $R$.

Write $U-R$ for the complement whenever the projector
exists. Follow just the summand labelled $w$ in characteristic $p$.
Lift it to the $p$-adic integers $\Z_p$ and then invert $p$.
\[
\begin{array}{c@{\qquad}c@{\qquad}c@{\qquad}c@{\qquad}c}
 &\F_p&\Z_p&\mathbb Q_p&\text{copies of }R\text{ over }\mathbb Q_p\\[2pt]
 p\mid\lambda & U & U & (U-R)\oplus R&1\\
 p\nmid\lambda & U-R & U-R & U-R&0
\end{array}
\]
In the second row $R$ already splits off modulo $p$, so we lift
only its complement.

For any cut, the signed weight satisfies the same
hypotheses in \autoref{lem:rectangle-two-rsk} and \autoref{lem:dynkin}.
Only the explicit block formula for $x$ in the proof of
\autoref{prop:fixed-parabolic-correction} uses alignment. The
restriction, descent and flag refinement there give the coefficient
at every cut.
\end{proof}

\begin{proof}[Proof of \autoref{thm:flags}]
Use an aligned cut of the $2r$-leg web $W_n^{\mathrm b}$ in
\autoref{thm:integer-pairings}. If $r$ is odd, the midpoint lies inside a pair. In that case,
reverse all orientations if necessary so that $\nu_r=2$. Each complete
pair contributes three to the first-half weight sum, so
$D=3r-\sum_{j\le r}\nu_j=\lfloor3r/2\rfloor=O(\log n)$. The two preceding lemmas give the permutations and
the coefficient.

Why does this force torsion? For $p\mid n$ the integral parity extension at $w$
has decomposable rationalization. If the integral intersection
complex had $p$-torsion-free stalks and costalks, rational parity
would identify it over the $p$-adic integers $\Z_p$ with this parity extension. Its
rationalization is indecomposable, a contradiction
\cite[proof of Theorem~3.7]{Wil14}. This proves the torsion claim and completes the proof of \autoref{thm:flags}.
\end{proof}

\begin{remark}\label{rem:three-row-threshold}
The lower label needs its third row. If the RSK shape of $x$ has at most two rows, i.e.\ if $x$ avoids $321$, then
$[\cw_x]\,{}^p\cw_w$ equals the Kronecker delta $\delta_{x,w}$ for every $w$. Indeed, the
Temperley--Lieb quotient kills the ordinary basis elements
containing $321$ and sends each remaining $\cw_y$ to its diagram
element $b_y$, the product along any reduced word
\cite[Theorem~3.6]{GL99}, \cite[Theorem~2.2.3 and
Corollary~3.1.2]{GL01}. The images of the $p$-canonical elements
have nonnegative diagram coefficients \cite[Proposition~4.2]{JW17}.
For $321$-avoiding $w$ the reduced Bott--Samelson product maps
to $b_w$ and contains $ {}^p\cw_w$ once. Otherwise choose a reduced
word containing $sts$, with $s,t$ adjacent simple reflections, and replace the three factors by $\cw_{sts}$.
This smooth rank-two character is the same in every characteristic.
The product maps to zero and contains $ {}^p\cw_w$ once by length
additivity. Positivity gives the assertion in both cases.
\end{remark}

\subsection{Two more local forms}\label{sub:nilhecke-forms}

A reduced word allows us to see the same integers by nil Hecke
calculus. Write $s_{i:j}$ for the consecutive simple reflections from
$s_i$ to $s_j$, in decreasing index order if $i>j$. Label each step in a subexpression
by $\mathtt{U}$ or $\mathtt{D}$ according as the reflection would increase or decrease
length, and by $1$ or $0$ according as it is taken or skipped.
The resulting string of zeros and ones is the mask. Its defect
is $\#\mathtt{U}0-\#\mathtt{D}0$.

We are again pairing maps by composition. This time we
take Bott--Samelson objects for reduced words of $x$ and $w$.
Work modulo maps factoring through labels below $x$. After
specializing the Hom spaces at the origin, the defect-zero masks
ending at $x$ give bases in degree zero in both directions. So
they index the rows and columns of the middle local intersection
form. In each example below there is just one such mask.

\begin{example}[Two flowers]
Mark the upper join. At cut $a$ in \autoref{fig:flag-two-cuts} the
boundary word reads $221122112211221211$. In $S_{13}$ the pair is
\[
\begin{aligned}
 x&=(1,4,3,2,7,6,5,10,9,8,13,12,11),\\
 w&=(4,6,7,1,10,12,2,13,3,8,9,11,5).
\end{aligned}
\]
Their lengths are $12,30$ and the upper shape is $(6,6,1)$.
The orientation count $3$ gives $[\cw_x]\,{}^p\cw_w=\mathbf{1}_{p=3}$.
Moving the cut one leg clockwise to $b$ gives the boundary word
$211221122112212112$. This cut gives the two-flower entry in the table
in \autoref{sec:introduction}.

\begin{figure}[!htb]\centering
\begin{tikzpicture}[x=.89cm,y=.89cm,line cap=round,line join=round,
  web/.style={draw=flowerblue,line width=.72pt},
  rim/.style={draw=black!35,line width=.38pt}]
\begin{scope}[xshift=0cm]
\draw[rim] (-1.783,-0.500) -- (-1.783,0.500) -- (-1.325,1.294) -- (-0.459,1.794) -- (0.459,1.794) -- (0.770,1.340) -- (0.962,1.340) -- (1.273,1.794) -- (2.191,1.794) -- (3.057,1.294) -- (3.515,0.500) -- (3.515,-0.500) -- (3.057,-1.294) -- (2.191,-1.794) -- (1.273,-1.794) -- (0.459,-1.794) -- (-0.459,-1.794) -- (-1.325,-1.294) -- cycle;
\draw[web] (0.770,1.340) -- (0.770,1.000);
\draw[web] (0.962,1.340) -- (0.962,1.000);
\draw[web] (-1.325,1.294) -- (-1.155,1.000);
\draw[web] (-1.783,0.500) -- (-1.443,0.500);
\draw[web] (-0.459,1.794) -- (-0.289,1.500);
\draw[web] (0.459,1.794) -- (0.289,1.500);
\draw[web] (-1.783,-0.500) -- (-1.443,-0.500);
\draw[web] (1.273,1.794) -- (1.443,1.500);
\draw[web] (2.191,1.794) -- (2.021,1.500);
\draw[web] (-1.325,-1.294) -- (-1.155,-1.000);
\draw[web] (3.057,1.294) -- (2.887,1.000);
\draw[web] (-0.459,-1.794) -- (-0.289,-1.500);
\draw[web] (0.459,-1.794) -- (0.289,-1.500);
\draw[web] (3.515,0.500) -- (3.175,0.500);
\draw[web] (1.273,-1.794) -- (1.443,-1.500);
\draw[web] (2.191,-1.794) -- (2.021,-1.500);
\draw[web] (3.515,-0.500) -- (3.175,-0.500);
\draw[web] (3.057,-1.294) -- (2.887,-1.000);
\draw[web] (0.770,1.000) -- (0.962,1.000);
\draw[web] (0.770,1.000) -- (0.577,1.000);
\draw[web] (0.962,1.000) -- (1.155,1.000);
\draw[web] (-1.155,1.000) -- (-1.443,0.500);
\draw[web] (-1.155,1.000) -- (-0.577,1.000);
\draw[web] (-1.443,0.500) -- (-1.155,0.000);
\draw[web] (-0.289,1.500) -- (-0.577,1.000);
\draw[web] (-0.289,1.500) -- (0.289,1.500);
\draw[web] (-0.577,1.000) -- (-0.289,0.500);
\draw[web] (0.289,1.500) -- (0.577,1.000);
\draw[web] (-1.155,0.000) -- (-1.443,-0.500);
\draw[web] (-1.155,0.000) -- (-0.577,0.000);
\draw[web] (-1.443,-0.500) -- (-1.155,-1.000);
\draw[web] (-0.289,0.500) -- (-0.577,0.000);
\draw[web] (-0.289,0.500) -- (0.289,0.500);
\draw[web] (-0.577,0.000) -- (-0.289,-0.500);
\draw[web] (0.577,1.000) -- (0.289,0.500);
\draw[web] (0.289,0.500) -- (0.577,0.000);
\draw[web] (1.443,1.500) -- (1.155,1.000);
\draw[web] (1.443,1.500) -- (2.021,1.500);
\draw[web] (1.155,1.000) -- (1.443,0.500);
\draw[web] (2.021,1.500) -- (2.309,1.000);
\draw[web] (-1.155,-1.000) -- (-0.577,-1.000);
\draw[web] (-0.289,-0.500) -- (-0.577,-1.000);
\draw[web] (-0.289,-0.500) -- (0.289,-0.500);
\draw[web] (-0.577,-1.000) -- (-0.289,-1.500);
\draw[web] (0.577,0.000) -- (0.289,-0.500);
\draw[web] (0.577,0.000) -- (1.155,0.000);
\draw[web] (0.289,-0.500) -- (0.577,-1.000);
\draw[web] (1.443,0.500) -- (1.155,0.000);
\draw[web] (1.443,0.500) -- (2.021,0.500);
\draw[web] (1.155,0.000) -- (1.443,-0.500);
\draw[web] (2.309,1.000) -- (2.021,0.500);
\draw[web] (2.309,1.000) -- (2.887,1.000);
\draw[web] (2.021,0.500) -- (2.309,0.000);
\draw[web] (2.887,1.000) -- (3.175,0.500);
\draw[web] (-0.289,-1.500) -- (0.289,-1.500);
\draw[web] (0.577,-1.000) -- (0.289,-1.500);
\draw[web] (0.577,-1.000) -- (1.155,-1.000);
\draw[web] (1.443,-0.500) -- (1.155,-1.000);
\draw[web] (1.443,-0.500) -- (2.021,-0.500);
\draw[web] (1.155,-1.000) -- (1.443,-1.500);
\draw[web] (2.309,0.000) -- (2.021,-0.500);
\draw[web] (2.309,0.000) -- (2.887,0.000);
\draw[web] (2.021,-0.500) -- (2.309,-1.000);
\draw[web] (3.175,0.500) -- (2.887,0.000);
\draw[web] (2.887,0.000) -- (3.175,-0.500);
\draw[web] (1.443,-1.500) -- (2.021,-1.500);
\draw[web] (2.309,-1.000) -- (2.021,-1.500);
\draw[web] (2.309,-1.000) -- (2.887,-1.000);
\draw[web] (3.175,-0.500) -- (2.887,-1.000);
\draw[draw=flowerblue,fill=flowerblue,line width=.5pt] (-1.783,-0.500) circle[radius=1.20pt];
\draw[draw=flowerblue,fill=flowerblue,line width=.5pt] (-1.783,0.500) circle[radius=1.20pt];
\draw[draw=flowerblue,fill=white,line width=.5pt] (-1.325,1.294) circle[radius=1.20pt];
\draw[draw=flowerblue,fill=white,line width=.5pt] (-0.459,1.794) circle[radius=1.20pt];
\draw[draw=flowerblue,fill=flowerblue,line width=.5pt] (0.459,1.794) circle[radius=1.20pt];
\draw[draw=flowerblue,fill=flowerblue,line width=.5pt] (0.770,1.340) circle[radius=1.20pt];
\draw[draw=flowerblue,fill=white,line width=.5pt] (0.962,1.340) circle[radius=1.20pt];
\draw[draw=flowerblue,fill=white,line width=.5pt] (1.273,1.794) circle[radius=1.20pt];
\draw[draw=flowerblue,fill=flowerblue,line width=.5pt] (2.191,1.794) circle[radius=1.20pt];
\draw[draw=flowerblue,fill=flowerblue,line width=.5pt] (3.057,1.294) circle[radius=1.20pt];
\draw[draw=flowerblue,fill=white,line width=.5pt] (3.515,0.500) circle[radius=1.20pt];
\draw[draw=flowerblue,fill=white,line width=.5pt] (3.515,-0.500) circle[radius=1.20pt];
\draw[draw=flowerblue,fill=flowerblue,line width=.5pt] (3.057,-1.294) circle[radius=1.20pt];
\draw[draw=flowerblue,fill=flowerblue,line width=.5pt] (2.191,-1.794) circle[radius=1.20pt];
\draw[draw=flowerblue,fill=white,line width=.5pt] (1.273,-1.794) circle[radius=1.20pt];
\draw[draw=flowerblue,fill=flowerblue,line width=.5pt] (0.459,-1.794) circle[radius=1.20pt];
\draw[draw=flowerblue,fill=white,line width=.5pt] (-0.459,-1.794) circle[radius=1.20pt];
\draw[draw=flowerblue,fill=white,line width=.5pt] (-1.325,-1.294) circle[radius=1.20pt];
\draw[flowerred,line width=1.0pt] (-1.467,-0.847) -- (-1.727,-0.997);
\node[font=\small,text=flowerred,inner sep=0pt] at (-1.892,-1.092) {$a$};
\draw[flowerred,line width=1.0pt] (-1.683,0.000) -- (-1.983,0.000);
\node[font=\small,text=flowerred,inner sep=0pt] at (-2.173,0.000) {$b$};
\end{scope}
\begin{scope}[xshift=6.0cm]
\draw[rim] (-1.783,-0.500) -- (-1.783,0.500) -- (-1.325,1.294) -- (-0.459,1.794) -- (0.459,1.794) -- (0.770,1.340) -- (0.962,1.340) -- (1.273,1.794) -- (2.191,1.794) -- (3.057,1.294) -- (3.515,0.500) -- (3.515,-0.500) -- (3.057,-1.294) -- (2.191,-1.794) -- (1.273,-1.794) -- (0.459,-1.794) -- (-0.459,-1.794) -- (-1.325,-1.294) -- cycle;
\draw[web] (-1.783,0.500) .. controls (-1.358,0.500) and (-1.112,0.926) .. (-1.325,1.294);
\draw[web] (-0.459,1.794) .. controls (-0.246,1.426) and (0.246,1.426) .. (0.459,1.794);
\draw[web] (-1.783,-0.500) .. controls (-1.358,-0.500) and (-1.112,-0.926) .. (-1.325,-1.294);
\draw[web] (0.770,1.340) .. controls (0.770,0.915) and (0.962,0.915) .. (0.962,1.340);
\draw[web] (1.273,1.794) .. controls (1.486,1.426) and (1.978,1.426) .. (2.191,1.794);
\draw[web] (0.459,-1.794) .. controls (0.246,-1.426) and (-0.246,-1.426) .. (-0.459,-1.794);
\draw[web] (3.057,1.294) .. controls (2.844,0.926) and (3.090,0.500) .. (3.515,0.500);
\draw[web] (2.191,-1.794) .. controls (1.978,-1.426) and (1.486,-1.426) .. (1.273,-1.794);
\draw[web] (3.515,-0.500) .. controls (3.090,-0.500) and (2.844,-0.926) .. (3.057,-1.294);
\draw[draw=flowerblue,fill=flowerblue,line width=.5pt] (-1.783,-0.500) circle[radius=1.20pt];
\draw[draw=flowerblue,fill=flowerblue,line width=.5pt] (-1.783,0.500) circle[radius=1.20pt];
\draw[draw=flowerblue,fill=white,line width=.5pt] (-1.325,1.294) circle[radius=1.20pt];
\draw[draw=flowerblue,fill=white,line width=.5pt] (-0.459,1.794) circle[radius=1.20pt];
\draw[draw=flowerblue,fill=flowerblue,line width=.5pt] (0.459,1.794) circle[radius=1.20pt];
\draw[draw=flowerblue,fill=flowerblue,line width=.5pt] (0.770,1.340) circle[radius=1.20pt];
\draw[draw=flowerblue,fill=white,line width=.5pt] (0.962,1.340) circle[radius=1.20pt];
\draw[draw=flowerblue,fill=white,line width=.5pt] (1.273,1.794) circle[radius=1.20pt];
\draw[draw=flowerblue,fill=flowerblue,line width=.5pt] (2.191,1.794) circle[radius=1.20pt];
\draw[draw=flowerblue,fill=flowerblue,line width=.5pt] (3.057,1.294) circle[radius=1.20pt];
\draw[draw=flowerblue,fill=white,line width=.5pt] (3.515,0.500) circle[radius=1.20pt];
\draw[draw=flowerblue,fill=white,line width=.5pt] (3.515,-0.500) circle[radius=1.20pt];
\draw[draw=flowerblue,fill=flowerblue,line width=.5pt] (3.057,-1.294) circle[radius=1.20pt];
\draw[draw=flowerblue,fill=flowerblue,line width=.5pt] (2.191,-1.794) circle[radius=1.20pt];
\draw[draw=flowerblue,fill=white,line width=.5pt] (1.273,-1.794) circle[radius=1.20pt];
\draw[draw=flowerblue,fill=flowerblue,line width=.5pt] (0.459,-1.794) circle[radius=1.20pt];
\draw[draw=flowerblue,fill=white,line width=.5pt] (-0.459,-1.794) circle[radius=1.20pt];
\draw[draw=flowerblue,fill=white,line width=.5pt] (-1.325,-1.294) circle[radius=1.20pt];
\draw[flowerred,line width=1.0pt] (-1.467,-0.847) -- (-1.727,-0.997);
\node[font=\small,text=flowerred,inner sep=0pt] at (-1.892,-1.092) {$a$};
\draw[flowerred,line width=1.0pt] (-1.683,0.000) -- (-1.983,0.000);
\node[font=\small,text=flowerred,inner sep=0pt] at (-2.173,0.000) {$b$};
\end{scope}

\foreach \left/\rows/\cut in {1.91/{6,6,1}/a,4.72/{7,5,1}/b}{
  \begin{scope}[shift={(\left,-2.28)},x=.23cm,y=.23cm]
    \node[font=\small,text=flowerred] at (3.5,.8) {cut $\cut$};
    \foreach \rowlength [count=\row from 0] in \rows {
      \foreach \column in {1,...,\rowlength}{
        \draw[web] (\column-1,-\row) rectangle (\column,-\row-1);
      }
    }
  \end{scope}
}
\node[font=\small] at (4.22,-3.57) {$3$ orientations at either cut};
\end{tikzpicture}
\caption{Two cuts of the same web and its matching. Moving clockwise
from $a$ to $b$ takes the cut from inside a pair to between pairs.
The diagrams below give the shape of $w$ at each cut.
Filled boundary points have weight two and
open ones weight one.}\label{fig:flag-two-cuts}
\end{figure}
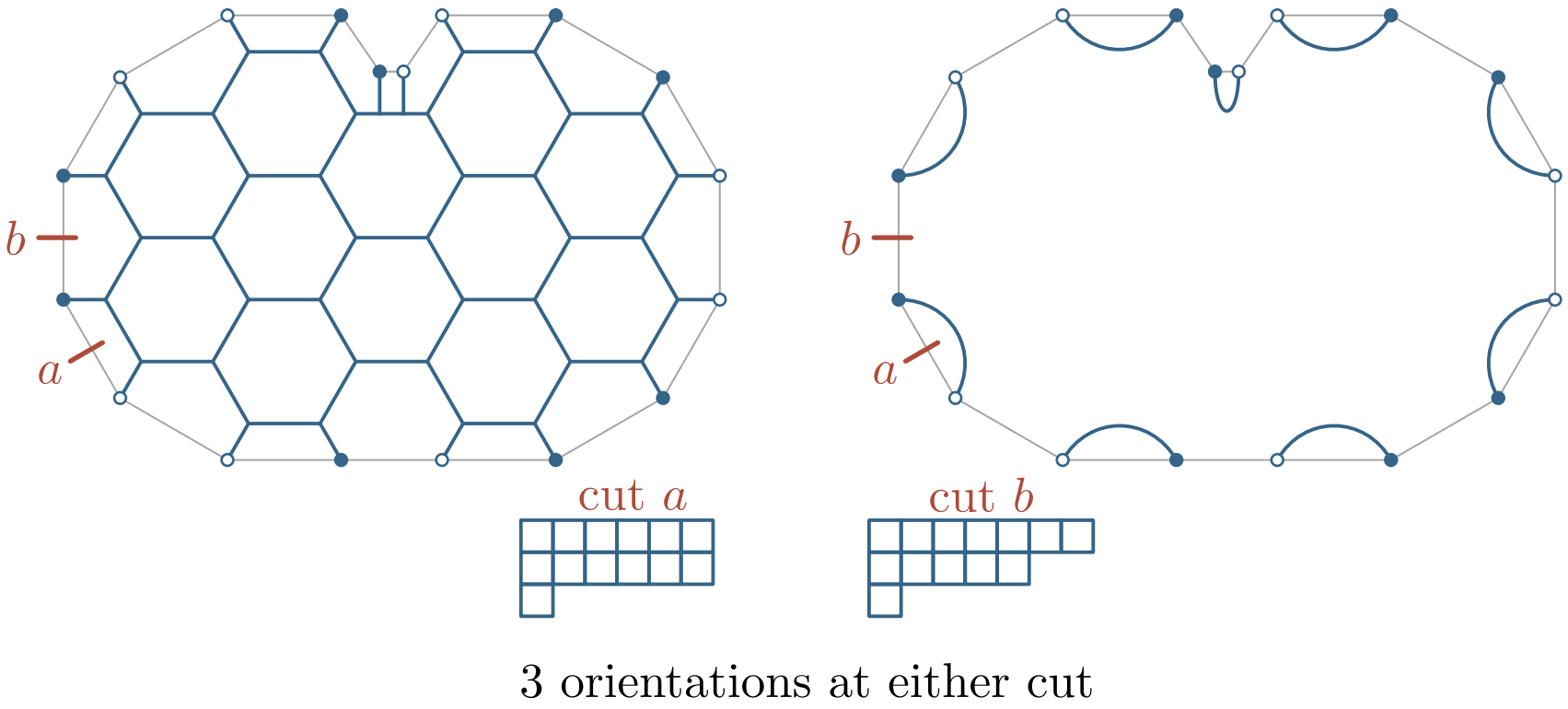

For the pair at cut $a$, take the reduced word
\[
 s_{5:12}\,s_{10:11}\,s_{8:10}\,s_{7:9}\,s_{3:8}\,s_{2:6}\,s_{1:3}.
\]
Enumerate the masks on each half of the word, matching intermediate
permutations and opposite defects. Exactly one defect-zero mask ends at $x$. It has no $\mathtt{D}1$,
and its $\mathtt{U}0$ positions are $3,6,9,13,14,18,21,25,28$. Insert
$\alpha_i=X_i-X_{i+1}$ at each $\mathtt{U}0$ and the divided difference
$D_i=(1-s_i)/\alpha_i$ elsewhere, using polynomial coordinates $X_1,\ldots,X_{13}$, \cite[Theorem~5.1]{HW18}.

Read from bottom to top. On the left take every
crossing. On the right go straight at each red mark. There are
nine solid and nine hollow marks, so the defect is zero.
\[
\begin{tikzpicture}[x=.43cm,y=.15cm,line cap=round,line join=round,
     wire/.style={draw=flowerblue,line width=.79pt},
     every node/.style={font=\scriptsize,inner sep=1pt}]
  \def\maskband{(7.48,11.06) -- (10.51,14.09)
        -- (11.49,12.94) -- (8.46,9.91) -- cycle}
  \foreach \offset/\masked/\name/\toprow in
    {0/0/w/{4,6,7,1,10,12,2,13,3,8,9,11,5},
     18/1/x/{1,4,3,2,7,6,5,10,9,8,13,12,11}}{
    \begin{scope}[shift={(\offset,0)}]
      \fill[flowerpale,rounded corners=2pt] \maskband;
      \foreach \v [count=\k] in \toprow {
        \node at (\k,32.1) {$\v$};
        \node at (\k,-1.05) {$\k$};
        \draw[wire] (\k,.05) -- (\k,30.95);
      }
      \node[font=\normalsize,anchor=east] at (.3,32.1) {$\name$};
      \foreach \level/\a/\kind in
        {1/5/1,2/6/1,3/7/2,4/8/1,5/9/1,6/10/2,7/11/1,8/12/1,
         9/10/2,10/11/1,11/8/1,12/9/0,13/10/2,
         14/7/2,15/8/0,16/9/0,17/3/1,18/4/2,19/5/1,
         20/6/0,21/7/2,22/8/0,23/2/1,24/3/1,25/4/2,26/5/0,
         27/6/0,28/1/2,29/2/0,30/3/0}{
        \begin{scope}[shift={(\a,\level)}]
          \ifnum\masked=0 \def\kind{1}\fi
          \ifnum\kind=1
            \def\wirebg{white}
            \ifnum\level>10 \ifnum\level<14 \def\wirebg{flowerpale}\fi\fi
            \fill[\wirebg] (-.055,-.485) rectangle (1.055,.485);
            \draw[wire] (0,-.50) -- (1,.50)
                         (1,-.50) -- (0,.50);
          \else
            \draw[flowerred,line width=.5pt] (.07,0)--(.93,0);
            \ifnum\kind=2
              \fill[lava] (.5,0) circle[radius=1.45pt];
            \else
              \draw[flowerred,fill=white,line width=.6pt] (.5,0) circle[radius=1.4pt];
            \fi
          \fi
        \end{scope}
      }
      \draw[flowerred,line width=.48pt,rounded corners=2pt] \maskband;
    \end{scope}
  }
  \draw[wire] (14.8,19.5)--(15.8,20.5) (15.8,19.5)--(14.8,20.5);
  \node[anchor=west,font=\small] at (16,20) {$\mathtt{U}1$};
  \foreach \y/\colour/\labeltext in {16/lava/\mathtt{U}0,12/white/\mathtt{D}0}{
    \draw[flowerred,line width=.52pt] (14.8,\y)--(15.8,\y);
    \draw[flowerred,fill=\colour,line width=.6pt] (15.3,\y) circle[radius=1.45pt];
    \node[anchor=west,font=\small] at (16,\y) {$\labeltext$};
  }
\end{tikzpicture}
\]
The shaded strip is $s_{8:10}$. On the right the four strands
enter in the order $9,10,8,13$. We interchange $9$ and $10$,
then skip a descent ($9>8$) and an ascent ($8<13$). Only the
last step gives a root, so the strip contributes $D_8D_9\alpha_{10}$.

Write $D_x$ for the divided-difference product along a reduced word
for $x$ and $\delta_x$ for the group-basis element of the localized nil
Hecke algebra. The divided differences are indexed by simple reflections of the parabolic subgroup $S_3^4$, whose longest
element is $x$. Thus only $D_x$ contributes to the coefficient of
$\delta_x$. In the divided-difference basis the coefficient of $D_x$ is a polynomial over $\Z$. With $\deg X_i=1$, the mask operator and $D_x$ both have degree $-12$, so this polynomial is an integer. We can therefore
find it by evaluating the ratio of the two $\delta_x$ coefficients
at any point with distinct coordinates. At $X_i=i$ the $\delta_x$ coefficient is $-3/16$ for the mask
and $1/16$ for $D_x$. The entire middle form is therefore $(-3)$. Up to sign we recover the three orientations of the middle red graph
in \autoref{fig:first-counts}.
\end{example}

\begin{example}[Three flowers]\label{ex:three-flower-form}
Mark both joins below. Take the aligned cut with clockwise boundary
word $122121211221122112211221$. Here $x$ reverses six consecutive triples and
\[
       w=(6,9,2,12,3,4,5,14,1,18,7,8,15,16,10,17,11,13).
\]
Their lengths are $18,46$ and the upper shape is $(9,7,2)$.
Use the reduced word
\[
\begin{aligned}
 &s_{13:17}\,s_{11:15}\,s_{16:15}\,s_{10:13}\,s_{14:12}\,s_{8:11}\\[-2pt]
 &\qquad{}\cdot s_{7:10}\,s_{5:1}\,s_{6:3}\,s_{2:3}\,s_{7:5}\,s_{4:8}.
\end{aligned}
\]
Again there is one defect-zero mask at $x$, with no $\mathtt{D}1$. Its divided differences are indexed by simple reflections in $S_3^6$, whose longest element is $x$. The mask operator has degree $-18$, so the polynomial coefficient of $D_y$ has degree $\ell(y)-18$. Thus all terms with $y<x$ vanish and the operator is an integer multiple of $D_x$. It sends $\prod_{j=0}^5 X_{3j+1}^2X_{3j+2}$ to $4$, and
$D_x$ sends it to $1$. Hence the entire middle form is $(4)$.
The mask and the evaluation are checked over $\Z$ in
\texttt{pruned\_flag\_masks.py}.
\end{example}

\begin{remark}
For an ordinary chain of $n\ge2$ flowers, every cut gives at least $\lceil(n-1)/6\rceil$
boxes in the third row of the upper tableau. To see this, let
$c_1\ge c_2\ge c_3$ be the signed column heights after $r=3(n+1)$
legs. The opposite boundary sector has depth $h=c_1-c_3$. The
longest and shortest flag rows have lengths $t+h$ and $t$, where
$t=r-c_1$, so $D\le3t+2h$. Each boundary sector is at most two dual
edges from a flower center and consecutive centers are two edges
apart. Thus $h\le2(n+1)$. At most $r/2+1$ of the first $r$ weights
are two, giving $D\ge3r/2-1$. Combining the two bounds gives the
claim.
\end{remark}

\subsection{What the integral local form remembers}\label{sub:local-form}

The coefficient in \autoref{cor:chain-flag-coefficient}
cannot tell $(p)$ from $(p^2)$. Can we still see the difference on
the flag side? For this we keep track of all the scalars we can
get by going from the lower object to the upper one and back.

Fix a prime $p\mid\lambda$, where $(\lambda)$ is the one-by-one matrix of the full degree-zero pairing of $U$ with $R$, and the aligned labels $x,w$ of
\autoref{prop:fixed-parabolic-correction}. Work over $\mathcal O=\Z_p$
with fraction field $K=\mathbb Q_p$. Write $C_x$ for the Schubert cell
in its closure $X_x$. Write $\mathrm{Fl}_D$ for the full flag variety.
In $Y=\mathrm{Fl}_D\setminus(X_x\setminus C_x)$ the inclusion
$\iota:C_x\hookrightarrow Y$ is closed. We have removed the smaller
cells in $X_x$ so that the lower object is supported on just one
cell. Let $\mathcal E_u(\mathcal O)$
be the indecomposable parity extension for $C_u$. Put
$E=\mathcal E_w(\mathcal O)|_Y$ and let $d=\ell(x)$ be the length of $x$.
We use $\iota^*$ for ordinary restriction to the cell and $\iota^!$ for extraordinary restriction. In the map below, evaluate the degree-$-d$ cohomology sheaves at a point of $C_x$.

\begin{lemma}\label{prop:local-primary-form}
The costalk-to-stalk map
\[
              H^{-d}(\iota^!E)\longrightarrow H^{-d}(\iota^*E)
\]
has one nonzero Smith invariant, generating $\lambda\mathcal O$.
For every $k\ge1$, the invariant $p^k$ occurs in flag size
$O(k\log p)$ with at most three rows in each RSK shape.
\end{lemma}

\begin{proof}
If $\End^0(A)=\mathcal O$, denote by $I(A,B)$ the ideal generated
by degree-zero composites $A\to B\to A$.
For one flower we can see the generator of
$I(R,W)$. On the left are three horizontal slices of the foam.
Read from the bottom up, first $i$ and then $\redfoam$.
\[
\begin{tikzpicture}[line join=round,line cap=round,
    webedge/.style={draw=flowerblue,line width=.71pt},
    slantview/.style={cm={.578,0,.089,.206,(0,0)}},
    every node/.style={font=\small,inner sep=1pt}]
  \def\petalpoints{%
    \begin{scope}[slantview,rotate=\angle,shift={(1.73205,0)}]
      \coordinate (a) at (30:2);
      \coordinate (b) at (-30:2);
      \coordinate (c) at (1.02,.52);
      \coordinate (d) at (1.02,-.52);
    \end{scope}}
  \foreach \angle in {0,60,...,300}{
    \petalpoints
    \foreach \pt in {a,b}
      \draw[black!30,densely dashed,line width=.34pt]
        ([yshift=-1.61cm]\pt)--([yshift=1.61cm]\pt);
    \foreach \lift in {-1.61,1.61}{
      \draw[webedge] ([yshift=\lift cm]a)
        .. controls ([yshift=\lift cm]c) and ([yshift=\lift cm]d)
        .. ([yshift=\lift cm]b);
    }
  }
  \begin{scope}[slantview]
    \foreach \angle in {0,60,...,300}{
      \begin{scope}[rotate=\angle,shift={(1.73205,0)}]
        \filldraw[fill=flowerice,webedge] (30:1)
          \foreach \a in {90,150,210,270,330}{--(\a:1)} --cycle;
        \draw[webedge] (-30:1)--(-30:2) (30:1)--(30:2);
      \end{scope}
    }
    \draw[flowerred,densely dashed,line width=.65pt] (0:1.73205)
      \foreach \angle in {60,120,...,360}{--(\angle:1.73205)};
  \end{scope}
  \foreach \angle in {0,60,...,300}{
    \path[slantview] (\angle:1.73205) coordinate (redvertex);
    \draw[red hexagon vertex] (redvertex) circle[radius=1.45pt];
  }
  \foreach \yy/\lab in {-1.61/R,-.8/i,0/W,.8/{\redfoam},1.61/R}
    \node at (-2.51,\yy) {$\lab$};
  \node[font=\large] at (2.82,0) {$=$};
  \node[font=\large] at (7.94,0) {$+$};
  \foreach \offset/\sense in {5.37/1,10.51/-1}{
    \begin{scope}[xshift=\offset cm]
      \begin{scope}[yshift=.35cm]
        \foreach \angle in {120,60,180,0,240,300}{
          \petalpoints
          \path[left color=flowerblue!30,right color=flowerblue!39,
             middle color=flowerice,draw=flowerblue!60,line width=.44pt]
            (a) .. controls (c) and (d) .. (b) -- ([yshift=.89cm]b)
            .. controls ([yshift=.89cm]d) and ([yshift=.89cm]c)
            .. ([yshift=.89cm]a) --cycle;
          \draw[webedge] (a) .. controls (c) and (d) .. (b);
          \draw[webedge] ([yshift=.89cm]a)
            .. controls ([yshift=.89cm]c) and ([yshift=.89cm]d)
            .. ([yshift=.89cm]b);
        }
      \end{scope}
      \begin{scope}[yshift=-1.33cm,xscale=\sense]
        \foreach \a in {0,60,...,300}{
          \draw[flowerred,line width=.75pt] (\a:.68)--(\a+60:.68);
          \draw[flowerred,line width=.75pt,-{Stealth[length=4pt,width=3.9pt]}]
            (\a:.68)--($(\a:.68)!.64!(\a+60:.68)$);
        }
        \foreach \a in {0,60,...,300}
          \draw[red hexagon vertex] (\a:.68) circle[radius=1.45pt];
      \end{scope}
    \end{scope}
  }
\end{tikzpicture}
\]
Each way round the red ring leaves six strips, one for each arc of
$R$. Thus, up to the common sign, we get $2\,\id_R$. Since $i$
and $\redfoam$ generate the two mixed Hom groups in degree zero,
every such composite is a multiple of this one.
We follow this ideal from the web to the cell.

\smallskip\noindent\textit{The web.}
The lifted modular decomposition of $U$ has a unique summand $M$
containing a generic copy of $R$. All other composites vanish over
$K$, hence over $\mathcal O$. Thus $I(R,M)=I(R,U)=\lambda\mathcal O$.

\smallskip\noindent\textit{The two partial flags.}
Write $P_x,P_w$ for the corresponding integral Dynkin projectives.
The cyclotomic quotient takes these to $R,M$ up to a common shift.
Indeed, over the residue field the quotient gives the projective
cover of the same surviving simple, by adjunction and the
surjection on idempotent endomorphism rings. Projective lifts are
unique \cite[\S2.3]{Wil14}. The two shifts agree because the web
copy of $R$ is unshifted and the generic Dynkin multiplicity
polynomial is $1$. In either direction, lift the homogeneous
matrix entries of a map between $R$ and $M$ in their required degrees,
then multiply by the two degree-zero idempotents.

The contravariant Dynkin equivalence \cite[(3.1)]{Wil14},
restriction to the injective-arrow locus $\mathcal U$ and frame-bundle descent give two-flag objects
$A,B$ from $P_x,P_w$. Write $Q$ for the cyclotomic
quotient with the common grading shift removed, so $Q(P_x)=R$ and
$Q(P_w)=M$. Write $F$ for the contravariant functor to the two flags,
using descent inverse to $q^*[d_q]$ for the frame bundle $q$ of relative
dimension $d_q$. Thus $F(P_x)=A$ and $F(P_w)=B$ in the dense-orbit
normalization.
We need to lift a pair of maps in opposite
directions to the projectives $P_x,P_w$.
\[
\begin{tikzpicture}[>=stealth,
     every node/.style={inner sep=2pt},lab/.style={font=\small}]
  \foreach \pos/\hi/\lo/\titletext/\downmap/\upmap in
    {0/R/M/{webs}/{Q(u)}/{Q(v)},
     5/{P_x}/{P_w}/{KLR projectives}/u/v,
     10/A/B/{two partial flags}/{F(v)}/{F(u)}}{
    \node[lab] at (\pos,.65) {\titletext};
    \node (h\pos) at (\pos,0) {$\hi$};
    \node (l\pos) at (\pos,-1.35) {$\lo$};
    \draw[->] (\pos-.09,-.25) -- (\pos-.09,-1.10)
      node[midway,left,lab] {$\downmap$};
    \draw[->] (\pos+.09,-1.10) -- (\pos+.09,-.25)
      node[midway,right,lab] {$\upmap$};
  }
  \foreach \row in {h,l}{
    \draw[->] (\row5) -- (\row0) node[midway,above,lab] {$Q$};
    \draw[->] (\row5) -- (\row10) node[midway,above,lab] {$F$};
  }
\end{tikzpicture}
\]
On the web side the two
idempotents did the job. On the flag side we use parity, keeping
in mind that $F$ reverses the maps.
Work equivariantly over $\mathcal O$ with the constant pariversity.
Write $E_1,E_2$ for the Dynkin parity complexes corresponding to $P_x,P_w$. The unshifted generic copy at $x$ shows that they are both even or both odd.
For the inclusion $t$ of the complement of $\mathcal U$, the obstruction group
$\Hom(t^*E_1,t^!E_2[1])$ vanishes \cite[Corollary~2.8 and
Proposition~2.11]{JMW14}.
Thus degree-zero maps between the restrictions lift. Interchanging
$E_1$ and $E_2$ gives the other direction.

The support of $A$ pulls back to the
smooth orbit closure for the parabolic longest element $x$ in the
double full flag. Smoothness descends along the flag bundle, so $A$
is the shifted constant sheaf on its support. In particular
$\End^0(A)=\mathcal O$ and $\End^{<0}(A)=0$. Let $S$
be the multiplicity-one top summand of $P_x\otimes K$, corresponding
to the intersection complex of the Dynkin orbit closure labeled by $x$.
It maps to $R_K$ under the quotient by \autoref{lem:dynkin}, and to
$A_K$ under restriction and descent. Since $R_K$ and $A_K$ are
indecomposable, the other summands map to zero on each side.
For $u:P_x\to P_w$ and $v:P_w\to P_x$ of degree zero,
the middle vertical arrow takes the $S,S$ matrix entry over $K$.
It is $c\,\id_S$ since $\End^0(S)=K$. The outer vertical arrows
extend scalars.
\[
\begin{array}{c@{\;}c@{\;}c@{\;}c@{\;}c}
 \Hom^0(R,M)&\twoheadleftarrow&\Hom^0(P_x,P_w)&\twoheadrightarrow&\Hom^0(B,A)\\
 \Hom^0(M,R)&\twoheadleftarrow&\Hom^0(P_w,P_x)&\twoheadrightarrow&\Hom^0(A,B)\\[3pt]
 Q(v)Q(u)&\longleftarrow&vu&\longrightarrow&F(u)F(v)\\
 \big\downarrow &&\big\downarrow &&\big\downarrow\\
 c\,\id_{R_K}&\longleftarrow&c\,\id_S&\longrightarrow&c\,\id_{A_K}.
\end{array}
\]
Both integral composites therefore have the same scalar in
$\mathcal O\subset K$. Lifting a pair of maps from either side gives
both inclusions, so $I(A,B)=I(R,M)=\lambda\mathcal O$.

\smallskip\noindent\textit{The full flag.}
For either refinement $f$, the flag-bundle formula and adjunction
express maps between the pullbacks as sums $\sum_h c_h f^*u_h$.
Here the tautological classes act naturally, $c_0=1$ and the other
$c_h$ have positive degree. A degree-zero map has
$\deg u_h=-\deg c_h$. In a composite any term with
$\deg c_h+\deg c_j>0$ vanishes by $\End^{<0}(A)=0$. Both
refinements therefore preserve the ideal. Fixing the first full
flag gives $I(\mathcal E_x(\mathcal O),\mathcal E_w(\mathcal O))
=\lambda\mathcal O$. Restriction
to $Y$ surjects on mixed maps by the same parity argument. The
lower object there is $\iota_*\mathcal O[d]$, still with scalar
degree-zero endomorphisms.

\smallskip\noindent\textit{The cell.}
By adjunction a scalar composite factors through
$\iota^!E\to \iota^*E$ \cite[\S3.1 and Remark~3.12]{JMW14}. Both
complexes split into shifted constants on $C_x$.
Pick a summand $\mathcal O[d+t]$ of $\iota^!E$
and a summand $\mathcal O[d+s]$ of $\iota^*E$. Going from
$\mathcal O[d]$ through these two summands and back to $\mathcal O[d]$
gives three degrees $t,s-t,-s$ in stabilizer cohomology.
For a nonzero term all three must be nonnegative. They add up to zero, so
$s=t=0$. We are left with a column, the matrix in the lemma and
a row. Taking the column and row to be coordinate vectors picks
out any one entry.
Thus the matrix in the lemma has entry ideal
$\lambda\mathcal O$. Over $K$ the unshifted intersection complex
of $X_x$ contributes an identity block of rank one. Any other nonzero middle block would split
off another copy on $Y$ by adjunction, contrary to the generic
decomposition.
Parity makes both modules free, so the entry ideal gives its
sole nonzero Smith invariant. Taking $n=p^k$ in
\autoref{thm:integer-pairings} gives $\lambda=p^k$.
Using the aligned labels gives the size and row bounds.
\end{proof}

So far we have used the indecomposable parity extension
at $w$. A reduced word for $w$ gives a Bott--Samelson object.
The word can change the other summands, but our summand occurs
once for every choice.

\begin{lemma}\label{cor:integral-local-intersection}
For the aligned binary labels $x<w$ of \autoref{thm:flags}, the
integral middle local intersection form at $C_x$ has a direct
summand $\Z/n\Z$ in its cokernel for every reduced expression of $w$.
\end{lemma}

\begin{proof}
For $p\mid n$ the shifted Bott--Samelson pushforward over $\Z_p$
is parity. The resolution is an isomorphism over $C_w$, so its
restriction there is $\Z_p[\ell(w)]$. This gives exactly one unshifted
copy of $\mathcal E_w(\Z_p)$ \cite[Theorem~4.6 and
Proposition~4.11]{JMW14}. The local form respects the splitting,
so its cokernel has a summand of order $p^{v_p(n)}$ by
\autoref{prop:local-primary-form}. The labels and reduced word are
fixed as $p$ varies. Flat extension of the integral local cochains
gives the same matrix over $\Z_p$. The resulting cyclic summands
in the primary parts of the integral cokernel together give $\Z/n\Z$.
\end{proof}

\begin{remark}
For $j:Y\setminus C_x\hookrightarrow Y$, the same invariant gives
the torsion subgroup $\mathcal O/\lambda\mathcal O$ of
$H^{-d}(\iota^*Rj_*j^*E)$. This follows from the triangle with
$\iota^!E$ and $\iota^*E$, since $H^{-d+1}(\iota^!E)=0$. Here the
coefficient complex on the punctured neighborhood is the parity
extension. The cyclic summand $\Z/n\Z$ in
\autoref{cor:integral-local-intersection} belongs to the Bott--Samelson
cokernel. For the ordinary integral intersection complex on $X_w$,
\autoref{thm:flags} detects $p$-torsion in a stalk or costalk for each
$p\mid n$. Its torsion exponents remain open.
\end{remark}

\subsection{One Schubert variety for many primes}\label{sub:layered}

\begin{figure}[!htb]\centering
\begin{tikzpicture}[x=.18cm,y=.18cm]
\begin{scope}[xshift=0.0cm]
\draw[step=1,gray!25,line width=.13pt] (0,0) grid (15,15);
\fill[black] (0.5,12.5) circle[radius=1.35pt];
\fill[black] (1.5,13.5) circle[radius=1.35pt];
\fill[black] (2.5,14.5) circle[radius=1.35pt];
\fill[black] (3.5,9.5) circle[radius=1.35pt];
\fill[black] (4.5,10.5) circle[radius=1.35pt];
\fill[black] (5.5,11.5) circle[radius=1.35pt];
\fill[black] (6.5,6.5) circle[radius=1.35pt];
\fill[black] (7.5,7.5) circle[radius=1.35pt];
\fill[black] (8.5,8.5) circle[radius=1.35pt];
\fill[black] (9.5,3.5) circle[radius=1.35pt];
\fill[black] (10.5,4.5) circle[radius=1.35pt];
\fill[black] (11.5,5.5) circle[radius=1.35pt];
\fill[black] (12.5,0.5) circle[radius=1.35pt];
\fill[black] (13.5,1.5) circle[radius=1.35pt];
\fill[black] (14.5,2.5) circle[radius=1.35pt];
\node[below] at (7.5,-.3) {$b_5$};
\end{scope}
\begin{scope}[xshift=3.6cm]
\fill[flowerice] (0,0) rectangle (6,15);
\draw[step=1,gray!25,line width=.13pt] (0,0) grid (15,15);
\fill[flowerblue] (0.5,12.5) circle[radius=1.35pt];
\fill[flowerblue] (1.5,13.5) circle[radius=1.35pt];
\fill[flowerblue] (2.5,14.5) circle[radius=1.35pt];
\fill[flowerblue] (3.5,9.5) circle[radius=1.35pt];
\fill[flowerblue] (4.5,10.5) circle[radius=1.35pt];
\fill[flowerblue] (5.5,11.5) circle[radius=1.35pt];
\fill[black] (6.5,3.5) circle[radius=1.35pt];
\fill[black] (7.5,1.5) circle[radius=1.35pt];
\fill[black] (8.5,7.5) circle[radius=1.35pt];
\fill[black] (9.5,0.5) circle[radius=1.35pt];
\fill[black] (10.5,6.5) circle[radius=1.35pt];
\fill[black] (11.5,5.5) circle[radius=1.35pt];
\fill[black] (12.5,4.5) circle[radius=1.35pt];
\fill[black] (13.5,2.5) circle[radius=1.35pt];
\fill[black] (14.5,8.5) circle[radius=1.35pt];
\draw[flowerblue,densely dashed] (6,0)--(6,15);
\node[below] at (7.5,-.3) {$z_{2,5}$};
\end{scope}
\begin{scope}[xshift=7.2cm]
\fill[flowerice] (0,0) rectangle (2,15);
\draw[step=1,gray!25,line width=.13pt] (0,0) grid (15,15);
\fill[flowerblue] (0.5,12.5) circle[radius=1.35pt];
\fill[flowerblue] (1.5,13.5) circle[radius=1.35pt];
\fill[black] (2.5,9.5) circle[radius=1.35pt];
\fill[black] (3.5,7.5) circle[radius=1.35pt];
\fill[black] (4.5,6.5) circle[radius=1.35pt];
\fill[black] (5.5,14.5) circle[radius=1.35pt];
\fill[black] (6.5,0.5) circle[radius=1.35pt];
\fill[black] (7.5,11.5) circle[radius=1.35pt];
\fill[black] (8.5,4.5) circle[radius=1.35pt];
\fill[black] (9.5,3.5) circle[radius=1.35pt];
\fill[black] (10.5,2.5) circle[radius=1.35pt];
\fill[black] (11.5,10.5) circle[radius=1.35pt];
\fill[black] (12.5,1.5) circle[radius=1.35pt];
\fill[black] (13.5,8.5) circle[radius=1.35pt];
\fill[black] (14.5,5.5) circle[radius=1.35pt];
\draw[flowerblue,densely dashed] (2,0)--(2,15);
\node[below] at (7.5,-.3) {$z_{3,5}$};
\end{scope}
\end{tikzpicture}
\caption{Two strata in $Y_5$. The shaded prefix agrees with $b_5$.
The web prescribes the relative order of the remaining dots. In
each panel, column $i$ records the value in position $i$, counted
from below.}\label{fig:layered}
\end{figure}
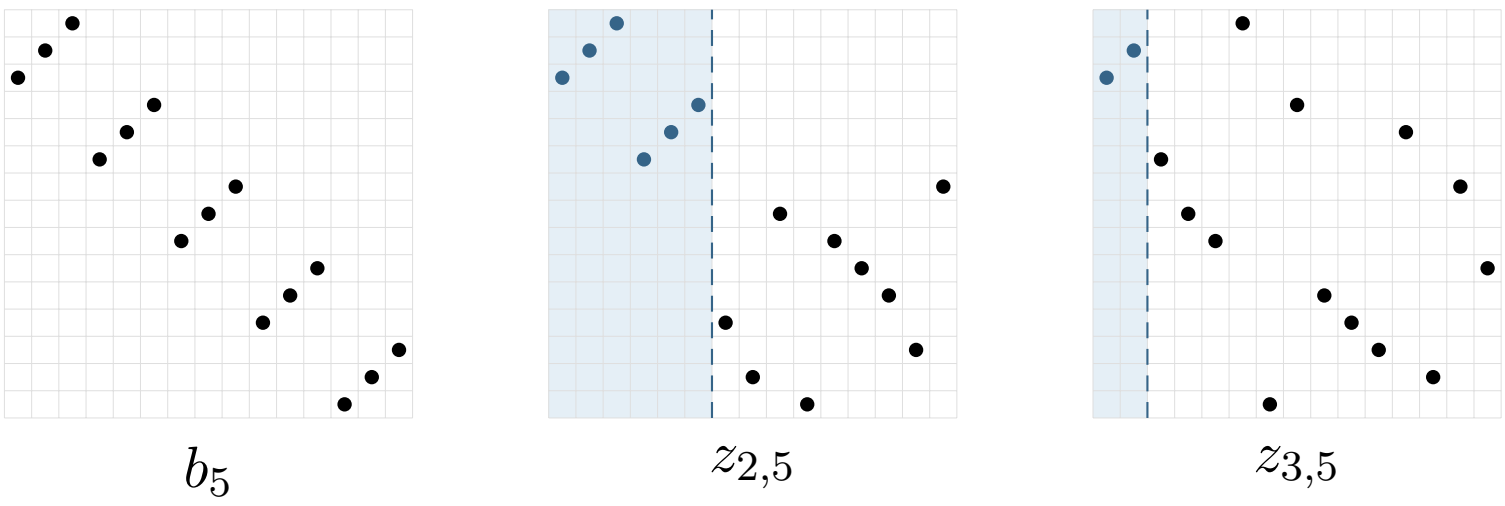

In $S_{3k}$, let $b_k$ list the increasing triples
$(3k-2,3k-1,3k),\ldots,(1,2,3)$ in decreasing block order. Put
$Y_k=X_{b_k}$. The first panel in \autoref{fig:layered} shows
$b_5$. The construction below fits both examples in $Y_5$
using aligned cuts. Keeping its first six entries leaves room for
the one-flower stratum in $S_9$. Keeping its first two leaves room for
the two-flower stratum in $S_{13}$, using cut $b$ in
\autoref{fig:flag-two-cuts}. Their multiplicities in the reduction of
the same integral intersection complex detect $2$ and $3$, respectively.

Write $\mathrm{IC}_A(u)$ for the perverse middle intersection
complex of $X_u$ over $A$. Write $[M:L]$ for the multiplicity of a simple object $L$ in a perverse sheaf $M$ and $\otimes^{\mathbf L}$ for derived tensor product.

\begin{lemma}\label{thm:layered}
For $k\ge8$ and $2\le n\le 2^{\lfloor k/4\rfloor}+1$ there is
an explicit $z_{n,k}<b_k$ such that, for every prime $p$,
\[
 [\F_p\otimes_{\Z}^{\mathbf L}\mathrm{IC}_{\Z}(b_k):
                \mathrm{IC}_{\F_p}(z_{n,k})]=\mathbf{1}_{p\mid n}.
\]
\end{lemma}

\begin{proof}
Write $d(t)=t^{-1}w_0$, where $w_0$ is the longest permutation
in the symmetric group containing $t$. Evaluation at $1$ forgets
the grading shifts. Achar and Riche's decomposition formula gives
\[
 [\F_p\otimes_{\Z}^{\mathbf L}\mathrm{IC}_{\Z}(d(u)):
             \mathrm{IC}_{\F_p}(d(v))]
       = \bigl([\cw_u]\,{}^p\cw_v\bigr)(1).
\]
Indeed, their parity entry $(a,b)$ sums shifts for $a^{-1},b^{-1}$
and equals the projective entry $(aw_0,bw_0)$. The projective
matrix is the transpose of the intersection-complex matrix
\cite[\S2.7 and Theorem~2.6]{AR16}. All primes are good for
$\mathrm{GL}_D$ and flat extension to $\Z_p$ commutes with middle
extension.

Take the aligned binary pair $x<w$ in $S_D$ from
\autoref{thm:flags}, with $2r$ signed legs and $D=\lfloor3r/2\rfloor$. The formula and
\autoref{cor:chain-flag-coefficient} give the required multiplicity
in $X_{d(x)}$. Since $d$ reverses Bruhat order, the matching now
tells us which Schubert variety to take. The web tells us where
to look inside it.

For cut $b$ in \autoref{fig:flag-two-cuts}, turn each dot
picture a quarter turn counterclockwise.
\[
\begin{tikzpicture}[x=.222cm,y=.222cm,line cap=round,
    every node/.style={font=\small,inner sep=1pt}]
  \foreach \offset/\permname/\permvals in
    {0/x/{3,2,1,6,5,4,9,8,7,12,11,10,13},
     36/w/{9,3,5,6,7,1,11,12,2,13,4,8,10}}{
    \begin{scope}[shift={(\offset,0)}]
      \foreach \turn/\pos/\lab in {0/0/{\permname},90/20/{d(\permname)}}{
        \begin{scope}[shift={(\pos,0)}]
          \node[anchor=base] at (6.5,-1.8) {$\lab$};
          \begin{scope}[rotate around={\turn:(6.5,6.5)}]
            \fill[flowerpale] (12,0) rectangle (13,13);
            \draw[step=1,flowerblue!27,line width=.22pt] (0,0) grid (13,13);
            \draw[flowerblue!62,line width=.4pt] (0,0) rectangle (13,13);
            \foreach \val [count=\col] in \permvals {
              \ifnum\col=13
                \fill[lava] (\col-.5,\val-.5) circle[radius=2.1pt];
              \else
                \fill[flowerblue] (\col-.5,\val-.5) circle[radius=1.55pt];
              \fi
            }
          \end{scope}
        \end{scope}
      }
      \node at (16.5,7.8) {$90^\circ$};
      \draw[flowerred,line width=.75pt,-{Stealth[length=4.6pt,width=4.2pt]}]
        (14.35,6.6) arc[start angle=-135,end angle=-45,radius=3.04];
    \end{scope}
  }
\end{tikzpicture}
\]
The last column becomes the top row. In general, the dot
$(i,t(i))$ moves to $(D+1-t(i),i)$. For instance, $w(13)=10$
gives $d(w)(4)=13$. It remains to find room for $D$ letters.

For $n\ge4$, if $j$ is the bit length of $n-2$,
then $2r\le16j-2$ and $j\le\lfloor k/4\rfloor$. Hence
$D\le12j-2\le3k$. For $n=2,3$ our chosen cuts give $D=9,13$,
respectively, so these two examples fit already at $k=5$.

It remains to fit this pair in $Y_k$. The last $D$ entries of
$b_k$ have relative order $d(x)=xw_0$, since the aligned lower label $x$ is an involution.
This relative order consists of an increasing block of size $D\bmod3$
followed by increasing triples in descending block order. Keep the first $3k-D$ entries of $b_k$ and put its remaining
values in relative order $d(w)$. This is $z_{n,k}$.
For instance, in the last panel of \autoref{fig:layered} we
keep $13,14$. The unused values are $1,\ldots,12,15$, so the red
dot of $d(w)$ ends up in column $6$ at height $15$.

Project to the partial flag of the first $3k-D$ steps. The common
prefix determines a cell $C$ open in the image of $Y_k$.
Unipotent echelon representatives transport the fiber over the
coordinate flag to each point of $C$. At that flag the unused coordinate
indices identify the dense fiber cell with $C_{d(x)}$. Taking its
closure in the fiber gives the stratified product $C\times X_{d(x)}$
over $C$.
The cell of $z_{n,k}$ corresponds to $C\times C_{d(w)}$.
Thus the restriction of $\mathrm{IC}_{\Z}(b_k)$ is the pullback
from $X_{d(x)}$, shifted by $\dim C$. Exact restriction preserves
the multiplicities of the surviving simple strata.
\end{proof}

\begin{lemma}\label{cor:many-constituents}
Let $k\ge8$ and $M=2^{\lfloor k/4\rfloor}+1$. For each prime
$p\le M$, the reduction of $\mathrm{IC}_{\Z}(b_k)$ has at least
$\lfloor M/p\rfloor/10$ distinct multiplicity-one constituents.
The characteristic cycle of the ordinary complex intersection
cohomology $D$-module of $Y_k$ has at least $c\,2^{k/4}$
distinct irreducible components, for an absolute $c>0$.
\end{lemma}

\begin{proof}
Integers with distinct sets of prime divisors give distinct strata
by \autoref{thm:layered}. Just reduce at a prime dividing exactly one of them. Take $n=pt$, with
$t\le L=\lfloor M/p\rfloor$ squarefree and prime to $p$.
Discard multiples of $p$ and of prime squares $q^2$ for $q\ne p$.
There remain at least
\[
 L\big(1-\tfrac1p-\sum_{q\ne p}q^{-2}\big)
 \ \ge\ L\big(\tfrac34-\sum_{j=2}^{\infty}j^{-2}\big)>L/10
\]
choices, since $(p-1)/p^2\le1/4$. Their prime divisor sets are
distinct. For $p=2$, the corresponding conormal closures occur
in the characteristic cycle with at least the modular decomposition
multiplicity \cite[Theorem~2.1]{VW13}.
\end{proof}

\begin{remark}
The $t$-fold Kashiwara--Saito product also has at least $2^t$
conormal components \cite{KS97,VW13}. Here the stratum in $Y_k$
records all prime divisors of $n$. The choice of triples matters:
if a permutation $u$ has no increasing subsequence of length three,
$x=w_0u^{-1}$ avoids $321$. By \autoref{rem:three-row-threshold}
and the decomposition formula,
\[
 [\F_p\otimes_{\Z}^{\mathbf L}\mathrm{IC}_{\Z}(u):\mathrm{IC}_{\F_p}(z)]
       =\delta_{u,z}.
\]
In particular reversing the order of increasing pairs gives
simple reduction at every prime.
\end{remark}

\subsection{Lusztig's and James's conjectures}\label{sub:lusztig-james}

The web gives a specified coefficient for a pair of permutations
whose RSK shapes have at most three rows.
For the comparison with Williamson we can forget the
permutations and just keep the integer. For James we will use
both permutations to write down a particular adjustment matrix
entry.

Take an ordinary chain of
$n$ flowers, with $r=3(n+1)$ matched boundary pairs. For $n\ge3$, write the end vectors in \eqref{eq:transfer} as rows
or columns of the squares of the top and bottom transfer matrices. The count is then a matrix entry of a
word of length $n+1$ in those two matrices. For $n=1,2$ take the upper-right
entry of the square or cube of the top matrix, respectively. Williamson realizes these
entries up to sign as rank-one Bott--Samelson forms in flag size
$3n+8$ \cite[\S6.2]{Wil17}. Together with congruence expansion
this gives a Bott--Samelson cokernel with a summand $\Z/n_0\Z$ in
flag size $O(\log n_0)$ for every $n_0\ge2$. Indeed, the scalar $\lambda$
in \autoref{cor:log-prime} satisfies $v_p(\lambda)=v_p(n_0)$ at each
$p\mid n_0$, so $\Z/n_0\Z$ splits off $\Z/\lambda\Z$. For $n_0=p$ prime,
\cite{BT26} gives $p$-torsion in flag size $O(\log p)$.

\begin{example}
For the Fibonacci prime $F_{47}=2\,971\,215\,073$, the $45$ flowers give
flag size $207$. Williamson's size is $143$. For the equioriented
comparison, forking gives $414$ positive legs. The dimension-vector
entries $3\min(i,138)-i$ for $1\le i<414$ sum to flag size $57\,132$
\cite{LM98}. Two smaller aligned cuts illustrate the binary
construction:
\[
 \begin{array}{c|c|cc|c|c}
 \text{absolute pairing }\lambda&D&\ell(x)&\ell(w)&\text{RSK shape of }w&
       \text{primes with }[\cw_x]\,{}^p\cw_w=1\\ \hline
 6&25&24&82&(12,8,5)&2,3\\
 13&42&42&172&(18,14,10)&13
 \end{array}
\]
For $6$, the doubled rail in \autoref{fig:intro-six} changes
$(2,1)$ to $(4,1)$ and closing gives $4+2=6$. From the marked cut the
first two legs have weights $1,2$. The depths go $0,1,0$ in the
matching and $0,1,2$ in the web. The rule of
\autoref{ex:flag-braden} puts $1$ in column one of both tableaux
and $2$ in columns two and three for the matching, one and two for
the web. Reading the remaining legs the same way and applying
\autoref{lem:rectangle-two-rsk} gives the two permutations in
\autoref{ex:intro-six}. To check the order of the flags, the intervals
$[1,32]$ and $[2,33]$ have multiplicities $1$ and $0$ in this web.
These are entries $(1,2)$ and $(2,1)$ of the relative-position matrix,
with left flag increments indexing its rows. The second row of the table uses the $56$ legs of
\autoref{fig:binary}. Both cuts are specified in \texttt{binary\_flags.py}.
\end{example}

\begin{proof}[Proof of \autoref{cor:james}]
Since $ {}^p\cw_w\ne\cw_w$, Williamson's criterion gives the
failure of Lusztig's conjectured bound for $p>D$
\cite[Proposition~7.2]{Wil17}. For James assume $p>D(D-1)/2$ and put
\[
 \rho_D=(D-1,\ldots,0),\qquad
 \sigma=(p-1)\rho_D,\qquad \eta_t=(\sigma+t w_0\rho_D)'
 \quad(t\in S_D),
\]
where $w_0$ is the longest permutation in $S_D$ and the prime conjugates the partition. The partitions $\eta_t$ index the decomposition entries below.
Write $h_{x,w}(v)$ and \({}^ph_{x,w}(v)\) for the coefficients of the
standard basis element $H_x$ in $\cw_w$ and \({}^p\cw_w\), respectively.
In the $p$-restricted convention, Ringel duality and the Schur functor identify the
decomposition numbers with costandard row $\eta_s$ and simple column
$\eta_t$ as $(\mathcal D_0)_{\eta_s,\eta_t}=h_{s,t}(1)$ and
$(\mathcal D_p)_{\eta_s,\eta_t}={}^ph_{s,t}(1)$ for $s,t\in S_D$ \cite[\S8]{Wil17}.
The extra summand at $x$ contributes $h_{x,x}(1)=1$ and the remaining
contributions are nonnegative. This already detects a change of
decomposition number. But taking the coefficient of $H_x$ can
pick up other summands as well. The adjustment matrix isolates the contribution of $\cw_x$.

The beta numbers (abacus bead positions)
$p(D-i)+t^{-1}(i)-1$ for $\eta_t'$ slide to $0,\ldots,D-1$.
Thus the partitions have empty $p$-core and block weight $D(D-1)/2$.
For $t\in S_D$, the $p$-quotient of $\eta_t$ has a column
$(1^{D-t(j)})$ on runner $D-j$ for $1\le j\le D$ and is empty elsewhere
(runners numbered from zero, with a multiple of $p$ beads).
Passing from $D$ to $p$ beads moves runner $j-1$ to $p-D+j-1$,
which conjugation sends to $D-j$.

To illustrate the runner numbering, take Braden's
$w=46718235$ and $p=29$. We show only runners $0$ to $7$.
Slide each bead up to get the core. The number of steps gives
the height of the corresponding column on the right.
\[
\begin{tikzpicture}[x=.655cm,y=.357cm,line cap=round,
    every node/.style={font=\scriptsize,inner sep=.8pt}]
  \node[font=\small] at (3.5,2.45) {$\eta_w'$ \ (eight beads)};
  \node[font=\small] at (14.65,2.45) {$29$-quotient of $\eta_w$};
  \node[anchor=east] at (-.65,1.05) {runner};
  \node[anchor=east] at (10.5,1.05) {runner};
  \foreach \level in {0,...,7}
    \node at (-.93,-\level) {$\level$};
  \foreach \hgt [count=\j from 0] in {4,2,1,7,0,6,5,3}{
    \def\ink{flowerblue}\def\tint{flowerice}
    \ifnum\j=5 \def\ink{lava}\def\tint{lava!9}\fi
    \pgfmathtruncatemacro{\qrun}{7-\j}
    \node[text=\ink] at (\j,1.05) {$\j$};
    \draw[flowerblue!45,line width=.48pt] (\j,.3)--(\j,-7.28);
    \foreach \r in {0,...,7}
      \filldraw[fill=white,draw=flowerblue!50,line width=.36pt]
        (\j,-\r) circle[radius=1.12pt];
    \ifnum\hgt>0
      \draw[\ink,line width=.62pt,-{Stealth[length=3.7pt,width=3.3pt]}]
        (\j+.24,-\hgt)--(\j+.24,0);
    \fi
    \fill[\ink] (\j,-\hgt) circle[radius=2.65pt];
    \begin{scope}[shift={(11.15+\qrun,0)}]
      \node[text=\ink] at (0,1.05) {$\qrun$};
      \ifnum\hgt=0
        \node[text=\ink] at (0,0) {$\varnothing$};
      \else
        \foreach \boxnum in {1,...,\hgt}
          \draw[fill=\tint,draw=\ink,line width=.45pt]
            (-.273,1.5-\boxnum) rectangle ++(.546,-1);
      \fi
    \end{scope}
  }
\end{tikzpicture}
\]
Follow $w(6)=2$ again. The bead on runner $5$ sits $8-2=6$
steps down, at position $6\cdot29+5$. Passing to $29$ beads
moves it to runner $5+(29-8)=26$. Conjugation puts the column
of six boxes on runner $28-26=2$.

Why can we restrict the product $\mathcal D_p=\mathcal D_0 A$,
with adjustment matrix $A$, to our list? By triangularity, only
partitions between the two labels in dominance order can intervene.
These labels form a dominance interval in the block. Indeed, the conjugate of
an intervening partition has at most $D$ parts, and its $D$ beta numbers
$b_1>\cdots>b_D$ have residues $0,\ldots,D-1$ in some order.
Since the residues sum to $D(D-1)/2<p$, dominance bounds on each partial sum give
$\sum_{i=1}^k\lfloor b_i/p\rfloor=\sum_{i=1}^k(D-i)$.
Taking differences gives $\lfloor b_i/p\rfloor=D-i$, as required.
We can therefore compare the two products on
this list. Expand first in the ordinary KL basis and then take
the coefficient of $H_s$ at $v=1$.
\[
 {}^ph_{s,t}(1)=\sum_{u\in S_D} h_{s,u}(1)
       \bigl([\cw_u]\,{}^p\cw_t\bigr)(1).
\]
The first factor is the $(\eta_s,\eta_u)$ entry of $\mathcal D_0$.
Comparing with $\mathcal D_p=\mathcal D_0 A$ gives the second
factor as the $(\eta_u,\eta_t)$ entry of $A$. In particular,
\[
 A_{\eta_x,\eta_w}=\bigl.([\cw_x]\,{}^p\cw_w)\bigr|_{v=1}=1.
\]

For $n=p$ with $p-2$ of bit length $j$, we have $D\le12j-2$.
At $j=15$ already $2^{14}>\binom{178}{2}$. Each successive
doubling of $2^{j-1}$ exceeds the growth factor of
$\binom{12j-2}{2}$. The case $j=14$ also gives the inequality
for $p\ge2^{14}$, completing the proof of \autoref{cor:james}.
\end{proof}

\begin{example}
The $45$-flower prime satisfies $\binom{207}{2}=21\,321<F_{47}$.
For a smaller James example take $17$ flowers with marks
\texttt{TBTBTBTTBTTBTBTB}. Here \texttt{T} marks the upper shared face and \texttt{B} the lower one. The row before the final bottom rung is
$(773,1263)$, giving the prime $3299$. Now $D=81$ and
$\binom{81}{2}=3240<3299$. Here $x,w\in S_{81}$, while
$\eta_x,\eta_w$ are partitions of $10\,688\,760$.
At the first aligned cut $(\ell(x),\ell(w))=(81,283)$ and
$\operatorname{sh}(w)=(45,26,10)$. For instance, $x$ starts with $3,2,1$.
So in the $3299$-quotient of $\eta_x$ the runners $80,79,78$
carry columns of heights $78,79,80$, respectively. The program \texttt{james\_partitions.py}
prints the two partitions as distinct parts with multiplicities.
\end{example}

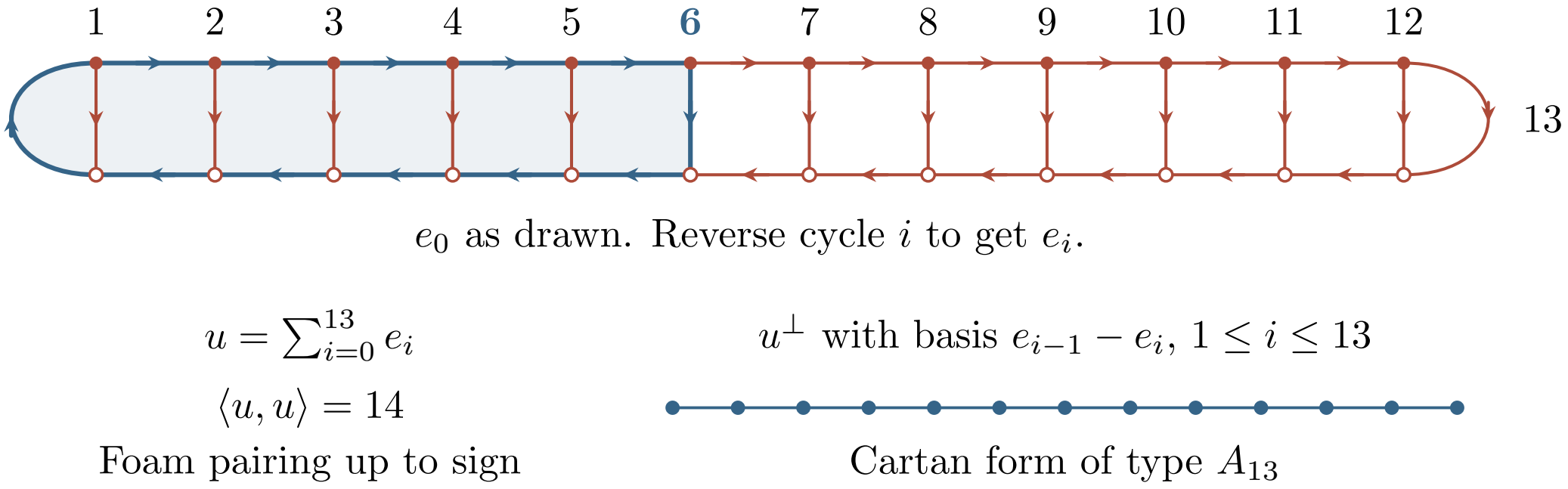
\begin{figure}[!htb]
\centering
\begingroup
\definecolor{speyergraph}{HTML}{AD4B39}
\definecolor{speyercycle}{HTML}{356488}
\begin{tikzpicture}[
  x=1.04cm,y=1.04cm,font=\small,line cap=round,line join=round,
  graph/.style={draw=speyergraph,line width=.76pt},
  cycle/.style={draw=speyercycle,line width=1.16pt},
  direction/.style={-{Stealth[length=3.9pt,width=3.55pt]}},
  topvertex/.style={circle,inner sep=0pt,minimum size=3.25pt,fill=speyergraph},
  bottomvertex/.style={topvertex,fill=white,draw=speyergraph,line width=.66pt},
  root/.style={circle,inner sep=0pt,minimum size=3.55pt,fill=speyercycle}
]
\foreach \i in {1,...,12}{
  \coordinate (t\i) at ({\i-1},.47);
  \coordinate (b\i) at ({\i-1},-.47);
}
\fill[speyercycle!9]
  (t1) -- (t6) -- (b6) -- (b1)
  .. controls (-.95,-.47) and (-.95,.47) .. (t1) -- cycle;
\foreach \i [evaluate=\i as \j using int(\i+1)] in {1,...,11}{
  \ifnum\i<6 \def\railstyle{cycle}\else \def\railstyle{graph}\fi
  \draw[\railstyle] (t\i) -- (t\j) (b\j) -- (b\i);
  \draw[\railstyle,direction] ($(t\i)!.34!(t\j)$) -- ($(t\i)!.57!(t\j)$);
  \draw[\railstyle,direction] ($(b\j)!.34!(b\i)$) -- ($(b\j)!.57!(b\i)$);
}
\foreach \i in {1,...,12}{
  \ifnum\i=6 \def\rungstyle{cycle}\else \def\rungstyle{graph}\fi
  \draw[\rungstyle] (t\i) -- (b\i);
  \draw[\rungstyle,direction] ($(t\i)!.34!(b\i)$) -- ($(t\i)!.57!(b\i)$);
}
\draw[cycle] (b1) .. controls (-.95,-.47) and (-.95,.47) .. (t1);
\draw[cycle,direction] (-.7125,-.14) -- (-.7125,.025);
\draw[graph] (t12) .. controls (11.95,.47) and (11.95,-.47) .. (b12);
\draw[graph,direction] (11.7125,.14) -- (11.7125,-.025);
\foreach \i in {1,...,12}{
  \node[topvertex] at (t\i) {};
  \node[bottomvertex] at (b\i) {};
  \ifnum\i=6
    \node[text=speyercycle] at ({\i-1},.82) {\bfseries \i};
  \else
    \node at ({\i-1},.82) {\i};
  \fi
}
\node[anchor=west] at (11.87,0) {13};

\node at (5.5,-.99)
  {$e_0$ as drawn. Reverse cycle $i$ to get $e_i$.};

\node at (1.8,-1.82) {$u=\sum_{i=0}^{13} e_i$};
\node at (1.8,-2.43) {$\langle u,u\rangle=14$};
\node at (1.8,-2.9) {Foam pairing up to sign};

\node at (8.15,-1.82) {$u^\perp$ with basis $e_{i-1}-e_i$, $1\le i\le13$};
\draw[speyercycle,line width=.72pt] (4.85,-2.43) -- (11.45,-2.43);
\foreach \i in {0,...,12}
  \node[root] at ({4.85+.55*\i},-2.43) {};
\node at (8.15,-2.9) {Cartan form of type $A_{13}$};
\end{tikzpicture}%
\endgroup
\caption{The contracted red graph of the all-top chain of thirteen flowers.
The downward route $i$ determines a directed cycle, shown in blue for $i=6$.
Leaving the arrows as drawn or reversing one cycle gives the fourteen
fitting orientations.}
\label{fig:speyer-flower-lattice}
\end{figure}

\begin{example}
Speyer's characteristic-$7$ counterexample to James's conjecture
for the Hecke algebra of $S_{24}$ at a primitive fourth root of unity
comes from a Specht module Gram matrix
\cite[Theorem~1.1 and \S3]{Spe26}.
This example lies outside our James family, which has quantum characteristic $p$.

After deleting its six zero rows and columns, Speyer's Gram matrix is
integrally congruent to the negative Cartan matrix of type $A_{13}$.
Take the fourteen fitting orientations of the all-top chain of thirteen
flowers as an orthonormal basis. Their sum has squared norm $14$, the
absolute value of the foam pairing, and its orthogonal complement is
the $A_{13}$ root lattice. See \autoref{fig:speyer-flower-lattice}.

When the quantum characteristic equals $p$, the smallest examples known to Mathas are two for
$S_{44}$ in characteristic seven, both of block weight six \cite{Matxx}. These 
don't seem to arise from our construction.
\end{example}

\subsection{Optimal torsion explosion and some proliferation via flowers}\label{sec:better}

So far we have grown flowers along a chain. We can also branch, or
add whole layers of hexagons and fill a patch of the plane.
\autoref{fig:where-flowers-grow} shows what this buys us. A strip can be
made entirely of hexagons and have no complete flowers. A honeycomb
disk of radius $L$ has $1+3L(L+1)$ bounded faces and $6(L+1)$ boundary
legs. Spacing the centers a fixed distance apart gives
$\Theta(L^2)$ disjoint flowers.

\figureweb[!htb]{.62}{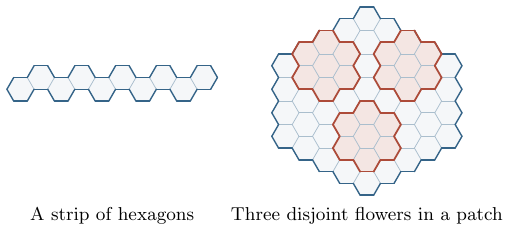}
{Where the flowers grow}
{Each cell depicts a bounded face. The strip has no complete flower.
The patch has three disjoint flowers, outlined in red.}
{fig:where-flowers-grow}

The same geometry occurs more generally. For a connected non-elliptic
web with $b$ legs, Euler's formula and trivalence give
\[
 d_\infty+\sum_{f\text{ bounded}}\big(d(f)-6\big)=4b-6,
\]
as in \autoref{prop:size}. Here $d(f)$ is the number of sides of $f$
and $d_\infty$ is the length of the outer face walk. Each nonhexagon
has at least eight sides, so their total perimeter and $d_\infty$
are both $O(b)$. Thus only $O(b)$ faces are nonhexagons or touch a
nonhexagon or the boundary. With $\Theta(b^2)$ bounded faces, the
remaining faces contain $\Theta(b^2)$ disjoint flowers.

The first gain is in the size of the pairing for a given boundary.
In \autoref{fig:torsion-explosion-optimization}, both arrangements have
seven cells and give webs with $48$ legs. The chain reaches $34$ and
the branched patch gives $41$ by \autoref{lem:polygon-closure}.

\figureweb[!htb]{.87}{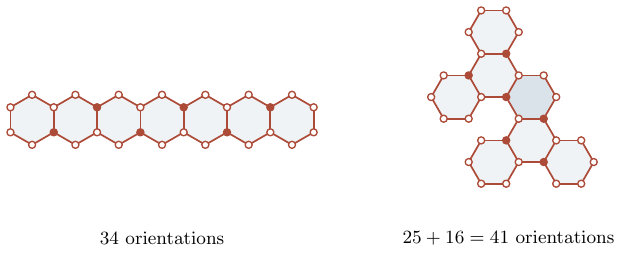}
{Seven cells in a chain and in a branched patch}
{Two marked dissections with the same boundary cost. On the right,
the two states of the shaded middle cell give $25$ and $16$ fitting
orientations. Filled vertices need two outgoing arrows, open vertices one.}
{fig:torsion-explosion-optimization}

How far can the boundary savings go? Williamson attains primes
exponential in the flag size \cite[\S6.2 and Appendix~A]{Wil17}.
An odd prime dividing an exact red graph scalar is at most $2^{b-2}$
by \autoref{prop:size}. This leaves room to improve the constant
within the scalar construction. The disk suggests a different scale:
its disjoint flowers already give a foam composite of size
$2^{\Theta(L^2)}$, entirely from factors of two.
The catch is that we have computed one composite.
As in \autoref{sub:local-form}, we need to know what happens to the
rank of the full pairing modulo $p$.
Could overlapping reductions through the same lower label give a
nonzero Smith invariant of the full integral pairing with a prime
divisor $p\ge\exp(cL^2)$ for some $c>0$ and arbitrarily large $L$?
If such a rank drop transferred to flags of size $O(L)$, it would give
flag size $O(\sqrt{\log p})$ along those primes, improving the order
attained by Williamson's examples. Such examples would give, along the same primes, counterexamples to
Lusztig's bound for $\SL_D$ with $D=O(\sqrt{\log p})$ and to James's
conjecture in $S_{k}$ on $k=O(p\log p)$ letters, by the argument
in \autoref{sub:lusztig-james}.

\begin{lemma}\label{L:Optimal}
The square-root-log scale would be optimal in order for almost all primes.
\end{lemma}

\begin{proof}[Proof sketch]
One reduced word per permutation in $S_d$ gives at most $(d!)^2$
pairs of labels, each with at most $d(d-1)+1$ grading blocks
since the defect is bounded in absolute value by the word length. Their ranks in all shifts detect the torsion
primes \cite[\S3, Lemma~3.4]{JW17}. Their dimensions are at most
$2^{d(d-1)/2}$. In the localized subexpression basis for a reduced
word for the lower label $x$, only the all-ones subexpression gives $x$.
Maps through lower labels vanish on this summand and the identity acts by one,
so the diagonal entry of a degree-zero leaf composite there is its integral local-form entry.
At the specialization $X_i=i$ of the nil Hecke polynomial coordinates, all roots have absolute value
between $1$ and $d-1$. Each localized generator acts on at most three
strands and its fixed local matrix has only roots in the denominators,
so its matrix has row sums of absolute values bounded by $d^{O(1)}$. A light leaf uses $O(d^2)$ steps, for each of which we may
choose $O(d^4)$ braid moves by \cite{AD10}. For two leaves of opposite
degrees, multiplying the row norms bounds this entry by $d^{O(d^6)}$.
Every rank-dropping prime divides a
chosen nonzero minor of maximal rank. One such minor per block
suffices. If its determinant is $m$, at most $\log_2|m|$ primes
can lower the rank of that block. Hadamard's inequality and
summing over $d\le D$ give at most $2^{D(D-1)/2+O(D\log D)}$
torsion primes through flag size $D$. For $D=\lfloor c\sqrt{\log X}\rfloor$ with $c>0$ small,
this is $o(X/\log X)$. Hence for a density-one set of primes $p$,
Schubert $p$-torsion requires flag size at least $c\sqrt{\log p}$.
\end{proof}

One can already do this count for full degree-zero foam pairings
with a matching. For each signed boundary on $b$ legs there are at most
$3^b$ non-elliptic webs \cite{Kup96}. Their mixed closures with matchings
have $O(b^2)$ edges, as in the proof of \autoref{cor:optimal-web}.
Circle, digon and square removal give at most $2^{O(b^2)}$ basis foams,
each built in $O(b^2)$ steps. To read off an entry up to sign, close
the composite with two dots on each matching circle. Cutting the
$O(b^2)$ necks leaves at most $2^{O(b^2)}$ terms, each $0$ or $\pm1$
by the sphere and theta relations. The same minor count now gives
at most $2^{O(b^2)}$ rank-dropping primes through $b$ legs, hence
the same square-root lower bound for almost all primes.

In another direction, for a fixed prime $p$, \cite{BT26} show that the proportion of Schubert
varieties carrying $p$-torsion tends to one. That paper starts
with a torsion example in flag size $m=O(\log p)$. In type $A$, the
block argument therein bounds the exceptional proportion in $S_D$ by
$(1-1/m!)^{\lfloor D/m\rfloor}$.
A smaller planar example would improve that estimate. So would finding
$s$ distinct upper labels carrying $p$-torsion at the same size $m$,
since each block would then have $s$ chances to match and $1/m!$ would
become $s/m!$.

Packing a disk suggests looking within one Schubert variety as well.
Can these flowers give $2^{cL^2}$ cyclic $2$-primary summands in one
degree of an integral intersection cohomology stalk or costalk at flag
size $O(L)$? The next step is to see which contributions survive in
the full integral pairings and then in intersection cohomology. We
leave the planar questions open.

\section{From flowers to large change-of-basis coefficients}\label{sec:honeycomb}

What happens if we leave the flowers in the honeycomb?
Reducing $k$ disjoint flowers and composing with the reflection
gives one scalar $\pm2^k$. Here we want $2^k$ summands of the
same web. In each disk we can take the matching or its complement.
Can some of these choices give zero when we glue the disks back in?
The remaining sections are close to
\cite{G26b,G26a}.

\subsection{One projector for each subset}

Index the hexagons by axial coordinates $(u_1,u_2)$. The honeycomb disk $H_L$ consists of
those with $\max(|u_1|,|u_2|,|u_1+u_2|)\le L$.
Attach a leg at each bivalent perimeter vertex and orient the web bipartitely. Cf. \autoref{fig:packing}.

\figureweb[!htb]{.84}{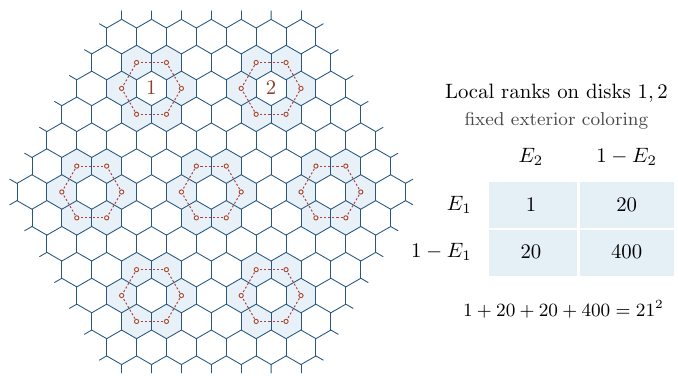}{Seven disjoint flowers in a honeycomb}{Seven disjoint flowers. Reducing the seven dashed rings gives scalar $\pm 2^7$. Keeping the individual rings gives $2^7$ orthogonal projectors.}{fig:packing}

Each new layer adds six legs, so $H_L$ has $b=6(L+1)$ legs and $O(L^2)$ vertices.
Take the flowers centered in $4\Z^2$ with $\max(|u_1|,|u_2|,|u_1+u_2|)\le L-2$.
Their disks are disjoint and their number is $k=\Theta(L^2)$.

In disk $j$ let $\redfoam_j$ be the reduction to the six arcs $R$
and $i_j$ its reflection, as in \autoref{fig:flower}. Keeping $i_j$
fixed, choose the sign of $\redfoam_j$ so that $\redfoam_j i_j=2\,\id_R$.
Then $E_j=i_j\redfoam_j/2$ projects onto the matching. Extend it by
the identity outside the disk.

Look at one disk and drop the index. Read from the bottom up.
\[
\begin{tikzpicture}[line cap=round,line join=round,
    web/.style={draw=flowerblue,line width=.67pt},
    slice/.style={cm={.485,0,.075,.133,(0,0)}},
    every node/.style={inner sep=1pt,font=\small}]
  \foreach \off/\first/\last/\formula in
      {0/0/2/{\redfoam i=2\,\id_R},
       5.22/1/2/{i\redfoam=2E},
       10.44/1/4/{(i\redfoam)^2=2i\redfoam}}{
    \begin{scope}[xshift=\off cm]
      \node at (0,-2.86) {$\formula$};
      \ifnum\last=4
        \fill[flowerpale,rounded corners=3pt] (-2.49,-1.46) rectangle (1.96,1.46);
      \fi
      \foreach \angle in {0,60,...,300}{
        \begin{scope}[slice,rotate=\angle,shift={(1.73205,0)}]
          \coordinate (a) at (30:2);
          \coordinate (b) at (-30:2);
        \end{scope}
        \foreach \pt in {a,b}
          \draw[black!35,densely dashed,line width=.3pt]
            ([yshift=-.52*\last cm]\pt)--([yshift=.52*\last cm]\pt);
      }
      \foreach \level in {0,...,\last}{
        \begin{scope}[yshift={(1.04*\level-.52*\last)*1cm}]
          \ifodd\numexpr\level+\first\relax
            \node at (-2.18,0) {$W$};
            \begin{scope}[slice]
              \foreach \angle in {0,60,...,300}{
                \begin{scope}[rotate=\angle,shift={(1.73205,0)}]
                  \filldraw[fill=flowerice,web] (30:1)
                    \foreach \a in {90,150,...,330}{--(\a:1)} --cycle;
                  \draw[web] (-30:1)--(-30:2) (30:1)--(30:2);
                \end{scope}
              }
              \draw[flowerred,line width=.62pt,dash pattern=on 2pt off 1.6pt]
                (0:1.73205) \foreach \a in {60,120,...,360}{--(\a:1.73205)};
            \end{scope}
            \ifnum\level<\last \node at (-2.18,.52) {$\redfoam$};\fi
          \else
            \node at (-2.18,0) {$R$};
            \begin{scope}[slice]
              \foreach \angle in {0,60,...,300}{
                \begin{scope}[rotate=\angle,shift={(1.73205,0)}]
                  \draw[web] (30:2) .. controls (1,.55) and (1,-.55) .. (-30:2);
                \end{scope}
              }
            \end{scope}
            \ifnum\level<\last \node at (-2.18,.52) {$i$};\fi
          \fi
        \end{scope}
      }
    \end{scope}
  }
\end{tikzpicture}
\]
On the left we start with the matching. In the middle we start
with the flower. Stack two copies of the middle picture and the
shaded part is exactly the picture on the left. This is why we
divide by two.
The disks are disjoint, so the $E_j$ commute. For $I\subseteq\{1,\ldots,k\}$ put
\[
 Q_I=\prod_{j\in I}E_j\prod_{j\notin I}(1-E_j).
\]
These projectors are orthogonal and sum to one. We need all of them to survive.
For instance, on the two numbered disks in
\autoref{fig:packing}, $E_1(1-E_2)$ asks for the matching
in disk $1$ and its complement in disk $2$.

\begin{lemma}\label{lem:packing-projectors}
Every $Q_I$ is nonzero over $\C$.
\end{lemma}

\begin{proof}
Deform the dot relation to $X^3=c$ over $\C[c]$, with $\deg c=6$
and $X$ denoting the dot operator.
Circle, digon and square decompositions give finite graded-free Hom spaces
\cite[Lemma~2.9]{MV07}. For six disjoint arcs, the circle decomposition
puts the identity in degree zero and all other basis elements in positive
degrees. Since $c$ has positive degree, the relation $\redfoam_ji_j=\pm2\,\id$
at $c=0$ holds throughout the deformation.
Indeed, a correction divisible by $c$ would need an
endomorphism of the six arcs in degree at most $-6$. So we can
use the same projectors at $c=1$, where we can count colorings.

At $c=1$ the three roots of $X^3=1$ give three edge colors. For fixed
boundary colors the matrix algebra of endomorphisms has a basis of matrix
units indexed by pairs of compatible web colorings
\cite[Theorem~3.10 and Proposition~3.13]{MPT14}.
Give the full honeycomb its periodic three-coloring of faces, with adjacent
faces colored differently.
Give each edge the missing color, including the edges cut by the outer
boundary. Fix this coloring outside the flower disks.
The projector onto colorings with this exterior commutes with the $E_j$ because their foams are vertical there.
It suffices to see a nonzero matrix for this one
exterior. In particular, we can keep the colors on the twelve
ends of each disk fixed.

Write $d_j$ for the number of extensions across disk $j$.
The switch in \autoref{fig:colorings} gives $d_j\ge2$
(the pictured boundary has $21$ extensions).

\figureweb[!htb]{.78}{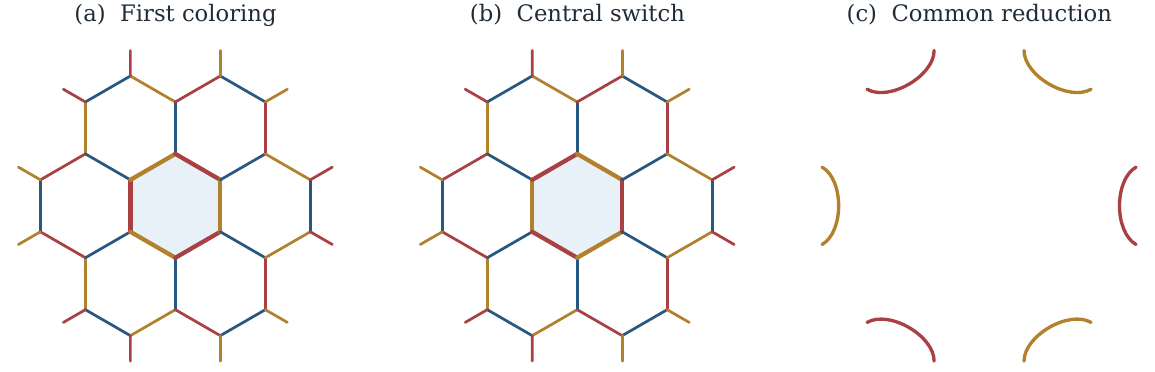}{A color switch inside a flower}{The two colors around the central hexagon can be interchanged with the exterior fixed. Each arc in the reduction joins two ends of the same color.}{fig:colorings}

On every disk, up to cyclic rotation and permuting the colors, the twelve ends read
$(\alpha,\alpha,\beta,\beta)^3$. The matching joins successive pairs,
so its six arcs have the unique coloring $(\alpha,\beta)^3$.

\begingroup
\interlinepenalty=10000
Where do the $21$ come from? Each petal has three edges on
the rim. The first and last have the same color since the two
legs agree. Put a dot in the petal if this color is blue.
Two dotted petals cannot be neighbors. The dots determine
the rim and hence the spokes.
\[
\begin{tikzpicture}[line cap=round,line join=round,
      side/.style={line width=.80pt},copyedge/.style={line width=1.31pt},
      every node/.style={font=\small,inner sep=1pt}]
  \definecolor{petalgold}{RGB}{189,129,39}
  \definecolor{petalblue}{RGB}{34,91,134}
  \definecolor{petalred}{RGB}{181,59,62}
  \foreach \xoff/\marks/\ways/\fills in
    {0/{0/0,0/0,0/0,0/0,0/0,0/0}/1/2,3.04/{1/0,0/0,0/0,0/0,0/0,0/1}/6/1,
     6.08/{1/0,0/1,1/0,0/0,0/0,0/1}/6/1,
     9.12/{1/0,0/0,0/1,1/0,0/0,0/1}/3/1,
     12.16/{1/0,0/1,1/0,0/1,1/0,0/1}/2/2}{
    \begin{scope}[xshift=\xoff cm]
      \begin{scope}[scale=.401]
        \foreach \chosen/\neighbor [count=\j from 0] in \marks {
          \ifodd\j
            \def\leg{petalgold}\def\other{petalred}
          \else
            \def\leg{petalred}\def\other{petalgold}
          \fi
          \ifnum\chosen=1
            \def\paircol{petalblue}\let\rimcol\other
          \else
            \let\paircol\other\def\rimcol{petalblue}
          \fi
          \begin{scope}[rotate=60*\j,shift={(1.73205,0)}]
            \ifnum\chosen=1
              \fill[flowerice] (30:1)--(90:1)--(150:1)--(210:1)--(270:1)--(330:1)--cycle;
              \fill[petalblue] (0,0) circle[radius=.158];
            \fi
            \ifnum\neighbor=1
              \draw[side,\leg] (90:1)--(150:1);
            \else
              \draw[side,\rimcol] (90:1)--(150:1);
            \fi
            \draw[side,\leg] (30:1)--(30:1.59) (-30:1)--(-30:1.59);
            \draw[side,\rimcol] (30:1)--(-30:1);
            \draw[copyedge,\paircol] (90:1)--(30:1) (-90:1)--(-30:1)
                                    (150:1)--(210:1);
          \end{scope}
        }
      \end{scope}
      \node at (0,-1.66) {$\ways\cdot\fills$};
    \end{scope}
  }
  \foreach \xoff in {1.52,4.56,7.6,10.64}
    \node at (\xoff,-1.66) {$+$};
  \node at (13.55,-1.66) {$=21$.};
\end{tikzpicture}
\]
\endgroup
Each product counts placements of the dots times fillings of
the center. For one filling, copy the common color to the edge
of the petal on the central hexagon. Changing one central edge
forces the same two colors to switch all the way round. This
works only in the first and last pictures. For nonvanishing we
only need the two colorings in \autoref{fig:colorings}.

For a subset $J$ of the disks, let $V_J$ be the complex vector space
on colorings of the web reduced at $J$ with our fixed exterior.
Each unreduced disk $j$ still has $d_j$ independent choices, so
$\dim V_J=\prod_{j\notin J}d_j$. The reduction $\redfoam_J$ and its normalized
reflection $i_J$ preserve the exterior colors. On these spaces they give
\[
 V_\varnothing \xrightarrow{\ \redfoam_J\ } V_J
 \xrightarrow{\ i_J\ } V_\varnothing,\qquad
 \redfoam_Ji_J=\id_{V_J},\qquad i_J\redfoam_J=\prod_{j\in J}E_j .
\]
The first identity follows by canceling the signed factor of two at each
reduced disk. Thus the rank of the product is $\dim V_J$
(cf.\ \cite[\S3]{MV07}).
For the two disks in \autoref{fig:packing} fix all
other colors. Of the $21^2$ choices, reducing either disk
leaves $21$ and reducing both leaves one. Hence $E_1(1-E_2)$
has rank $21-1=20$ and $(1-E_1)(1-E_2)$ has rank
$21^2-21-21+1=400$.
Inclusion-exclusion gives
\[
 \operatorname{rank}(Q_I)=\prod_{j\notin I}(d_j-1)=20^{k-|I|}>0
\]
on the same exterior.

Now return to $c=0$. If $Q_I=cT$, then
$Q_I=Q_I^2=c^2T^2$, and we can repeat this.
If $Q_I$ vanished at $c=0$, idempotence would put it
in $c^r\End(H_L)$ for every $r$. Graded freeness rules this out.
In the ordinary fiber the normalized foams lie in the finite
free degree-zero endomorphism algebra over $\Z[1/2]$. This algebra
embeds into its scalar extension to every characteristic-zero field, so
nonvanishing over $\C$ gives nonvanishing over each such field.
\end{proof}

\begin{proof}[Proof of \autoref{thm:honeycomb}]
The $2^k$ nonzero projectors give at least $2^k$ indecomposable summands,
counted with multiplicity. How many different shifted types can occur?
Two orthogonal projectors may well have isomorphic
images. In fact this is what we want. Copies with the same label
and the same shift contribute to a single coefficient
of a single power of $v$.
Up to shift, the indecomposables are indexed by dual canonical vectors
\cite[Theorem~5.31]{MPT14}, with at most $3^b$ labels.
Write $P_{H_L}$ for the projective of $H_L$. Its grading shift down by $b$, denoted $P_{H_L}\{-b\}$, is self-dual
\cite[Lemma~5.30]{MPT14}. Taking self-dual representatives of the
indecomposables, a summand at shift $s$ also occurs at shift $-s$.
These copies give an endomorphism of degree $2|s|$.
Use the identity between the underlying copies,
going in the direction of nonnegative degree.
The bracket of the double has degree $O(L^2)$ by circle, digon and
square reduction. Hence only $O(L^2)$ shifts can occur.

Some shifted indecomposable has multiplicity at least
$2^k/(O(L^2)3^b)=2^{\Omega(L^2)}$. Its multiplicity is the coefficient of
the corresponding power of $v$ in the web-to-dual-canonical expansion.
Forking each negative leg changes $b$ to $9(L+1)$ and adds $O(L)$ vertices.
The exterior coloring extends over the forks and all the local projectors
still commute, so the same count proves the all-positive case of \autoref{thm:honeycomb}.
\end{proof}

\subsection{The sharp exponent}

Let $M(b)$ be the largest coefficient of a single power of $v$ in the
dual canonical expansion of a non-elliptic planar web with at most $b$ legs.

\begin{lemma}\label{cor:optimal-web}
In characteristic zero, $M(b)=2^{\Theta(b^2)}$, also for all-positive
boundaries. All the $Q_I$ remain nonzero in odd characteristic.
\end{lemma}

\begin{proof}
For the lower bound take the largest honeycomb within the leg budget.
For the upper bound draw the dual diskoid as in \autoref{fig:honeycomb-dual}.
Each trivalent web vertex gives a triangle. Each internal face gives a
vertex of degree at least six by non-ellipticity \cite[\S3.3 of the preprint]{FKK13}.

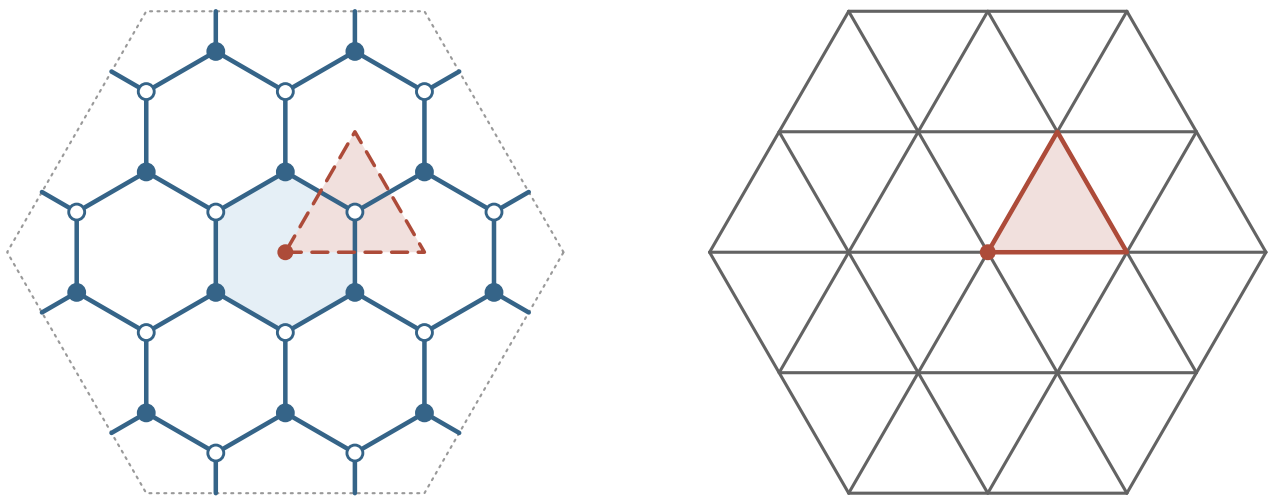
\begin{figure}[!htb]\centering
\begin{tikzpicture}[x=.92cm,y=.92cm,line cap=round,line join=round,
  web/.style={draw=flowerblue,line width=.85pt},
  ring/.style={circle,draw=flowerblue,line width=.54pt,minimum size=3pt,inner sep=0pt},
  dual/.style={draw=black!61,line width=.58pt}]
  \fill[flowerice] (30:.57735) -- (90:.57735) -- (150:.57735)
                -- (210:.57735) -- (270:.57735) -- (330:.57735) -- cycle;
  \fill[flowerred!17] (0,0) -- (1,0) -- (.5,.86603) -- cycle;
  \draw[black!40,densely dotted] (0:2) -- (60:2) -- (120:2) --
                             (180:2) -- (240:2) -- (300:2) -- cycle;
  \foreach \j in {0,...,5}{
    \begin{scope}[rotate={60*\j}]
      \draw[web] (.5,.28868) -- (.5,-.28868)
        (.5,.28868) -- (1,.57735) -- (1.5,.28868) -- (1.5,-.28868) -- (1,-.57735)
        (1.5,.28868) -- (1.75,.43301) (1.5,-.28868) -- (1.75,-.43301);
    \end{scope}
  }
  \foreach \j in {0,...,5}{
    \begin{scope}[rotate={60*\j}]
      \ifodd\j\relax\def\first{flowerblue}\def\second{white}%
      \else\def\first{white}\def\second{flowerblue}\fi
      \node[ring,fill=\first] at (.5,.28868) {};
      \node[ring,fill=\second] at (1,.57735) {};
      \node[ring,fill=\first] at (1.5,.28868) {};
      \node[ring,fill=\second] at (1.5,-.28868) {};
    \end{scope}
  }
  \draw[flowerred,line width=.66pt,densely dashed] (0,0) -- (1,0) -- (.5,.86603) -- cycle;
  \fill[flowerred] (0,0) circle[radius=1.5pt];
  \begin{scope}[shift={(5.05,0)}]
    \fill[flowerred!17] (0,0) -- (1,0) -- (.5,.86603) -- cycle;
    \foreach \angle in {0,60,120}{
      \begin{scope}[rotate=\angle]
        \draw[dual] (-2,0) -- (2,0);
        \foreach \sign in {-1,1}{
          \draw[dual] (-1.5,{\sign*.8660254}) -- (1.5,{\sign*.8660254})
                      (-1,{\sign*1.7320508}) -- (1,{\sign*1.7320508});
        }
      \end{scope}
    }
    \draw[flowerred,line width=.85pt] (0,0) -- (1,0) -- (.5,.86603) -- cycle;
    \fill[flowerred] (0,0) circle[radius=1.5pt];
  \end{scope}
\end{tikzpicture}
\caption{The seven-hexagon web $H_1$ and its dual diskoid. The shaded
triangle joins the centers of the three faces at one web vertex. The
central hexagon gives the marked vertex of degree six. Each of the
twelve legs meets one boundary edge.}\label{fig:honeycomb-dual}
\end{figure}

Split the diskoid at boundary cut vertices and
discard edges in no triangle. The disk pieces have simple boundaries of
total perimeter at most $b$.
Take two tripods and an arc. The red vertex in the
middle picture is dual to the region between the three components.
\[
\begin{tikzpicture}[x=1cm,y=1cm,line join=round,line cap=round,
    leg/.style={draw=flowerblue,line width=.88pt},
    de/.style={draw=black!70,line width=.66pt},
    every node/.style={font=\small,inner sep=1pt}]
  \foreach \panel/\captiontext in
    {0/{$b=8$},1/{boundary walk of length $8$},2/{$l_1+l_2=3+3$}}{
    \begin{scope}[xshift={5.17cm*\panel}]
      \node at (0,-1.39) {\captiontext};
      \ifnum\panel=2 \def\gap{.48}\else \def\gap{0}\fi
      \ifnum\panel<2
        \draw[black!38,rounded corners=5pt,densely dotted]
           (-2.02,-1.02) rectangle (2.02,1.02);
      \fi
      \foreach \sgn/\shade in {-1/flowerice,1/flowerpale}{
        \begin{scope}[xscale=\sgn]
          \ifnum\panel>0
            \begin{scope}[shift={(\gap,0)}]
              \draw[de,fill=\shade] (0,-.12)--(1.49,.7)--(1.49,-.7)--cycle;
              \foreach \y in {-.7,.7}
                \fill[black!70] (1.49,\y) circle[radius=1.45pt];
              \fill[lava] (0,-.12) circle[radius=2.05pt];
            \end{scope}
          \fi
          \ifnum\panel<2
            \draw[leg] (1.15,0)--(2.02,0) (.77,1.02)--(1.15,0)--(.77,-1.02);
            \fill[flowerblue] (1.15,0) circle[radius=1.52pt];
          \fi
        \end{scope}
      }
      \ifnum\panel<2
        \draw[leg] (-.48,1.02) .. controls (-.48,.1) and (.48,.1) .. (.48,1.02);
      \fi
      \ifnum\panel=1
        \draw[flowerred,line width=1.1pt] (0,-.12)--(0,.77);
        \fill[black!70] (0,.77) circle[radius=1.45pt];
        \fill[lava] (0,-.12) circle[radius=2.05pt];
      \fi
    \end{scope}
  }
\end{tikzpicture}
\]
The boundary walk uses the red edge twice, once for each end of
the arc. Splitting at the red vertex and dropping this edge leaves
two triangles of total perimeter six. For a piece of perimeter $l$, the number $V$ of
vertices is $O(l^2)$ by the isoperimetric inequality of
Angel, Benjamini and Horesh \cite{ABH16}.
Euler's formula gives $2V-l-2=O(l^2)$ triangles. Even counting circles from boundary arcs, the
double therefore has $O(b^2)$ edges.

At $v=1$ there are at most three color choices per edge and the local tensor
entries have absolute value at most one. By \autoref{lem:mixed-hom},
the total endomorphism dimension is at most $3^{O(b^2)}$.
Multiplicity $d$ at one shift contributes $d^2$ matrix units in degree zero.
We may independently choose which copy to project
onto and which copy to include back into the web.
This gives the claimed upper bound.

Finally $Q_I$ is defined over $\Z[1/2]$. If it vanished modulo an odd
prime $p$, idempotence would put it in every $p^r\End(H_L)$, contradicting
freeness and \autoref{lem:packing-projectors}.
\end{proof}

\section{From flowers to large mu-coefficients}\label{sec:finite}

We now change bases once more. In \autoref{sec:honeycomb}
we expanded a web in the dual canonical basis. Here we take
one dual canonical vector and expand it in tensor words.
We want the coefficient of $v$ in two of its coordinates.
The two words differ only at the last six legs.
In this section $v$ is the web grading variable, and $q$ is the
variable in the ordinary KL polynomials.

\subsection{A strip with a flower at its end}

\begin{figure}[!htb]\centering
\begin{tikzpicture}
  \node[anchor=south west,inner sep=0pt] (strip) at (0,0)
    {\includegraphics[width=.83\linewidth]{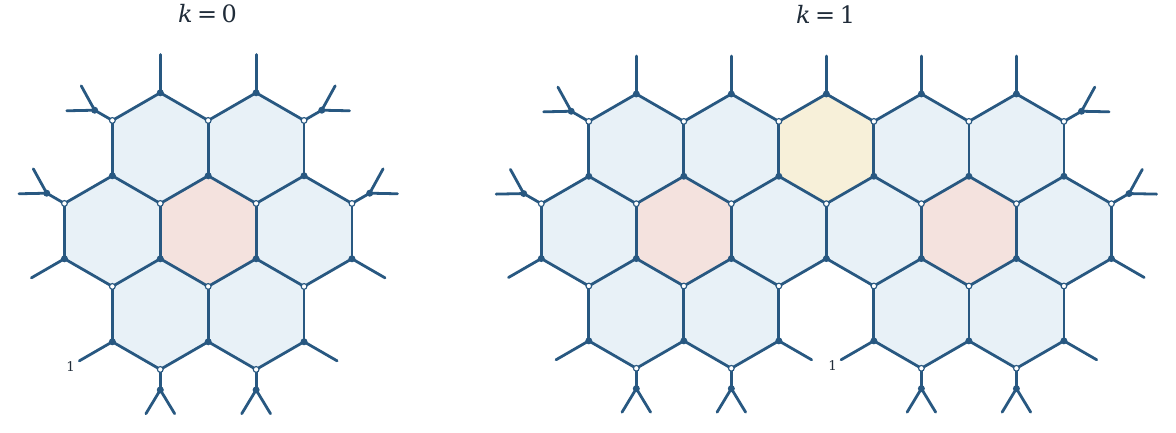}};
  \begin{scope}[x={(strip.south east)},y={(strip.north west)}]
    \foreach \start/\turn/\finish in {.058/.074/.111,.705/.721/.758}
      \draw[red,-{Stealth[length=3pt]},line width=.65pt]
        (\start,.124) .. controls (\turn,.085) .. (\finish,.045);
  \end{scope}
\end{tikzpicture}
\caption[The first two finite strips]{The strips for $k=0,1$. The pink hexagons are the flower centers. One middle block adds a flower and a gray-green connector. The small $1$ marks the first leg. Read the boundary word counterclockwise from this leg.}\label{fig:strip}
\end{figure}

Start with the flower of \cite[\S9B]{G26b}. Fork the negative legs and
insert $k$ copies of the middle block at the three-strand cut, keeping the flower
as in \autoref{fig:strip}.

The strip has leading tensor word
$c_k=SM^kE$, where
\[
 S=\codeword{AABABBAACACC},\qquad M=\codeword{BBBAACACC},\qquad
 E=\codeword{BBCBCC}.
\]
The words $S,M,E$ are the start, middle and end blocks, respectively.
Here is the second web of \autoref{fig:strip}.
Start at the arrow and read counterclockwise. As in
\autoref{ex:flag-braden}, follow the boundary depths. A rise,
no change and a drop give $\word A,\word B,\word C$, respectively.
For instance, $0,1,2,2$ gives the first three letters $\word{AAB}$.
\[
\begin{tikzpicture}[x=.60622cm,y=.35cm,line join=round,line cap=round,
    strand/.style={draw=flowerblue,line width=.78pt},
    cut/.style={draw=lava,dash pattern=on 3pt off 1.9pt,line width=.8pt},
    every node/.style={inner sep=1pt,font=\small},
    letter/.style={font=\small\ttfamily}]
  \colorlet{tailink}{teal!85!black}
  \foreach \xx/\yy/\shade in
    {-5/0/flowerice,-3/0/flowerred!19,-1/0/flowerice,
      1/0/flowerice,3/0/flowerred!19,5/0/flowerice,
     -4/3/flowerice,-2/3/flowerice,0/3/flowerpale,2/3/flowerice,4/3/flowerice,
     -4/-3/flowerice,-2/-3/flowerice,2/-3/flowerice,4/-3/flowerice}{
    \begin{scope}[shift={(\xx,\yy)}]
      \filldraw[strand,fill=\shade] (0,2)--(1,1)--(1,-1)--(0,-2)
          --(-1,-1)--(-1,1)--cycle;
    \end{scope}
  }
  \foreach \sgn in {-1,1}{
    \begin{scope}[xscale=\sgn]
      \draw[strand] (1,-4)--(.31,-4.69) (5,-4)--(5.69,-4.69)
          (6,-1)--(6.69,-1.69);
      \foreach \xx in {2,4}{
        \draw[strand] (\xx,5)--(\xx,6.38) (\xx,-5)--(\xx,-5.74)
          --(\xx-.32,-6.67) (\xx,-5.74)--(\xx+.32,-6.67);
        \fill[flowerblue] (\xx,-5.74) circle[radius=1.2pt];
      }
      \foreach \xx/\yy in {6/1,5/4}{
        \draw[strand] (\xx,\yy)--(\xx+.37,\yy+.37)--(\xx+.96,\yy+.37)
          (\xx+.37,\yy+.37)--(\xx+.67,\yy+1.26);
        \fill[flowerblue] (\xx+.37,\yy+.37) circle[radius=1.2pt];
      }
    \end{scope}
  }
  \draw[strand] (0,5)--(0,6.38);
  \draw[cut] (0,-6.54)--(0,-3)--(3.4,7.2);
  \draw[cut] (0,-3)--(-6.64,-3);
  \foreach \xx/\yy in {.5/-1.5,1.5/1.5,2.5/4.5,-1/-3,-3/-3,-5/-3}
    \filldraw[fill=lava,draw=white,line width=.34pt] (\xx,\yy) circle[radius=1.9pt];
  \foreach \col/\chars in {
      flowerblue/{.47/-5.35/A,1.65/-7.32/A,2.35/-7.32/B,3.65/-7.32/A,
        4.35/-7.32/B,5.99/-5.13/B,7.03/-1.99/A,7.31/1.32/A,
        6.91/2.74/C,6.32/4.33/A,5.97/5.79/C,4/7.07/C},
      flowerred/{2/7.07/B,0/7.07/B,-2/7.07/B,-4/7.07/A,
        -5.97/5.79/A,-6.32/4.33/C,-6.91/2.74/A,-7.31/1.32/C,-7.03/-1.99/C},
      tailink/{-5.99/-5.13/B,-4.35/-7.32/B,-3.65/-7.32/C,-2.35/-7.32/B,
        -1.65/-7.32/C,-.47/-5.35/C}}{
    \foreach \xx/\yy/\charcode in \chars
      \node[letter,text=\col] at (\xx,\yy) {\charcode};
  }
  \draw[lava,-{Stealth[length=4.1pt,width=3.7pt]},line width=.66pt]
    (.31,-5.97) .. controls (.36,-6.75) and (.66,-7.16) .. (1.14,-7.29);
  \foreach \yy/\block/\wordletters/\range/\col in
      {4/S/AABABBAACACC/{1\text{--}12}/flowerblue,
       0/M/BBBAACACC/{13\text{--}21}/flowerred,
      -4/E/BBCBCC/{22\text{--}27}/tailink}{
    \node[anchor=west] at (8.48,\yy+.65) {$\block$ \quad legs $\range$};
    \node[anchor=west,text=\col] at (8.48,\yy-.72) {$\codeword{\wordletters}$};
  }
\end{tikzpicture}
\]
From the starting sector we can cut off the twelve legs of
$S$ along the sloping line, or the six legs of $E$ along the
horizontal line. This leaves the nine legs of $M$ in between.
Each cut crosses three strands and opens up two hexagons.
The web block for $S$ contains five complete hexagons. Each $M$ contains
six, and each join completes two more. In $S$ and each $M$, a central hexagon has
four neighbors in the block and two at the outgoing join. The sixth face
internal to $M$ is the connector. This accounts for $k+1$ flowers and
$k$ connectors. Indeed Euler's formula with $25k+30$ trivalent vertices
and $9k+18$ boundary vertices gives precisely $8k+7$ bounded faces.
The six-cycles and their attachments can be read from
\texttt{check\_strip\_faces.py}.

Recall that for $x<y$ of odd length gap $d=\ell(y)-\ell(x)$, we write
$\mu(x,y)=[q^{(d-1)/2}]P_{x,y}(q)$. Set $\mu(x,y)=0$ in all other cases.

A word is balanced if the three letters occur equally often and
dominant if each prefix has $\#\word A\ge\#\word B\ge\#\word C$.
A dominant word of content $(N,N,N)$, meaning $N$ copies of each letter, records the rows of a standard tableau.
For any word of this content, $\pi$ lists the positions of the $\word C$'s,
then the $\word B$'s, then the $\word A$'s, increasingly within each block.
These permutations are the minimum-length representatives of the cosets
$x(S_N\times S_N\times S_N)$ in $S_{3N}$. Put $y_k=\pi(c_k)$ and $\omega=(\word{ABC})^4$.
We compare two lower words, which differ only at the last six letters. Namely,
\[
 a_k=\omega(\word{ABC})^{3k}\word{ABCABC},\qquad
 a'_k=\omega(\word{ABC})^{3k}\word{AABBCC}.
\]
For $c_k,a_k,a'_k$ we have $N=6+3k$.
Here are the two tails on their own. Renumber the six
positions from $1$ to $6$. Put the positions of $\word A,\word B,\word C$
in the first, second and third rows, respectively. Read the rows
from the bottom up to get the dots.
\[
\begin{tikzpicture}[x=.46cm,y=.46cm,line cap=round,
    every node/.style={inner sep=1pt,font=\small}]
  \foreach \off/\letters/\perm in {0/ABCABC/{3,6,2,5,1,4},17.65/AABBCC/{5,6,3,4,1,2}}{
    \begin{scope}[shift={(\off,0)}]
      \node at (2,5.9) {$\codeword{\letters}$};
      \foreach \row/\lettername/\tint in {0/A/flowerice,1/B/flowerpale,2/C/lava!8}{
        \node[font=\small\ttfamily] at (-.18,4.1-1.37*\row) {\lettername};
        \fill[\tint] (11.15-2*\row,.5) rectangle ++(2,6);
      }
      \foreach \j in {0,1,2}{
        \foreach \k in {1,2}{
          \pgfmathtruncatemacro{\pos}{2*\j+\k-1}
          \pgfmathtruncatemacro{\val}{{\perm}[\pos]}
          \ifcase\j \def\tint{lava!8}\or\def\tint{flowerpale}\or\def\tint{flowerice}\fi
          \draw[flowerblue!68,fill=\tint,line width=.4pt]
            (.6+1.37*\k-1.37,.675+1.37*\j) rectangle ++(1.37,1.37);
          \node[text=flowerblue] at (.6+1.37*\k-.685,1.36+1.37*\j) {$\val$};
        }
      }
      \begin{scope}[shift={(7.15,0)}]
        \foreach \r in {0,...,6}{
          \draw[black!26,line width=.3pt] (\r,.5)--(\r,6.5) (0,\r+.5)--(6,\r+.5);
        }
        \foreach \xx/\name in {1/C,3/B,5/A}
          \node[font=\small\ttfamily] at (\xx,7.15) {\name};
        \foreach \val [count=\idx] in \perm {
          \fill[flowerblue] (\idx-.5,\val) circle[radius=1.8pt];
          \node at (\idx-.5,-.17) {$\val$};
        }
      \end{scope}
    \end{scope}
  }
\end{tikzpicture}
\]
In the full permutation the positions from the common prefix
come first in each of the three blocks. The pictures give the
relative order of the six remaining entries.

\subsection{Reading the two coefficients}\label{sub:strip-transfer}

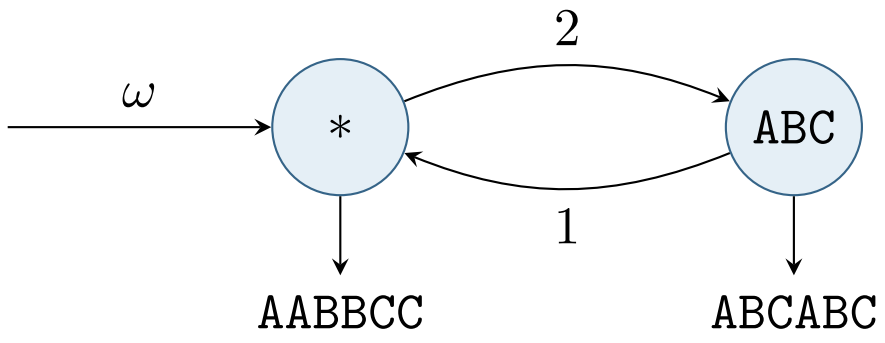
\begin{figure}[!htb]\centering
\begin{tikzpicture}[>=stealth,baseline=(current bounding box.center),
                    state/.style={circle,draw=flowerblue,fill=flowerice,
                       minimum size=9mm,inner sep=2pt},font=\small]
\node[state] (s) at (1.9,0) {$*$};
\node[state] (a) at (4.9,0) {$\word{ABC}$};
\draw[->] (-.3,0) -- node[above] {$\omega$} (s);
\draw[->] (s) to[bend left=22] node[above] {$2$} (a);
\draw[->] (a) to[bend left=22] node[below] {$1$} (s);
\draw[->] (s) -- +(0,-.98) node[below] {$\word{AABBCC}$};
\draw[->] (a) -- +(0,-.98) node[below] {$\word{ABCABC}$};
\end{tikzpicture}
\caption{Start at $*$ and follow one curved arrow for each middle block
read as $(\word{ABC})^3$. Multiply its weights. The downward arrow gives
the terminal word carrying this coefficient in degree one.}\label{fig:strip-states}
\end{figure}

At the three-strand cut, the transfer uses the $27$ tensor words of
length three and one scalar state, denoted by $*$. For the readout in
\autoref{fig:strip-states}, the degree-one calculation uses just
$(\word{ABC},*)$ in that order.
Each cut strand carries an $\word A$, $\word B$
or $\word C$. The extra state $*$ carries a scalar, with no
strands across the cut. We use the transfer twice. First we
check the leading word. Then we prescribe the outside letters
and look for the coefficient of $v$. Only the second calculation
reduces to two states.

\begin{proof}[Proof of \autoref{thm:strip}]
We first correct the raw web to the dual canonical vector $b_{c_k}$.
Why correct it? Already for $k=0$ the raw web has
a constant term at $a_0$ as well as at $c_0$
(see \autoref{rem:strip}).
Use the middle-block transfer matrix $T$, the tail column $\rho_{\rm tail}$ and
the change of cut basis $G$ from \cite[\S\S6--8]{G26b}. Let $\tau$ be the tripod and $\eta$ its merge, with $\tau^4$ denoting
four side-by-side tripods. In the original cut basis the prefix row is
$\mathbf p=(P,-\tau^4)$, where $P$ is the web in \autoref{fig:finite-prefix-web}.
In the new basis the product is $(\mathbf pG^{-1})(GTG^{-1})^k(G\rho_{\rm tail})$.
The adjacent $G^{-1}G$ cancel at every cut.
The point of inserting them is to get rid of negative powers
of $v$ in the individual blocks.
The string of operators for the prefix $P$ is
\[
 Y_1Y_2H_2H_1Y_0Y_4H_3Y_2Y_4H_3H_2Y_1Y_3H_2H_1Y_0 .
\]
Here $Y$ is a split and $H$ is the elementary H-web of \cite[\S3C]{G26b}. Read right to left,
numbering positions from zero.
Here are the first four steps on input $\word{AAA}$.
The shading picks out the piece we have just added.
\[
\begin{tikzpicture}[x=.72cm,y=.59cm,line cap=round,line join=round,
    strand/.style={draw=flowerblue,line width=.86pt},
    point/.style={circle,draw=flowerblue,minimum size=3.45pt,
                  line width=.62pt,inner sep=0pt},
    every node/.style={inner sep=1pt,font=\small}]
  \foreach \step/\op in {0/Y_0,1/H_1,2/H_2,3/Y_3}{
    \begin{scope}[shift={(5.62*\step,0)}]
      \ifcase\step
        \fill[flowerpale,rounded corners=3pt] (-.25,.35) rectangle (1.25,1.58);
      \or
        \fill[flowerpale,rounded corners=3pt] (.72,1.17) rectangle (2.28,2.03);
      \or
        \fill[flowerpale,rounded corners=3pt] (1.72,2.02) rectangle (3.28,2.88);
      \or
        \fill[flowerpale,rounded corners=3pt] (2.76,2.93) rectangle (4.24,4.04);
      \fi
      \draw[strand] (.5,0)--(.5,.75) (0,4.1)--(0,1.38)--(.5,.75)
        --(1,1.38)--(1,4.1) (2,0)--(2,4.1);
      \node[point,fill=white] at (.5,.75) {};
      \ifnum\step=3
        \draw[strand] (3,0)--(3,2.45)--(3.5,3.3)
                      (3,4.1)--(3.5,3.3)--(4,4.1);
        \node[point,fill=flowerblue] at (3.5,3.3) {};
        \node[font=\scriptsize] at (4,4.52) {$4$};
      \else
        \draw[strand] (3,0)--(3,4.1);
      \fi
      \foreach \j in {1,2}{
        \ifnum\j>\step\else
          \draw[strand] (\j,.75+.85*\j)--(\j+1,.75+.85*\j);
          \node[point,fill=flowerblue] at (\j,.75+.85*\j) {};
          \node[point,fill=white] at (\j+1,.75+.85*\j) {};
        \fi
      }
      \foreach \x in {.5,2,3}
        \node[font=\scriptsize\ttfamily,text=flowerblue] at (\x,-.38) {A};
      \foreach \j in {0,1,2,3}
        \node[font=\scriptsize] at (\j,4.52) {$\j$};
      \node at ({1.5+.5*(\step==3)},-1.17) {$\op$};
    \end{scope}
  }
\end{tikzpicture}
\]
After splitting strand $0$ we have four strands. Put in a rung
between $1$ and $2$, then one between $2$ and $3$. Now split
strand $3$. In all, the nine splits take us from three strands
to the twelve in \autoref{fig:finite-prefix-web}.

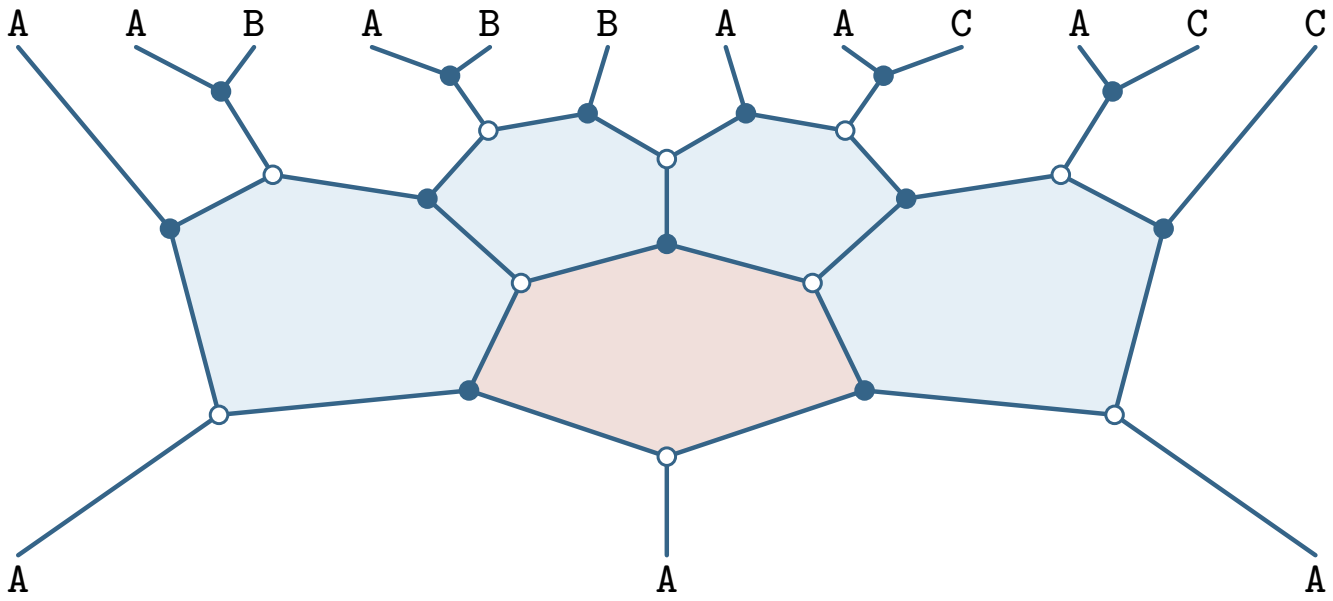
\begin{figure}[!htb]\centering
\begin{tikzpicture}[x=.78cm,y=.84cm,line cap=round,line join=round,
  web/.style={draw=flowerblue,line width=.84pt},
  vertex/.style={circle,draw=flowerblue,line width=.56pt,minimum size=3.3pt,inner sep=0pt},
  letter/.style={font=\scriptsize\ttfamily,inner sep=1.9pt}]
  \coordinate (i0) at (0.000,0.000);
  \coordinate (i1) at (5.500,0.000);
  \coordinate (i2) at (11.000,0.000);
  \coordinate (o0) at (0.000,4.000);
  \coordinate (o1) at (1.000,4.000);
  \coordinate (o2) at (2.000,4.000);
  \coordinate (o3) at (3.000,4.000);
  \coordinate (o4) at (4.000,4.000);
  \coordinate (o5) at (5.000,4.000);
  \coordinate (o6) at (6.000,4.000);
  \coordinate (o7) at (7.000,4.000);
  \coordinate (o8) at (8.000,4.000);
  \coordinate (o9) at (9.000,4.000);
  \coordinate (o10) at (10.000,4.000);
  \coordinate (o11) at (11.000,4.000);
  \coordinate (s0) at (1.703,1.105);
  \coordinate (s1l) at (3.823,1.297);
  \coordinate (s1r) at (5.500,0.776);
  \coordinate (s2l) at (7.177,1.297);
  \coordinate (s2r) at (9.297,1.105);
  \coordinate (s3) at (9.713,2.571);
  \coordinate (s4) at (4.264,2.143);
  \coordinate (s5l) at (5.500,2.451);
  \coordinate (s5r) at (6.736,2.143);
  \coordinate (s6l) at (7.530,2.807);
  \coordinate (s6r) at (8.841,2.995);
  \coordinate (s7) at (9.280,3.651);
  \coordinate (s8) at (5.500,3.119);
  \coordinate (s9l) at (6.171,3.479);
  \coordinate (s9r) at (7.013,3.343);
  \coordinate (s10) at (7.338,3.775);
  \coordinate (s11) at (1.287,2.571);
  \coordinate (s12l) at (2.159,2.995);
  \coordinate (s12r) at (3.470,2.807);
  \coordinate (s13l) at (3.987,3.343);
  \coordinate (s13r) at (4.829,3.479);
  \coordinate (s14) at (3.662,3.775);
  \coordinate (s15) at (1.720,3.651);
  \fill[flowerice] (s0) -- (s11) -- (s12l) -- (s12r) -- (s4) -- (s1l) -- cycle;
  \fill[flowerred!18] (s1l) -- (s4) -- (s5l) -- (s5r) -- (s2l) -- (s1r) -- cycle;
  \fill[flowerice] (s2l) -- (s5r) -- (s6l) -- (s6r) -- (s3) -- (s2r) -- cycle;
  \fill[flowerice] (s4) -- (s12r) -- (s13l) -- (s13r) -- (s8) -- (s5l) -- cycle;
  \fill[flowerice] (s5l) -- (s8) -- (s9l) -- (s9r) -- (s6l) -- (s5r) -- cycle;
  \draw[web]
    (s0) -- (i0)
    (s0) -- (s1l)
    (s0) -- (s11)
    (s1l) -- (s1r)
    (s1l) -- (s4)
    (s1r) -- (i1)
    (s1r) -- (s2l)
    (s2l) -- (s2r)
    (s2l) -- (s5r)
    (s2r) -- (i2)
    (s2r) -- (s3)
    (s3) -- (s6r)
    (s3) -- (o11)
    (s4) -- (s5l)
    (s5l) -- (s5r)
    (s5l) -- (s8)
    (s5r) -- (s6l)
    (s6l) -- (s6r)
    (s6l) -- (s9r)
    (s6r) -- (s7)
    (s7) -- (o9)
    (s7) -- (o10)
    (s8) -- (s9l)
    (s9l) -- (s9r)
    (s9l) -- (o6)
    (s10) -- (s9r)
    (s10) -- (o7)
    (s10) -- (o8)
    (s11) -- (s12l)
    (s11) -- (o0)
    (s12l) -- (s12r)
    (s12l) -- (s15)
    (s12r) -- (s4)
    (s12r) -- (s13l)
    (s13l) -- (s13r)
    (s13l) -- (s14)
    (s13r) -- (s8)
    (s13r) -- (o5)
    (s14) -- (o3)
    (s14) -- (o4)
    (s15) -- (o1)
    (s15) -- (o2);
  \foreach \v in {s1l,s2l,s3,s5l,s6l,s7,s9l,s10,s11,s12r,s13r,s14,s15}
    \node[vertex,fill=flowerblue] at (\v) {};
  \foreach \v in {s0,s1r,s2r,s4,s5r,s6r,s8,s9r,s12l,s13l}
    \node[vertex,fill=white] at (\v) {};
  \foreach \i in {0,1,2}{\node[letter,below] at (i\i) {A};}
  \foreach \i/\a in {0/A,1/A,2/B,3/A,4/B,5/B,6/A,7/A,8/C,9/A,10/C,11/C}{\node[letter,above] at (o\i) {\a};}
\end{tikzpicture}
\caption{The prefix $P$ has three inputs below and twelve outputs above.
For input $\word{AAA}$ the labels above give its unique degree-zero
output $S$. Four petals already meet the central hexagon. The join
adds the other two.}\label{fig:finite-prefix-web}
\end{figure}

The diagonal correction $\Delta^{-1}$ multiplies the $\word{ABC},\word{ACB},\word{BAC}$ columns by $v$ and fixes the others. In the new basis the prefix is
\[
 \mathbf pG^{-1}=\big((P-v\tau^4\eta)\Delta^{-1},\ \tau^4\big).
\]
Only the columns $\word{ABC},\word{ACB},\word{BAC}$ of $P$ have negative
degrees. The sole term below degree $-1$ is $v^{-2}\omega$ in the
$\word{ABC}$ column. To see the subtraction, read the
three bottom letters into the merge $\eta$. Above the dashed
line each tripod contributes $\word{ABC}$ with coefficient one.
We give the coefficient of $\omega$ below each picture.
\[
\begin{tikzpicture}[x=.47cm,y=.47cm,line cap=round,line join=round,
   webedge/.style={draw=flowerblue,line width=.85pt},
   letter/.style={font=\scriptsize\ttfamily,text=flowerblue},
   every node/.style={font=\small,inner sep=1pt}]
  \foreach \off/\lhs/\coef in {0/{\tau^4\eta}/{v^{-3}},17.65/{\tau^4}/{1}}{
    \begin{scope}[shift={(\off,0)}]
      \foreach \cx in {1,4.3,7.6,10.9}{
        \begin{scope}[xshift=\cx*.47cm]
          \draw[webedge] (-1,3.85)--(-1,3.42)--(0,2.55)--(1,3.42)--(1,3.85)
                         (0,2.55)--(0,3.85);
          \fill[flowerblue] (0,2.55) circle[radius=1.6pt];
          \foreach \xx/\ltr in {-1/A,0/B,1/C}
            \node[letter] at (\xx,4.39) {\ltr};
        \end{scope}
      }
      \draw[black!40,densely dashed,line width=.48pt] (-.55,1.94)--(12.45,1.94);
      \ifdim\off pt=0pt
        \draw[webedge] (4.95,0)--(4.95,.43)--(5.95,1.3)--(6.95,.43)--(6.95,0)
                     (5.95,1.3)--(5.95,0);
        \draw[flowerblue,line width=.7pt,fill=white] (5.95,1.3) circle[radius=1.6pt];
        \foreach \xx/\ltr in {4.95/A,5.95/B,6.95/C}
          \node[letter] at (\xx,-.54) {\ltr};
        \node at (1.0,.66) {$\eta$};
      \else
        \node[font=\large] at (5.95,.6) {$*$};
      \fi
      \node at (5.95,-1.7) {$\lhs$ \quad (coefficient $\coef$)};
    \end{scope}
  }
\end{tikzpicture}
\]
On the left the merge contributes $v^{-3}$. Multiplying by $v$
gives exactly the $v^{-2}$ to be subtracted. On the right the
scalar column still contributes $1$ at $\omega$.
The diagonal correction then makes the prefix polynomial in $v$. At input $\word{AAA}$ its only constant output is $S$, with
coefficient one (see \autoref{app:prefix}). The corrected middle and tail have polynomial entries. Write $e_u$ for the standard tensor vector indexed by a word $u$. Then $(G\rho_{\rm tail})\big\vert_{v=0}=e_{\word{AAA}}\otimes e_E$
and $\bigl((GTG^{-1})\big\vert_{v=0}\bigr)e_{\word{AAA}}=e_{\word{AAA}}\otimes e_M$
\cite[Lemmas~7D.1 and~7D.3]{G26b}. Thus for every $k$ only the $\word{AAA}$
column reaches the prefix modulo $v$, giving $e_{SM^kE}$. In the original
basis the web maps $P,-\tau^4$ commute with the tensor bar involution, which sends the scalar $v$ to $v^{-1}$, as do $T$ and $\rho_{\rm tail}$ \cite[proof of Lemma~7E.1]{G26b}. Hence the product is $b_{c_k}$.
So the new basis lets us read off the leading word
modulo $v$, while bar invariance is clear in the original basis.
Together these characterize the dual canonical vector.

We now keep the exterior word $\omega$ at the prefix. On the six
permutations of $\word{ABC}$ in lexicographic order, the row of $P$ is
\[
 (v^{-2}+5+3v^2,\ v^{-1}+4v+v^3,\ v^{-1}+4v+v^3,\ 1+v^2,\ 1+v^2,\ v).
\]
After correction the only constant entry is $1$ in the scalar state
$*$. A middle block read as $(\word{ABC})^3$ uses just the two
states $(\word{ABC},*)$, with constant transfer
$K=\mat{0}{1}{2}{0}$. Both terminal words have zero constant column.
Their linear columns are $(1,0)^{\mathsf T}$ for $\word{ABCABC}$ and
$(0,1)^{\mathsf T}$ for $\word{AABBCC}$. For the second, apply the
$Y$-tables to $\word{ABC}$ in the tail $v^2\tau^2+vW_{\word{AABBCC}}$,
where $W_{\word{AABBCC}}$ is the tail web with leading tensor word
$\word{AABBCC}$ \cite[\S\S6--8]{G26b}.
Now the tail has to supply the $v$. Its constant term
is zero, and we have already ruled out negative degrees. So we
take the constant term everywhere else. For instance, with one
middle block we start in $*$ and end in $\word{ABC}$ with weight
two. Only the tail $\word{ABCABC}$ picks this up.
Thus the two linear coefficients are the entries of $(0,1)K^k$,
as in \autoref{fig:strip-states}. Since $K^2=2I_2$, this gives the two cases.

It remains to identify the linear coefficients with ordinary $\mu$.
The length gaps from $\pi(a_k)$ and $\pi(a'_k)$ to $y_k$ are $17k+24$ and $17k+21$, respectively. For a word $a$ of content
$(N,N,N)$ we have $\ell(\pi(a))=3N^2-\inv(a)$, counting inversions
in the order $\word A<\word B<\word C$. Here
$\inv(c_k)=21+46k+27\binom{k}{2}$ and $\inv(a_k)=3\binom{6+3k}{2}$.
Changing the tail removes three inversions.
In $\word{ABCABC}$ the first $\word B$ passes the
second $\word A$ when we sort the word. The first $\word C$
passes the second $\word A$ and the second $\word B$. Inversions
with the prefix stay the same.
Write $x=\pi(a)$, $y=\pi(c_k)$ and $d=\ell(y)-\ell(x)$.
With FKK's quantum parameter $z=-v^{-1}$, the coefficient of the
tensor word $a$ in $b_{c_k}$ is $v^dP^{J,+}_{x,y}(v^{-2})$, where $P^{J,+}$ is the
alternating parabolic KL polynomial for $W_J=S_N^3$
\cite[Theorem~$2.5'$]{FKK98}, \cite[(4A.3)]{G26b}.
A term $q^j$ thus appears at $v^{d-2j}$. In our
one-block example the gap for $a_1$ is $41$, so the $2$ we just
found at $v$ sits at $q^{20}$. Why does it survive the passage
from the parabolic to the ordinary polynomial?
For an odd gap $d$, the other terms in Deodhar's alternating
formula \cite[Theorem~1.3(2), equation~(1.6)]{FKK98} have the form
$\pm P_{xu,y}$, with $u$ a nonidentity element of $W_J$.
Minimality gives $\ell(xu)=\ell(x)+\ell(u)$, and $xu\ne y$ since the
cosets differ. Thus any such term has degree strictly below $(d-1)/2$.
Only $P_{x,y}$ contributes to the top allowed degree. For an even gap the linear term vanishes
by parity. This completes the proof of \autoref{thm:strip}.
\end{proof}

\begin{remark}\label{rem:strip}
The same number occurs before correcting the web. Number its flowers
$0,\ldots,k$. Neighboring rings have one dual edge between them.
Select the rings $k,k-2,\ldots$ of positive index. These are disjoint
and nonadjacent, with a unique pairing and two orientations per cycle.
Their exact red graph gives $\pm2^{\lceil k/2\rceil}$ by
\eqref{eq:robert}. A direct identification with the tensor coefficient
is open.
Here is the strip for $k=3$, straightened out with
the start block on the right. Choose rings $3$ and $1$. Either
can be reversed independently, giving $2\cdot2=4$ orientations.
\[
\begin{tikzpicture}[x=1cm,y=1cm,line cap=round,line join=round,
    web/.style={draw=flowerblue,line width=.72pt},
    ring/.style={draw=flowerred,line width=.93pt},
    every node/.style={font=\small,inner sep=1pt}]
  \def\core{(0,.93)--(.53,1.3)--(.48,1.95)--(0,2.25)
                      --(-.48,1.95)--(-.53,1.3)--cycle}
  \foreach \idx/\off in {0/10.2,1/6.8,2/3.4,3/0}{
    \begin{scope}[xshift=\off cm]
      \ifodd\idx\def\shade{flowerice}\else\def\shade{white}\fi
      \draw[web,fill=flowerred!16] \core;
      \node at (0,1.58) {$\idx$};
      \foreach \sgn in {-1,1}{
        \begin{scope}[xscale=\sgn]
          \draw[web,fill=\shade] (0,.93)--(.53,1.3)--(1.17,1.3)
              --(1.7,.93)--(1.7,0)--(0,0)--cycle;
          \draw[web,fill=\shade] (.53,1.3)--(1.17,1.3)--(1.22,1.95)
              --(1.07,2.43)--(.705,2.43)--(.48,1.95)--cycle;
          \draw[web,fill=\shade] (0,2.25)--(.48,1.95)--(.705,2.43)
              --(.605,2.98)--(.30,3.13)--(0,2.89)--cycle;
          \draw[web] (1.07,2.43)--(1.23,2.83) (.605,2.98)--(.79,3.32)
              (.30,3.13)--(.30,3.37)--(.13,3.67) (.30,3.37)--(.47,3.67);
        \end{scope}
      }
      \ifodd\idx
        \ifnum\idx=1 \def\sense{1}\else\def\sense{-1}\fi
        \begin{scope}[xscale=\sense]
          \foreach \p/\q in {{.82,.66}/{.85,1.80},{.85,1.80}/{.32,2.62},
              {.32,2.62}/{-.32,2.62},{-.32,2.62}/{-.85,1.80},
              {-.85,1.80}/{-.82,.66},{-.82,.66}/{.82,.66}}{
            \draw[ring] (\p)--(\q);
            \draw[ring,-{Stealth[length=4.6pt,width=4.2pt]}]
               (\p)--($(\p)!.59!(\q)$);
          }
          \foreach \p in {{.82,.66},{.85,1.80},{.32,2.62},{-.32,2.62},{-.85,1.80},{-.82,.66}}
            \draw[red hexagon vertex] (\p) circle[radius=1.45pt];
        \end{scope}
      \fi
    \end{scope}
  }
  \foreach \off in {1.7,5.1,8.5}{
    \begin{scope}[xshift=\off cm]
      \draw[web,fill=flowerpale] \core;
      \draw[web] (0,2.25)--(0,2.66);
    \end{scope}
  }
  \foreach \off/\sgn in {0/-1,10.2/1}{
    \begin{scope}[xshift=\off cm,xscale=\sgn]
      \draw[web] (1.7,0)--(2.19,-.16);
      \foreach \xx/\yy in {1.7/.93,1.22/1.95}
        \draw[web] (\xx,\yy)--(\xx+.25,\yy+.17)--(\xx+.64,\yy+.11)
                    (\xx+.25,\yy+.17)--(\xx+.36,\yy+.52);
    \end{scope}
  }
\end{tikzpicture}
\]
In the tensor calculation $(0,1)K^3=(4,0)$. We do not know
how to read a tensor contribution off an individual orientation.

For $k=0$ the raw coordinate at $a_0$ is $1+7v^2+11v^4+2v^6$.
The matching summand supplies its constant term
(see \autoref{thm:flower-pairing}). The other terminal word $a'_0$ has
linear coefficient one after correction.
\end{remark}

\subsection{Varying the boundary word}

Let $\mathcal A_k$ consist of $\omega=(\word{ABC})^4$ followed by $k$
words of length nine and one of length six, each dominant and balanced.
\begin{lemma}\label{prop:strip-sum}
Every nonzero $\mu(\pi(a),y_k)$ for $a\in\mathcal A_k$ is a power of two.
Let $[t^j]\Phi_k(t)$ count the words with coefficient $2^j$. Then
\[
 \Phi_0(t)=1,\qquad \Phi_1(t)=2+t,\qquad \Phi_{k+2}(t)=3\Phi_{k+1}(t)+(2+t)\Phi_k(t).
\]
In particular, the sum of these mu-coefficients is $4^k$.
\end{lemma}

\begin{proof}[Proof of \autoref{prop:strip-sum}]
Only six of the $42$ possible middle words survive in degree zero.
Their transfers on the states $(\word{ABC},*)$ are as follows,
with $E_{ij}$ the matrix unit in row $i$ and column $j$, and $K$ the constant transfer for $(\word{ABC})^3$ from the preceding proof.
\[
\begin{array}{lc}\toprule
 \text{middle word}&\text{transfer}\\ \midrule
 \word{ABCABCABC}&K\\
 \word{AABBACBCC},\ \word{AABCBCABC}&E_{21}\\
 \word{ABABACBCC},\ \word{ABACBCABC},\ \word{ABCAABBCC}&E_{11}\\ \bottomrule
\end{array}
\]
The local tables give no transitions to other states. Of the five possible
tails, only the two in \autoref{fig:strip-states} contribute in degree one.
For instance, with one middle block we use the
second row of each matrix since we start at $*$.
The three $E_{11}$ words give zero. With tail $\word{ABCABC}$
each $E_{21}$ word gives one and the $K$ word gives two.
This is the $2+t$ in $\Phi_1(t)$.
A given word specifies at most one path from the initial state $*$,
and its terminal word specifies the final state. Thus its nonzero entry
is $2^j$, where $j$ counts uses of the weight-two arrow. Mark that arrow
by $t$ and sum over all words. This gives
\[
 \Phi_k(t)=(0,1)\begin{pmatrix}3&1\\2+t&0\end{pmatrix}^{k}\binom11 .
\]
The characteristic polynomial gives the recurrence. At $t=2$ both row
sums are four, giving $\Phi_k(2)=4^k$.

Varying the blocks reduces the all-$\word{ABC}$ length gap by at most
$9k+3$, so all words considered have length below $\ell(y_k)$.
For comparable pairs the linear term gives $\mu$ as above. For
incomparable pairs it vanishes by triangularity. For instance,
at $k=1$ the word $\omega\word{AAABBBCCC}\word{AABBCC}$ has gap $29$.
Its permutation has eight entries at most $15$ in its first $18$ positions,
whereas $y_1$ has nine. Hence the pair is incomparable.
Call this word $a$. The first $18$ positions are the
$\word C$ and $\word B$ blocks. Count the dots up to height $15$
in these two blocks.
\[
\begin{tikzpicture}[x=.207cm,y=.207cm,
    every node/.style={inner sep=1pt,font=\small}]
  \foreach \off/\permname/\counted/\vals in {
   0/{\pi(a)}/8/{3,6,9,12,19,20,21,26,27,2,5,8,11,16,17,18,24,25,1,4,7,10,13,14,15,22,23},
   36/{y_1}/9/{9,11,12,18,20,21,24,26,27,3,5,6,13,14,15,22,23,25,1,2,4,7,8,10,16,17,19}}{
    \begin{scope}[shift={(\off,0)}]
      \fill[flowerice!60] (0,0) rectangle (27,27);
      \fill[flowerpale] (0,0) rectangle (18,15);
      \draw[step=1,flowerblue!18,line width=.23pt] (0,0) grid (27,27);
      \draw[flowerblue!65,line width=.5pt] (0,0) rectangle (27,27)
                  (9,0)--(9,27) (18,0)--(18,27);
      \draw[flowerred,line width=.68pt] (0,0) rectangle (18,15);
      \foreach \x/\ltr in {4.5/C,13.5/B,22.5/A}
        \node[font=\small\ttfamily,text=flowerblue] at (\x,28.3) {\ltr};
      \foreach \val [count=\j] in \vals{
        \ifnum\j<19 \ifnum\val<16
          \fill[lava] (\j-.5,\val-.5) circle[radius=1.53pt];
        \else
          \fill[flowerblue] (\j-.5,\val-.5) circle[radius=1.29pt];
        \fi\else
          \fill[flowerblue] (\j-.5,\val-.5) circle[radius=1.29pt];
        \fi
      }
      \node[anchor=east,font=\scriptsize] at (-.42,14.5) {$15$};
      \node[font=\scriptsize] at (17.5,-1.3) {$18$};
      \node at (13.5,-3.45) {$\permname$\quad $\counted$ dots};
    \end{scope}
  }
\end{tikzpicture}
\]
For $\pi(a)\le y_1$ the left count would have to be at least
the right count in every such rectangle. The length gap already
rules out the reverse inequality.
\end{proof}

\begin{example}
$\Phi_3(t)=28+16t+t^2$. There are $28$ words with $\mu=1$, sixteen with
$\mu=2$ and one with $\mu=4$.
\end{example}

\subsection{The all-top chain}\label{sub:all-top}

In the strip a single coefficient could be large.
What happens if we go back to the overlapping flowers of
\autoref{sec:chains}? Here we let the lower word run through
all balanced words of the given length.

Fork the negative legs of the all-top chain in \autoref{sec:chains},
obtaining $W_n^+,R_n^+$ on $3N$ positive ends, where $N=3n+3$ is the number of each letter in their tensor words.
Before forking, take the leftmost leg (the lower one in a tie) to be
positive. Start just before that leg and read clockwise. Let $c_n^+$ be the leading tensor word of $W_n^+$ and put
$y_n^+=\pi(c_n^+)$. For the parabolic subgroup $W_J=S_N\times S_N\times S_N$, write $(S_{3N})^J$
for the minimum-length representatives of the cosets $xW_J$.

\begin{lemma}\label{prop:square-mass}
For $x\in(S_{3N})^J$, every $\mu(x,y_n^+)$ is zero or one. The number of
ones is
\[
 \sum_{x\in(S_{3N})^J}\mu(x,y_n^+)^2=
 \begin{cases}
 66,& n=1,\\
 169\cdot3^{n-2}+9n-2,& n\ge2.
 \end{cases}
\]
\end{lemma}

\begin{proof}
By \autoref{thm:chain-order}, $W_n-R_n$ is the class of one self-dual
indecomposable in characteristic zero. Each fork multiplies its normalized
double by $1+v^2$, by digon removal. The forked complement $B_n^+=W_n^+-R_n^+$ still has scalar
degree-zero endomorphisms and none in negative degrees. Hence
$B_n^+$ is the dual canonical vector with leading word $c_n^+$.

Write $u_a$ for the standard tensor coordinate of $B_n^+$ at $a$.
We compare two counts.
Closing the web gives the sum of the squares of
the linear coefficients. Adding one cell at a time gives the
sum of the coefficients themselves. First, the dot product of the standard coordinates
of webs $f,g$ on $b$ output legs is $v^b\br{\overline f g}$, extended
bilinearly, with the bracket in $v$ as in \autoref{lem:mixed-hom}. Indeed, transposing a split gives $v$ times the reflected
merge \cite[\S3C]{G26b}. For a cup the factor is $v^2$ since the cup and cap
entries on $\word{AC},\word{BB},\word{CA}$ are $(1,v,v^2)$ and
$(v^{-2},v^{-1},1)$. Reversing a generator inverts the factor, so the
total power of $v$ is the increase in boundary size.

Take just one cup. Cut the circle along the dashed
line. Multiply the two weights and include the factor $v^2$ for
the two ends. This gives the square of the cup entry in each case.
\[
\begin{tikzpicture}[x=1cm,y=1cm,line cap=round,
    every node/.style={font=\small,inner sep=1pt},
    strand/.style={draw=flowerblue,line width=.85pt}]
  \node[anchor=east] at (-1.63,.34) {cap};
  \node[anchor=east] at (-1.63,-.34) {cup};
  \foreach \offset/\leftleg/\rightleg/\capwt/\cupwt/\term in
    {0/A/C/{v^{-2}}/1/{1^2},3.55/B/B/{v^{-1}}/v/{v^2},7.10/C/A/1/{v^2}/{(v^2)^2}}{
    \begin{scope}[shift={(\offset,0)}]
      \fill[flowerpale] (-.85,0) arc (180:0:.85)--cycle;
      \fill[flowerice] (-.85,0) arc (180:360:.85)--cycle;
      \draw[strand] (0,0) circle[radius=.85];
      \foreach \theta in {110,290}
        \draw[strand,-{Stealth[length=4.5pt,width=4pt]}]
          (\theta:.85) arc[start angle=\theta,delta angle=-25,radius=.85];
      \draw[black!55,densely dashed,line width=.45pt] (-.99,0)--(.99,0);
      \node[text=flowerblue] at (-1.16,0) {$\word{\leftleg}$};
      \node[text=flowerblue] at (1.16,0) {$\word{\rightleg}$};
      \node at (0,.34) {$\capwt$};
      \node at (0,-.34) {$\cupwt$};
      \node at (0,-1.36) {$\term$};
    \end{scope}
  }
  \node[anchor=east] at (-1.63,-1.36) {$v^2[3]=$};
  \foreach \x in {1.775,5.325}
    \node at (\x,-1.36) {$+$};
\end{tikzpicture}
\]

Now $u_{c_n^+}=1$ and all other $u_a$ lie in $v\Z[v]$.
The leading word contributes just $1$ to the dot
product. For every other word the only way to get degree two
is to take degree one on both sides of the cut.
Thus the coefficient of $v^2$ in the normalized double is
$\sum_{a\ne c_n^+}([v]u_a)^2$. For each balanced word $a\ne c_n^+$,
$[v]u_a=\mu(\pi(a),y_n^+)$ by the parabolic calculation in \autoref{sub:strip-transfer}.
\autoref{app:second-coefficient} evaluates this sum of squares, and
\autoref{app:row-count} sums the linear terms by adding one cell at a
time. Both give $169\cdot3^{n-2}+9n-2$ for $n\ge2$ and $66$ for $n=1$.
For example, the two-flower chain gives $185$ both
times. A single coefficient of $2$ would contribute $4$ to the
sum of squares and only $2$ to the sum.
Each $[v]u_a$ is a
nonnegative integer, so equality forces every one to be zero or one.
\end{proof}

\section{From flowers to large group cohomology}\label{sec:annular}

Finally, let us put everything on an annulus. The web gives us an affine permutation, and counting tableaux bounds its coefficients.

\subsection{Reading the annular webs}\label{sub:annular-reading}

\begin{figure}[htb]\centering
\includegraphics[width=.88\linewidth]{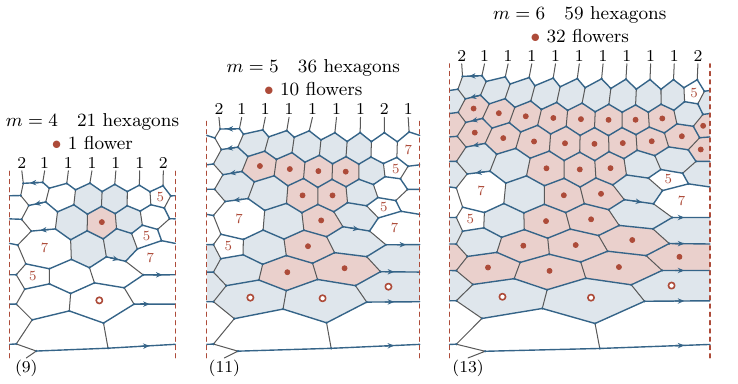}
\caption[Three cut-open near-Steinberg webs]{The cut-open webs for $m=4,5,6$.
Filled red dots mark flower centers. At open dots the petals meet again around
the annulus. Red numbers give face sizes (see \autoref{app:faces}).}\label{fig:annular}
\end{figure}

\begin{figure}[!htb]\centering
\includegraphics{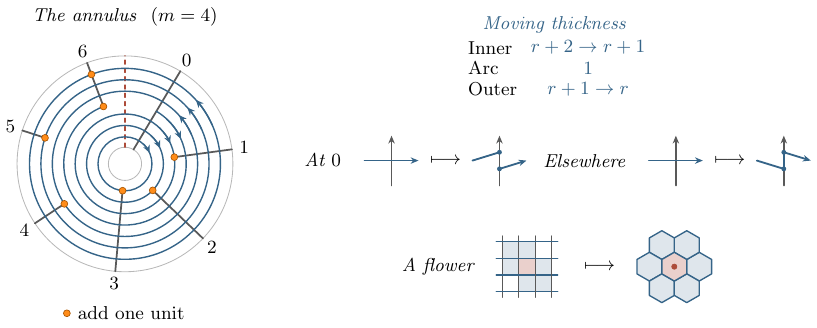}
\caption[Drawing the annular webs]{Number the spokes clockwise modulo $2m-1$.
From the hole out, add one unit at $r$ on the inner circles and at $-r$ on the
outer circles for $r=m-1,\ldots,1$. The arc ends at $-1$ ($-2$ for odd $m$).}\label{fig:annular-key}
\end{figure}

\begin{figure}[!htb]\centering
\includegraphics{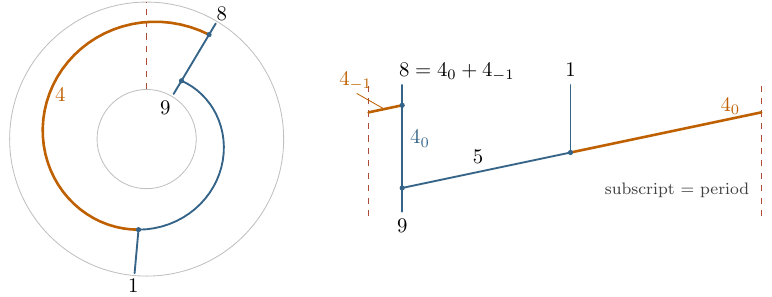}
\caption{The first forward sweep for $m=4$, on the annulus and cut
open. The gold strand leaves the strip on the right and returns on the
left, where $4+4=8$.}\label{fig:annular-first-sweep}
\end{figure}

\autoref{fig:annular} shows the annular symmetric webs for three near-Steinberg
examples \cite{SX10,Lue20,G26a}. Start at the bottom with a single strand of
thickness $N=2m+1$, the size of the affine permutation window.
Read the gray strands upwards and follow the arrows on the blue zigzags.
Thickness splits at a fork and adds at a merge. A strand leaving at
one dashed edge continues at the same height on the other.
See \autoref{fig:annular-key} for the drawing conventions.
\autoref{fig:annular-first-sweep} follows the first sweep for $m=4$.

For $m\ge2$ write $\tilde S_N$ for the affine symmetric group and $\rf=S_N$ for its finite subgroup, with longest element $w_0$. Put
$\rho=(m,m-1,\ldots,-m)$, $\theta=e_1-e_N$ and $\lambda=\rho-\theta$,
where the $e_i$ are the standard coordinate vectors, $\rho$ is the Weyl vector and $\theta$ is the highest root. We write the
affine window of $w$ as $[w(1),\ldots,w(N)]$, with $w(i+N)=w(i)+N$,
and write $t_\nu$ for translation by the sum-zero integer vector $\nu$, with window entries $t_\nu(i)=i+N\nu_i$ for $1\le i\le N$.
The web determines an affine permutation $C_m=u_mw_0$ as follows. Take
\[
 z=(m-1,\,-m+1,-m+2,\ldots,m-1,\,-m+1),
\]
interchanging the last two entries when $m$ is odd. We read these
windings from the three stages in \autoref{app:faces}, with $z_i$
indexed by residue $i$ before sorting the window.
The numbers $i-Nz_i$, $1\le i\le N$, give the window of $u_m$ in
increasing order and that of $C_m$ in decreasing order. In particular,
$C_m$ is longest in $C_m\rf$.

To locate $C_m$ in a double coset, start with the translation $t_\rho$.
Its descending window has entries $i+N(m+1-i)$. Left multiplication by the affine simple reflection $s_0$ moves the two extreme residues across the cut. This lowers the highest winding
by one and raises the lowest by one, giving the windings of $\lambda$.
For odd $m$ also multiply on the left by $s_{N-1}$.
The resulting window is that of $C_m$, so $C_m\in\rf t_\lambda\rf$.

For $C\in\rf t_\lambda\rf$ longest in $C\rf$, set
\[
 h_C(v)=v^{\ell(C)-\ell(w_0)}P_{w_0,C}(v^{-2}),\qquad
 a=\binom N2=m(2m+1),\qquad d_*=m(m-1)+(m-2)^2.
\]
The top possible KL coefficient is $[v]h_C$ when the length gap is odd. The number $a$ counts the positive roots in type $A_{N-1}$, and $d_*$ is the largest charge in the tableau construction of \eqref{eq:charge-product}.
Each increase of two in the $v$-degree lowers the KL degree by one.
We bound these coefficients by counting tableaux.

\begin{lemma}\label{cor:affine}
Fix $m\ge2$. For all sufficiently large primes $p$, the group
$G=\PSL_{2m+1}(\F_p)$ has a faithful absolutely irreducible
$\F_pG$-module $V_{m,p}$ that satisfies each of the three bounds in
\autoref{thm:affine} for $C=C_m$, with $\dim_{\F_p} H^d(G,V_{m,p})$
in place of $[v^d]h_{C_m}(v)$ and the same degree ranges.
In each bound the degree can be chosen before $p$.
\end{lemma}

For $m\ge4$ the number of interior hexagons grows quadratically.
There are $f_6(m)=2m^2-m-7-2\varepsilon$ hexagons, three pentagons and
$2+\varepsilon$ heptagons, where $\varepsilon=m\bmod 2$ (see \autoref{app:faces}). Thus the first estimate of \autoref{thm:affine}
gives a coefficient at least $2^{f_6(m)/4-O(m\log m)}$ within $O(m^2)$ degrees
of the degree-one coefficient. The full length gap has order $N^3$.

\subsection{From spherical to ordinary coefficients}\label{sub:averaging}\label{sec:averaging}

Let $n_\lambda$ be the longest element of $\rf t_\lambda\rf$.
The spherical formula \cite[Theorem~3.17(d)]{NR03} reads
$h_{n_\lambda}(v)=K_{\lambda,0}(v^2)$, where $K_{\lambda,0}(t)$ is the
weight-zero Kostka--Foulkes polynomial. The substitution $t=v^2$ doubles
degrees. The following lemma accounts for the remaining shift.

\begin{lemma}\label{lem:affine-averaging}
If $[t^j]K_{\lambda,0}(t)=A>0$, each $C$ in \autoref{thm:affine} satisfies
$[v^d]h_C(v)\ge A/N!$ for some $1\le d\le 2j+a$.
\end{lemma}

\begin{proof}
Consider $\cw_{w_0}\cw_C$. Left multiplication by a finite simple reflection
preserves the lower Bruhat ideal of $n_\lambda$, so the product is supported
there. Write $n_\lambda=xCy$ with $x,y\in\rf$. Since $Cy\le C$, the
standard term at $Cy$ occurs in $\cw_C$ at $v=1$, and multiplying by $x$ gives
$n_\lambda$. All terms are positive at $1$. Thus the coefficient $c(v)$ of
$\cw_{n_\lambda}$ in the KL basis is nonzero. It is bar-invariant with
nonnegative coefficients \cite{EW14}.

The coefficient of the standard basis element $H_{w_0}$ in $\cw_C$
is $h_C(v)$. Project $\cw_C$ onto the standard basis elements indexed by $\rf$.
Its finite right descents force this projection to be $h_C\cw_{w_0}$.
Left multiplication by $\cw_{w_0}$ preserves the span of each coset $\rf y$.
Comparing the standard $w_0$-coordinates gives
\[
 p_f(v)h_C(v)\ \ge_{\rm coeff}\ c(v)h_{n_\lambda}(v),
\]
where $\ge_{\rm coeff}$ means coefficientwise and $p_f$ is the symmetric
Poincar\'e polynomial of $\rf$, with $\cw_{w_0}^2=p_f(v)\cw_{w_0}$.
Choose an exponent $b\le0$ in $c(v)$. In degree $2j+b$ the right-hand side
is at least $A$. As $p_f(1)=N!$ and its support lies in $[-a,a]$, some
coefficient of $h_C$ in degree at most $2j+a$ is at least $A/N!$.
Finally $w_0<C$, so $h_C\in v\Z[v]$.
\end{proof}

\subsection{Counting low-charge tableaux}\label{sec:charge}

\begin{figure}[htb]
\centering\begin{tikzpicture}[x=.55cm,y=.53cm,font=\small]
  \foreach \shift/\first/\second/\cost in {0/4/2/0,10/3/3/3}{
    \begin{scope}[shift={(\shift,0)}]
      \foreach \j in {0,...,5}{
        \draw[gray!40] (\j,2)--(\j+.5,1)--(\j+1,2);
      }
      \foreach \j in {0,...,4}{
        \draw[gray!40] (\j+.5,1)--(\j+1,0)--(\j+1.5,1);
      }
      \foreach[count=\j from 0] \entry in {5,5,4,3,2,1,1}
        \node[fill=white,inner sep=1pt] at (\j,2) {$\entry$};
      \foreach[count=\j from 0] \entry in {4,4,3,2,2}
        \node[fill=white,inner sep=1pt] at (\j+1,0) {$\entry$};
      \foreach \j/\entry in {0/5,1/4,4/2,5/1}
        \node[fill=white,inner sep=1pt] at (\j+.5,1) {$\entry$};
      \node[fill=flowerice,inner sep=1pt,text=flowerblue] at (2.5,1) {$\first$};
      \node[fill=flowerice,inner sep=1pt,text=flowerblue] at (3.5,1) {$\second$};
      \node at (3,-.95) {charge contribution $\cost$};
    \end{scope}
  }
  \foreach \row/\level in {7/2,6/1,5/0}
    \node[anchor=east,font=\scriptsize] at (-.45,\level) {row $\row$};
\end{tikzpicture}
\caption{The first free choice for $m=4$. The two blue entries interlace
with the same neighbors. The right-hand choice forces a wrap from $6$ to $7$,
of charge $9-6=3$.}\label{fig:charge-roundings}
\end{figure}
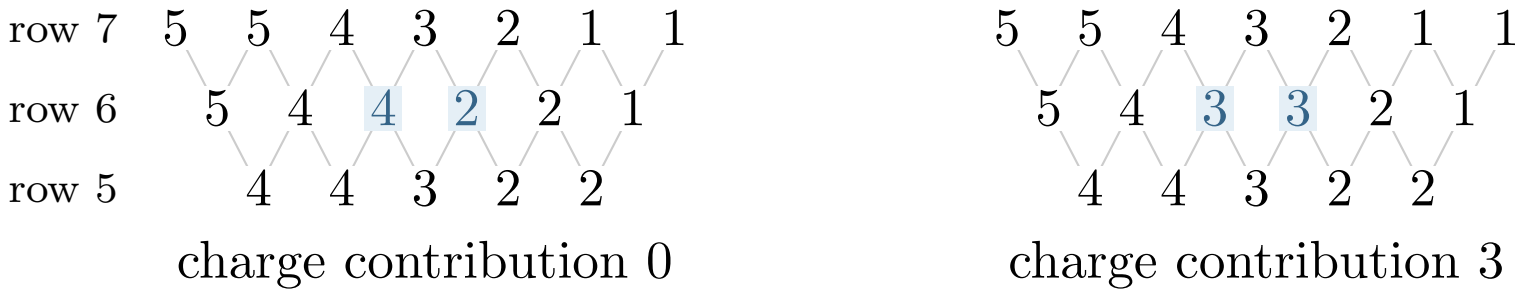

Put $c=m-1$ and shift $\lambda$ by $(c^N)=(c,\ldots,c)$.
Then $K_{\lambda,0}(t)$ counts semistandard tableaux of this shape with
$m-1$ copies of each letter, weighted by charge \cite[Theorem~4.12]{NR03}.
We construct some of them by choosing the shapes of the subtableaux on
$1,\ldots,i$. These shapes are the rows of a Gelfand--Tsetlin pattern.
Entry $(i,j)$ counts the boxes in tableau row $j$ with entries at most
$i$. In the charge scan, a wrap from $i$ to $i+1$ means restarting at the
right end of the reading word to find the next $i+1$. It contributes
$N-i$ to the charge. See \autoref{fig:charge-roundings}.

Start row $i$ with entries $B_{ij}=(N+i)/2-j-1$, $1\le j\le i$.
For $i\ge2$, subtract one from the first entry and add one to the last.
This fixes the odd rows. Take row two to be $(m-1,m-1)$. The entries in
each remaining even row are half-integers. Group them in consecutive pairs
and round one entry of each pair up and the other down. In the first and
last pairs always round the left entry up. Each middle pair gives a choice,
as in \autoref{fig:charge-roundings}.
Every rounded entry interlaces with the adjacent odd rows.
The row sums are $i(m-1)$ and the final row is the shifted $\lambda$.
This gives $2^{(m-1)(m-2)/2}$ distinct tableaux.

\begin{lemma}
The charge polynomial of these tableaux is
\begin{equation}\label{eq:charge-product}
 t^{m(m-1)}\prod_{s=3}^{m}\left(1+(2^{s-2}-1)t^{N-2s}\right)
 \ \le_{\rm coeff}\ K_{\lambda,0}(t).
\end{equation}
\end{lemma}

\begin{proof}
Read the tableau from bottom to top and each row from left to right.
In the right-to-left charge scan, matching $i$ to $i+1$ without wrapping
requires the latter in a strictly lower row. Let $a_i(r)$ count the
letters $i$ in the top $r$ rows. The number of wraps at this step is
the maximum of zero and the deficits $a_{i+1}(r)-a_i(r-1)$. Indeed,
these prefixes give all obstructions to a matching because the eligible
sets are nested. The greedy rule attains the bound by taking the nearest
eligible letter, or the rightmost remaining letter on a wrap.

Write $S_i(r)$ for the sum of the first $r$ entries of pattern row $i$,
padding with zeros. For $r\le i$ the deficit is
\[
 S_{i+1}(r)-S_i(r)-S_i(r-1)+S_{i-1}(r-1).
\]
For $r>i$ it vanishes. The base sum is $r(N+i-r-3)/2$, with
endpoint correction $-1$ for $0<r<i$ and zero at the ends.
Rounding adds $\epsilon_i(r)=\pm\tfrac12$ for even $i$ and odd $r$,
and zero otherwise. In the deficit the base contributes $1/2$, the endpoint
correction is nonpositive, and at most one rounding error survives.
Each step therefore wraps at most once, contributing $N-i$ when it does.

Steps $i=1,2$ have no wrap. Every odd step $i\ge3$ wraps, as its deficit
at $r=1$ is one. Together these steps contribute $m(m-1)$.
For $i=2s$, the rounding term is $-\epsilon_i(u)$ at the odd member $u$ of
$\{r-1,r\}$. A free pair beginning at $u$ has zero endpoint correction
at $r=u$. Thus the step wraps precisely when some free pair rounds down
first. Of the $2^{s-2}$ choices in row $2s$, exactly one avoids the wrap
($s\ge2$). The rows are independent, giving \eqref{eq:charge-product}.
\end{proof}

\begin{example}
For $m=4$ the product is $t^{12}(1+t^3)(1+3t)$. In degrees
$12,13,15,16$ our construction gives $1,3,1,3$ tableaux, respectively.
The corresponding coefficients of the full Kostka--Foulkes polynomial are
$25$, $59$, $255$ and $469$.
\end{example}

Since each step wraps at most once, these tableaux have charge at most $a$.
Some charge therefore occurs at least $2^{(m-1)(m-2)/2}/(a+1)$ times.
More precisely the top charge in \eqref{eq:charge-product} is $d_*$ and
its coefficient is $\prod_{j=1}^{m-2}(2^j-1)$.
\autoref{lem:affine-averaging} now gives the first bound in \autoref{thm:affine}.

\begin{lemma}\label{prop:charge-walks}
For every $\delta>0$ there is a $K_\delta$ such that, for all sufficiently
large $m$ and every $C$ in \autoref{thm:affine},
\[
 \max_{1\le d\le K_\delta m^2}[v^d]h_C(v)\ge 2^{(1-\delta)m^2}.
\]
\end{lemma}

\begin{proof}
Allow more roundings in each even row $2s\ge4$. Fix $h\ge1$, keep the
endpoint pairs, and round the $2s-4$ middle entries according to a walk
from $0$ to $0$ in $[-h,h]$, taking steps $+1$ for up and $-1$ for down.
Its height is twice the cumulative rounding error. Interlacing is unchanged
and the row sum is preserved. In a deficit the doubled errors at $r$ and
$r-1$ have opposite parity, each of absolute value at most $h$. Thus the
rounding contribution is at most $(2h-1)/2$. There are at most $h$ wraps
per step and the charge is at most $ha$.

Let $T_h$ be the adjacency matrix of the path on $-h,\ldots,h$.
The number of walks is $(T_h^{2s-4})_{00}$. Its top eigenvalue is
$\gamma_h=2\cos(\pi/(2h+2))$, and the squared central coordinate of the
normalized sine eigenvector is $1/(h+1)$. Since the power is even, the
number of walks is at least $\gamma_h^{2s-4}/(h+1)$. Multiply over
$3\le s\le m$, pigeonhole the charges, and apply \autoref{lem:affine-averaging}.
This gives
\[
 \max_{1\le d\le(2h+1)a}[v^d]h_C(v)
 \ \ge\ \frac{\gamma_h^{(m-1)(m-2)}}{(h+1)^{m-2}(ha+1)N!}.
\]
Fix $h$ with $\log_2\gamma_h>1-\delta$ and let $m$ grow.
\end{proof}

\subsection{The first spherical charges}

\begin{figure}[htb]
\centering\begin{tikzpicture}[x=.41cm,y=-.41cm,font=\scriptsize]
\foreach \r/\g in {1/3,2/3,3/2,4/1}{
  \foreach \j in {1,...,\g}{
    \draw[gray!58,fill=gray!10] (\j-1,\r-1) rectangle (\j,\r);
  }
  \foreach \a in {1,2}{
    \pgfmathtruncatemacro{\j}{\g+\a}
    \pgfmathtruncatemacro{\diag}{\r+\j}
    \ifnum\diag=6\relax
      \draw[flowerblue,fill=flowerice] (\j-1,\r-1) rectangle (\j,\r);
    \else
      \draw[flowerred,fill=flowerpale] (\j-1,\r-1) rectangle (\j,\r);
    \fi
    \node at (\j-.5,\r-.5) {$\diag$};
  }
}
\end{tikzpicture}
\caption{The staircase $\gamma$ (gray) and the band of new boxes for
$m=4$, $h=2$. Boxes on one antidiagonal carry the same row-plus-column
number and can be filled in any order.}\label{fig:affine-band}
\end{figure}
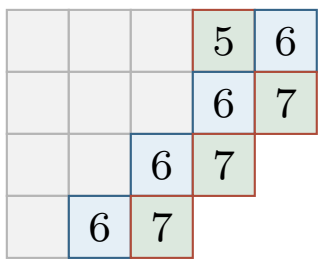

How far above the first charge does exponential growth begin?
Write $g_j=[t^j]K_{\lambda,0}(t)$. The positive coordinates of
$\lambda$ form $\gamma=(m-1,m-1,m-2,\ldots,1)$, of size
$k=m(m+1)/2-1$. The negative coordinates are their opposites in
reverse order. Extend each row of $\gamma$ by $h$ boxes, as below.
See \autoref{fig:affine-band}.

\begin{lemma}\label{prop:first-charges}
The first nonzero term occurs in degree $k$, and
$(g_k,g_{k+1},g_{k+2})=(1,m-1,(m-1)^2)$.
For each integer $h\ge1$,
\[
 \max_{k\le j\le k+hm} g_j\ge
 \frac{(m!)^{2h}}{m^2(hm)!\sum_{u=0}^{hm}\operatorname{part}(u)},
\]
where $\operatorname{part}(u)$ counts the partitions of $u$.
\end{lemma}

\begin{proof}
Write $V(\nu)$ for the irreducible $\GL_N$-module of highest weight
$\nu$. Let $M_d$ be the multiplicity of $V(\lambda)$ in
$\operatorname{Sym}^d(\mathfrak{gl}_N)$. By Kostant's harmonic decomposition
\cite[Proposition~2.1(1), equation~(4)]{LL20},
\[
 \sum_{d\ge0}M_dt^d=K_{\lambda,0}(t)\prod_{i=1}^N(1-t^i)^{-1}.
\]
By Cauchy's formula, $M_d$ sums the multiplicities in $\End(V(\mu))$ for
partitions $\mu$ of $d$ with at most $N$ parts. Here $\ell(\mu)$ counts the parts of $\mu$. Twisting by the $(m-1)$st power
of the determinant identifies the summand with the Littlewood--Richardson
coefficient $c_{\lambda+(c^N),\mu}^{\mu+(c^N)}$, where $c=m-1$.
This forces $\gamma\subseteq\mu$, so $g_j=0$ for $j<k$.

If $\ell(\mu)\le m+1$, the skew shape
$(\mu+(c^N))/(\lambda+(c^N))$ consists of $\mu/\gamma$ to the right of
column $c$ and a rotated $\gamma$ below and to the left. The components
share no rows or columns. Hence the multiplicity in $\End(V(\mu))$ is
the coefficient of $s_\mu$ in their Schur product, with $s_\nu$ denoting the Schur function of the straight or skew shape $\nu$,
\[
 [s_\mu]\bigl(s_{\mu/\gamma}s_\gamma\bigr)
 =\sum_\tau(c_{\gamma,\tau}^{\mu})^2.
\]
In degree $k$ only $\gamma$ contributes. In degree $k+1$ any of the
$m$ addable boxes contributes one. In degree $k+2$ two distinct addable
boxes contribute two, a horizontal domino in the first row contributes
one, and a vertical domino in the equal first two rows contributes one.
The remaining shape $(\gamma,1,1)$ contributes zero because the first $m$
coordinates of its highest weight $\mu-w_0\mu$ in $\End(V(\mu))$ sum to
$k-1$, while those of $\lambda$ sum to $k$. Thus
$(M_k,M_{k+1},M_{k+2})=(1,m,2\binom m2+2)$.
Dividing by the invariant series, which starts $1+t+2t^2$, gives
$(1,m-1,(m-1)^2)$ for the first three coefficients.

For the bound take $\mu=\gamma+(h^m)$. As in \autoref{fig:affine-band},
$\mu/\gamma$ has a first antidiagonal of size one, then $h-1$ of size
$m$, then one of size $m-1$. Fill by increasing antidiagonal, in any order
within each. This gives at least $(m!)^h/m$ standard tableaux. Write
$f^\nu$ for the number of standard tableaux of a straight or skew shape.
The skew character decomposition and Cauchy--Schwarz give
\[
 f^{\mu/\gamma}=\sum_\tau c_{\gamma,\tau}^\mu f^\tau,
 \qquad (f^{\mu/\gamma})^2\le(hm)!\sum_\tau(c_{\gamma,\tau}^\mu)^2.
\]
Thus $M_{k+hm}\ge (m!)^{2h}/(m^2(hm)!)$. In the harmonic formula
this multiplicity is a sum of $g_k,\ldots,g_{k+hm}$ with total weight at
most $\sum_{u=0}^{hm}\operatorname{part}(u)$, as claimed.
\end{proof}

Fix $0<\epsilon<1/e$ and take $h=\lfloor\epsilon m\rfloor$.
Stirling's formula and
$\log\sum_{u=0}^{hm}\operatorname{part}(u)=O(\sqrt{hm}+\log(hm+1))$ give a coefficient at
least $2^{(\epsilon\log_2(1/(e\epsilon))-o(1))m^2}$ within $\epsilon m^2$
charges of $k$. By \autoref{lem:affine-averaging}, the same exponential
rate holds in each $h_C$ in some degree between $1$ and
$2k+2\epsilon m^2+a$. The lower edge $k$ is specific to spherical charge. For any $\epsilon>0$,
choosing $0<\epsilon'<\min(\epsilon,1/e)$ gives some
$g_j\ge 2^{c_\epsilon m^2}$ with $k\le j\le k+\epsilon m^2$ for large $m$.

\subsection{The mean charge}

\begin{lemma}\label{prop:mean-charge}
The mean charge of a weight-zero tableau of shape $\lambda$ (after shifting)
is of order $N^{5/2}$. Each $h_C$ in \autoref{thm:affine} has a coefficient
at least $2^{a-O(N\log N)}$ in degree at most $2a\sqrt{N+1}+a$.
\end{lemma}
\begin{proof}
Write $m_\eta=\dim V(\lambda)_\eta$ for the dimension of the weight-$\eta$ subspace in the highest-weight module $V(\lambda)$. In the Weyl dimension formula each
root between two interior indices contributes a factor two. The other
factors are at least one. There are at most $(N-2)^N$ weights, since their
coordinates lie in $[-(m-1),m-1]$. The root operator moving one unit
from a positive to a negative coordinate is injective on that weight space.
Iterating shows that $m_0$ is maximal. Hence
$m_0\ge 2^{\binom{N-2}{2}}/(N-2)^N$.

Let $J$ be the charge of a uniformly chosen weight-zero tableau.
Fix a root $\alpha$. Of the $\mathfrak{sl}_2$-strings in direction
$\alpha$ through weight zero, choose one uniformly, counting multiplicities.
Write $K$ for its half-length. Then
$q_j=\Pr(K\ge j)=m_{j\alpha}/m_0$ is independent of $\alpha$ by Weyl
symmetry. The two means are related by
\[
 \mathbb E[J]=K'_{\lambda,0}(1)/m_0
 =\sum_{\alpha>0}\sum_{j\ge1}m_{j\alpha}/m_0=a\,\mathbb E[K].
\]
Indeed, differentiating $\prod_{\alpha>0}(1-te^{-\alpha})^{-1}$ at $1$
multiplies its value by $\sum_{\alpha>0}\sum_{j\ge1}e^{-j\alpha}$.
Multiply by the Weyl numerator and take the constant term.

The Cartan part of the quadratic Casimir vanishes on the zero-weight space.
For the raising and lowering operators $E_\alpha,F_\alpha$, the root contribution $E_\alpha F_\alpha+F_\alpha E_\alpha$ is
$2K(K+1)$ at the middle of a string. Taking traces gives
\[
 \mathbb E[K(K+1)]=\frac{(\lambda,\lambda+2\rho)}{2a}
 =\frac{N+1}{4}-\frac{4N-6}{N(N-1)}.
\]
Thus $\mathbb E[J]\le a\sqrt{N+1}/2$. At least half the tableaux have
charge at most $a\sqrt{N+1}$. Dividing $m_0/2$ by the number of these
possible charges and applying \autoref{lem:affine-averaging} gives the
claimed coefficient.

For the lower bound on the mean, the weights $j\alpha$ correspond
to tableau contents $(m-1)^N+j(e_u-e_v)$ for $\alpha=e_u-e_v$.
Thus the $q_j$ are log-concave by \cite[Theorem~2]{HMMS22}.
Since $q_0=1$, the decreasing successive ratios on the positive
support give $q_{i+j}\le q_iq_j$.
With $s=\mathbb E[K]$ this gives
$\mathbb E[K(K-1)]/2=\sum_{i,j\ge1}q_{i+j}\le s^2$.
The Casimir identity now gives $s\asymp\sqrt N$, as required.
\end{proof}

\begin{proof}[Proof of \autoref{thm:affine}]
The first bound, with $2d_*+a=6m^2-9m+8$, follows from \eqref{eq:charge-product} and
\autoref{lem:affine-averaging}, the second from \autoref{prop:charge-walks},
and the third from \autoref{prop:mean-charge} with $N=2m+1$.
\end{proof}

\subsection{From the web to group cohomology}

\begin{proof}[Proof of \autoref{cor:affine}]
Choose $C=C_m=u_mw_0$, with $u_m$ the increasing-window representative, and let $d$ be any of the degrees supplied by
\autoref{thm:affine}. We choose $p$ after $d$. We will obtain $V_{m,p}$
from the simple module of highest weight $u_m^{-1}\cdot_p0$. Our shifted
action at $p$ is
$(t_\nu\sigma)\cdot_p\eta=\sigma(\eta+\rho)+p\nu-\rho$.
Order the residues $i_j$ by decreasing $z_{i_j}$, breaking ties by
increasing residue, using the windings from \autoref{sub:annular-reading}.
For even and odd $m$ this gives, respectively,
\[
 (1,N-1,N-2,\ldots,2,N),\qquad
 (1,N,N-2,N-3,\ldots,2,N-1).
\]
For $\sigma(j)=i_j$, the window gives $u_m=t_{-z}\sigma$.
The shifted action then gives the coordinates $pz_{i_j}+j-i_j$ of
$u_m^{-1}\cdot_p0$.
For $p>N$ the successive differences lie in $[0,p-1]$, so the weight is
$p$-restricted. It is regular and nonzero, and its coordinates sum to zero.

In the convention of \cite[\S6B]{G26a}, the spherical formula and
KL inversion give the following formula for the parabolic KL
coefficient $m_{e,u_m^{-1}}(v)$, where $e$ is the identity.
\[
 m_{e,u_m^{-1}}(v)=v^{\ell(u_m)}P_{w_0,w_0u_m^{-1}}(v^{-2})
                =h_{C_m}(v).
\]
Here $\ell(C_m)=\ell(u_m)+\ell(w_0)$.
Take $p$ large enough for the eventual character formula and
$p>(4d+1)(N-1)$ for every chosen $d$.
By \cite[Theorem~4.5]{Lue20} with $y=e$ and $x=u_m^{-1}$, $[v^d]h_{C_m}$ is the degree-$d$ cohomology
dimension for the algebraic group with this simple highest-weight module.
The finite group $\SL_N(\F_p)$ has the same cohomology with the restricted
module by \cite[Theorem~7.5]{BNP01} with $s=d$, $r=1$, $u=u_m^{-1}$ and $\nu=0$. The weights in the comparison agree since
$u\cdot_p\nu=u\cdot_p0+p\nu=u_m^{-1}\cdot_p0$. The module has an absolutely irreducible
$\F_p$-form \cite[Proposition~5.3(a),(b)]{Lue20}.
Its root-lattice highest weight makes the center act trivially.
Quotienting by the center preserves cohomology since its order is prime to
$p$. The resulting nontrivial module for the simple group $\PSL_N(\F_p)$
is faithful.
\end{proof}

For $m=4$ set the parameter of the shifted action to $9$. Then the weight $u_4^{-1}\cdot_9 0$ is
$(6,7,7,7,7,7,7,6)$ in fundamental weight coordinates. Scott and
Sprowl use this weight at affine parameter $9$ and label it by $b$ with
$b\cdot_9(-2\rho)=u_4^{-1}\cdot_9 0$ \cite[\S2]{SS16}.
Since $-2\rho=w_0\cdot_9 0$ and $0$ is regular, $bw_0=u_4^{-1}$.
Conjugating by $w_0$ changes their negative affine wall to our positive
one and fixes the lower index $w_0$. Inverting the indices then gives
$(w_0bw_0)^{-1}=u_4w_0=C_4$. Scott and Sprowl compute the coefficient
modulo $2^{64}$, and \cite[Theorem~4.7]{Lue20} gives the exact value.

\subsection{How good are the bounds?}

Guralnick and Tiep ask how $\dim H^1$ can grow with rank and raise
the question of higher cohomology \cite[pp.~545--546]{GT11}.
In defining characteristic the root system
and $d$ bound $\dim H^d(G,V)$ uniformly over irreducible $V$
\cite[Theorem~1.2.1]{BNPPSS15}, with an explicit rank bound for $d=1$
in \cite[Theorem~B]{ParSte14}. The degree $d$ in our argument
can grow with $m$. How fast the near-Steinberg degree-one
coefficient grows, or equivalently how fast $\dim H^1$ grows for this
family in large characteristic \cite{And86,BNP01,Lue20}, remains open.
However, the third bound in \autoref{thm:affine} has the best possible leading
exponent uniformly over the double coset. At its longest element $n_\lambda$ the
coefficients sum to $\dim V(\lambda)_0$ by the spherical formula
\cite[Theorem~3.17(d)]{NR03}, and Weyl's dimension formula bounds this
by $2^{N(N-1)/2}$, with a factor of at most two per positive root.

\section{Computations, human contribution and AI declaration}\label{sec:methods}

See \cite{Gcode} for our code repository.

\subsection{Computations}
The source archive includes the programs and exact tables.
From the archive root, run \texttt{python3 -B code/verify.py}
to reproduce the checks below.
The binary double and strip use local tables to prove statements
for arbitrary lengths. The nil Hecke, charge and annular face checks
are for individual examples.

\begin{enumerate}
\item \textit{Flowers.} Two counts give the binary scalar, one by multiplying
the transfer matrices and one by orienting the red edges. For $n=13$ we
also reduce the mixed closure by squares and digons before cutting off any
prisms. The double uses six states for ordinary chains and $23$ for binary webs.
The full state, cap and matrix tables for binary webs are in
\texttt{code/binary-double-tables.json}. The program
\texttt{code/binary\_matrix\_audit.py} recomputes them independently.
\item \textit{Flags.} Tropical braid moves and standardization of the
boundary-depth tableaux give the Schubert labels. In $S_8$ and
$S_{13}$ the nil Hecke calculation gives the local forms directly.
In $S_{18}$ we use Bruhat order to discard masks that cannot reach
the lower label $x$ in \autoref{ex:three-flower-form}.
\item \textit{Finite coefficients.} Direct contraction gives $66$, $185$ and $532$
degree-one coordinates for the open all-top chains of one, two and three
flowers, respectively.
For the strip, \texttt{code/check\_strip.py} verifies all $27$ prefix
columns, $42$ middle readouts and five terminal readouts.
The script \texttt{code/check\_strip\_faces.py} checks the strip's
six-cycles and their attachments.
\item \textit{Annular coefficients.} The charge checks run through $m=7$
and the face counts through $m=30$. The optional SageMath checks
compare the first three Kostka--Foulkes coefficients with the staircase
calculation and the mean charge with root-weight multiplicities.
\end{enumerate}

\subsection{Human contribution}

This paper has a slightly convoluted, but very human, history.
In another world, it could have been part of the third author's PhD
thesis. Modulo memory flaws, here is how it went. 

While working on
\cite{MPT14}, Mackaay, Pan and the third author talked about studying
the modular behavior of foams. The verdict at the time was
``no one cares'' (blissful ignorance) so the paper stayed over $\mathbb{C}$.
The connections were already there, albeit not in a fully fledged form. 
Ben Webster had suggested using
skew Howe duality to relate the web algebra to cyclotomic KLR algebras
\cite[Proposition~5.18]{MPT14}, and Mackaay and the fourth 
author had related the
diagrammatic Soergel category to foams \cite{MV10}. The flower was also already there and
one of the examples that mattered. The authors of \cite{MPT14} missed
it in the first arXiv version, and Mikhail Khovanov pointed it out to
them.

Anyway, that is how life goes, and it took about fifteen years 
and the work on \cite{G26b,G26a}
for us to come back to the modular question. From there it went much
as in those papers, and was short and sweet. The other directions are natural continuations of \cite{G26b,G26a}.

\subsection{AI declaration}

We knew what should work, and ChatGPT and Codex
helped with the missing pieces, from exploring constructions and
developing mathematical arguments to implementing and running the
checks, drawing figures, and drafting and revising the manuscript.

\appendix
\hypersetup{next-anchor=appendix.prefix}
\section{The finite prefix calculation}\label{app:prefix}

The proof of \autoref{thm:strip} uses only the negative part of the
prefix and two constant-term calculations. Start with one input word $s$
of length three on $\word A,\word B,\word C$ in degree zero.
Read the operator string for the prefix web $P$ in \autoref{sub:strip-transfer}
from right to left, building the web in \autoref{fig:finite-prefix-web}
from the bottom up. The split $Y$ replaces one letter and the H-web $H$ replaces two, using the tensor rules of \cite[\S3C]{G26b}. Add degrees
and collect equal words.

Put $\omega=(\word{ABC})^4$. Only three of the $27$ inputs contribute
in negative degree. The table lists every such output, each with
coefficient one. Here $\mathcal E$ is a set of fourteen words.
\[
\begin{array}{@{}ccc@{}}\toprule
\text{input}&\text{degree}&\text{output}\\\midrule
\word{ABC}&-2&\omega\\
\word{ABC}&-1&\mathcal E\\
\word{ACB},\word{BAC}&-1&\omega\\\bottomrule
\end{array}
\qquad
\begin{array}{ll}
\multicolumn{2}{c}{\text{six words in }\mathcal E}\\[2pt]
\codeword{AABACBBACBCC} & \codeword{ABCABABACBCC}\\
\codeword{AABACBCBCABC} & \codeword{ABCABACBCABC}\\
\codeword{AABBCCABCABC} & \codeword{ABCABCAABBCC}
\end{array}
\]
The remaining eight words in $\mathcal E$ come from replacing one
$\word{ABC}$ in $\omega$ by $\word{ACB}$ or $\word{BAC}$.

Recall from \autoref{sub:strip-transfer} that $\tau$ and $\eta$ are
the tripod and its merge. Subtracting $v\tau^4\eta$ cancels $v^{-2}\omega$
in the $\word{ABC}$ column. The diagonal correction $\Delta^{-1}$ raises the
degree in the three listed columns by one, leaving only polynomial entries.
In the corrected prefix the $\word{AAA}$ column has a single constant
term, $\codeword{AABABBAACACC}$ with coefficient one. In the $\omega$
row every three-strand column has constant term zero, and the scalar
column $*$ has constant term one. The script \texttt{check\_strip.py} carries
out the same expansion.

\hypersetup{next-anchor=appendix.faces}
\section{Face counts in the annular webs}\label{app:faces}

Read the web from the inner boundary out. The $L=2m-1$ positions are
numbered cyclically from zero. The indices in the moves are taken
modulo $L$, with the seam between positions $L-1$ and $0$.
Initially position zero carries thickness
$N=2m+1$, and every other position is empty. A move of thickness $a$
splits the source strand if any thickness stays behind. It merges two
strands if the target is occupied. See \autoref{fig:annular-first-sweep}.

The index $t$ counts complete sweeps in each direction, starting at
zero. In \autoref{fig:annular-key} we use $r=m-1-t$, so $m+t\equiv-r\pmod L$.
Within a sweep, visit the positions $i$ in the listed order.
The first row below gives \autoref{fig:annular-first-sweep} at $m=4$, $t=0$.
Use all three rows in order to draw the webs in \autoref{fig:annular}.
Here $\varepsilon=m\bmod 2$. The indicator $\mathbf1_E$ is one if $E$ holds and zero otherwise.
\[
\begin{array}{@{}llll@{}}\toprule
\text{sweep}&t&\text{order of }i&\text{move and thickness}\\ \midrule
\text{forward}&0,\ldots,m-2&0,\ldots,L-1&i\to i+1,\quad a=m-t+\mathbf1_{\{i<m-1-t\}}\\
\text{partial}& &0,\ldots,L-2-\varepsilon&i\to i+1,\quad a=1\\
\text{backward}&0,\ldots,m-2&L-1,\ldots,0&i+1\to i,\quad a=m-1-t+\mathbf1_{\{i\ge m+t\}}\\ \bottomrule
\end{array}
\]
To read the leading term, label each unit of thickness by the period of its
input column in the periodic Schur matrix. All labels start at zero.
A forward move takes the smallest labels in the source row, and a backward
move takes the largest \cite[Algorithm~3.2 and Lemma~3.3]{LaiLuo17}.
These choices give the largest term at each move. The bidiagonal
multiplication formulas have coefficients in $\mathbb N[v,v^{-1}]$
\cite[Lemma~3.1]{LaiLuo17}, so this term survives. The Demazure product
is monotone in Bruhat order, so we can follow the largest term through
successive moves.
Periodicity subtracts one from each label crossing the seam forwards
and adds one on a backward crossing.

In forward sweep $t$ the moving strands have label $-t$. The drop in
thickness leaves one at $m-1-t$, and the other $m-t$ cross the seam and
return to position zero with label $-(t+1)$. Thus after the forward sweeps
position zero holds $m$ zeros and two copies of $1-m$. The partial sweep
takes one of the latter to $L-1-\varepsilon$. In backward sweep $t$,
$m-t$ strands labelled $t$ cross the seam. One stays at $m+t$ with label
$t+1$, and the other $m-1-t$ return to position zero. This gives the induction on $t$ in each direction.

In the longest representative the inverse window decreases within each
output block, so the larger input period comes first. Position zero now
gives $(m-1,1-m)$. Each position $j=1,\ldots,L-1$ contributes $j+1-m$,
with the extra $1-m$ in the last position for even $m$ and the penultimate
position for odd $m$. This gives exactly the winding vector $z$ of
\autoref{sub:annular-reading}. For $m=4$ it is
$(3,-3,-2,-1,0,1,2,3,-3)$.

For $m\ge4$ the face count has three parts.
\begin{enumerate}
\item \textit{Forward bands.} The two arcs between successive bridges
have lengths $2$ and $2$, or $1$ and $3$ across the cut. Together with
the two bridges they bound a hexagon. There are $(m-2)(m+1)/2$ such faces.
\item \textit{Reversal bands.} Their face lengths are $(5,6,\ldots,6,7)$
and $(7,6,\ldots,6,5)$, with $m$ faces in each band.
\item \textit{Backward bands.} There are $(m-2)(3m+1)/2-\varepsilon$ faces.
Number the band between backward sweeps $t$ and $t+1$ by $t$,
and put $j=L-1-\varepsilon$, the position where the partial sweep stops.
The pentagon lies between positions $j-1$ and $j$ in band
$t=j-m-1=m-3-\varepsilon$. For odd $m$ the next band, $t=m-3$,
also has a heptagon from $j$ to $0$ across the seam. All other faces
in the backward bands are hexagons.
\end{enumerate}
In total there are three pentagons, $2+\varepsilon$ heptagons and
\[
 \frac{(m-2)(m+1)}2+2(m-2)+\frac{(m-2)(3m+1)}2-1-2\varepsilon
 =2m^2-m-7-2\varepsilon
\]
hexagons. The script \texttt{check\_annular\_faces.py} traces the faces
from the cyclic edge orders and discards those meeting either boundary.

\hypersetup{next-anchor=appendix.double}
\section{The double of a flower chain}\label{app:double}
\subsection{Six states at a join}

Let $W_n$ be the marked chain of $n$ flowers and $R_n$ its matching
as in \autoref{sec:chains}. Cut the chain just before the first gray
leg at a join. The cut meets three strands. Doubling the web gives six ends, and reduction at
these ends gives the six webs below. Number the three strands from the
bottom and read products from left to right.
\begin{center}
\resizebox{.92\linewidth}{!}{\begin{tikzpicture}[x=6.0mm,y=5.6mm,line width=.72pt,line cap=round,line join=round]
\def\wire#1#2#3{\draw (#1,#3)--(#2,#3);}
\def\lowerH#1#2{%
  \pgfmathsetmacro{\hhL}{#1+.32*(#2-#1)}
  \pgfmathsetmacro{\hhR}{#1+.68*(#2-#1)}
  \foreach \y in {0,1}{\draw (#1,\y) .. controls (\hhL,\y) .. (\hhL,.5);
                        \draw (\hhR,.5) .. controls (\hhR,\y) .. (#2,\y);}
  \draw (\hhL,.5)--(\hhR,.5);
  \fill (\hhL,.5) circle[radius=.65pt] (\hhR,.5) circle[radius=.65pt];
  \wire{#1}{#2}{2}}
\def\upperH#1#2{%
  \pgfmathsetmacro{\hhL}{#1+.32*(#2-#1)}
  \pgfmathsetmacro{\hhR}{#1+.68*(#2-#1)}
  \foreach \y in {1,2}{\draw (#1,\y) .. controls (\hhL,\y) .. (\hhL,1.5);
                        \draw (\hhR,1.5) .. controls (\hhR,\y) .. (#2,\y);}
  \draw (\hhL,1.5)--(\hhR,1.5);
  \fill (\hhL,1.5) circle[radius=.65pt] (\hhR,1.5) circle[radius=.65pt];
  \wire{#1}{#2}{0}}
\begin{scope}\foreach \y in {0,1,2}{\wire{0}{2}{\y}}\node at (1,-.65) {$1$};\end{scope}
\begin{scope}[xshift=2.8cm]\upperH{0}{2}\node at (1,-.65) {$h_2$};\end{scope}
\begin{scope}[xshift=5.6cm]\lowerH{0}{2}\node at (1,-.65) {$h_1$};\end{scope}
\begin{scope}[xshift=8.4cm]
  \foreach \y in {0,1,2}{\draw (0,\y)..controls(.30,\y)..(.72,1);
                          \draw (1.28,1)..controls(1.70,\y)..(2,\y);}
  \fill (.72,1) circle[radius=.65pt] (1.28,1) circle[radius=.65pt];
  \node at (1,-.65) {$d$};
\end{scope}
\begin{scope}[xshift=11.2cm]\lowerH{0}{1.25}\upperH{1.25}{2.50}
  \node at (1.25,-.65) {$h_1h_2$};\end{scope}
\begin{scope}[xshift=14.3cm]\upperH{0}{1.25}\lowerH{1.25}{2.50}
  \node at (1.25,-.65) {$h_2h_1$};\end{scope}
\end{tikzpicture}}
\end{center}

The double $\overline W_nW_n$ is obtained by gluing $W_n$ to its reflection along the boundary.

\begin{lemma}\label{lem:ordinary-chain-double}
For every marking of $W_n$, the bracket $\br{\overline W_nW_n}$ has
degree $6n+6$ and leading coefficient two.
\end{lemma}

\begin{proof}
For $n\ge2$ the left cap gives a row $L$. An interior flower with its
preceding join gives a matrix $M_\sigma$, and the right cap
with its join gives a column $R_\sigma$. Write
$\sigma_j\in\{\mathtt T,\mathtt B\}$ for the top or bottom mark at the $j$th join
from the left. The bracket is
\[
 L M_{\sigma_1}\cdots M_{\sigma_{n-2}}R_{\sigma_{n-1}}.
\]
Set $s_i=\deg L_i$. In the order of the six webs above, $s=(5,4,4,6,3,3)$.
The following entries record the degree lost on passing from state $i$
to state $j$, and on closing at the right cap. The row and column labels $1,h_2,h_1,d,h_1h_2,h_2h_1$ name the six pictured webs.
\[
 \begin{array}{c|rrrrrr|r}
       &1&h_2&h_1&d&h_1h_2&h_2h_1& R_{\mathtt T}\\\hline
1      &0&0&0&2&0&0&0\\
h_2    &2&2&2&4&2&2&2\\
h_1    &2&0&0&2&0&0&2\\
d      &2&0&0&0&0&0&0\\
h_1h_2 &4&2&2&4&2&2&4\\
h_2h_1 &4&2&2&4&2&2&4
 \end{array}
 \quad
 \begin{aligned}
  \mathrm{loss}(i,j)&=6+s_j-s_i-\deg(M_{\mathtt T})_{ij},\\
  \mathrm{loss}(i,R_{\mathtt T})&=18-s_i-\deg(R_{\mathtt T})_i.
 \end{aligned}
\]
For the bottom mark interchange $h_1,h_2$ and $h_1h_2,h_2h_1$.
To obtain a row, glue its pictured web to the left ends of the middle
piece and resolve. A digon adds one to the degree, a circle adds two,
and a square gives the larger degree of its two resolutions. In a tie
add the leading coefficients. The same rule computes the caps. At $1,d$
the left cap, the diagonal transition and the right cap each have leading
coefficient one. The file \texttt{double\_transfer.py} also compares the
Laurent polynomials with uncut reductions through three flowers.

The losses along a path add up to $18+6(n-2)$ minus its degree.
By the cap column, a path of zero loss must end at $1$ or $d$. In the
column for each of these states only the diagonal entry is zero, for
either mark. Reading backwards gives two constant paths, each with
leading coefficient one. For $n=1$ use direct
reduction or the two unshifted summands of \cite[Theorem~4]{KK99}.
\end{proof}

\hypersetup{next-anchor=appendix.second-coefficient}
\subsection{The second coefficient}\label{app:second-coefficient}

In this subsection and the next, put every mark on top.
We need the coefficient two degrees below the leading term of the double.
The bracket is invariant under $v\mapsto v^{-1}$, so this is the
coefficient of $v^2$ in the normalized double of \autoref{sub:all-top}.
Set $t=v^{-2}$ and remove the top powers allowed above by putting
\[
 \tilde L_i=v^{-s_i}L_i,\qquad
 \tilde M_{ij}=v^{s_i-s_j-6}(M_{\mathtt T})_{ij},\qquad
 \tilde R_i=v^{s_i-18}(R_{\mathtt T})_i.
\]
These entries are polynomials in $t$. Write $l_j,r_j$ for the coefficients
of $t^j$ in the row and column, and $C,D$ for the constant and linear
coefficients of $\tilde M$. The local reductions give
\[
\begin{aligned}
 l_0&=(1,9,9,1,11,11),&
 r_0&=(1,0,0,1,0,0)^{\mathsf T},& Cr_0&=r_0,\\
 g&=(C-I)r_1+Dr_0,&
 g&=(61,0,26,62,0,0)^{\mathsf T},\\
 Cg-g&=52h,& h&=(2,0,1,2,0,0)^{\mathsf T},& Ch&=3h.
\end{aligned}
\]
Put $A_k=[t](\tilde L\tilde M^k\tilde R)$. The caps give
$A_0=209$. Since $Cr_0=r_0$, subtracting two consecutive products gives
$A_{k+1}-A_k=l_0C^kg=338\cdot3^k+19$. With $k=n-2$ this gives the first
row of the table below. The next two rows follow from the prism formula
of \autoref{lem:chain-closure} and $\br{\overline R_nR_n}=[3]^{3n+3}$. Recall that $[3]=v^2+1+v^{-2}$. Write $B_n=W_n-R_n$ for the class of the characteristic-zero complement in the web space.
Each entry is the coefficient of $t$ after division by $v^{6n+6}$
in the corresponding bracket.
\[
\renewcommand{\arraystretch}{1.2}
\begin{array}{l|c|l}
 &n=1&n\ge2\\\hline
 \overline W_nW_n &80&169\cdot3^{n-2}+19n+2\\
 \overline W_nR_n &13&8n+5\\
 \overline R_nR_n &6&3n+3\\\hline
 \overline B_nB_n &60&169\cdot3^{n-2}+6n-5
\end{array}
\]
The two mixed terms agree by symmetry. Each of the $3n+3$
forks adds a digon and a boundary point, multiplying the normalized
double by $1+v^2$. The constant term of the normalized double of $B_n$
is one, so the forks add $3n+3$ to its second coefficient. Thus the square sum of \autoref{prop:square-mass} is $66$ for $n=1$ and
$169\cdot3^{n-2}+9n-2$ otherwise. The local calculation is in
\texttt{square\_mass.py}. Direct contraction of the first three open
webs is in \texttt{tensor\_mass.py}.

\hypersetup{next-anchor=appendix.row-count}
\subsection{Counting the degree-one coordinates}\label{app:row-count}

We now use the same transfer notation for the $27$ color triples
in place of the six webs of the preceding calculation.
Cut the all-top chain on either side of an interior flower.
The three horizontal stubs on each side of \autoref{fig:open-chain-cell}
mark a cut. Their colors are shared by successive cells.

\begin{figure}[!htb]\centering
\begin{minipage}{.26\linewidth}\centering
\resizebox{.9\linewidth}{!}{\begin{tikzpicture}[line cap=round,line join=round,font=\small]
\draw[flowerblue,line width=.9pt] (2.833,1.500)--(2.333,0.750);
\draw[flowerblue,line width=.9pt] (2.333,0.750)--(2.833,0.000);
\draw[flowerblue,line width=.9pt] (0.833,-1.500)--(1.333,-2.250);
\draw[flowerblue,line width=.9pt] (1.333,2.250)--(0.833,1.500);
\draw[flowerblue,line width=.9pt] (1.333,0.750)--(0.833,0.000);
\draw[flowerblue,line width=.9pt] (0.833,-3.000)--(1.333,-2.250);
\draw[flowerblue,line width=.9pt] (3.000,-1.500)--(2.833,-1.500);
\draw[flowerblue,line width=.9pt] (2.833,3.000)--(2.333,2.250);
\draw[flowerblue,line width=.9pt] (0.833,3.000)--(1.333,2.250);
\draw[flowerblue,line width=.9pt] (1.333,-2.250)--(2.333,-2.250);
\draw[flowerblue,line width=.9pt] (1.333,-0.750)--(0.833,-1.500);
\draw[flowerblue,line width=.9pt] (2.833,-1.500)--(2.333,-2.250);
\draw[flowerblue,line width=.9pt] (0.500,1.500)--(0.833,1.500);
\draw[flowerblue,line width=.9pt] (1.333,0.750)--(2.333,0.750);
\draw[flowerblue,line width=.9pt] (1.333,-0.750)--(2.333,-0.750);
\draw[flowerblue,line width=.9pt] (2.333,2.250)--(2.833,1.500);
\draw[flowerblue,line width=.9pt] (2.833,0.000)--(2.333,-0.750);
\draw[flowerblue,line width=.9pt] (0.167,1.500)--(0.500,1.500);
\draw[flowerblue,line width=.9pt] (3.000,1.500)--(2.833,1.500);
\draw[flowerblue,line width=.9pt] (2.333,-0.750)--(2.833,-1.500);
\draw[flowerblue,line width=.9pt] (0.500,3.000)--(0.500,1.500);
\draw[flowerblue,line width=.9pt] (0.000,1.500)--(0.167,1.500);
\draw[flowerblue,line width=.9pt] (0.833,1.500)--(1.333,0.750);
\draw[flowerblue,line width=.9pt] (1.333,2.250)--(2.333,2.250);
\draw[flowerblue,line width=.9pt] (3.000,0.000)--(2.833,0.000);
\draw[flowerblue,line width=.9pt] (0.167,3.000)--(0.167,1.500);
\draw[flowerblue,line width=.9pt] (0.000,-1.500)--(0.833,-1.500);
\draw[flowerblue,line width=.9pt] (0.000,0.000)--(0.833,0.000);
\draw[flowerblue,line width=.9pt] (0.833,0.000)--(1.333,-0.750);
\draw[flowerblue,line width=.9pt] (2.833,-3.000)--(2.333,-2.250);
\fill[flowerblue] (2.833,-1.500) circle (.038);
\fill[flowerblue] (0.167,1.500) circle (.038);
\fill[flowerblue] (2.833,0.000) circle (.038);
\fill[flowerblue] (1.333,-2.250) circle (.038);
\fill[flowerblue] (0.833,1.500) circle (.038);
\fill[flowerblue] (1.333,-0.750) circle (.038);
\fill[flowerblue] (2.333,0.750) circle (.038);
\fill[flowerblue] (2.833,1.500) circle (.038);
\fill[flowerblue] (0.833,-1.500) circle (.038);
\fill[flowerblue] (2.333,-0.750) circle (.038);
\fill[flowerblue] (1.333,0.750) circle (.038);
\fill[flowerblue] (0.833,0.000) circle (.038);
\fill[flowerblue] (2.333,2.250) circle (.038);
\fill[flowerblue] (0.500,1.500) circle (.038);
\fill[flowerblue] (2.333,-2.250) circle (.038);
\fill[flowerblue] (1.333,2.250) circle (.038);
\node[right,inner sep=1.5pt] at (3.000,-1.500) {$a'^{-}$};
\node[above,inner sep=1pt] at (0.167,3.000) {$+$};
\node[left,inner sep=1.5pt] at (0.000,1.500) {$c^{+}$};
\node[right,inner sep=1.5pt] at (3.000,0.000) {$b'^{-}$};
\node[below,inner sep=1pt] at (0.833,-3.000) {$-$};
\node[right,inner sep=1.5pt] at (3.000,1.500) {$c'^{-}$};
\node[left,inner sep=1.5pt] at (0.000,-1.500) {$a^{+}$};
\node[left,inner sep=1.5pt] at (0.000,0.000) {$b^{+}$};
\node[above,inner sep=1pt] at (2.833,3.000) {$+$};
\node[above,inner sep=1pt] at (0.500,3.000) {$-$};
\node[below,inner sep=1pt] at (2.833,-3.000) {$+$};
\node[above,inner sep=1pt] at (0.833,3.000) {$-$};
\end{tikzpicture}}
\end{minipage}\hspace{.035\linewidth}
\begin{minipage}{.52\linewidth}
Read each cut from bottom to top. The three colors on a cut range
independently over $0,1,2$. The primed triple on the right becomes
the input of the next cell. Sum over the six free legs, four above
and two below.
\end{minipage}
\caption{One all-top cell. Bending the west inputs exposes
$a^+,b^+,c^+$. The three east outputs are negative.}
\label{fig:open-chain-cell}
\end{figure}

Write $F(f)$ for the sum of all standard tensor coordinates of $f$.
Recall that $B_n^+=W_n^+-R_n^+$ is the difference of the forked
web and its forked matching. For each fixed input a fork has two terms of weights $1,v$,
and a cup has weights $1,v,v^2$. With $N=3n+3$ forks, we get
\[
 F(B_n^+)=(1+v)^N\big(F(W_n)-(1+v+v^2)^N\big).
\]
The two terms in parentheses have constant terms $2$ and $1$.
The forks therefore contribute $N$ to the linear coefficient, and
subtracting the matching contributes $-N$. Hence
$[v]F(B_n^+)=[v]F(W_n)$.

For a coloring of \autoref{fig:open-chain-cell}, require distinct
colors at every vertex. An exposed edge of color $a$ has label $a$
if positive and $2-a$ if negative, with $\word A,\word B,\word C=0,1,2$.
Use the boundary orientation of \autoref{sub:all-top}.
From the western cut the clockwise output signs of the cell are
$(+,-,-,+)$ across the top, $(-,-,-)$ down the eastern cut, and
$(+,-)$ across the bottom. For labels $i,j$ on the two parallel
sides of a split or merge use the weights
\[
 w_{\mathrm{split}}(i,j)=v^{\mathbf1_{i>j}},\qquad
 w_{\mathrm{merge}}(i,j)=v^{-\mathbf1_{i<j}}.
\]
Bending the west inputs adds three cups
$\word{AC}+v\word{BB}+v^2\word{CA}$. Divide out $v^{a+b+c}$,
their weight for the west triple in the picture, where $a,b,c$ are the three cut colors from bottom to top. Sum over colorings with
both triples of colors on the cuts fixed to get a $27$-by-$27$ matrix $M$. The same rules
give a row $l$ for the left cap and a column $r$ for the right cap,
bending only the latter's inputs. Thus $F(W_n)=lM^{n-2}r$ for $n\ge2$.

For cut triples $000,001,\ldots,222$ in lexicographic order put
\[
 (s_i)=(2,2,2,1,1,1,2,2,3;\ 1,1,1,0,0,1,1,1,2;\ 1,1,2,1,1,1,2,2,3).
\]
Multiply $l_i,M_{ij},r_i$ by $v^{-s_i},v^{s_i-s_j},v^{s_i}$,
respectively. These changes cancel at each cut and leave polynomial
entries. Write $\tilde l,\tilde M,\tilde r$ for the
resulting row, matrix and column. Write $C,D$ for the constant and linear
coefficients of $\tilde M$ and $l^{(j)},r^{(j)}$ for the coefficients of
$v^j$ in $\tilde l,\tilde r$.
For example, with cut triples $111$ and $122$, the free legs
have color words $211020$ and $011220$, read clockwise from the
upper left. The split, merge and net cup exponents give
$8-7+2=3$ and $6-6+2=2$. Thus $M_{111,122}=v^3+v^2$.
The shift $s_{111}-s_{122}=-2$ gives $\tilde M_{111,122}=1+v$, so
$C_{111,122}=D_{111,122}=1$.
The coloring rules
give $l^{(0)}r^{(0)}=2$, $Cr^{(0)}=r^{(0)}$, $l^{(1)}r^{(0)}+l^{(0)}r^{(1)}=185$. Put
\[
 g=(C-I)r^{(1)}+Dr^{(0)},\qquad h=Cg-g.
\]
The only nonzero entries of $g$ and $h$, as computed by
the same rules in \texttt{color\_transfer.py}, are
\[
\begin{array}{c|rrrrrrr}
 &010&011&012&110&111&120&121\\ \hline
 g&26&26&52&35&35&26&26\\
 h&52&52&104&52&52&52&52
\end{array}
\qquad Ch=3h,\quad l^{(0)}g=347,\quad l^{(0)}h=676.
\]
Let $T_j=[v]\bigl(\tilde l\tilde M^j\tilde r\bigr)$.
Taking the linear term when one more cell is
inserted gives
\[
 T_{j+1}-T_j=l^{(0)}C^jg=347+676\frac{3^j-1}{2}=338\cdot3^j+9.
\]
Summing from $T_0=185$ gives
$T_{n-2}=169\cdot3^{n-2}+9n-2$. For one flower, direct contraction gives $[v]F(W_1)=66$.
Keeping the individual words in \texttt{tensor\_mass.py} also
gives $66$, $185$ and $532$ distinct linear terms for chains of one, two
and three flowers, respectively.

\hypersetup{next-anchor=appendix.four-rails}
\subsection{Four strands for the binary web}\label{app:four-rails}

Cut inside a polygon cell of the signed binary web $W_n^{\mathrm b}$ of
\autoref{sub:binary}. From bottom to top the dashed line
meets the lower rim, the lower and upper sides of the cell cycle, and
the upper rim. Writing $i'$ for the reflection of port $i$, the boundary
darts $0,\ldots,7$ in the tables correspond in order to
$1,2,3,4,4',3',2',1'$. The
four webs on the right are the only states that can occur on a
top-degree path. Each
state has the four original ends on its left and their reflections on its right.
\begin{center}
\raisebox{-.5\height}{\resizebox{.58\linewidth}{!}{%
 \tikzset{every picture/.append style={execute at end picture={%
   \foreach \x/\y in {5.180/-1.219,5.473/-.378}
     \filldraw[draw=red,fill=red,line width=.7pt] (\x,\y) circle[radius=.065];}}}%
 \input{figures/binary-cut}}}\hspace{.05\linewidth}
\raisebox{-.5\height}{\resizebox{.30\linewidth}{!}{\begin{tikzpicture}[x=7mm,y=5.5mm,line width=.7pt,line cap=round,line join=round]
\def\ports#1{\foreach \j in {0,1,2,3}{\draw[gray!65] (#1-.06,\j)--(#1+.06,\j);}}
\begin{scope}
 \foreach \j in {0,2}{
  \draw (0,\j) .. controls (.9,\j) and (.9,\j+1) .. (0,\j+1);
  \draw (2.5,\j) .. controls (1.6,\j) and (1.6,\j+1) .. (2.5,\j+1);}
 \node at (1.25,-.75) {$P$};
\end{scope}
\begin{scope}[xshift=3.25cm]
 \foreach \j in {0,1,2,3}{\draw (0,\j)--(2.5,\j);}
 \node at (1.25,-.75) {$I$};
\end{scope}
\begin{scope}[yshift=-2.8cm]
 \foreach \j in {0,3}{\draw (0,\j)--(2.5,\j);}
 \foreach \j in {1,2}{\draw (0,\j)..controls(.50,\j)..(.78,1.5);
                        \draw (1.72,1.5)..controls(2,\j)..(2.5,\j);}
 \draw (.78,1.5)--(1.72,1.5);
 \fill (.78,1.5) circle[radius=.68pt] (1.72,1.5) circle[radius=.68pt];
 \node at (1.25,-.75) {$H$};
\end{scope}
\begin{scope}[xshift=3.25cm,yshift=-2.8cm]
 \foreach \x/\d in {0/1,2.5/-1}{
  \foreach \j in {0,3}{\draw (\x,\j)..controls({\x+.9*\d},\j)..({\x+1.02*\d},1.5);}
  \foreach \j in {1,2}{\draw (\x,\j)..controls({\x+.36*\d},\j)..({\x+.45*\d},1.5);}
  \draw ({\x+.45*\d},1.5)--({\x+1.02*\d},1.5);
  \fill ({\x+.45*\d},1.5) circle[radius=.68pt] ({\x+1.02*\d},1.5) circle[radius=.68pt];}
 \node at (1.25,-.75) {$T$};
\end{scope}
\end{tikzpicture}}}
\end{center}

The following convention puts consecutive cuts in the same positions
even when several hexagons lie on one rail. The letter $A$ adds the
top-rail hexagon with corners $X,Y$, and $D$ adds a bottom-marked rung.
From left to right the vertices belong to the following pieces.
\[
\begin{array}{c|l}
 \text{piece} & \text{vertices assigned to it}\\\hline
 \text{left cap} & \text{left closing cell and first rung}\\
 A & X,Y\text{ and the four outer vertices of the added hexagon}\\
 D & \text{last bivalent vertex on each rail of the base cell and the next rung}\\
 \text{right cap} & \text{last two bivalent vertices and right closing cell}.
\end{array}
\]
Assign both cycle vertices over a polygon edge to the later of its two
endpoint pieces. The two legs at each marked corner stay with that corner. In particular,
the two filled ports pass straight through an $A$, from $1$
to $1$ and from $2$ to $2$, and likewise on the reflected sheet.

\begin{lemma}\label{lem:binary-top-degree}
The bracket of the double of $W_n^{\mathrm b}$ has degree equal to its number of
legs and leading coefficient two.
\end{lemma}

\begin{proof}
For $n\ge4$, reduce the doubled left cap and close the resulting set of
states under adjoining $A$ and $D$. This gives $23$ reduced webs on eight
ends. Let $L_i,R_i$ be the left and right cap coefficients at state
$i$, and $m^\sigma_{ij}$ the degree of the coefficient of the transition
$i\to j$ on a letter $\sigma\in\{A,D\}$, with $\deg0=-\infty$.
Write $|A|=10$, $|D|=6$ for their leg counts.

We bound the degree coming from each side of a cut. For a cut in state
$i$, the numbers $s_i,t_i$ below bound the respective contributions
after subtracting the leg counts of the letters on that side.
Indices follow the edge encodings in \texttt{binary-double-tables.json}.
\[
\begin{array}{c|rrrrrrrrrrrr}
i&0&1&2&3&4&5&6&7&8&9&10&11\\\hline
s_i&4&4&4&6&3&3&-1&3&7&3&-1&3\\
t_i&20&18&18&18&19&17&19&17&17&17&19&17\\[2pt]
i&12&13&14&15&16&17&18&19&20&21&22&\\\hline
s_i&3&2&6&0&4&6&0&2&3&3&1&\\
t_i&19&18&16&18&16&18&18&18&17&17&19&
\end{array}
\]
Indeed, digon and square resolution of the caps and the two local
pieces gives
\[
 \deg L_i\le s_i,\qquad s_i+m^\sigma_{ij}\le \lvert\sigma\rvert+s_j,\qquad
 \deg R_i\le t_i,\qquad m^\sigma_{ij}+t_j\le \lvert\sigma\rvert+t_i.
\]
The first two inequalities propagate the left bound one letter at a time,
and the last two propagate the right bound. The full Laurent entries are
in the same data file, generated by \texttt{binary\_double\_transfer.py}
from the two local pieces for $A$ and $D$.

For example, append $D$ to $P$ (state $0$).
The four reduction branches ending at $T$ (state $17$)
remove $8,6,6,4$ digons and no circles. The entry is
$[2]^8+2[2]^6+[2]^4$, where $[2]=v+v^{-1}$, so the leading term is $v^8$.
Both bounds are equalities, $s_0+8=|D|+s_{17}=12$ and
$8+t_{17}=|D|+t_0=26$. The transition to state $14$ also has degree
$8$, but $8+t_{14}=24<26$.

The table gives $s_i+t_i\le24$. Equality holds only at the four pictured
states $P,I,H,T$, with indices $0,3,8,17$. Thus a path can attain the
leg count $24+10\#A+6\#D$ of $W_n^{\mathrm b}$ only if it visits these states
at every cut and attains both bounds there. The left cap attains its bound at $H,T$,
the right cap at all four. For each letter $\sigma$ and source state $i$, the table gives the unique
target attaining both bounds.
\[
\begin{array}{c|cccc}
 \sigma\backslash i&P&I&H&T\\\hline
 A&P&I&I&P\\
 D&T&H&H&T
\end{array}
\]
\centerline{\includegraphics[width=.57\linewidth]{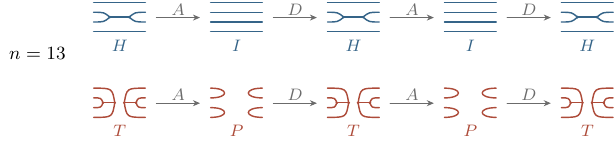}}
All the cap and transition terms used here have leading coefficient one.
Either starting state determines one path for any word, so the top
coefficient is two. For $n=2,3$ use the one- and two-flower cases of
\autoref{lem:ordinary-chain-double}, giving degrees $12,18$.
\end{proof}

\section{Relation cheat sheet}\label{app:foam-relations}

Read foams from bottom to top. A black dot on a facet acts by $X$ and has degree two.
We use Khovanov's integral relations \cite[\S3]{Kho04}, with the sphere and seam
signs of \cite[\S2]{MV07}. Over $\Z[a,b,c]$ the dot polynomial is
$P(X)=X^3-aX^2-bX-c$. Setting $a=b=c=0$ gives the ordinary relations.

\begingroup
\tikzset{sheet/.style={draw=flowerblue,fill=flowerice,line width=.72pt,line join=round},
  rim/.style={draw=flowerblue,line width=.65pt},
  backrim/.style={draw=flowerblue!65,densely dashed,line width=.45pt},
  seamline/.style={draw=flowerred,line width=.9pt},
  foamlabel/.style={font=\small,inner sep=1pt}}
\newcommand{\fcSphere}[1]{%
 \draw[sheet] (0,0) circle (.34);
 \draw[backrim] (-.34,0) arc[start angle=180,end angle=0,x radius=.34,y radius=.095];
 \draw[rim] (-.34,0) arc[start angle=180,end angle=360,x radius=.34,y radius=.095];
 \ifcase#1\relax\or\fill (0,.15) circle (1.3pt);\or
   \fill (-.095,.15) circle (1.3pt) (.095,.15) circle (1.3pt);\fi}
\newcommand{\fcTube}{%
 \path[sheet] (-.59,.43)..controls(-.31,.21) and (-.31,-.21)..(-.59,-.43)
  arc[start angle=180,end angle=360,x radius=.59,y radius=.115]
  ..controls(.31,-.21) and (.31,.21)..(.59,.43)
  arc[start angle=0,end angle=180,x radius=.59,y radius=.115]--cycle;
 \draw[rim] (0,.43) ellipse[x radius=.59,y radius=.115];
 \draw[backrim] (-.59,-.43) arc[start angle=180,end angle=0,x radius=.59,y radius=.115];
 \draw[flowerred,dashed,thin] (0,0) ellipse[x radius=.386,y radius=.075];}
\newcommand{\fcCaps}[2]{%
 \path[sheet] (-.48,.43)..controls(-.42,.17) and (.42,.17)..(.48,.43)
  arc[start angle=0,end angle=180,x radius=.48,y radius=.10]--cycle;
 \draw[rim] (0,.43) ellipse[x radius=.48,y radius=.10];
 \path[sheet] (-.48,-.43)..controls(-.42,-.17) and (.42,-.17)..(.48,-.43)
  arc[start angle=0,end angle=-180,x radius=.48,y radius=.10]--cycle;
 \draw[backrim] (-.48,-.43) arc[start angle=180,end angle=0,x radius=.48,y radius=.10];
 \foreach \n/\yy in {#1/.30,#2/-.30}{\ifcase\n\relax\or
  \fill (0,\yy) circle (1.15pt);\or
  \fill (-.095,\yy) circle (1.15pt) (.095,\yy) circle (1.15pt);\fi}}

\medskip\noindent\textit{Dots and spheres.}
Three dots on one facet give $X^3=0$ in the ordinary theory. In the universal
theory replace $X^3$ by $aX^2+bX+c$. In both, the sphere trace is
$\epsilon(1)=\epsilon(X)=0$ and $\epsilon(X^2)=-1$.
\begin{center}
\begin{tikzpicture}[baseline=(current bounding box.center)]
 \foreach \xx/\n/\v in {0/0/0,2.6/1/0,5.2/2/{-1}}{
  \begin{scope}[shift={(\xx,0)}]\fcSphere{\n}\node[right] at (.49,0) {$=\v$};\end{scope}}
\end{tikzpicture}
\end{center}

\noindent\textit{Neck cutting.}
Cut the tube along the dashed circle and cap both rims. Write $C_{ij}$ for
$i$ dots on the upper cap and $j$ on the lower. In the ordinary theory,
\begin{center}
\begin{tikzpicture}[baseline=(current bounding box.center)]
 \fcTube
 \node at (1.01,0) {$=$}; \node at (1.56,0) {$-$};
 \begin{scope}[xshift=2.40cm]\fcCaps{2}{0}\end{scope}
 \node at (3.37,0) {$-$};
 \begin{scope}[xshift=4.34cm]\fcCaps{1}{1}\end{scope}
 \node at (5.31,0) {$-$};
 \begin{scope}[xshift=6.28cm]\fcCaps{0}{2}\end{scope}
\end{tikzpicture}
\end{center}
Over $\Z[a,b,c]$ add $a(C_{10}+C_{01})+bC_{00}$ to the right-hand side.

\medskip\noindent\textit{The theta foam.}
Three disks meet along the oriented red circle. The entries $(r,s,t)$ count
dots on the upper, lower and middle disks, respectively. First reduce each count
to at most two by the dot relation.
\begin{center}
\begin{tikzpicture}[baseline=(current bounding box.center)]
 \path[sheet] (-.66,0)..controls(-.59,.70) and (.59,.70)..(.66,0)
  ..controls(.59,-.70) and (-.59,-.70)..cycle;
 \filldraw[draw=flowerred,fill=flowerpale,line width=.8pt] (0,0) ellipse[x radius=.66,y radius=.16];
 \draw[seamline,-{Stealth[length=3.5pt]}] (.30,.143)..controls(.17,.155) and (.02,.16)..(-.12,.158);
 \node[foamlabel] at (0,.34) {$r$}; \node[foamlabel] at (0,-.34) {$s$};
 \node[foamlabel] at (0,0) {$t$};
\end{tikzpicture}\qquad
$\displaystyle
 \theta(r,s,t)=\begin{cases}
 +1 &(r,s,t)\text{ is a cyclic permutation of }(1,2,0),\\
 -1 &(r,s,t)\text{ is a cyclic permutation of }(2,1,0),\\
 0 &\text{otherwise.}
 \end{cases}$
\end{center}
Reversing the seam reverses the sign.

\medskip\noindent\textit{Dot migration at a seam.}
In a transverse slice, let $X_i$ place a dot on facet $i$. The three elementary
symmetric polynomials in these commuting operators act as follows.
\begin{center}
\begin{tikzpicture}[baseline=(current bounding box.center)]
 \foreach \angle/\v in {90/1,210/2,330/3}{
  \draw[rim,line width=1.2pt] (0,0)--(\angle:.45);
  \node[foamlabel] at (\angle:.70) {$X_{\v}$};}
 \fill[flowerred] (0,0) circle (1.6pt);
\end{tikzpicture}\qquad
$\begin{aligned}
 X_1+X_2+X_3&=a,\\
 X_1X_2+X_2X_3+X_3X_1&=-b,\\
 X_1X_2X_3&=c.
\end{aligned}$
\end{center}

\noindent\textit{The colored zip and circle.}
When $P$ splits with invertible root differences, the projector onto color $x$
is $e_x=\prod_{y\ne x}(X-y)/(x-y)$. Distinct colors $x,y$ at a zip force the
third root on the seam's remaining facet. The zip followed by its reflection
acts by $\pm(x-y)$ on these colors, as in \autoref{fig:local-colors}.
Closing a cup decorated by $e_x$ with a cap gives $\epsilon(e_x)=-1/P'(x)$.

\begin{center}
\raisebox{-.5\height}{\includegraphics[height=1.95cm]{figures/colored-zip-reflection.pdf}}
\hspace{2.2cm}
\begin{tikzpicture}[baseline=(current bounding box.center)]
 \draw[sheet] (0,0) circle (.36);
 \draw[backrim] (-.36,0) arc[start angle=180,end angle=0,x radius=.36,y radius=.09];
 \draw[rim] (-.36,0) arc[start angle=180,end angle=360,x radius=.36,y radius=.09];
 \node[font=\scriptsize,inner sep=0pt] at (0,.16) {$e_x$};
 \node[right] at (.48,0) {$=-1/P'(x)$};
\end{tikzpicture}
\end{center}

\noindent\textit{Circle, digon and square removal.}
The foams give the following graded direct sums \cite[Lemma~2.9]{MV07}.
Here $[k]U$ means one copy of $U$ in each shift $k-1,k-3,\ldots,1-k$.
Taking graded ranks recovers \autoref{fig:background-web}.
\begin{center}
\resizebox{.86\linewidth}{!}{%
\begin{tikzpicture}[x=1cm,y=1cm,baseline=(current bounding box.center),
  web/.style={draw=flowerblue,line width=1pt,line cap=round,line join=round},
  disk/.style={draw=black!26,fill=black!2,line width=.4pt,dash pattern=on 1.7pt off 1.7pt},
  direction/.style={web,-{Stealth[length=3.4pt,width=3.5pt]}},
  source/.style={circle,draw=flowerblue,fill=flowerblue,inner sep=0pt,minimum size=2.9pt},
  sink/.style={circle,draw=flowerblue,fill=white,line width=.65pt,inner sep=0pt,minimum size=3.1pt},
  lab/.style={font=\small,inner sep=1pt}]

  \draw[disk] (0,0) circle (.74);
  \draw[web] (0,0) circle (.36);
  \draw[direction] (22:.36) arc[start angle=22,end angle=86,radius=.36];
  \node at (1.03,0) {$\cong$};
  \node at (1.51,0) {$[3]$};
  \draw[disk] (2.60,0) circle (.74);
  \node[lab] at (1.30,-1.02) {circle};

  \begin{scope}[xshift=4.70cm]
    \draw[disk] (0,0) circle (.74);
    \draw[web] (0,-.74)--(0,-.32) (0,.32)--(0,.74);
    \draw[direction] (0,-.72)--(0,-.45);
    \draw[direction] (0,.35)--(0,.64);
    \draw[web] (0,.32) .. controls (-.41,.18) and (-.41,-.18) .. (0,-.32)
                        .. controls (.41,-.18) and (.41,.18) .. cycle;
    \node[source] at (0,.32) {};
    \node[sink] at (0,-.32) {};
    \node at (1.04,0) {$\cong$};
    \node at (1.52,0) {$[2]$};
    \begin{scope}[xshift=2.61cm]
      \draw[disk] (0,0) circle (.74);
      \draw[web] (0,-.74)--(0,.74);
      \draw[direction] (0,-.72)--(0,-.45);
      \draw[direction] (0,.35)--(0,.64);
    \end{scope}
    \node[lab] at (1.30,-1.02) {digon};
  \end{scope}

  \foreach \position/\term in {9.40/0,11.40/1,13.40/2}{
    \begin{scope}[xshift=\position cm]
      \draw[disk] (0,0) circle (.74);
      \foreach \x/\y in {-1/1,1/1,-1/-1,1/-1}{
        \draw[web] ({.52326*\x},{.52326*\y}) -- ({.26*\x},{.26*\y});
        \ifnum\x=\y\relax
          \draw[direction] ({.507*\x},{.507*\y}) -- ({.352*\x},{.352*\y});
        \else
          \draw[direction] ({.29*\x},{.29*\y}) -- ({.455*\x},{.455*\y});
        \fi
      }
      \ifcase\term\relax
        \draw[web] (-.26,.26)--(.26,.26)--(.26,-.26)--(-.26,-.26)--cycle;
        \node[source] at (-.26,.26) {}; \node[source] at (.26,-.26) {};
        \node[sink] at (.26,.26) {}; \node[sink] at (-.26,-.26) {};
      \or
        \foreach \y in {-1,1}{
          \draw[web] (.26,{.26*\y}) .. controls
            (.13,{.13*\y}) and (-.13,{.13*\y}) .. (-.26,{.26*\y});
        }
      \or
        \foreach \x in {-1,1}{
          \draw[web] ({.26*\x},.26) .. controls
            ({.13*\x},.13) and ({.13*\x},-.13) .. ({.26*\x},-.26);
        }
      \fi
    \end{scope}
  }
  \node at (10.40,0) {$\cong$}; \node at (12.40,0) {$\oplus$};
  \node[lab] at (11.40,-1.02) {square};
\end{tikzpicture}}%
\end{center}
\endgroup

Here $a=b=c=0$. In Robert's notation a decorated planar web represents the foam
obtained by stacking $R\xrightarrow{i}U\xrightarrow{\redfoam}R$ with the indicated dots. Here $R$ is the matching, $\redfoam$ the reduction foam and $i$ its reflection.
A red vertex selects a face, a black dot marks a facet, and dashed arcs pair gray ends.
Once all red vertices have been removed, the remaining web stands for its identity foam.
The local identities below are \cite[Proposition~3.16]{Rob15}.

\begingroup
\tikzset{wr/.style={draw=flowerblue,line width=.9pt,line cap=round,line join=round},
 rd/.style={draw=flowerred,line width=.95pt,line cap=round},
 tip/.style={-{Stealth[length=3.7pt,width=3.1pt]}},
 pr/.style={gray!85,dashed,line width=.55pt}}
\def\rv#1{\fill[flowerred] #1 circle[radius=1.8pt];}
\def\fd#1{\fill[black] #1 circle[radius=2.0pt];}
\newcommand{\splitpatch}[1]{%
 \draw[wr] (-.85,.48)..controls(-.20,.48) and (-.20,-.48)..(-.85,-.48)
  (.85,.48)..controls(.20,.48) and (.20,-.48)..(.85,-.48);
 \draw[wr,tip] (-.81,.48)--(-.62,.45) (.81,.48)--(.62,.45);
 \rv{(-.85,0)}\rv{(.85,0)}
 \ifnum#1=1\relax\fd{(.3625,0)}\else\fd{(-.3625,0)}\fi}
\medskip\noindent\textit{Resolve a crossed edge (the E-relation).}
Unzip the crossed edge. The two terms place one dot on opposite sides of the
smoothing. Direct the red edge toward the face receiving the dot. Its coefficient
is $+1$ if the dotted side runs counterclockwise around that face and $-1$ if it
runs clockwise \cite[Figures~16--17 and Lemma~3.20]{Rob15}.
\begin{center}
\begin{tikzpicture}[baseline=(current bounding box.center)]
 \draw[wr] (-.85,.48)..controls(-.35,.48) and (-.18,.41)..(0,.25)
  ..controls(.18,.41) and (.35,.48)..(.85,.48)
  (-.85,-.48)..controls(-.35,-.48) and (-.18,-.41)..(0,-.25)
  ..controls(.18,-.41) and (.35,-.48)..(.85,-.48);
 \draw[wr,tip] (0,-.25)--(0,.18);\draw[wr] (0,.18)--(0,.25);
 \draw[rd] (-.85,0)--(.85,0);\rv{(-.85,0)}\rv{(.85,0)}
 \node at (1.33,0) {$=$};
 \begin{scope}[xshift=2.72cm]\splitpatch{1}\end{scope}
 \node at (4.12,0) {$-$};
 \begin{scope}[xshift=5.52cm]\splitpatch{2}\end{scope}
\end{tikzpicture}
\end{center}

\noindent\textit{Erase an isolated red vertex.}
With zero gray ends use the sphere trace above. With two gray
ends the following entries multiply the identity on the single remaining strand.
The top edge of the pictured digon runs counterclockwise around its interior.
\newcommand{\rdigon}[1]{%
 \path[fill=flowerpale] (-.43,0)..controls(-.28,.43) and (.28,.43)..(.43,0)
 ..controls(.28,-.43) and (-.28,-.43)..cycle;
 \draw[wr] (-.43,0)..controls(-.28,.43) and (.28,.43)..(.43,0)
 ..controls(.28,-.43) and (-.28,-.43)..cycle;
 \draw[wr,tip] (-.87,0)--(-.46,0) (.43,0)--(.84,0);
 \rv{(0,0)}
 \ifodd#1\relax\fd{(0,.3225)}\fi
 \ifnum#1>1\relax\fd{(0,-.3225)}\fi}
\begin{center}
\begin{tikzpicture}
 \foreach \x/\n/\val in {0/0/0,2.5/1/{+1},5/2/{-1},7.5/3/0}{
  \begin{scope}[shift={(\x,0)}]\rdigon{\n}\node at (0,-.64) {$\val$};\end{scope}}
\end{tikzpicture}
\end{center}
With four gray ends, an undotted square gives minus the identity on its chosen
smoothing. The dashed arcs specify which ends to join.
\newcommand{\rsquare}[1]{%
 \filldraw[fill=flowerpale,wr] (-.34,-.34) rectangle (.34,.34);
 \foreach \x in {-1,1}\foreach \y in {-1,1}{\draw[wr] (.34*\x,.34*\y)--(.59*\x,.59*\y);}
 \foreach \y in {-1,1}{\ifnum#1=1\relax
  \draw[pr] (-.33,.30*\y)..controls(-.14,.12*\y) and (.14,.12*\y)..(.33,.30*\y);
 \else\draw[pr] (.30*\y,-.33)..controls(.12*\y,-.14) and (.12*\y,.14)..(.30*\y,.33);\fi}
 \rv{(0,0)}}
\begin{center}
\begin{tikzpicture}[scale=.73]
 \foreach \x/\kind in {0/1,5.5/2}{
  \begin{scope}[xshift=\x cm]\rsquare{\kind}\node at (1.23,0) {$=-$};
   \begin{scope}[xshift=2.50cm]
    \foreach \s in {-1,1}{\ifnum\kind=1\relax
     \draw[wr] (-.58,.58*\s)..controls(-.15,.12*\s) and (.15,.12*\s)..(.58,.58*\s);
    \else \draw[wr] (.58*\s,-.58)..controls(.12*\s,-.15) and (.12*\s,.15)..(.58*\s,.58);\fi}
   \end{scope}
  \end{scope}}
\end{tikzpicture}
\end{center}

\noindent\textit{Which terms survive?}
At a selected $2k$-gon $f$ let $d$ be its red degree and $g=2k-2d$ its number of gray
ends. Each incoming arrow supplies one dot. Using the level from
\autoref{def:red-fitting}, the number of dots is
\[
 d-\operatorname{outdeg}(f)=2-g/2-\operatorname{lev}(f).
\]
In an exact graph the levels sum to zero. A nonfitting orientation therefore has
a face of positive level. There it gives a sphere with fewer than two dots or an
undotted digon, and that term vanishes. A fitting orientation has level zero
throughout, giving exactly two dots on a sphere, one on a digon and none on a square.

\medskip\noindent\textit{Why the signs agree.}
Group each edge sign with the face receiving its dot. At a digon the two ways
to contribute are $(+1)(+1)$ and $(-1)(-1)$. On a sphere the two dots lie on the
same oriented circle, so their edge signs multiply to $+1$ and the sphere trace
contributes $-1$. A square contributes $-1$ for either pairing. The resulting
sign is independent of the fitting orientation \cite[Lemmas~3.21--3.23]{Rob15}.

\medskip\noindent\textit{One and two flowers.} For one flower all six petals give digons. A fitting orientation puts one dot
on each, so one arrow forces the other five around the ring. Each of the two
cycles contributes $+\id_R$ in the pictured convention. This gives
$\redfoam i=2\,\id_R$ in \autoref{fig:red-fit}, up to the choice of signs for the generators.

For two flowers, contract the bivalent paths as in \autoref{fig:theta}. The octagon
$A$ needs two outgoing routes, and the hexagon $B$ needs one. Any of the three
routes can run from $B$ to $A$, and the other two are then forced. At $B$ the two
incoming dots evaluate on a sphere. All other selected faces give one-dot digons.
Thus the three terms have the same sign and the pairing has absolute value three.
\begin{center}
\resizebox{.63\linewidth}{!}{
\begin{tikzpicture}[x=1cm,y=1cm,line cap=round,line join=round,
  forward/.style={draw=flowerred!72!black,line width=.7pt},
  backward/.style={draw=flowerred,line width=1.12pt},
  branch/.style={circle,draw=flowerred,line width=.75pt,inner sep=1.65pt},
  >=stealth]
  \foreach \panel/\returnroute in {0/1,1/0,2/-1}{
    \begin{scope}[xshift={3.20cm*\panel}]
      \foreach \route in {1,0,-1}{
        \ifnum\route=\returnroute\relax
          \def\edgestyle{backward}\def\direction{-1}%
        \else
          \def\edgestyle{forward}\def\direction{1}%
        \fi
        \draw[\edgestyle]
          (-.92,0)--(-.66,{.39*\route})--(-.25,{.54*\route})
          --(.25,{.54*\route})--(.66,{.39*\route})--(.92,0);
        \draw[\edgestyle,->] ({-.18*\direction},{.54*\route})
                          --({.07*\direction},{.54*\route});
      }
      \node[branch,fill=flowerred] at (-.92,0) {};
      \node[branch,fill=white] at (.92,0) {};
      \node[anchor=east,inner sep=3pt,font=\small] at (-.92,0) {$A$};
      \node[anchor=west,inner sep=3pt,font=\small] at (.92,0) {$B$};
    \end{scope}
  }
\end{tikzpicture}}
\end{center}
To identify this count with the full integral pairing, one also needs the
reduction and its reflection to generate the two mixed Hom groups.
The colored zip and circle above supply the local units in the
proof of \autoref{lem:pigments}.

\endgroup

\section{A quick summary of the arguments}\label{app:plain-summary}

\begin{itemize}
\item \textit{Count orientations.} Reduce $U$ to its matching $R$ by
$\redfoam$ and let $i$ be its reflection. The calculation is essentially
Robert's \cite[Lemmas~3.20--3.23]{Rob15}. The two resolutions at a red
edge give its two arrow directions, with a dot at the head. A term
survives when every selected $2k$-gon sends out $k-2$ arrows. This
leaves two dots on a sphere, one on a digon and none on a square, so
every surviving term gives $\id_R$ with the same sign.

\item \textit{Prescribe the count.} Keep two counts at a cut, one for
each direction of the top rail. An extra hexagon sends $(s,1)$ to
$(2s,1)$, a bottom-marked rung sends it to $(s+1,1)$, and closing gives
$s+2$. So we read $n-2$ in binary, doubling for each new bit and adding
one when it is $1$. Each move costs only a few legs. The trick in
\autoref{sub:binary} is to realize these moves in a web while keeping
the red graph minimal. One and two flowers take care of $2$ and $3$.

\item \textit{Check the integral pairing.} The leading term of the
bracket of the mixed closure gives rank one in degree zero in both
directions. The point is to show that our two foams actually generate
over $\Z$. We choose three colors so that each local evaluation is a
unit, which forces $\redfoam$ and $i$ to be primitive
(see \autoref{lem:pigments}). The full pairing is then $\pm n$.

\item \textit{Pass to flags.} The foams have done the counting. The
route through cyclotomic KLR projectives and parity sheaves is
essentially in the literature, see e.g. \cite{JW17,LQR15,MPT14,Wil14}.
In \autoref{sec:flags} we check that the comparison works integrally
and follow the two labels all the way to full flags. With the cut and orientation chosen in the proof of
\autoref{thm:flags}, the $2r$ legs give flag size
$D=\lfloor3r/2\rfloor$. The tableau rule gives labels $x<w$
for the matching and its rational complement. Both RSK shapes have at most three rows. If $p\mid n$, the matching disappears
modulo $p$ and comes back once when we lift the indecomposable at
$w$ to characteristic zero. If $p\nmid n$, it already splits off
over $\Z_p$. Thus $[\cw_x]{}^p\cw_w=\mathbf1_{p\mid n}$.

The middle Bott--Samelson form at $x$ even remembers the whole integer,
through a $\Z/n\Z$ summand in its cokernel
(see \autoref{cor:integral-local-intersection}). From here we follow
Williamson. Every prime dividing $n$ gives Schubert torsion
\cite[proof of Theorem~3.7]{Wil14}. Taking $n=p$ gives flag size
$O(\log p)$ and counterexamples to both the Lusztig and James bounds
for sufficiently large $p$ \cite[Proposition~7.2 and \S8]{Wil17}.

\item \textit{Rearrange the flowers.} In the disk, each of $k$ disjoint
flowers gives a choice of projector or complement. The work is to
show that all $2^k$ products survive. A color switch inside each
flower, with the exterior fixed, does this
(see \autoref{lem:packing-projectors}). There are only exponentially many
labels in the number of legs, but quadratically many flowers, so
some shifted summand has to occur many times.

In the strip, we use the cut basis of \cite{G26b}. The calculation is
to make the dual canonical correction and see that only two states
matter in degree one. Each block switches the state, and two blocks
double the coefficient. This tells us which terminal word carries
the nonzero $\mu$-coefficient.

On the annulus, the windings give $C_m$. The spherical formula and
the passage to cohomology come from the literature
\cite{NR03,Lue20,BNP01}. We find many tableaux of the same low charge
and carry their count to $C_m$ by finite Weyl group averaging. If $A$
tableaux have charge $j$, this gives $[v^d]h_{C_m}\ge A/N!$ for some
$1\le d\le 2j+\binom{N}{2}$, where $N=2m+1$ and $h_{C_m}$ is the KL
polynomial at $w_0,C_m$ in the grading variable $v$. For sufficiently
large primes this coefficient is a degree-$d$ cohomology dimension.
\end{itemize}

\par\smallskip
{\centering\includegraphics[width=.94\linewidth]{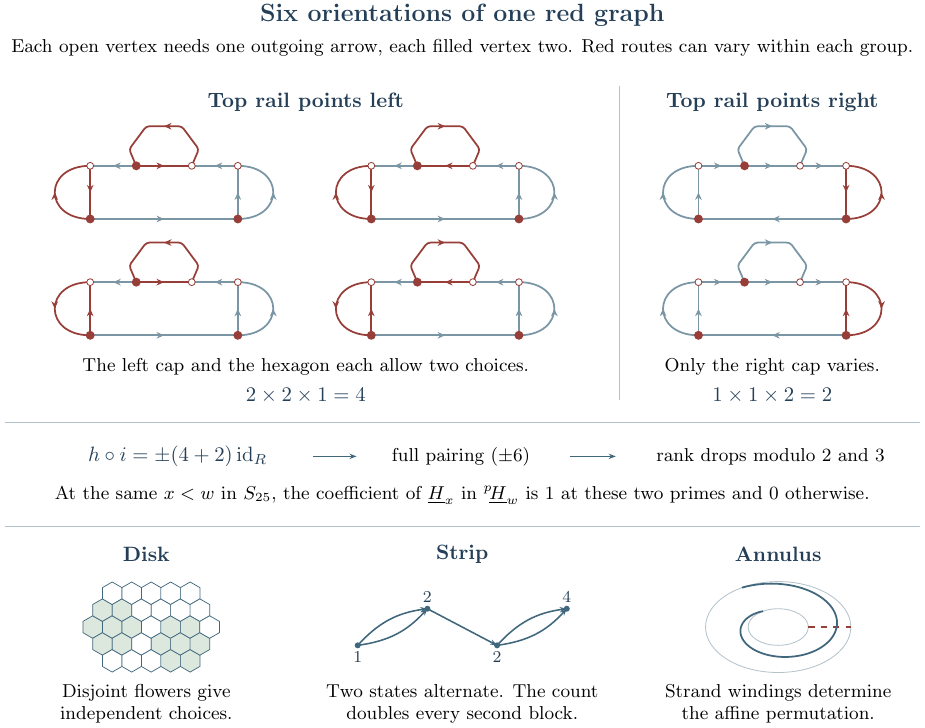}\par}

\smallskip
\noindent\textit{Dictionary for a binary web $U=W_n^{\mathrm b}$ with an aligned cut.}
Number the legs clockwise from the cut. The boundary weight $\nu_j$ is $1$ at a positive leg and $2$ at a negative leg.
\par\smallskip
{\footnotesize\setlength{\tabcolsep}{3pt}\renewcommand{\arraystretch}{1.13}
\noindent\begin{tabular}{@{}>{\raggedright\arraybackslash}p{.248\linewidth}
>{\raggedright\arraybackslash}p{.340\linewidth}
>{\raggedright\arraybackslash}p{.374\linewidth}@{}}
\toprule
\textbf{Webs and foams} & \textbf{Cyclotomic KLR projectives} & \textbf{Soergel bimodules and flags}\\
\midrule
$2r$ signed legs in matched pairs
 & Type $A_{2r-1}$, $\Lambda=3\omega_r$. The middle vertex has dimension $D=\beta_r$.
 & Flags in dimension $D=3r-\sum_{j=1}^r\nu_j$. The Weyl group is $S_D$.\\
The $34$-leg web $W_6^{\mathrm b}$
 & Type $A_{33}$, $\beta_{17}=25$ at this cut
 & $S_{25}$, of type $A_{24}$\\
Matching $R$ and the rational complement of $R$ in $U$
 & Indecomposable projectives labeled by the tableaux $T(R)$ and $T(U)$
 & Indecomposable bimodules $B_x,B_w$ over $\mathbb Q$, with $x=w_{T(R)}$, $w=w_{T(U)}$.\\
The pairing $\pm n$ loses rank modulo $p\mid n$.
 & The lift of the modular projective at $T(U)$ contains the rational projective at $T(R)$ once.
 & The middle Bott--Samelson form at $x$ has a $\Z/n\Z$ summand in its cokernel. The character gives $[\cw_x]{}^p\cw_w=1$.\\
\bottomrule
\end{tabular}\par}

\clearpage
\hypersetup{next-anchor=appendix.notation}
\section{Table of notation}\label{app:notation}

\begingroup
\footnotesize
\setlength{\tabcolsep}{5pt}
\renewcommand{\arraystretch}{1.11}
\begin{longtable}{@{}>{\raggedright\arraybackslash}p{.23\linewidth}
                      >{\raggedright\arraybackslash}p{.51\linewidth}
                      >{\raggedright\arraybackslash}p{.20\linewidth}@{}}
\toprule
Symbol & Meaning & See \\
\midrule
\endhead
\bottomrule
\endfoot
\multicolumn{3}{@{}l}{\textit{Webs, foams and counts}} \\
$W,R$ & The single flower and its matching. & \autoref{fig:flower} \\
$U,V$; $\redfoam,i$ & General webs. For a reduction $R$ of $U$, the reduction foam is $\redfoam:U\to R$ and its reflection up to sign is $i:R\to U$. & \autoref{sub:red graph} \\
$b$; $v$ & Number of boundary legs and the web grading variable. & \autoref{sub:webs-and-foams} \\
$\overline U V$, $\br{\overline U V}$ & Closure formed by gluing the reflection of $U$ to $V$, and its web bracket. For $V=U$ this closure is the double. & \autoref{sub:webs-and-foams} \\
$[2],[3]$ & Quantum integers $v+v^{-1}$ and $v^2+1+v^{-2}$. & \autoref{fig:background-web} \\
$G,\operatorname{lev}(f)$ & Red graph and the level of a selected face $f$. & \autoref{def:red graph}, \autoref{def:red-fitting} \\
$W_n,R_n$ & Marked chain and its matching. The subscript $n$ counts flowers. & \autoref{sec:chains} \\
$W_n^{\mathrm b},R_n^{\mathrm b}$ & Binary web and its matching, with prescribed absolute pairing $n$. & \autoref{sub:binary} \\
$\lambda$; $z$ & Positive pairing scalar and the endomorphism $i\redfoam$ of the web. & \autoref{thm:chain-order}, \autoref{cor:binary-order} \\
$\mathsf{U},\mathsf{D},\mathsf{A}$ & Transfer matrices for the top mark, bottom mark and extra rail hexagon, respectively. & \eqref{eq:transfer}, \autoref{sub:binary} \\
$F_j$; $v_p(n)$ & The $j$th Fibonacci number ($F_1=F_2=1$) and the exponent of the prime $p$ in $n$. & \autoref{prop:size}, \autoref{cor:log-prime} \\
\midrule
\multicolumn{3}{@{}l}{\textit{Schubert varieties and torsion}} \\
$\nu,\Lambda,\beta,D$ & Signed boundary weight, skew Howe highest weight, quiver dimension vector and common flag dimension $D=\beta_r$. & \autoref{sub:two-flags} \\
$R(\beta), R^\Lambda_A(\beta)$ & KLR algebra and its cyclotomic quotient at $\Lambda$ over $A$. & \autoref{lem:integral} \\
$T(U),T(R)$; $w_T$ & Canonical-flow-tableaux and the longest permutation in the two-flag double coset of a tableau $T$. & \autoref{cor:chain-flag-coefficient}, \autoref{lem:rectangle-two-rsk} \\
$x,w$; $\operatorname{sh}(w)$ & Matching and web-complement labels and the RSK shape of $w$. & \autoref{sub:intro-flags} \\
$H_x,\cw_x,{}^p\cw_w$ & Standard, ordinary KL and $p$-canonical Hecke basis elements. & \autoref{sub:intro-flags}, \autoref{sub:lusztig-james} \\
$[\cw_x]$; $\mathbf 1_E$ & Ordinary KL coordinate and the indicator of $E$. & \autoref{sub:intro-flags} \\
$C_x,X_x,\mathrm{IC}_A(x)$ & Schubert cell, its closure and the middle intersection complex over $A$. & \autoref{sub:local-form}, \autoref{sub:layered} \\
\midrule
\multicolumn{3}{@{}l}{\textit{Disks and strips}} \\
$H_L$; $[u]_{\dc}$ & Radius-$L$ honeycomb web and the coordinate at dual canonical basis vector $u$. & \autoref{thm:honeycomb} \\
$P_{x,y}(q),\ell,\mu(x,y)$ & Ordinary KL polynomial, Coxeter length and KL coefficient at the top allowed degree for odd length gap. & \autoref{sub:intro-arrangements} \\
$\pi,c_k,y_k$ & Reading permutation (the positions of $\word C,\word B,\word A$, in that order), strip word with $k$ middle blocks and its permutation $y_k=\pi(c_k)$. & \autoref{sec:finite} \\
$a_k,a'_k$; $*$ & Lower strip words differing in their last six letters, and the scalar state at the cut. & \autoref{sec:finite}, \autoref{sub:strip-transfer} \\
\midrule
\multicolumn{3}{@{}l}{\textit{Annuli and group cohomology}} \\
$N,C_m,u_m$ & Window size $N=2m+1$, affine permutation read from the web and its increasing-window part. & \autoref{sub:annular-reading} \\
$\rho,\theta,\lambda,t_\lambda$ & Weyl vector, highest root, translation vector $\lambda=\rho-\theta$ and its affine translation. & \autoref{sub:annular-reading} \\
$\rf,w_0,n_\lambda$ & Finite Weyl subgroup $S_N$, its longest element, and the longest element in $\rf t_\lambda\rf$. & \autoref{sub:annular-reading}, \autoref{sub:averaging} \\
$h_C(v)$ & KL polynomial for $w_0,C$ in the $v$-normalization. & \autoref{thm:affine} \\
$K_{\lambda,0}(t)$; $V_{m,p}$ & Weight-zero Kostka--Foulkes polynomial and the simple module for $\PSL_N(\F_p)$ in the cohomology bounds. & \autoref{sub:averaging}, \autoref{cor:affine} \\
\end{longtable}
\endgroup

\end{document}